\documentclass[11pt]{amsart}
\usepackage[letterpaper,textwidth=6.35in,textheight=9in,centering]{geometry}
\usepackage{amsmath,amssymb,amsthm,mathtools,mathrsfs}
\usepackage{enumitem,microtype}
\usepackage[hidelinks]{hyperref}
\usepackage{xurl,etoolbox}
\makeatletter
\patchcmd{\@maketitle}{\dimen@34\p@}{\dimen@16\p@}{}{\PackageError{layout}{Unexpected AMS title spacing}{}}
\patchcmd{\@starttoc}{\addvspace{32\p@\@plus14\p@}}{}{}{\PackageError{layout}{Unexpected AMS contents spacing}{}}
\patchcmd{\section}{\@plus\linespacing}{\@plus 2\p@}{}{}
\patchcmd{\subsection}{\@plus.7\linespacing}{\@plus 2\p@}{}{}
\patchcmd{\@starttoc}{\linespacing\@plus\linespacing}{.55\linespacing\@plus 2\p@}{}{}
\makeatother
\hypersetup{pdftitle={Global expansion and long-range asymptotics for radial Euler-Poisson flows with general pressure laws},pdfauthor={Gong Chen and Zhiwu Lin}}
\allowdisplaybreaks[3]
\makeatletter
\def\@textbottom{\vskip\z@ plus 12pt}
\@clubpenalty=\clubpenalty
\makeatother
\numberwithin{equation}{section}
\setlist[enumerate]{label=\textup{(\roman*)},leftmargin=*,itemsep=2pt,topsep=4pt,parsep=0pt,partopsep=0pt,beginpenalty=10000}
\newtheorem{theorem}{Theorem}[section]
\newtheorem{proposition}[theorem]{Proposition}
\newtheorem{lemma}[theorem]{Lemma}
\newtheorem{corollary}[theorem]{Corollary}
\theoremstyle{definition}
\newtheorem{definition}[theorem]{Definition}
\theoremstyle{remark}
\newtheorem{remark}[theorem]{Remark}
\newcommand{\dd}{\,\mathrm d}
\newcommand{\R}{\mathbb R}
\renewcommand{\AA}{\mathcal A}
\newcommand{\YY}{\mathcal Y}
\newcommand{\JJ}{\mathcal J}
\newcommand{\TT}{\mathcal T}
\newcommand{\pa}{\partial}
\newcommand{\XX}{\mathcal X}
\newcommand{\ip}[2]{\left\langle #1,#2\right\rangle}
\newcommand{\proofstep}[1]{\par\addvspace{.25\baselineskip}\noindent\textit{#1.}\nobreak\ }
\title[Expansion for general equations of state]{Global expansion and long-range asymptotics for\\
radial Euler--Poisson flows with general pressure laws}
\author{Gong Chen}
\address{School of Mathematics, Georgia Institute of Technology, Atlanta, Georgia 30332, USA}
\email{gc@math.gatech.edu}
\author{Zhiwu Lin}
\address{School of Mathematical Sciences, Fudan University, Shanghai 200433, China}
\email{zwlin@fudan.edu.cn}
\date{}

\newcommand{\HD}{\mathcal H_{\rm div}}
\newcommand{\HQ}{\mathcal H_Q}
\newcommand{\J}{\mathcal J_{\rm div}}
\newcommand{\RR}{\mathcal R}
\newcommand{\NN}{\mathcal N}
\newcommand{\GG}{\mathcal G}
\newcommand{\FF}{\mathcal F}
\newcommand{\aaa}{\mathfrak a}
\newcommand{\eps}{\varepsilon}

\begin{document}

\begin{abstract}
We consider the radial Euler--Poisson equations for a gas with a physical-vacuum boundary, allowing pressure laws with any fixed vacuum exponent $\gamma>1$, including the full Chandrasekhar law for white dwarfs. Given an admissible density profile of any mass, we prove that the initial velocity $u_0(R)=HR$ yields a global classical expanding solution for all sufficiently large $H$. The initial data need not be close to equilibrium. The same holds for $u_0(R)=Hw(R)$ if $w'>0$ and $w(|X|)X/|X|$ is a smooth radial vector field. The key observation is that the principal pressure term in the equation for the radial divergence of the deformation is a positive multiple of a fixed Jacobi operator. We exploit this structure to derive weighted energy estimates at fractional regularity and recover regularity at the center by an interior comparison argument. The Jacobi framework may also apply to more general radial Euler--Poisson dynamics.

For $u_0(R)=HR$, we compute the first correction to the asymptotic velocity as $H\to\infty$. Its coefficient involves an integral of the pressure coefficient over the densities attained along the free motion of each shell. For fixed $H$, we derive asymptotic expansions of the particle trajectories by comparing the decay of gravity with that of the pressure force, as determined by the pressure law near vacuum. At $\gamma=4/3$, both forces contribute to the logarithmic term in the position. We also obtain the limit of the rescaled density from mass conservation.

If $P(\rho)=O(\rho^{4/3})$ at high density, energy conservation gives a necessary lower bound on $H$ that becomes arbitrarily large along a sequence of density profiles of fixed mass and outer radius, provided the mass is sufficiently large. For the full Chandrasekhar law, we prove this for every mass strictly above the Chandrasekhar mass and indicate how the construction extends to the critical mass.

\end{abstract}
\maketitle

\setcounter{tocdepth}{1}
\tableofcontents


\section{Introduction and main results}\label{s:intro}
We study the expansion of a spherically symmetric gas under its own
pressure and gravity. Given an initial density with a physical-vacuum
boundary, we prescribe the radial velocity $u_0(R)=HR$. For every
admissible density of finite mass we prove that the gas expands for
all time if $H$ is sufficiently large. In particular,  the density need not be close to an equilibrium or a particular expanding solution, and the mass may be arbitrarily large. The required size of $H$ depends on the prescribed density and pressure law.

Our principal example is a nonrotating white dwarf. In hydrostatic
equilibrium its mass is bounded by the Chandrasekhar
mass~\cite{Chandrasekhar1931,Chandrasekhar1935}. The pressure is
due to electron degeneracy and satisfies, in nondimensional units,
\begin{equation}\label{e:examples}
 \begin{gathered}
 P'_{\mathrm{Ch}}(\rho)=\frac{4\rho^{2/3}}{3\sqrt{1+\rho^{2/3}}},\\
 P_{\mathrm{Ch}}(\rho)=\frac45\rho^{5/3}(1+O(\rho^{2/3}))
       \quad(\rho\to0),\qquad
 P_{\mathrm{Ch}}(\rho)=\rho^{4/3}(1+o(1))
       \quad(\rho\to\infty).
 \end{gathered}
\end{equation}
Thus the $4/3$ approximation describes a dense interior, while the
$5/3$ law describes the dilute region near the surface. During
expansion the interior passes through intermediate densities before
becoming dilute. A single polytropic law does not describe this
evolution over the full density range.

For the full law \eqref{e:examples}, we constructed in
\cite{ChenLinCollapse} solutions that collapse in finite time for
each mass in a small interval above the Chandrasekhar mass. At the
same masses Theorem~\ref{t:physical-main} gives solutions that expand
for all time. With a further regularity argument at vacuum one can
even take the density of a collapsing solution at a fixed time before
collapse and obtain global expansion by prescribing the new velocity
$u_0(R)=HR$ with $H$ sufficiently large.


For polytropic gases, earlier constructions start near an expanding affine or stellar motion~\cite{HJEuler,HJGW,HJL,SS}, or prescribe a
small initial density~\cite{HJ,PHJ}.  A polytropic pressure force
separates into a time factor and a spatial profile under a uniform
dilation. This separation generally fails. For example, under the Chandrasekhar law \eqref{e:examples}, the spatial profile itself changes under dilation. 
Instead we estimate the deviation from the free motion of the
prescribed density. We compare the
solution directly with the free motion determined by the initial
velocity $u_0(R)=HR$, under which a shell initially at radius $R$
moves to $(1+Ht)R$ at time $t$.

To estimate the deviation from this motion, we use the radial
divergence of the deformation. It satisfies a wave equation whose
principal spatial part is a fixed Jacobi operator multiplied by a
positive coefficient. 
Taking the divergence of the gravitational force differentiates the
enclosed mass and thus introduces the density. When the density
vanishes like a noninteger power of the distance to the surface,
its boundary regularity gives an upper bound on the order of the
energy estimate. The product estimates for the nonlinear pressure
term give a lower bound. For some vacuum exponents there is no
integer between these bounds. The Jacobi expansion then allows us
to close the energy estimate at a fractional order in this range.

We further study the asymptotic behavior of these expanding solutions. Each material shell has a limiting velocity. With the initial density fixed, the leading $H^{-1}$ correction to limiting velocity involves
the full pressure law between vacuum and the initial density of
each shell. To compute its first
correction for large $H$, we integrate the forces along the free
motion. This integral samples the pressure law from the initial
density of the shell down to zero. For fixed $H$, the vacuum exponent determines how fast the pressure force decays
as $t\to\infty$. At $\gamma=4/3$ the leading pressure and
gravitational terms both have order $t^{-2}$ and both contribute to
the logarithmic term in the position.  We also prove convergence of the rescaled density.
For the Chandrasekhar law, the large-$H$ correction therefore retains
the full constitutive law, whereas the late-time pressure follows its dilute $5/3$ behavior.

Finally, we also illustrate that in general the mass and outer radius alone do not determine a
sufficient velocity threshold in Theorem~\ref{t:physical-main}. Indeed, suppose that
$P(\rho)=O(\rho^{4/3})$ at high density. At sufficiently large fixed
mass, concentrating the gas near the center while keeping the outer
radius fixed forces the necessary expansion rate to tend to infinity, see Proposition~\ref{p:mass-radius-obstruction}.

\subsection{The equation of state and the physical vacuum}

Let $\rho$, $v$, and $\Phi$ denote the density, velocity, and
gravitational potential. For a pressure law $P$ and gravitational
constant $G>0$, the Euler--Poisson equations in $\R^3$ read
\begin{equation}\label{e:Euler}
 \begin{aligned}
 \rho_t+\nabla_X\!\cdot(\rho v)&=0,\\
 \rho(v_t+v\cdot\nabla_Xv)+\nabla_XP(\rho)&=-\rho\nabla_X\Phi,\\
 \Delta_X\Phi&=4\pi G\rho,\qquad \Phi(t,X)\longrightarrow0\quad(|X|\to\infty)\,.
 \end{aligned}
\end{equation}
Under spherical symmetry the gas occupies the ball $|X|<R_b(t)$
and $v(t,X)=u(t,R)X/R$, where $R=|X|$. We assume
\begin{equation}\label{e:EOS}
 P(0)=0,\qquad P'(\rho)=\rho^\beta A(\rho^\beta),\qquad
 \beta=\gamma-1>0,\qquad A\in C^\infty([0,\infty)),\quad A>0.
\end{equation}
In the expanding solutions constructed below, the density decreases
along each particle path. It therefore suffices to prescribe the
pressure law up to the maximum initial density, see
Corollary~\ref{c:local-EOS}.
In particular, for a polytrope $P(\rho)=K\rho^\gamma$, the coefficient
$A=K\gamma$ is constant and  the Chandrasekhar law \eqref{e:examples}
has $\beta=2/3$ and $A(w)=4/(3\sqrt{1+w})$. We use this expression
in Subsection~\ref{s:white-dwarf} to compute the correction to the
asymptotic velocity.

For the pressure law \eqref{e:EOS}, the specific enthalpy is
\begin{equation}\label{e:enthalpy}
 h(\rho)=\int_0^\rho\frac{P'(s)}s\dd s
       =\frac1\beta\int_0^{\rho^\beta} A(q)\dd q.
\end{equation}
Expanding $A(q)=A(0)+O(q)$ at $q=0$ in \eqref{e:EOS} and \eqref{e:enthalpy} gives, as $\rho\to0$,
\begin{equation}\label{e:vac-asymptotics}
 h(\rho)=\frac{A(0)}\beta\rho^\beta+O(\rho^{2\beta}),\qquad
 P(\rho)=\frac{A(0)}{1+\beta}\rho^{1+\beta}+O(\rho^{1+2\beta}).
\end{equation}
The physical-vacuum condition is
\begin{equation}\label{e:PV}
 0<-\pa_Rh(\rho)(t,R_b(t)^-)<\infty.
\end{equation}
This is equivalent to the usual condition on the squared sound
speed $P'(\rho)$. Indeed,
\[
 \begin{aligned}
 \partial_RP'(\rho)
 &=\bigl[A(\rho^\beta)+\rho^\beta A'(\rho^\beta)\bigr]
       \partial_R(\rho^\beta),\qquad
 \partial_Rh(\rho)=\beta^{-1}A(\rho^\beta)
       \partial_R(\rho^\beta),
 \end{aligned}
\]
so $\partial_RP'(\rho)=\beta\,\partial_Rh(\rho)$ at vacuum.
We refer to $\gamma$ as the \emph{vacuum exponent} and keep it fixed
when choosing the initial velocity. By \eqref{e:vac-asymptotics} it
is the exponent of the pressure at zero density.

\subsection{Global expansion from a prescribed density}
We choose a material coordinate $a\in[0,1]$ in which $a=1$
labels the vacuum boundary. Write
\begin{equation}\label{e:alpha-p}
 \alpha=\beta^{-1}>0,\qquad p=3\beta=\frac3\alpha,\qquad \nu=\min\{1,p/2\}.
\end{equation}
Let $\mathrm B$ denote Euler's beta function. For a prescribed mass $M>0$, set
\begin{equation}\label{e:reference}
 I_\alpha=\int_0^1a^2(1-a^2)^\alpha\dd a
          =\frac12\mathrm B(3/2,\alpha+1),\qquad
 \kappa=\left(\frac{M}{4\pi I_\alpha}\right)^{1/\alpha},\qquad
 \bar\rho(a)=\kappa^\alpha(1-a^2)^\alpha.
\end{equation}
The label $a\in[0,1]$ is assigned through the enclosed mass
\begin{equation}\label{e:mass}
 m(a)=4\pi\int_0^a\bar\rho(s)s^2\dd s,\qquad m(1)=M.
\end{equation}
For an initial density $\rho_*$ of mass $M$, the shell $a$ starts
at the radius $r_*(a)$ enclosing mass $m(a)$, as in
\eqref{e:relabel-main}. Thus different physical densities of the
same mass can be compared in the same coordinate. The particle
radius $r(t,a)$ and the density at that radius satisfy
\begin{equation}\label{e:material}
 \rho(t,a)=\frac{\bar\rho(a)a^2}{r(t,a)^2r_a(t,a)},\qquad
 r_{tt}+\frac{\pa_a h(\rho)}{r_a}+\frac{Gm(a)}{r^2}=0.
\end{equation}
To state uniform estimates up to the center, put $z=a^2$ and set
\begin{equation}\label{e:X-spaces}
 \XX_j=\{a\phi(a^2):\phi\in C^j([0,1]_z)\},\qquad
 \|a\phi(a^2)\|_{\XX_j}=\|\phi\|_{C^j_z},\qquad j=0,1.
\end{equation}
For $F(a)=a\phi(a^2)$, both $F_a=\phi+2a^2\phi'$ and
$(F/a)_a=2a\phi'$ are continuous up to $a=0$. In particular,
convergence in $\XX_1$ implies convergence of $F$ and $F/a$ in
$C^1_a([0,1])$.

\begin{theorem}\label{t:physical-main}
Assume \eqref{e:EOS}, with any fixed $\gamma>1$.
Let $\rho_*(R)>0$ for $0\le R<R_*$ have mass
$M\in(0,\infty)$. Suppose that $\rho_*^{\gamma-1}$ is smooth
on $[0,R_*]$, defines a smooth radial function near the origin,
and satisfies
\begin{equation}\label{e:physical-data-hyp}
 \rho_*(R_*)^{\gamma-1}=0,\qquad
 -\left.\frac{d}{dR}\bigl(\rho_*^{\gamma-1}\bigr)
 \right|_{R=R_*}>0.
\end{equation}
There is $H_{\rm suff}<\infty$, depending on the fixed density,
$G$, $\gamma$, and the pressure law, such that the data
\begin{equation}\label{e:physical-data}
 \rho(0,R)=\rho_*(R),\qquad
 u(0,R)=HR,\qquad H\ge H_{\rm suff},
\end{equation}
generate a global solution, unique in the divergence energy
class of Definition~\ref{d:divergence}.
Let $r_*$ be the increasing initial material radius determined by
\begin{equation}\label{e:relabel-main}
 4\pi\int_0^{r_*(a)}\rho_*(R)R^2\dd R=m(a).
\end{equation}
Then the following assertions hold, with constants $c,C>0$
independent of $H\ge H_{\rm suff}$.
\begin{enumerate}
\item
The equations hold classically in the positive-density interior.
At every finite time the velocity, $\rho^\beta$, and the enthalpy
are $C^1$ up to the moving boundary, where \eqref{e:PV} holds.
Near the boundary $\rho\sim(R_b-R)^\alpha$, and for
$1<\gamma\le2$ the density itself is $C^1$ up to the boundary.

\item
The particle radius and velocity satisfy
\begin{equation}\label{e:physical-geometry-main}
 c(1+Ht)\le r/a,r_a\le C(1+Ht),\qquad
 cH\le r_t/a,r_{ta}\le CH,
\end{equation}
and
\begin{equation}\label{ag:e:ballistic-main}
 \sup_{t\ge0}\left(
 \left\|\frac{r(t)}{1+Ht}-r_*\right\|_{\XX_1}
 +\left\|\frac{r_t(t)}H-r_*\right\|_{\XX_1}
 \right)\le CH^{-2}.
\end{equation}

\item
There is $v_\infty\in\XX_1$ such that
\begin{equation}\label{e:v-margins}
 \begin{gathered}
 v_\infty/a\ge cH,\qquad (v_\infty)_a\ge cH,\\
 r_t\longrightarrow v_\infty,\qquad
 r/t\longrightarrow v_\infty
 \quad\hbox{in }\XX_1.
 \end{gathered}
\end{equation}

\item
For fixed parameters, the data \eqref{e:physical-data} have an open
neighborhood at fixed mass in the topology \eqref{e:initial-topology}.
The corresponding solutions expand globally, satisfy \eqref{e:PV},
and have $r_t/a,r_{ta}>0$ and an asymptotic velocity in $\XX_1$.
For perturbed data the right-hand side of \eqref{ag:e:ballistic-main}
is $C(H^{-2}+d_{\rm in})$, where $d_{\rm in}$ is the initial distance
in \eqref{e:initial-topology} (Proposition~\ref{p:openness}).
\end{enumerate}
\end{theorem}
For the higher regularity estimates below we may increase $H_{\rm suff}$
at finitely many orders. Theorem~\ref{t:velocity-shape} also allows
initial velocities $u_0(R)=Hw(R)$, where $w'>0$ and $w(|X|)X/|X|$
is smooth across the center. In material coordinates these conditions
give
\[
 w(r_*(a))=a\omega(a^2),\qquad
 \min\omega>0,\qquad \min(\omega+2z\omega_z)>0.
\]
The free motion is now $r^0(t,a)=r_*(a)+Ht\,a\omega(a^2)$.
By \eqref{e:shape-free-close},
$\|(r-r^0)/(1+Ht)\|_{\XX_1}\le CH^{-2}$ uniformly in time.

\subsection{The full pressure law and the asymptotic velocity}
Fix $\rho_*$ and take $u_0(R)=HR$. As $H\to\infty$ with the
physical parameters fixed, Proposition~\ref{p:large-H-impulse} gives
\begin{equation}\label{e:impulse-main}
 \begin{split}
 v_\infty&=Hr_*+H^{-1}\mathcal I_*+O_{\XX_0}(H^{-3}),\\
 \mathcal I_*&=-\frac{A_{\rm av}(w_0)}{\beta p}
                    \frac{(w_0)_a}{(r_*)_a}-\frac{Gm}{r_*^2},\qquad
 A_{\rm av}(w)=\int_0^1A(\zeta w)\dd\zeta.
 \end{split}
\end{equation}
Here $w_0=\rho_*(r_*(a))^\beta$. Along the free motion, the density
power on shell $a$ is $(1+Ht)^{-p}w_0(a)$. Integrating the pressure
force over time therefore averages $A$ over $[0,w_0(a)]$. The two
terms in $\mathcal I_*$ also recover the initial internal and
gravitational energies of \eqref{e:initial-energy-components} through
the identity $\int r_*\mathcal I_*\dd m=U_*+W_*$.

A different coefficient appears if $H$ is held fixed and
$t\to\infty$. The pressure acceleration then has order $t^{-1-p}$
and its coefficient involves $A(0)$. In particular, the $5/3$ power
in \eqref{e:examples} determines the leading pressure contribution
to the long-time trajectories of a white dwarf.

\subsection{Higher regularity and trajectory asymptotics}
For $1<\gamma\le5/3$ the trajectories can also be estimated in
weighted Sobolev norms. Write $\mathfrak a=4z(1-z)$ and
$\varpi_\alpha=z^{5/2}(1-z)^{\alpha+1}$. At integer orders
$s\ge0$, $\HQ^s$ is the completion of the polynomials in the norm
\begin{equation}\label{e:H-def}
 \|q\|_{\HQ^s}^2\sim\sum_{j=0}^s\int_0^1
       \varpi_\alpha\mathfrak a^j|\pa_z^jq|^2\dd z.
\end{equation}
For real $s\ge0$ we define $\HQ^s$ by its Jacobi coefficients as in
Subsection~\ref{s:reconstruction}. Appendix~\ref{s:dyadic} proves
the equivalence \eqref{e:H-def} at integer orders.

For $\alpha\ge3/2$ and $s>\alpha+2$, define
\begin{equation}\label{e:primitive-spaces}
 \TT q(z)=\int_0^zq(y)\dd y,\qquad
 \AA^s=\{b+\TT q:b\in\R,\ q\in\HQ^s\},\qquad
 \|b+\TT q\|_{\AA^s}=|b|+\|q\|_{\HQ^s},
\end{equation}
and
\begin{equation}\label{e:Y-def}
 \YY_s=\{a\phi(a^2):\phi\in\AA^s\},\qquad
 \|a\phi(a^2)\|_{\YY_s}=\|\phi\|_{\AA^s}.
\end{equation}
The embedding $\AA^s\hookrightarrow C^1_z$ gives
\begin{equation}\label{e:Cstar}
 \|F/a\|_{C^1_a([0,1])}+\|F_a\|_{L^\infty_a([0,1])}
       \le C\|F\|_{\YY_s}.
\end{equation}

For $\alpha\ge3/2$, let $N$ be the smallest even integer strictly
larger than $\alpha+4$. We use order $N$ on the full material interval, so that
\begin{equation}\label{e:N-choice}
 N=2\left\lfloor\frac{\alpha+4}{2}\right\rfloor+2,
 \qquad s_*=N-2.
\end{equation}
Thus $N=6$ for $3/2\le\alpha<2$, and
\begin{equation}\label{e:order-conditions}
 N\text{ is even},\qquad N>\alpha+4,\qquad s_*>\alpha+2.
\end{equation}

\begin{corollary}\label{c:physical-weighted}
Let $1<\gamma\le5/3$. The solution of Theorem~\ref{t:physical-main} belongs to the solution class of Definition~\ref{d:strong}, and its enthalpy has two continuous spatial derivatives up to the boundary. Moreover, $v_\infty\in\YY_N$, the two convergences in \eqref{e:v-margins} hold in $\YY_N$, and \eqref{ag:e:ballistic-main} holds with $\XX_1$ replaced by $\YY_N$.

The expanding class is open in \eqref{e:Cauchy-topology}, with the continuous-dependence conclusions of Proposition~\ref{p:terminal-continuity}.
\end{corollary}

Lemma~\ref{l:gravity} verifies that the chosen order is admissible,
and Subsection~\ref{s:high-transfer} proves the corresponding
$\HQ^r$ estimates. Constants in these norms may depend on the fixed
density, pressure law, exponent, and normalization. In the stated
large-$H$ estimates they are independent of $H\ge H_{\rm suff}$.

The limit $v_\infty$ determines the leading terms of the acceleration
along the shell $a$. In terms of the limiting density power $W_\infty$,
their coefficients are
\begin{equation}\label{e:physical-terminal-coefficients}
 W_\infty=\left[\frac{\bar\rho(a)a^2}{v_\infty(a)^2(v_\infty)_a(a)}\right]^\beta,
 \qquad \mathcal G_\infty=\frac{Gm}{v_\infty^2},\qquad
 \mathcal P_\infty=-\frac{A(0)}\beta\frac{(W_\infty)_a}{(v_\infty)_a}\,.
\end{equation}
The quotients are understood by continuity at $a=0$.
Proposition~\ref{p:terminal-pressure-all} shows that $(W_\infty)_a$
extends continuously to $a=1$, and that $\mathcal G_\infty$ and
$\mathcal P_\infty$ belong to $\XX_0$ for every $\gamma>1$.
If $1<\gamma\le5/3$, both belong to $\YY_{s_*}$.

Whenever the remainder in the acceleration has an integrable first
time moment, the position has a limit $r_\infty$ after subtraction
of the linear motion and the force corrections. We call $r_\infty$
the \emph{position shift}. We use the time units fixed in
Subsection~\ref{ss:notation} for all logarithms.

\begin{theorem}\label{t:main-asymptotics}
Assume the hypotheses of Theorem~\ref{t:physical-main}. Let
$p=3(\gamma-1)$, where $\gamma$ is the vacuum exponent in
\eqref{e:EOS}. Fix $H$ sufficiently large at the regularity orders
specified below. Then the following assertions hold as $t\to\infty$.
\begin{enumerate}
\item At global order $N$, if $1<p\le2$, there is
$r_\infty\in\YY_{s_*}$ such that
\begin{align}
 r_t&=v_\infty+\mathcal G_\infty/t
      +O_{\YY_{s_*}}(t^{-p}+t^{-2}\log t),\label{e:main-velocity}\\
 r&=tv_\infty+\mathcal G_\infty\log t+r_\infty
      +O_{\YY_{s_*}}(t^{1-p}+t^{-1}\log t).\label{e:main-position}
\end{align}
Moreover,
\begin{equation}\label{e:main-density}
 \frac{t^3\rho(t,a)}{\bar\rho(a)}
 =\frac1{(v_\infty/a)^2(v_\infty)_a}
       +O_{\HQ^{s_*}}(t^{-1}\log t).
\end{equation}
\item At global order $N$, if $p=1$, there is
$r_\infty\in\YY_{s_*}$ such that
\begin{align*}
 r_t&=v_\infty+(\mathcal G_\infty-\mathcal P_\infty)/t
                  +O_{\YY_{s_*}}(t^{-3/2}),\\
 r&=tv_\infty+(\mathcal G_\infty-\mathcal P_\infty)\log t+r_\infty
                  +O_{\YY_{s_*}}(t^{-1/2}).
\end{align*}
\item At global order $N$, if $0<p<1$, then
\begin{align*}
 r_t&=v_\infty-\mathcal P_\infty t^{-p}/p
                  +o_{\YY_{s_*}}(t^{-p}),\\
 r&=tv_\infty-\frac{\mathcal P_\infty}{p(1-p)}t^{1-p}
                  +o_{\YY_{s_*}}(t^{1-p}).
\end{align*}
If $2/3<p<1$, there is in addition a position shift after subtracting
the displayed pressure correction and $\mathcal G_\infty\log t$,
with error $O_{\YY_{s_*}}(t^{1-3p/2}+t^{-p})$.
\item If $p>2$, the basic physical class gives
$r_\infty\in\XX_0$ and
\begin{align}
 r_t&=v_\infty+\mathcal G_\infty/t
       +O_{\XX_0}(t^{-2}\log t),\label{ag:e:largep-velocity-main}\\
 r&=tv_\infty+\mathcal G_\infty\log t+r_\infty
       +O_{\XX_0}(t^{-1}\log t).\label{ag:e:largep-position-main}
\end{align}
The density satisfies \eqref{e:main-density} in $C^0_z$.
For $2<p\le3$, the same trajectory expansions hold in $\XX_1$
under the hypotheses of Proposition~\ref{p:C1-force-extension}.
\end{enumerate}
\end{theorem}
We make some comments on this theorem before closing this subsection. 

We actually further show that for $0<p\le2$, the expansions in parts~\textup{(i)--(iii)} also
hold for initial data of finite regularity, with the weighted norms
and smallness conditions specified in Theorems~\ref{t:quantitative}
and~\ref{t:frozen-profile}. For smooth data in this range, one may
prescribe finitely many admissible integer orders $j\ge N$ and then
choose a single $H$ large enough for all of them, see
 Corollary~\ref{c:finite-orders}.

It is observed that higher weighted regularity allows us to determine the position shift
for smaller values of $p$. At order $N+2$, subtracting the leading
pressure and gravitational terms from the acceleration leaves an
error $O(t^{-1-2p})$ for $0<p<1$. Its first time moment is finite
when $p>1/2$, which gives the constant term $r_\infty$ in the
position. At order $N+4$, subtracting a second pressure term gives
the position shift also for $1/3<p\le1/2$. We refer to 
Theorem~\ref{t:other-asymptotics} for more details.

At $p=1/2$, the leading pressure term gives the correction
$-4\mathcal P_\infty\sqrt t$ to the shell radius in
part~\textup{(iii)}. The coefficient of the next pressure term
depends on this first correction to the motion and on $A'(0)$.
This second term has the same $t^{-2}$ decay as gravity in the
acceleration, so both contribute to the coefficient of $\log t$
in the position. At $p=1$, the leading pressure term itself has
order $t^{-2}$ and contributes to the logarithm along with gravity.

The leading motion $r/t\to v_\infty$ also determines the limiting
density profile. Indeed, mass conservation \eqref{e:material} gives
\[
 \frac{t^3\rho(t,a)}{\bar\rho(a)}
 =\left(\frac{ta}{r(t,a)}\right)^2\frac{t}{r_a(t,a)}.
\]
The right-hand side defines the quotient at the vacuum boundary,
where $\bar\rho$ vanishes. By \eqref{e:v-margins}, $r/(ta)$ and
$r_a/t$ converge to $v_\infty/a$ and $(v_\infty)_a$, respectively.
Corollary~\ref{c:factored-density-C1} gives a rate of convergence
for the density and its first derivative in $z=a^2$. For $t\ge2$,
\begin{equation}\label{e:main-C1-density}
 \left\|\frac{t^3\rho}{\bar\rho}
       -\frac{1}{(v_\infty/a)^2(v_\infty)_a}\right\|_{C^1_z}
 \le C
 \begin{cases}
   t^{-p/2},     & 0<p<2,\\
   t^{-1}\log t, & 2\le p\le3.
 \end{cases}
\end{equation}
The basic regularity at the center suffices for this density estimate
throughout $0<p\le3$. For $0<p\le2$, the estimate holds at weighted
order $N$. At order $N+2$, the rate improves to $t^{-p}$ for $0<p<1$
and to $t^{-1}\log t$ for $p=1$. For $2<p\le3$, the density estimate
uses the global weighted order $r$ in \eqref{e:C1-extension-order}.
With this same global order and interior estimates of order six,
Proposition~\ref{p:C1-force-extension} gives the trajectory
expansions in part~\textup{(iv)} in $\XX_1$.

\subsection{Earlier work and the present results}\label{ss:literature}
For compressible Euler flow without gravity, Serre~\cite{Serre1997}
and Grassin~\cite{Grassin} proved global existence for sufficiently
expanding velocities in suitable smooth regimes. For compact gases
with a physical-vacuum boundary, Sideris~\cite{Sideris} constructed
affine motions, and Had\v zi\'c--Jang~\cite{HJEuler} and
Shkoller--Sideris~\cite{SS} proved stability of expanding affine
flows, the latter for every $\gamma>1$.
Parmeshwar--Had\v zi\'c--Jang~\cite{PHJ} constructed expanding flows from small,
otherwise general physical-vacuum densities and nearly linear outward
velocities. Their construction does not require an affine background.
These constructions for physical-vacuum gases assume a polytropic
pressure law. For other classes of expanding Euler flows we refer to
Serre~\cite{Serre}.

In the presence of gravity, the polytropic exponent $4/3$ admits the
homologous stellar motions of Goldreich--Weber~\cite{GW}.
Fu--Lin~\cite{FuLin1998} constructed particular solutions that
expand indefinitely below a critical mass. Had\v zi\'c--Jang~\cite{HJGW}
proved radial nonlinear stability of expanding Goldreich--Weber
stars. Had\v zi\'c--Jang--Lam~\cite{HJL} proved nonradial stability
of linearly expanding stars, as well as stability of self-similarly
expanding stars under their parameter, irrotationality, and
codimension-four assumptions.

Outside the Goldreich--Weber family,
Had\v zi\'c--Jang~\cite{HJ}
constructed nonradial Euler--Poisson flows with small, compactly
supported density near affine Euler motions,
for $1<\gamma<5/3$ subject to a weighted gravitational regularity
condition. In \cite[Remark~4.6]{PHJ}, Parmeshwar--Had\v zi\'c--Jang
note that their small-density construction extends to both the
attractive and repulsive Euler--Poisson systems for
$\gamma=1+1/n$, $n\ge2$, or $1<\gamma<14/13$.
In the same exponent range, Parmeshwar~\cite{PHJNbody}
proved global existence of multiple expanding self-gravitating
fluid bodies with small initial densities and suitably separated
initial positions and outgoing velocities.
Lai--Yuan~\cite{LY} proved radial smooth expansion for
$1<\gamma<3/2$ with noncompact finite-mass density and structural
assumptions on the data.

In the radial setting of Theorem~\ref{t:physical-main} it is enough
to prescribe a sufficiently large outward velocity for the given density.
After rescaling by this velocity, both forces enter the equation
with coefficients of order $H^{-2}$. The rescaling of time and
pressure in Corollary~\ref{c:small-density} gives a small-density
version of the same result.

General pressure laws, including white-dwarf laws, have also been
studied near equilibria and in weak solution classes.
Luo--Smoller~\cite{LS} treated stability of rotating and nonrotating
equilibria under their variational and evolution assumptions.
Lin--Wang--Zhu~\cite{LWZ} proved conditional orbital stability under
nonradial weak flows and constructed stable radial global weak flows
near linearly stable equilibria, assuming a nonzero mass derivative
along the equilibrium family. Chen--He--Wang--Yuan~\cite{CHWY}
and Chen--Huang--Li--Wang--Wang~\cite{CHLWW} constructed radial
finite-energy solutions for polytropic and general pressure laws,
respectively. Cheng--Cheng--Lin~\cite{CCL} obtained weak solutions in specified mass--energy
regimes and virial expansion under additional regularity assumptions.
We use their sharp variational constants in the concentration
argument of Section~\ref{s:threshold}.

For pressureless Euler--Poisson equations,
Engelberg--Liu--Tadmor~\cite{ELT} established critical-threshold
criteria. Huang--Yao~\cite{HuangYao} classified radial dust
trajectories and constructed gaseous collapse from suitable
collapsing dust motions. In a gas the pressure gradient couples neighboring shells.
Control of their separation requires an estimate for a spatial
derivative of the motion.

The local theory of the physical vacuum combines weighted estimates
at the free boundary with Sobolev estimates in the interior, see~\cite{JM1D,JM,CS,LXZ,GL,IT} and~\cite[Remark~2.8]{HJ}.
Here the weighted Jacobi energy controls the radial divergence of
the deformation on the full material interval. Near the center we
also solve the divergence equation in Cartesian coordinates. The
two solutions agree on an interior ball, which gives the additional
derivative bounds needed to estimate the pressure force there, see  Lemma~\ref{l:center-local-comparison}. 
Jacobi operators appear in Kopal's work on radial oscillations of
hydrostatic stellar models,  see~\cite{Kopal1948}
and~\cite{Kopal1950}, and in Makino's Nash--Moser construction of
spherically symmetric Euler--Poisson flows~\cite{Makino2015}.
Vasil et al.~\cite{Vasil2019} use Jacobi polynomials to construct
radial bases adapted to regularity at the origin. To estimate the
nonlinear pressure term in Proposition~\ref{p:exact} at fractional
orders, we need bounds for products, smooth compositions, and
commutators with the coefficient of the Jacobi operator. In
Appendix~\ref{s:dyadic} we derive these bounds from the localized
Jacobi kernels of~\cite{PX} and the decompositions of~\cite{KPX}.

\subsection{Main ideas of the proof}\label{ss:proof-ideas}
In the absence of forces, the data $u_0(R)=HR$ give
$r^0(t,a)=(1+Ht)r_*(a)$. To compare the solution with this motion,
write
\[
 \lambda=L(1+Ht),\qquad \tau=\log(1+Ht),\qquad
 r=\lambda a\eta(\tau,z),\qquad z=a^2,
\]
with $L>0$ fixed. Then $r^0/(\lambda a)=r_*/(La)$ is independent
of $\tau$. To prevent concentration at the origin and crossing of
neighboring shells, we need lower bounds on $r/(\lambda a)=\eta$
and $r_a/\lambda=\eta+2z\eta_z=:f$, respectively.

\proofstep{The divergence equation}
The pressure coefficient depends on $f$ and hence on the derivative
of $\eta$. We take the radial divergence $S$ as the unknown. Both
$\eta$ and $f$ are recovered without differentiating $S$, through the identities
\[
 S=3\eta+2z\eta_z,\qquad
 \eta(z)=\int_0^1 q^2S(zq^2)\dd q,\qquad f=S-2\eta.
\]
Proposition~\ref{p:exact} shows that the second derivative of $S$
and the linear drift in the pressure term combine into a positive
coefficient times
\[
 \J S=4z(1-z)S_{zz}+[6-(14+4\alpha)z]S_z.
\]
The coefficient contains the pressure law and the deformation. The
Jacobi operator itself depends only on $\alpha$ and is symmetric
with weight $z^{1/2}(1-z)^{\alpha+1}$.

At the vacuum boundary the gravitational source contains
$(1-z)^\alpha$. For noninteger $\alpha$ this factor belongs to
$\HD^s$ precisely when $s<3\alpha+2$, see Lemma~\ref{l:gravity},
whereas the products in the pressure term require $s>\alpha+2$.
For small $\alpha$ there is no integer between these bounds. By
expanding in Jacobi polynomials we can estimate the equation at the
real order $s=2\alpha+2$, which lies strictly between them for every
$\alpha>0$, see Propositions~\ref{p:energy-global} and~\ref{p:local}.

\proofstep{Global expansion}
In logarithmic time the divergence equation has the damping term
$S_\tau$, and the pressure and gravitational terms carry the
factors $\varepsilon=\sigma^2e^{-p\tau}$ and $g_0e^{-\tau}$,
respectively. For fixed physical data,
\[
 \int_0^\infty(\varepsilon+g_0e^{-\tau})\dd\tau
 =\frac{\sigma^2}{p}+g_0=O(H^{-2}).
\]
The energy estimate retains $\varepsilon$ on the highest spatial
derivative. For the stationary reference the initial perturbation
vanishes, and Proposition~\ref{p:bootstrap} gives
\[
 \int_0^\infty\|S_\tau\|_{\HD^s}\dd\tau
 \le C(\sigma^2+g_0).
\]
Reconstructing $\eta$ and $f$ from $S$ bounds their deviations from
their initial values in $C^0_z$ by $CH^{-2}$. Taking $CH^{-2}<\frac12\min\{\inf\eta(0),\inf f(0)\}$ keeps both
$\eta$ and $f$ positive. On any finite time interval $\varepsilon$
stays positive, so the energy controls the spatial norm required for
continuation. For
$u_0(R)=Hw(R)$ one subtracts the corresponding free motion, whose
normalized time derivative is integrable.

It remains to recover ordinary spatial derivatives at the origin.
We solve the equation there with the higher interior regularity of
the data. To identify this solution with the weighted one, we
estimate their difference on a ball whose boundary moves inward at
least as fast as the acoustic characteristics of either solution.
The boundary flux is then nonpositive. Since the two solutions have
the same initial data, they agree on the shrinking ball. Its radius
decreases by only $O(H^{-1})$ over all time, so the comparison gives
the required regularity on a fixed neighborhood of the center, see
 Lemma~\ref{l:center-local-comparison} and Proposition~\ref{p:center}.

\proofstep{The asymptotic velocity for large $H$}
The $O(H^{-2})$ bound on the normalized deformation allows us to
replace the forces by their values along $r^0$ to leading order.
For the pressure force, the required time integral is
\[
 \int_0^\infty (1+Ht)^{-1-p}
       A\bigl((1+Ht)^{-p}w_0\bigr)\dd t
 =\frac1{Hp}\int_0^1A(\zeta w_0)\dd\zeta
 =\frac{A_{\rm av}(w_0)}{Hp}.
\]
This gives the pressure contribution to \eqref{e:impulse-main}.
The gravitational contribution follows from
$\int_0^\infty(1+Ht)^{-2}\dd t=H^{-1}$. The force error in $\XX_0$ is bounded by
$CH^{-2}[(1+Ht)^{-1-p}+(1+Ht)^{-2}]$. Its integral is
$O(H^{-3})$, as claimed in Proposition~\ref{p:large-H-impulse}.

\proofstep{Long-time trajectories}
For fixed $H$, the limiting deformation determines the leading
pressure and gravitational accelerations
\[
 t^{-1-p}\mathcal P_\infty,\qquad -t^{-2}\mathcal G_\infty.
\]
The gravitational acceleration gives $\mathcal G_\infty/t$ in the
velocity and $\mathcal G_\infty\log t$ in the position. Integrating
the pressure acceleration twice gives a term of order $t^{1-p}$
for $p\ne1$ and a logarithm for $p=1$. At higher weighted regularity we also compute the second pressure
term. Its order is $t^{-1-2p}$, so for $p=1/2$ it contributes to the
same logarithmic correction as gravity.

Whenever the remaining acceleration $\mathcal E$ has a finite first
time moment, the error in the position expansion is
$\int_t^\infty(s-t)\mathcal E(s)\dd s$. Section~\ref{s:forces} estimates this
integral in the norms of Theorems~\ref{t:main-asymptotics}
and~\ref{t:other-asymptotics}. Once $r/(ta)$ and $r_a/t$ converge,
mass conservation gives the limiting rescaled density.

\subsection{Organization of the paper}
The construction and the global estimates occupy
Sections~\ref{s:normalization}--\ref{s:center-lift}. We derive the
trajectory asymptotics in Section~\ref{s:forces} and prove continuous
dependence in Section~\ref{s:stability}, where we also treat general
outward velocity profiles. Section~\ref{s:threshold} gives the
concentration argument. The proofs of the Jacobi estimates and of
the energy identity for time-dependent forms are in
Appendices~\ref{s:dyadic} and~\ref{app:moving}.

\subsection{Notation}\label{ss:notation}
We use $X\in\R^3$ and $R=|X|$ for physical coordinates, and
$a\in[0,1]$, $z=a^2$ for material coordinates. Interior estimates
identify $q(z)$ with $q(|x|^2)$ on a ball $B_b\subset\R^3$.
Subscripts on Lebesgue and Sobolev norms indicate the variable of integration.

Writing $r/\lambda=a\eta(\tau,a^2)$, we denote the radial
derivative by $f=r_a/\lambda=\eta+2z\eta_z$ and the divergence
by $S=f+2\eta$. In the asymptotic analysis we write
$\mathsf R=r/a$, $\phi=\mathsf R/t$, and $U=v_\infty/a$.
The force coefficients satisfy
$\mathcal P_\infty=aP_\infty$ and
$\mathcal G_\infty=aD^{\rm g}$. Quotients by $a$ are extended
continuously to the center. The ratio $t^3\rho/\bar\rho$ at vacuum
is defined through mass conservation.

We write $X\sim Y$ for $C^{-1}Y\le X\le CY$ with a fixed
$C>0$, $F=O_{\mathcal B}(g)$ for
$\|F\|_{\mathcal B}\le C|g|$, and $F=o_{\mathcal B}(g)$ when
$\|F\|_{\mathcal B}/|g|\to0$. A subscript $T$ on the implicit
constant allows dependence on the finite time interval.
We use $[A,B]=AB-BA$,
$$\langle u,v\rangle_w=\int_0^1uv\,w\dd z,$$ and
$(q)_j=q(q+1)\cdots(q+j-1)$, with $(q)_0=1$.

\section{Normalized equations and weighted estimates}\label{s:normalization}\label{s:calculus}

We begin by introducing material coordinates. The key feature is that  after dividing the radius by the
free expansion factor and  taking its radial divergence,  the principal
pressure term in the resulting equation is a scalar multiple of a
Jacobi operator. We determine the Sobolev orders at which its
coefficients and the gravitational source can be estimated together.

\subsection{Material coordinates and the normalized radius}
Let $\rho_*$ satisfy the hypotheses of Theorem~\ref{t:physical-main}.
With the reference mass $m(a)$ from \eqref{e:mass}, define the enclosed
physical mass and its inverse by
\begin{equation}\label{e:initial-mass-inverse}
 m_*(R)=4\pi\int_0^R\rho_*(s)s^2\dd s,\qquad
 r_*(a)=m_*^{-1}(m(a)).
\end{equation}
Both mass functions are strictly increasing onto $[0,M]$.
Differentiating $m_*(r_*(a))=m(a)$ for $0<a<1$ gives
\begin{equation}\label{e:initial-density-pullback}
 \rho_*(r_*(a))\left(\frac{r_*(a)}a\right)^2r_*'(a)=\bar\rho(a).
\end{equation}
The following lemma extends the change of labels to the center and
the vacuum boundary.

\begin{lemma}\label{l:prescribed-relabeling}
Under the hypotheses of Theorem~\ref{t:physical-main}, the map $r_*$ defined by \eqref{e:relabel-main} satisfies
\[
 r_*(a)/a\in C^\infty([0,1]_z),\qquad z=a^2,\qquad
 \min_{[0,1]}\{r_*/a,r_*'\}>0.
\]
\end{lemma}
\begin{proof}
For $0<a<1$, positivity of the density gives $m_*'(r_*(a))>0$.
The inverse function theorem and \eqref{e:initial-density-pullback}
therefore give a smooth $r_*$ with
\[
 r_*'(a)=\frac{\bar\rho(a)a^2}{\rho_*(r_*(a))r_*(a)^2}>0.
\]
Near the center both densities are smooth functions of the squared
radius, with positive central values. Changing variables in the mass
integrals gives
\[
 \begin{aligned}
 m_*(R)&=R^3A_*(R^2),&
 A_*(R^2)&=4\pi\int_0^1\rho_*(Rt)t^2\dd t,\\
 m(a)&=a^3A_0(a^2),&
 A_0(z)&=4\pi\kappa^\alpha\int_0^1t^2(1-zt^2)^\alpha\dd t.
 \end{aligned}
\]
Both factors are smooth and positive near zero. Substituting
$r_*(a)=a\zeta(a^2)$ into the mass identity gives
\[
 \begin{gathered}
 \zeta(z)^3A_*(z\zeta(z)^2)=A_0(z),\qquad
 \zeta(0)=\left(\frac{A_0(0)}{A_*(0)}\right)^{1/3}>0,\\
 \pa_\zeta\bigl[\zeta^3A_*(z\zeta^2)\bigr]_{z=0}
       =3\zeta(0)^2A_*(0)>0.
 \end{gathered}
\]
The implicit function theorem gives a positive smooth $\zeta$.
Since $m_*$ is strictly increasing, $r_*(a)=a\zeta(a^2)$, and hence
$r_*'(0)=\zeta(0)>0$.

Near the surface write $d=R_*-R$ and $D=1-a^2$. The physical-vacuum
condition gives $\rho_*(R_*-d)^\beta=d\vartheta(d)$, where
$\vartheta$ is smooth and $\vartheta(0)>0$. Integrating from the
shell to the surface in each coordinate gives
\begin{align}
 M-m_*(R_*-d)&=d^{\alpha+1}B_*(d),\notag\\
 B_*(d)&=4\pi\int_0^1s^\alpha\vartheta(ds)^\alpha(R_*-ds)^2\dd s,
 \label{e:prescribed-tail}\\
 M-m(a)&=D^{\alpha+1}B_0(D),\notag
\end{align}
where
\[
 B_0(D)=2\pi\kappa^\alpha\int_0^1s^\alpha(1-Ds)^{1/2}\dd s,
 \qquad
 B_*(0)=\frac{4\pi R_*^2\vartheta(0)^\alpha}{\alpha+1}>0.
\]
Differentiation under the integral shows that both factors are smooth
near zero. Equality of the enclosed masses is equivalent to
\[
 d B_*(d)^{1/(\alpha+1)}=D B_0(D)^{1/(\alpha+1)}.
\]
The derivative of the left-hand side with respect to $d$ at zero is
$B_*(0)^{1/(\alpha+1)}>0$.
The implicit-function theorem yields a smooth $d(D)$ with
\[
 d'(0)=\left(\frac{B_0(0)}{B_*(0)}\right)^{1/(\alpha+1)}>0,
 \qquad r_*'(1)=2d'(0)>0.
\]
It follows that $r_*(\sqrt z)/\sqrt z=(R_*-d(1-z))/\sqrt z$
is smooth near $z=1$. We have now shown that $r_*/a$ and $r_*'$
are positive on the closed interval, which proves the lower bound.
\end{proof}

For the initial velocity $u_0(R)=HR$, the free motion is
$r^0(t,a)=(1+Ht)r_*(a)$. Fix $L>0$, set $V=HL$, and normalize by
\begin{equation}\label{e:normalization}
 \lambda=L+Vt,\qquad \tau=\log(\lambda/L),\qquad
 r(t,a)=\lambda a\eta(\tau,z),\qquad z=a^2.
\end{equation}
In these variables Lemma~\ref{l:prescribed-relabeling} gives a
smooth initial profile $\eta_*$ satisfying
\[
 \begin{gathered}
 \eta_*(z)=\frac{r_*(\sqrt z)}{L\sqrt z},\qquad \eta(0,z)=\eta_*(z),\\
 \min_{[0,1]}\eta_*>0,\qquad
 \min_{[0,1]}\bigl(\eta_*+2z(\eta_*)_z\bigr)
 =L^{-1}\min_{[0,1]}r_*'>0.
 \end{gathered}
\]
In particular, $\eta_*$ belongs to the Jacobi spaces of every finite
order introduced in Subsection~\ref{s:reconstruction}.

Differentiating \eqref{e:normalization} gives
\begin{equation}\label{e:normalized-acceleration}
 \partial_t=\frac V\lambda\partial_\tau,\qquad
 r_t=Va(\eta+\eta_\tau),\qquad
 r_{tt}=\frac{V^2a}{\lambda}(\eta_{\tau\tau}+\eta_\tau).
\end{equation}
Since $r_t(0,a)=Hr_*(a)=Va\eta_*(z)$, we have $\eta_\tau(0)=0$.
In the absence of forces $\eta_{\tau\tau}+\eta_\tau=0$, so that
$\eta(\tau,z)=\eta_*(z)$. For the Euler--Poisson flow the errors
in position and velocity are therefore
\[
 \frac{r}{1+Ht}-r_*=La(\eta-\eta_*),\qquad
 \frac{r_t}{H}-r_*=La(\eta-\eta_*+\eta_\tau).
\]

For a smooth deformation with $\eta>0$ and $r_a>0$, set
\[
 f:=\frac{r_a}{\lambda}=\eta+2z\eta_z>0.
\]
The deformation and velocity gradients are
\begin{equation}\label{e:normalized-geometry}
 \begin{aligned}
 \frac ra&=\lambda\eta,& r_a&=\lambda f,\\
 \frac{r_t}a&=V(\eta+\eta_\tau),& r_{ta}&=V(f+f_\tau).
 \end{aligned}
\end{equation}
Thus the bounds in \eqref{e:physical-geometry-main} reduce to
bounds from above and below on $\eta,f,\eta+\eta_\tau$ and
$f+f_\tau$. Mass conservation with volume Jacobian
$(r/a)^2r_a=\lambda^3\eta^2f$ gives
\begin{equation}\label{e:chi}
 \begin{aligned}
 \rho&=\frac{\kappa^\alpha(1-z)^\alpha}{\lambda^3\eta^2f},\\
 \chi:=\rho^\beta&=\kappa\lambda^{-p}(1-z)\eta^{-2\beta}f^{-\beta},
 \qquad p=3\beta.
 \end{aligned}
\end{equation}
It follows that
\[
 P'(\rho)=\kappa\lambda^{-p}(1-z)\eta^{-2\beta}f^{-\beta}A(\chi),
\]
so the squared sound speed vanishes to first order in $1-z$.
Positive upper and lower bounds for $\eta,f$ place the argument of
$A$ in a compact interval on each finite time interval. We use the
normalized parameters
\begin{equation}\label{e:parameters}
 \begin{gathered}
 k=\kappa\lambda^{-p}=\theta e^{-p\tau},\qquad
 \theta=\kappa/L^p,\qquad
 \eps=k/V^2=\sigma^2e^{-p\tau},\\
 \sigma^2=\frac{\kappa}{L^pV^2},\qquad
 g_0=\frac{GM}{LV^2},\qquad \delta=\sigma^2+g_0.
 \end{gathered}
\end{equation}
Since $V=HL$,
\begin{equation}\label{e:H-threshold}
 \delta=\sigma^2+g_0
 =H^{-2}\left(\frac\kappa{L^{p+2}}+\frac{GM}{L^3}\right).
\end{equation}
The initial profile and the upper bound $\theta$ for $k$ are independent of $H$.

The normalized enclosed mass is
\[
 \mu(z)=\frac{m(\sqrt z)}{Mz^{3/2}}
       =\frac1{I_\alpha}\int_0^1s^2(1-zs^2)^\alpha\dd s,
 \qquad \mu(0)=\frac1{3I_\alpha}.
\]
Differentiating $z^{3/2}\mu(z)=m(\sqrt z)/M$ yields
\begin{equation}\label{e:mass-identity}
 3\mu+2z\mu'=I_\alpha^{-1}(1-z)^\alpha.
\end{equation}

Let $F_p=-h_a/r_a$ and $F_g=-Gm/r^2$ denote the pressure and
gravitational accelerations in material coordinates. Using
$h_a=\beta^{-1}A(\chi)\chi_a$ and $\partial_a=2a\partial_z$, we obtain
\begin{equation}\label{e:physical-forces}
 \begin{aligned}
 \frac{F_p}{a}
 &=-\frac{2A(\chi)}{\beta\lambda f}\chi_z
   =\kappa\lambda^{-1-p}\FF(k;\eta),\\
 \frac{F_g}{a}
 &=-GM\lambda^{-2}\mu\eta^{-2},
 \end{aligned}
\end{equation}
where
\begin{equation}\label{e:F-eta}
 \FF(k;\eta)
 =-\frac{2A(\chi)}{\beta f}
       \partial_z\bigl[(1-z)\eta^{-2\beta}f^{-\beta}\bigr].
\end{equation}
Dividing $r_{tt}=F_p+F_g$ by $V^2a/\lambda$ gives the normalized radius equation
\begin{equation}\label{e:eta}
 \eta_{\tau\tau}+\eta_\tau
 =\eps\FF-g_0e^{-\tau}\mu\eta^{-2},
\end{equation}
because $\kappa\lambda^{-p}/V^2=\eps$ and
$GM/(V^2\lambda)=g_0e^{-\tau}$. These identities hold for $a>0$
and extend to the center for smooth radial deformations.

The time weights satisfy
\[
 \int_0^\infty\eps(\tau)\dd\tau=\frac{\sigma^2}{p},
 \qquad
 \int_0^\infty g_0e^{-\tau}\dd\tau=g_0.
\]
Both integrals are $O(H^{-2})$ by \eqref{e:H-threshold}.

\subsection{The divergence variable and Jacobi operator}\label{s:reconstruction}
Expanding the force in \eqref{e:F-eta}, with $f_z=3\eta_z+2z\eta_{zz}$, gives
\[
 \begin{gathered}
 \FF=c\bigl\{4z(1-z)\eta_{zz}
       +(1-z)(6+4f/\eta)\eta_z+2\alpha f\bigr\},\\
 c=\eta^{-2\beta}f^{-\beta-2}A(\chi),
 \qquad \chi=k(1-z)\eta^{-2\beta}f^{-\beta}.
 \end{gathered}
\]
The coefficient $c$ already contains a derivative of $\eta$ through
$f$. To express it in terms of undifferentiated unknowns, set
\begin{equation}\label{e:S}
 S=3\eta+2z\eta_z,\qquad d=S-3\eta,\qquad f=S-2\eta.
\end{equation}
Equivalently,
\[
 S=\frac1{a^2}\partial_a(a^3\eta),\qquad
 d=2z\eta_z,\qquad f=\eta+2z\eta_z.
\]
Integrating the divergence from the center recovers $\eta$ from
$S$. For bounded $\eta$ this gives
\begin{equation}\label{e:R}
 \eta=\RR S,\qquad
 (\RR q)(z)=\frac1{2z^{3/2}}\int_0^z y^{1/2}q(y)\dd y
 =\frac12\int_0^1t^{1/2}q(tz)\dd t.
\end{equation}
For continuous $q$, $(\RR q)(0)=q(0)/3$ and
$\|\RR q\|_{L^\infty_z}\le\|q\|_{L^\infty_z}/3$.

In particular, the arguments $\eta=\RR S$ and $f=S-2\RR S$ of $c$
require no derivatives of $S$. We prove boundedness of $\RR$ in
the energy spaces in Lemma~\ref{l:R}.

When $3+2z\partial_z$ is applied to the pressure force, the
second derivatives of $S$ occur in $c\J S$, where
\begin{equation}\label{e:J}
 \J=\aaa\partial_z^2+[6-(14+4\alpha)z]\partial_z,
 \qquad \aaa=4z(1-z).
\end{equation}
Proposition~\ref{p:exact} computes the remaining terms.
To put this operator in symmetric divergence form, the weight must satisfy
\[
 \frac{\omega'}{\omega}
 =\frac{6-(14+4\alpha)z-\aaa'}{\aaa}
 =\frac1{2z}-\frac{\alpha+1}{1-z}.
\]
Thus, up to a constant factor,
\begin{equation}\label{e:weight}
 \omega=z^{1/2}(1-z)^{\alpha+1},\qquad
 \J=\omega^{-1}\partial_z(\aaa\omega\partial_z).
\end{equation}
The substitution $z=a^2$ gives
\begin{equation}\label{e:radial-J}
 \J=(1-a^2)\partial_a^2+
       \left(\frac2a-(6+2\alpha)a\right)\partial_a.
\end{equation}
Near $a=0$, this is the three-dimensional radial Laplacian plus
terms with smooth Cartesian coefficients. The weighted measure and
quadratic form are
\begin{equation}\label{e:jacobi-radial-form}
 \begin{aligned}
 \omega\dd z&=2a^2(1-a^2)^{\alpha+1}\dd a,\\
 -\int_0^1q\J q\,\omega\dd z
 &=\int_0^1\aaa|q_z|^2\omega\dd z
 =2\int_0^1a^2(1-a^2)^{\alpha+2}
       |\partial_a[q(a^2)]|^2\dd a.
 \end{aligned}
\end{equation}
For smooth $q$, the boundary term vanishes because
$\aaa\omega=4z^{3/2}(1-z)^{\alpha+2}$ vanishes at both endpoints.
The quadratic form therefore controls one radial derivative with
weight $1-a^2$. We define higher orders by the Jacobi expansion.
Let $\pi_n$ be the $L^2_z(\omega\dd z)$-normalized polynomial
proportional to $P_n^{(\alpha+1,1/2)}(2z-1)$. For $r\ge0$, define
$\Lambda^r$ by its action on these polynomials and set
\begin{equation}\label{e:Hs}
 \begin{gathered}
 \J\pi_n=-\ell_n\pi_n,\qquad
 \ell_n=4n(n+\alpha+5/2),\qquad
 \Lambda^r\pi_n=(1+\ell_n)^{r/2}\pi_n,\\
 \|q\|_{\HD^r}^2
 =\sum_{n\ge0}(1+\ell_n)^r
       |\langle q,\pi_n\rangle_\omega|^2
 =\|\Lambda^r q\|_{L^2_z(\omega\dd z)}^2.
 \end{gathered}
\end{equation}
The space $\HD^r$ consists of the functions for which this sum is finite.
Let $P_n$ denote the orthogonal projection onto
$\operatorname{span}\{\pi_0,\ldots,\pi_n\}$:
\[
 P_nq=\sum_{j=0}^n\langle q,\pi_j\rangle_\omega\pi_j.
\]
In particular,
\begin{equation}\label{e:div-form-norm}
 \|q\|_{\HD^1}^2
 =\|q\|_{L^2_z(\omega\dd z)}^2
  +\|\sqrt\aaa\,q_z\|_{L^2_z(\omega\dd z)}^2.
\end{equation}
For $q\in\HD^1$, the integration-by-parts identity
\eqref{e:jacobi-radial-form} is interpreted as
\eqref{e:closed-form-ibp}.
For every integer $m\ge0$, the shifted Jacobi derivative identity \eqref{e:integer-spectral-equivalence} gives
\[
 \|q\|_{\HD^m}^2\sim
 \sum_{j=0}^m4^j\int_0^1
 z^{j+1/2}(1-z)^{j+\alpha+1}|\partial_z^jq|^2\dd z,
\]
with constants depending on $m$ and $\alpha$. Each derivative
increases both weight exponents by one.
The identities extend from finite polynomial sums by convergence
in these norms. For noninteger orders we use the coefficient norm \eqref{e:Hs}
throughout.

In particular, the quadratic form at order $s$ controls the spatial
norm in the acoustic energy through the identity
\[
 \|\Lambda^s q\|_{\HD^1}=\|q\|_{\HD^{s+1}},\qquad s\ge0.
\]
We estimate the commutator of $\Lambda^s$ with $c$ in
Proposition~\ref{p:energy-global}.

For derivatives of the radius quotient, we use the spaces $\HQ^r$
associated with the second Jacobi operator
\begin{equation}\label{e:weight-J}
 \mathfrak a=4z(1-z),\qquad
 \varpi_\alpha=z^{5/2}(1-z)^{\alpha+1},\qquad
 \JJ_\alpha=\mathfrak a\pa_z^2+[14-(22+4\alpha)z]\pa_z.
\end{equation}
For $n\ge0$, let $\pi_{Q,n}$ be the polynomial of degree $n$
proportional to $P_n^{(\alpha+1,5/2)}(2z-1)$, normalized in
$L^2_z(\varpi_\alpha\dd z)$. These polynomials form an
orthonormal basis and satisfy
$\JJ_\alpha\pi_{Q,n}=-4n(n+\alpha+9/2)\pi_{Q,n}$.
For any $\alpha>0$ and real $s\ge0$, the space $\HQ^s$
consists of the functions $q\in L^2_z(\varpi_\alpha\dd z)$
with finite norm
\[
 \|q\|_{\HQ^s}^2
 =\sum_{n\ge0}\bigl[1+4n(n+\alpha+9/2)\bigr]^s
       \left|\int_0^1q(z)\pi_{Q,n}(z)\varpi_\alpha(z)\dd z\right|^2.
\]

\begin{lemma}\label{l:R}
For every real $r\ge0$, $\RR:\HD^r\to\HD^r$ is bounded. It preserves
$C^\infty([0,1])$ and the space of polynomials, and satisfies
\[
 (3+2z\partial_z)\RR q=q.
\]
For general $q\in\HD^r$ this identity holds in distributions on
$(0,1)$. The reconstructed function is the unique solution in
$L^2_z(\omega\dd z)$.
\end{lemma}
\begin{proof}
For a polynomial $q$ and an integer $j\ge0$, put
$g=\partial_z^j\RR q$. Differentiating the reconstruction identity gives
\[
 (3+2j)g+2zg_z=\partial_z^jq.
\]
Testing against $w_jg$, with $w_j=z^{j+1/2}(1-z)^{j+\alpha+1}$,
and integrating $zw_j\partial_z(g^2)$ by parts gives
\begin{equation}\label{e:R-identity}
 \left(j+\frac32\right)\int_0^1w_jg^2\dd z
 +(j+\alpha+1)\int_0^1\frac{z}{1-z}w_jg^2\dd z
 =\int_0^1w_j(\partial_z^jq)g\dd z.
\end{equation}
Here $zw_jg^2$ vanishes at both endpoints. Discarding the second
term on the left and applying Cauchy--Schwarz gives
\[
 \|\partial_z^j\RR q\|_{L^2_z(w_j\dd z)}
 \le\left(j+\frac32\right)^{-1}\|\partial_z^jq\|_{L^2_z(w_j\dd z)}.
\]
Since $\omega\aaa^j=4^jw_j$, summing these bounds for $0\le j\le m$
and using \eqref{e:integer-spectral-equivalence} yields
$\|\RR q\|_{\HD^m}\le C_m\|q\|_{\HD^m}$ for each integer $m\ge0$.
For $r=m+\vartheta$, $0<\vartheta<1$, the weighted sequence norms
in \eqref{e:Hs} interpolate between orders $m$ and $m+1$. Hence
$\|\RR q\|_{\HD^r}\le
C_m^{1-\vartheta}C_{m+1}^{\vartheta}\|q\|_{\HD^r}$.
Since $q_n=P_nq\to q$ in $\HD^r$ by \eqref{e:Hs}, the estimate
extends $\RR$ by density. To identify the extension with
\eqref{e:R}, note that for $0<z<1$,
\[
 |\RR(q_n-q)(z)|
 \le\frac{1}{2z^{3/2}}
       \left(\int_0^z y^{1/2}(1-y)^{-\alpha-1}\dd y\right)^{1/2}
       \|q_n-q\|_{L^2_z(\omega\dd z)}\longrightarrow0.
\]
For smooth $q$, differentiation under the integral gives
\[
 \partial_z^j\RR q(z)=\frac12\int_0^1t^{j+1/2}q^{(j)}(tz)\dd t,
 \qquad \RR(z^n)=\frac{z^n}{2n+3}.
\]
This proves preservation of smooth functions and polynomials.
Since the weight is bounded below on compact subintervals of $(0,1)$,
$(3+2z\partial_z)\RR q_n=q_n$ passes to the distributional limit.
The homogeneous solutions are $g=Cz^{-3/2}$. For $C\ne0$ they are
excluded by
\begin{equation}\label{e:kernel-exclusion}
 \int_0^{1/2}|z^{-3/2}|^2\omega(z)\dd z
 \sim\int_0^{1/2}z^{-5/2}\dd z=\infty.
\end{equation}
This proves uniqueness in $L^2_z(\omega\dd z)$.
\end{proof}

Bounded reconstruction also gives, for every real $r\ge0$,
\[
 \|\eta\|_{\HD^r}+\|f\|_{\HD^r}+\|d\|_{\HD^r}
 \le C_r\|S\|_{\HD^r}.
\]

\subsection{The nonlinear pressure identity}\label{s:identity}
For partial derivatives of the coefficients below, $(k,z,\eta,S)$
are independent arguments. We write $\partial_z$ for the total
spatial derivative along a deformation. Put
\begin{equation}\label{e:coeff}
 D_0=\eta^{-2\beta}f^{-\beta},\qquad
 \chi=k(1-z)D_0,\qquad
 c=\eta^{-2\beta}f^{-\beta-2}A(\chi).
\end{equation}
We first express \eqref{e:F-eta} in terms of $S$ and its first
derivative:
\begin{equation}\label{e:F}
 \FF=c\left\{2(1-z)S_z+2\alpha f
              +\frac{2(1-z)}\eta\frac{d^2}{z}\right\}.
\end{equation}
Indeed, differentiation along the deformation gives
\[
 \begin{aligned}
 \frac{\partial_zD_0}{D_0}
    &=-2\beta\frac{\eta_z}{\eta}-\beta\frac{f_z}{f},\\
 \partial_z[(1-z)D_0]
    &=-D_0\left[1+\beta(1-z)
          \left(\frac{2\eta_z}{\eta}+\frac{f_z}{f}\right)\right].
 \end{aligned}
\]
Substitution in \eqref{e:F-eta}, using $c=D_0A(\chi)/f^2$, gives
\[
 \FF=c\left[2\alpha f+4(1-z)\frac{f\eta_z}{\eta}
                         +2(1-z)f_z\right].
\]
The identities $f_z=S_z-2\eta_z$ and $f-\eta=d=2z\eta_z$ give
\[
 4\frac{f\eta_z}{\eta}+2f_z
    =2S_z+4\eta_z\frac{f-\eta}{\eta}
    =2S_z+\frac{2d^2}{z\eta},
\]
which proves \eqref{e:F}.

Differentiating at fixed $(k,z,\eta)$ gives $f_S=1$ and
$\chi_S=-\beta\chi/f$. At fixed $(k,\eta,S)$ we have
$\chi_z=-kD_0$. Consequently,
\begin{equation}\label{e:c-identities}
 \begin{aligned}
 c_z&=-kD_0c\frac{A'(\chi)}{A(\chi)},\\
 f c_S&=-(\beta+2)c-\beta\chi c\frac{A'(\chi)}{A(\chi)}\\
      &=-(\beta+2)c+\beta(1-z)c_z.
 \end{aligned}
\end{equation}
Similarly, $f_\eta=-2$ at fixed $S$, so that
\[
 \frac{c_\eta}{c}
 =-\frac{2\beta}{\eta}+\frac{2(\beta+2)}f
   +\frac{A'(\chi)}{A(\chi)}\chi
       \left(-\frac{2\beta}{\eta}+\frac{2\beta}f\right).
\]
Define the bilinear differential expression
\begin{equation}\label{e:Gamma}
 \Gamma(u,v)=\aaa u_zv_z
 =\tfrac12\{\J(uv)-u\J v-v\J u\}.
\end{equation}
Set
\begin{align}
 C_1&=c_\eta+\frac{4c+2dc_S}{\eta},\label{e:C1}\\
 V_0&=2\alpha\{f(3c+2zc_z+c_\eta d)-2cd\},\label{e:V0}\\
 V_2&=\frac{-(10-6z)c+4z(1-z)c_z
                   +2(1-z)d(c_\eta-c/\eta)}{\eta}.\label{e:V2}
\end{align}
These coefficient functions are smooth on every compact set with
$\eta,f>0$.
\begin{proposition}\label{p:exact}
Let $\eta$ be smooth in $(\tau,z)$, with $\eta>0$ and
$f=\eta+2z\eta_z>0$, and put $S=3\eta+2z\eta_z$. Then
\begin{equation}\label{e:transformed-force}
 (3+2z\partial_z)\FF=c\J S+\NN,
\end{equation}
where
\begin{equation}\label{e:N}
 \NN=c_S\Gamma(S,S)+C_1\Gamma(\eta,S)
                 +2c_z\Gamma(z,S)+V_0+V_2\frac{d^2}{z}.
\end{equation}

The normalized radius equation \eqref{e:eta} therefore implies
\begin{equation}\label{e:S-eq}
 S_{\tau\tau}+S_\tau-\eps c\J S
          =\eps\NN-g_0e^{-\tau}\GG,\qquad \eta=\RR S,
\end{equation}
with
\begin{equation}\label{e:G}
 \GG=I_\alpha^{-1}(1-z)^\alpha\eta^{-2}
                    -2\mu\eta^{-3}d.
\end{equation}
\end{proposition}
\begin{proof}
Write $B=2\alpha f+2(1-z)d^2/(z\eta)$, so that
$\FF=c[2(1-z)S_z+B]$. Subscripts on $B$ also denote partial
derivatives with $(z,\eta,S)$ treated as independent arguments.
Along a deformation,
\[
 \partial_zc=c_z+c_\eta\frac d{2z}+c_SS_z.
\]
Applying $3+2z\partial_z$ to $\FF$ gives the second-derivative
term $c\aaa S_{zz}$ and the quadratic term $c_S\Gamma(S,S)$.
The remaining coefficient of $S_z$ is
\[
 [6-10z]c+\aaa(c_z+c_\eta\eta_z)+2z(c_SB+cB_S).
\]
Since $B_S=2\alpha+4(1-z)d/(z\eta)$ and $d=2z\eta_z$, the first-derivative terms satisfy
\begin{align*}
 &\bigl\{[6-10z]c+\aaa(c_z+c_\eta\eta_z)
                  +2z(c_SB+cB_S)\bigr\}S_z\\
 &\quad-[6-(14+4\alpha)z]cS_z
        -2c_z\Gamma(z,S)-C_1\Gamma(\eta,S)\\
 &=4z\bigl\{\alpha fc_S+(1+2\alpha)c-(1-z)c_z\bigr\}S_z=0.
\end{align*}
Indeed, $\alpha fc_S=-(1+2\alpha)c+(1-z)c_z$ by
\eqref{e:c-identities}. It remains to compute the terms without
derivatives of $S$. Their sum is
\[
 (3c+2zc_z+c_\eta d)B+2zcB_z+cB_\eta d.
\]
Using
\[
 B_z=-\frac{2d^2}{z^2\eta},\qquad
 B_\eta=-4\alpha+\frac{2(1-z)}z
                \left(-\frac{6d}\eta-\frac{d^2}{\eta^2}\right)
\]
gives
\begin{align*}
 &(3c+2zc_z+c_\eta d)B+2zcB_z+cB_\eta d\\
 &\quad=2\alpha\{f(3c+2zc_z+c_\eta d)-2cd\}\\
 &\qquad\quad+\frac{d^2}{z\eta}
       \bigl\{-(10-6z)c+4z(1-z)c_z
                    +2(1-z)d(c_\eta-c/\eta)\bigr\}.
\end{align*}
The last expression equals $V_0+V_2d^2/z$ by
\eqref{e:V0}--\eqref{e:V2}. This proves \eqref{e:transformed-force}.
For gravity we compute
\[
 (3+2z\partial_z)(\mu\eta^{-2})
 =(3\mu+2z\mu')\eta^{-2}-4z\mu\eta^{-3}\eta_z,
\]
and \eqref{e:mass-identity} gives \eqref{e:G}.
\end{proof}

\subsection{Products, coefficients, and the center term}
The two endpoints contribute different powers to the Sobolev
embedding. In the variables $a=\sqrt z$ at the center and
$b=\sqrt{1-z}$ at the surface, we have
\[
 \begin{aligned}
 \omega\dd z&=2a^2(1-a^2)^{\alpha+1}\dd a,
 &\sqrt\aaa\,\partial_z&=\sqrt{1-a^2}\,\partial_a,\\
 \omega|\dd z|&=2(1-b^2)^{1/2}b^{2\alpha+3}\dd b,
 &\sqrt\aaa\,\partial_z&=-\sqrt{1-b^2}\,\partial_b.
 \end{aligned}
\]
In each coordinate the derivative is nondegenerate at the
corresponding endpoint. The powers $a^2$ and $b^{2\alpha+3}$ in
the measures give effective dimensions $3$ and $2\alpha+4$.
Half the latter dimension is the lower bound on $s$ in the
following estimates.

\begin{lemma}\label{l:calculus}
Let $s>\alpha+2$. Then
\begin{align}
 \|u\|_{L^\infty_z}+\|\sqrt{\aaa}\,u_z\|_{L^\infty_z}
 &\le C\bigl(\|u\|_{\HD^s}+\|u\|_{\HD^{s+1}}\bigr),\label{e:embed}\\
 \|uv\|_{\HD^s}&\le C\|u\|_{\HD^s}\|v\|_{\HD^s},\label{e:product}\\
 \|uv\|_{\HD^{s-1}}&\le C\|u\|_{\HD^s}\|v\|_{\HD^{s-1}},\label{e:mult}\\
 \|uv\|_{L^2_z(\omega\dd z)}&\le C\|u\|_{\HD^1}\|v\|_{\HD^{s-1}},\label{e:diff-product}\\
 \|[\Lambda^s,c]\J q\|_{L^2_z(\omega\dd z)}
 &\le C\|c\|_{\HD^{s+1}}\|q\|_{\HD^{s+1}},\label{e:comm}\\
 \|\Gamma(u,v)\|_{\HD^s}
 &\le C\|u\|_{\HD^{s+1}}\|v\|_{\HD^{s+1}}.\label{e:gamma-est}
\end{align}
In \eqref{e:embed}, $\|u\|_{L^\infty_z}$ is bounded by
$C\|u\|_{\HD^s}$ and $\|\sqrt\aaa u_z\|_{L^\infty_z}$ by
$C\|u\|_{\HD^{s+1}}$. The corresponding representatives are
continuous, and $\sqrt\aaa u_z$ has zero endpoint values.

Let $r>0$, and let $F$ be smooth on a neighborhood of a compact
set containing the range of $u$. Then
\begin{equation}\label{e:moser}
 \|F(u)\|_{\HD^r}\le C_{F,r,\|u\|_{L^\infty_z}}
                         (1+\|u\|_{\HD^r}).
\end{equation}
The estimate also holds for a smooth function of finitely many arguments, with smooth explicit dependence on $z$. On bounded subsets of
$\HD^s$, with ranges in a fixed compact coefficient set,
composition is locally Lipschitz in both $\HD^s$ and
$\HD^{s-1}$.
\end{lemma}
\begin{proof}
Take $(A_J,B_J)=(\alpha+1,1/2)$ in Appendix~\ref{s:dyadic}.
Then $A_J,B_J>-1/2$ and $D_J=\alpha+2<s$. Summing
\eqref{e:Bernstein} gives \eqref{e:embed}, including the zero
traces by uniform convergence of the weighted derivatives.
The bounds \eqref{e:product}--\eqref{e:gamma-est} follow from
Subsection~\ref{ss:Jacobi-products} with these same parameters.
Subsection~\ref{ss:Jacobi-composition} gives \eqref{e:moser}
and the two difference estimates.
\end{proof}

\begin{lemma}\label{l:center-product}
Let $s>\alpha+2$, $\eta=\RR S$, and $d=S-3\eta$.
If $\eta\in\HD^{s+1}$ and $d\in\HD^s$, then
\begin{equation}\label{e:center-product}
 \left\|\frac{d^2}{z}\right\|_{\HD^s}
 \le C\bigl(\|\eta\|_{\HD^{s+1}}^2+\|d\|_{\HD^s}^2\bigr).
\end{equation}
For nonsmooth functions, the quotient is the limit in $\HD^s$
of the corresponding quotients for smooth approximations.
\end{lemma}
\begin{proof}
The apparent singularity at $z=0$ disappears upon writing
$d=2z\eta_z$. In fact,
\begin{equation}\label{e:center-split}
 \frac{d^2}{z}
 =4z\eta_z^2
 =\Gamma(\eta,\eta)+d^2.
\end{equation}
Equations~\eqref{e:product} and \eqref{e:gamma-est} give
\eqref{e:center-product}. More generally,
\[
 \frac{d_1d_2}{z}
 =\Gamma(\eta_1,\eta_2)+d_1d_2.
\]
The right-hand side is continuous in
$(\eta_i,d_i)\in\HD^{s+1}\times\HD^s$ by
\eqref{e:gamma-est} and \eqref{e:product}. Thus any smooth
reconstructed approximations converging in these norms yield the
same limit for $d^2/z$. Taking the two factors to be the sum and
difference of two reconstructed states and applying \eqref{e:mult},
\eqref{e:lower-Gamma-explicit}, and Lemma~\ref{l:R}, we obtain
\[
 \left\|\frac{d_1^2-d_2^2}{z}\right\|_{\HD^{s-1}}
 \le C\bigl(\|S_1\|_{\HD^{s+1}}+\|S_2\|_{\HD^{s+1}}\bigr)
                  \|S_1-S_2\|_{\HD^s}.\qedhere
\]
\end{proof}

\subsection{The endpoint regularity of gravity}
\begin{lemma}\label{l:gravity}
For every $0\le s<3\alpha+2$,
$(1-z)^\alpha,\mu\in\HD^s$ and $\mu'\in\HQ^s$.
More precisely, for noninteger $\alpha$ and $s\ge0$,
\begin{equation}\label{e:gravity-sharp-thresholds}
 \begin{aligned}
 (1-z)^\alpha\in\HD^s&\quad\Longleftrightarrow\quad s<3\alpha+2,\\
 \mu\in\HD^s&\quad\Longleftrightarrow\quad s<3\alpha+4,\\
 \mu'\in\HQ^s&\quad\Longleftrightarrow\quad s<3\alpha+2.
 \end{aligned}
\end{equation}
The function $\mu$ is smooth at the center. If $\alpha$ is a
positive integer, all three displayed memberships hold for every $s\ge0$.
\end{lemma}
\begin{proof}
We first compute the regularity of a pure boundary power. For
$A_J,B_J>-1$ and $t>0$, its Jacobi coefficient is
\begin{equation}\label{e:jacobi-coeff}
 \int_0^1 z^{B_J}(1-z)^{A_J+t}
       P_n^{(A_J,B_J)}(2z-1)\dd z
 =\frac{(-t)_n}{n!}\,\mathrm B(n+B_J+1,A_J+t+1).
\end{equation}
Rodrigues' formula proves this identity by $n$ integrations by
parts when $t>n$. The finite polynomial expansion makes both
sides real analytic for $t>0$, so the identity holds on that whole
interval. The squared norm is
\[
 h_n=\frac{\Gamma(n+A_J+1)\Gamma(n+B_J+1)}
 {(2n+A_J+B_J+1)\Gamma(n+1)\Gamma(n+A_J+B_J+1)}.
\]
For noninteger $t>0$, the asymptotic formula for ratios of gamma
functions gives
\[
 \frac{(-t)_n\mathrm B(n+B_J+1,A_J+t+1)}{n!\sqrt{h_n}}
 =\frac{\sqrt2\,\Gamma(A_J+t+1)}{\Gamma(-t)}
       n^{-A_J-2t-3/2}\bigl(1+O(n^{-1})\bigr).
\]
Since $t$ is not an integer, the leading constant is nonzero.
The relation $1+4n(n+A_J+B_J+1)\sim(1+n)^2$ then shows that
the order-$s$ coefficient norm is finite exactly when
\[
 \sum_{n\ge1}n^{2s-2A_J-4t-3}<\infty
 \quad\Longleftrightarrow\quad s<A_J+2t+1.
\]
Putting $A_J=\alpha+1$, $B_J=1/2$, and $t=\alpha$
gives precisely $s<3\alpha+2$. At equality the series is
harmonic. An integer power is a polynomial and has no such
restriction.

The integral defining $\mu$ is smooth near $z=0$, where
$1-zt^2$ is bounded away from zero. At vacuum, put $x=1-z$.
Integration of the remaining mass gives
\[
 \begin{split}
 \mu(1-x)&=(1-x)^{-3/2}\bigl[1-x^{\alpha+1}b(x)\bigr],\\
 b(x)&=\frac1{2I_\alpha}\int_0^1t^\alpha(1-xt)^{1/2}\dd t,
 \qquad b(0)=\frac1{2I_\alpha(\alpha+1)}.
 \end{split}
\]
Expanding the analytic factor $b$ at $x=0$ gives
\[
 \begin{split}
 \mu(1-x)&=(1-x)^{-3/2}
       -\frac{x^{\alpha+1}}{2I_\alpha(\alpha+1)}
       +x^{\alpha+2}b_1(x),\\
 \mu'(1-x)&=-\frac32(1-x)^{-5/2}
       +\frac{x^\alpha}{2I_\alpha}
       +x^{\alpha+1}b_2(x),
 \end{split}
\]
where $b_1,b_2$ are analytic near zero. Localize to vacuum by a smooth
cutoff. The cutoff changes each pure power by a smooth function, which belongs
to every Jacobi space by \eqref{e:integer-spectral-equivalence}.
It remains to estimate the Taylor remainders of the analytic factors.

Consider a localized remainder $x^t b_3(x)$ with $b_3$ smooth.
Leibniz' rule gives $|\partial_x^j(x^tb_3)|\le C_jx^{t-j}$
near zero, and hence the weighted squared derivative is bounded by
\[
 C_j\int_0^{x_0}x^{A_J+2t-j}\dd x.
\]
Cutting off $x<\epsilon$ thus gives a squared error of order
$\epsilon^{A_J+2t+1-j}$ when $j<A_J+2t+1$. On the transition
region $x\sim\epsilon$, each derivative falling on the cutoff
costs $\epsilon^{-1}$ and gives the same bound. Given a real
order $s$, choose an integer $m>s$ and expand the analytic
factor far enough that $m<A_J+2t+1$ for the remainder. The cutoff
approximations converge in the weighted derivative norms through
order $m$. By \eqref{e:integer-spectral-equivalence} the remainder
therefore belongs to the Jacobi space of order $m$, hence also of
order $s$.
The pure-power criterion $s<A_J+2t+1$ does not depend on $B_J$.
For $\mu'$ take $A_J=\alpha+1$, $B_J=5/2$ and $t=\alpha$.
The remainder belongs to $\HQ^{3\alpha+2}$, whereas the leading
power, with coefficient $1/(2I_\alpha)$, belongs to $\HQ^s$
exactly for $s<3\alpha+2$. For $\mu$ take $B_J=1/2$ and
$t=\alpha+1$. Its remainder belongs to $\HD^{3\alpha+4}$ and
its leading power has nonzero coefficient. This proves all three
equivalences in \eqref{e:gravity-sharp-thresholds}. For integer
$\alpha$, expansion of $(1-zs^2)^\alpha$ in the integral for
$\mu$ shows directly that $\mu$ and $\mu'$ are polynomials.
\end{proof}

The algebra estimates and the gravitational source bounds hold
simultaneously for
\begin{equation}\label{e:window}
 \alpha+2<s<3\alpha+2,
 \qquad s=2\alpha+2\text{ is admissible for every }\alpha>0.
\end{equation}
For positive integer
$\alpha$, only the lower bound $s>\alpha+2$ is required.
For the differentiated quotient $Q=\eta_z$, the operator and measure in \eqref{e:weight-J} become
\[
 \begin{aligned}
 \JJ_\alpha&=(1-a^2)\partial_a^2+
       \left(\frac6a-(10+2\alpha)a\right)\partial_a,\\
 \varpi_\alpha\dd z&=2a^6(1-a^2)^{\alpha+1}\dd a.
 \end{aligned}
\]
The center factor $a^6$ corresponds to dimension seven. Thus
Appendix~\ref{s:dyadic} gives
\begin{equation}\label{e:two-Jacobi-scales}
 \HD^s\text{ is an algebra for }s>\alpha+2,
 \qquad
 \HQ^s\text{ is an algebra for }s>\max\{\alpha+2,7/2\}.
\end{equation}

For $0<\alpha\le1/2$, no order $s<3\alpha+2$ satisfies the
algebra condition for $\HQ^s$. The divergence variable leaves
the full interval \eqref{e:window} available. Its upper endpoint
comes from the factor $(1-z)^\alpha$ in \eqref{e:G}, whose
regularity is sharp by Lemma~\ref{l:gravity}. Throughout, $\alpha$
and $s$ are fixed. Constants may depend on the distance of $s$
from the endpoints of \eqref{e:window}.
The main physical theorem uses $s=2\alpha+2$, or $s=N$ for
the stronger conclusions when $\alpha\ge3/2$.

\subsection{Regularity of the normalized sources}
Fix an admissible $s$, a bound $R$, and $m>0$. Suppose
\[
 \|S\|_{\HD^s}\le R,\qquad 0\le k\le\theta,\qquad
 \eta=\RR S\ge m,\qquad f=S-2\eta\ge m.
\]
Lemma~\ref{l:R} and \eqref{e:embed} bound $\eta,f$ above by
$B=\max\{m,C_sR\}$. On this coefficient set,
\begin{equation}\label{e:coefficient-box}
 \begin{gathered}
 0\le\chi\le\chi_{\max}:=\theta m^{-3\beta},\qquad
 A_-:=\min_{[0,\chi_{\max}]}A>0,\qquad
 A_+:=\max_{[0,\chi_{\max}]}A,\\
 A_-B^{-(3\beta+2)}\le c\le A_+m^{-(3\beta+2)}.
 \end{gathered}
\end{equation}
For the composition estimates it suffices to control $A_-^{-1}$
and the following derivatives of $A$:
\begin{equation}\label{e:source-EOS-order}
 j_s=\left\lfloor\frac{s+1}{2}\right\rfloor+1,\qquad
 d_s=2j_s+4,\qquad
 \max_{0\le j\le d_s}\|A^{(j)}\|_{L^\infty_w([0,\chi_{\max}])}.
\end{equation}
Indeed, the coefficients and their first partial derivatives
involve $A,A',A''$. The composition estimate in
Appendix~\ref{s:dyadic} differentiates these functions at most
$2j_s+1$ more times, with one further derivative for differences.
Thus \eqref{e:source-EOS-order}, $A_-^{-1}$ and the fixed
$m,B,\theta,s$ bound the required derivatives of smooth
extensions from this coefficient range.
For every coefficient $C$ in
\eqref{e:coeff}, \eqref{e:C1}--\eqref{e:V2}, smooth composition gives
\[
 \|C\|_{\HD^s}\le C_{R,m},\qquad
 \|C\|_{\HD^{s+1}}\le C_{R,m}(1+\|S\|_{\HD^{s+1}}).
\]
These bounds also hold for the partial coefficient derivatives.
Here $C_{R,m}$ may also depend on the fixed $\alpha,s,\theta$
and the pressure bounds in
\eqref{e:coefficient-box}--\eqref{e:source-EOS-order}. These
constants are uniform in $k\in[0,\theta]$.
For the differentiated terms in \eqref{e:N},
\eqref{e:gamma-est}, Lemma~\ref{l:R}, and
\eqref{e:center-split} give
\[
 \begin{aligned}
 \|\Gamma(S,S)\|_{\HD^s}
   +\|\Gamma(\eta,S)\|_{\HD^s}
   &\le C\|S\|_{\HD^{s+1}}^2,\\
 \|\Gamma(z,S)\|_{\HD^s}&\le C\|S\|_{\HD^{s+1}},\\
 \|d^2/z\|_{\HD^s}
   &\le C\bigl(\|S\|_{\HD^{s+1}}^2+R^2\bigr).
 \end{aligned}
\]
Multiplication by the coefficients is bounded in $\HD^s$ by
\eqref{e:product}. For gravity, this estimate and
Lemma~\ref{l:gravity} yield
\[
 \|\GG(S)\|_{\HD^s}
 \le C\|(1-z)^\alpha\|_{\HD^s}\|\eta^{-2}\|_{\HD^s}
   +C\|\mu\|_{\HD^s}\|\eta^{-3}\|_{\HD^s}\|d\|_{\HD^s}
 \le C_{R,m}.
\]
Thus
\begin{equation}\label{e:source-map-bounds}
 \|\NN(k,S)\|_{\HD^s}
       \le C_{R,m}(1+\|S\|_{\HD^{s+1}}^2),\qquad
 \|\GG(S)\|_{\HD^s}\le C_{R,m}.
\end{equation}
For two states in this region, put $v=S_1-S_2$ and suppose
$\|S_1\|_{\HD^{s+1}}+\|S_2\|_{\HD^{s+1}}\le K$.
The line segment between their pairs $(\eta_i,f_i)$ stays in the
positive region. For any smooth coefficient $C$,
\[
 \begin{aligned}
 &C(k,z,\eta_1,S_1)-C(k,z,\eta_2,S_2)\\
 &\qquad=(\RR v)\int_0^1 C_\eta(k,z,\eta_2+t\RR v,S_2+tv)\dd t\\
 &\qquad\quad+v\int_0^1 C_S(k,z,\eta_2+t\RR v,S_2+tv)\dd t.
 \end{aligned}
\]
Both integrals on the right are bounded in $\HD^s$ by
\eqref{e:moser}. Applying \eqref{e:product} and \eqref{e:mult}
and using boundedness of $\RR$ therefore bounds the coefficient
difference by $C_{R,m}\|v\|_{\HD^r}$ for $r=s,s-1$.
To estimate the difference of the pressure terms, write
\[
 \begin{aligned}
 \Gamma(S_1,S_1)-\Gamma(S_2,S_2)
   &=\Gamma(v,S_1+S_2),\\
 \Gamma(\eta_1,S_1)-\Gamma(\eta_2,S_2)
   &=\Gamma(\RR v,S_1)+\Gamma(\eta_2,v),\\
 \frac{d_1^2-d_2^2}{z}
   &=\Gamma(\eta_1+\eta_2,\RR v)
       +(d_1+d_2)(v-3\RR v).
 \end{aligned}
\]
The mixed-order bound \eqref{e:lower-Gamma-explicit} and
\eqref{e:mult} place each right-hand side in $\HD^{s-1}$ with
norm at most $C_K\|v\|_{\HD^s}$. Together with the coefficient
difference bound this proves the pressure estimate in
\begin{equation}\label{e:source-map-differences}
 \begin{split}
 \|\NN(k,S_1)-\NN(k,S_2)\|_{\HD^{s-1}}
      &\le C_{R,m,K}\|S_1-S_2\|_{\HD^s},\\
 \|\GG(S_1)-\GG(S_2)\|_{\HD^{s-1}}
      &\le C_{R,m}\|S_1-S_2\|_{\HD^{s-1}}.
 \end{split}
\end{equation}
For the second estimate, use
\[
 \begin{split}
 \GG_1-\GG_2={}&I_\alpha^{-1}(1-z)^\alpha
       (\eta_1^{-2}-\eta_2^{-2})\\
 &-2\mu\bigl[(\eta_1^{-3}-\eta_2^{-3})d_1
                 +\eta_2^{-3}(v-3\RR v)\bigr]
 \end{split}
\]
and \eqref{e:mult}.

To extend these formulas to $S\in\HD^{s+1}$, take $S_n=P_nS$.
The partial sums converge in $\HD^{s+1}$, and their reconstructed
factors converge uniformly. Hence the factors have common positive
lower bounds for large $n$. On this coefficient set, the product
estimates at order $s$ give
\[
 \|\NN(k,S_n)-\NN(k,S_m)\|_{\HD^s}
       +\|\GG(S_n)-\GG(S_m)\|_{\HD^s}
 \le C\|S_n-S_m\|_{\HD^{s+1}}.
\]
Both source sequences converge in $\HD^s$. Their distributional
limits on $(0,1)$ are precisely \eqref{e:N} and \eqref{e:G}.

\section{Local existence and global expansion}\label{s:global-construction}
With the estimates of Section~\ref{s:calculus} at hand,
we establish local well-posedness for the divergence
equation \eqref{e:S-eq} and derive global bounds for
solutions near a prescribed free motion. Both arguments
rely on the acoustic energy estimates developed below.
We first specify the class of solutions in which we work
\begin{definition}\label{d:divergence}
A divergence solution at order $s$ solves \eqref{e:S-eq} in
distributions and satisfies, on each compact interval in $\tau$,
\begin{equation}\label{e:div-class}
 S\in C_\tau\HD^{s+1}\cap C^1_\tau\HD^s\cap C^2_\tau\HD^{s-1},\qquad
 \eta=\RR S,\qquad \min\{\eta,S-2\eta\}>0.
\end{equation}
Here $s$ is an admissible order. For smooth prescribed data we use
$s_0=2\alpha+2$ and at the additional finite orders specified in each
result. For finite-regularity data, we use the stated order.
\end{definition}

\subsection{The acoustic energy}\label{s:energy}
For a radial acoustic characteristic $R=r(t,a(t))$,
\[
 r_t+r_a\frac{\mathrm da}{\mathrm dt}
       =r_t\pm\sqrt{P'(\rho)}.
\]
Hence
\begin{equation}\label{e:material-characteristics}
 \frac{\mathrm da}{\mathrm d\tau}
 =\pm\frac\lambda V\frac{\sqrt{P'(\rho)}}{r_a}
 =\pm\frac{\sqrt{P'(\rho)}}{Vf}
 =\pm\sqrt{\eps c(1-a^2)}.
\end{equation}
Here we used \eqref{e:chi} and \eqref{e:parameters}. Thus the
coefficient $\eps c$ multiplying $\J$ also determines the speed
of the acoustic characteristics.

To estimate the departure from free motion, fix
\begin{equation}\label{e:free-reference}
 S_*(\tau)=S_++e^{-\tau}(S_--S_+),\qquad
 S_\pm\in\HD^{s+2},\qquad (S_*)_{\tau\tau}+(S_*)_\tau=0.
\end{equation}
Then $\|S_*\|_{\HD^{s+2}}\le C_*$ and
$\|(S_*)_\tau\|_{\HD^{s+2}}\le C_*e^{-\tau}$.
Set $\iota_*=0$ for a stationary reference and $\iota_*=1$ otherwise.
Only the factors reconstructed from $S$ enter the pressure law.
The choice $S_*=0$ will therefore also be available for the local
construction. Write
\[
 W=S-S_*,\quad u=\Lambda^s W,\quad X=\|W\|_{\HD^{s+1}},\quad
 \nu=\min\{1,p/2\}.
\]
Set
\begin{equation}\label{e:decay-envelope}
 h_p(\tau)=
 \begin{cases}
 e^{-p\tau/2},&0<p<2,\\
 (1+\tau)e^{-\tau},&p\ge2.
 \end{cases}
\end{equation}
For $p<2$, convolution of either forcing term with
$e^{-p\tau/2}$ preserves this rate. For $p\ge2$ the homogeneous
rate is $e^{-\tau}$, and convolution with the gravitational
forcing produces $\tau e^{-\tau}$. We allow constants to depend
on $p$.

Suppose $\eta$ and $f$ lie in a compact subinterval of $(0,\infty)$
and $\|S\|_{\HD^s}$ is bounded. Substituting $S=S_*+W$ in the
coefficient and source bounds of Section~\ref{s:calculus} gives
\begin{align}
 \|c\|_{\HD^{s+1}}+\|\sqrt\aaa\,\partial_zc\|_{L^\infty_z}
 &\le C_*(1+X),\label{e:c-bound}\\
 \|\NN\|_{\HD^s}&\le C_*(1+X+X^2),\label{e:N-bound}\\
 \|\GG\|_{\HD^s}&\le C_*,\label{e:G-bound}\\
 \|c_\tau/c\|_{L^\infty_z}&\le C_*(e^{-p\tau}+\iota_*e^{-\tau}+\|W_\tau\|_{\HD^s}).\label{e:ct-bound}
\end{align}
For the last bound, total time differentiation gives
\[
 \partial_\tau c=-pkc_k+c_\eta\RR S_\tau+c_SS_\tau,
 \qquad k=\theta e^{-p\tau}.
\]
The partial derivatives are bounded on the chosen range.
Inserting $S_\tau=W_\tau+(S_*)_\tau$ gives \eqref{e:ct-bound},
since $\|(S_*)_\tau\|_{\HD^{s+2}}\le C_*\iota_*e^{-\tau}$.

Define
\begin{equation}\label{e:energy}
 E=K+U,\quad K=\frac12\int\omega u_\tau^2\dd z,\quad
 U=\frac\eps2\int\omega(c\aaa u_z^2+u^2)\dd z,\quad F=\sqrt E.
\end{equation}
The zeroth-order term in $U$ controls the constant mode of $\J$.
The coefficient bounds and \eqref{e:div-form-norm} give
\begin{equation}\label{e:equivalence}
 E\sim\|W_\tau\|_{\HD^s}^2+\eps X^2.
\end{equation}

\begin{proposition}\label{p:energy-global}
Let $S$ be a divergence solution at an admissible order $s$, and
suppose the preceding bounds on $\|S\|_{\HD^s}$, $\eta$, and $f$ hold.
Relative to the free motion \eqref{e:free-reference}, the energy
\eqref{e:energy} satisfies the identity \eqref{e:energy-id} and the
differential inequalities \eqref{e:E-ineq}--\eqref{e:F-ineq}.
The constants depend only on the stated bounds, $s$, the reference
profile, and the pressure bounds in
\eqref{e:coefficient-box}--\eqref{e:source-EOS-order}. For the Jacobi projections of the
equation, the same estimates hold relative to $P_nS_*$ uniformly in $n$.
\end{proposition}
\begin{proof}
Subtracting \eqref{e:free-reference} from \eqref{e:S-eq} and
applying $\Lambda^s$, which commutes with $\J$, gives
\begin{equation}\label{e:u}
 u_{\tau\tau}+u_\tau-\eps c\J u=\mathcal S,
\end{equation}
where
\[
 \mathcal S=\eps\{\Lambda^s(c\J S_*+\NN)+[\Lambda^s,c]\J W\}
       -g_0e^{-\tau}\Lambda^s\GG.
\]
The commutator and product estimates in Lemma~\ref{l:calculus} give
\[
 \begin{aligned}
 \|[\Lambda^s,c]\J W\|_{L^2_z(\omega\dd z)}
 &\le C\|c\|_{\HD^{s+1}}\|W\|_{\HD^{s+1}}
       \le C_*(1+X)X,\\
 \|c\J S_*\|_{\HD^s}
 &\le C\|c\|_{\HD^s}\|S_*\|_{\HD^{s+2}}\le C_*.
 \end{aligned}
\]

Together with \eqref{e:N-bound}--\eqref{e:G-bound}, these estimates give
\begin{equation}\label{e:source}
 \|\mathcal S\|_{L^2_z(\omega\dd z)}\le C_*\eps(1+X+X^2)+C_*g_0e^{-\tau}.
\end{equation}
For smooth functions, integration by parts in the principal term gives
\[
 \begin{aligned}
 -\ip{c\J u}{u_\tau}_\omega
 ={}&\frac12\partial_\tau\int\omega c\aaa u_z^2\dd z
     -\frac12\int\omega c_\tau\aaa u_z^2\dd z\\
    &+\int\omega\aaa(\partial_zc)u_zu_\tau\dd z.
 \end{aligned}
\]
Multiplying \eqref{e:u} by $u_\tau$ and using $\eps'=-p\eps$ yields
\begin{align}\label{e:energy-id}
 E'+2K+pU={}&\ip{\mathcal S}{u_\tau}_\omega
 -\eps\int\omega\aaa(\partial_zc)u_zu_\tau\dd z\notag\\
 &+\frac\eps2\int\omega c_\tau\aaa u_z^2\dd z
 +\eps\ip{u}{u_\tau}_\omega.
\end{align}
For a Jacobi approximation $S_n$ use the reference
$S_{*,n}=P_nS_*$ and set $u_n=\Lambda^s(S_n-S_{*,n})$.
Projection can only decrease the $\HD^{s+2}$ norm of the
reference. Moreover, $P_n$ commutes with $\Lambda^s$ and fixes
$(u_n)_\tau$. Thus it drops out of the energy pairing:
\[
 \langle P_n(\eps c_n\J u_n+\mathcal S_n),(u_n)_\tau\rangle_\omega
 =\langle\eps c_n\J u_n+\mathcal S_n,(u_n)_\tau\rangle_\omega.
\]
Thus \eqref{e:energy-id} holds for the approximations as well.

By \eqref{e:equivalence},
$\sqrt\eps X+\|W_\tau\|_{\HD^s}\le C_*F$. In particular,
\[
 \eps X\|u_\tau\|_{L^2_z(\omega\dd z)}\le C_*\sqrt\eps F^2,
 \qquad
 \eps X^2\|u_\tau\|_{L^2_z(\omega\dd z)}\le C_*F^3.
\]
For the spatial coefficient term, \eqref{e:c-bound} gives
\[
 \begin{split}
 \eps\left|\int\omega\aaa(\partial_zc)u_zu_\tau\dd z\right|
 &\le\eps\|\sqrt\aaa\,\partial_zc\|_{L^\infty_z}
       \|\sqrt\aaa\,u_z\|_{L^2_z(\omega\dd z)}
       \|u_\tau\|_{L^2_z(\omega\dd z)}\\
 &\le C_*\sqrt\eps(1+X)F^2
 \le C_*(\sqrt\eps+F)F^2.
 \end{split}
\]
For the term involving $c_\tau$, retain $c$ in the potential
energy and apply \eqref{e:ct-bound} to the quotient:
\[
 \frac\eps2\left|\int\omega c_\tau\aaa u_z^2\dd z\right|
 \le\|c_\tau/c\|_{L^\infty_z}U
 \le C_*(e^{-p\tau}+\iota_*e^{-\tau}+F)E.
\]
Using \eqref{e:source} for the source term and Cauchy--Schwarz
for the zeroth-order term, we have
\[
 \begin{aligned}
 |\langle\mathcal S,u_\tau\rangle_\omega|
 &\le C_*(\eps+g_0e^{-\tau})F+C_*\sqrt\eps F^2+C_*F^3,\\
 \eps|\langle u,u_\tau\rangle_\omega|
 &\le C_*\sqrt\eps F^2.
 \end{aligned}
\]
Since $2K+pU\ge2\nu E$, substitution in \eqref{e:energy-id} gives
\begin{align}\label{e:E-ineq}
 E'+2\nu E
 &\le C_*(e^{-p\tau}+\iota_*e^{-\tau}+\sqrt\eps+F)E
                +C_*(\eps+g_0e^{-\tau})F,\\
 F'+\nu F
 &\le C_*(e^{-p\tau}+\iota_*e^{-\tau}+\sigma e^{-p\tau/2})F+C_*F^2
                +C_*(\sigma^2e^{-p\tau}+g_0e^{-\tau}).\label{e:F-ineq}
\end{align}
For a solution in the energy space we use
\eqref{e:closed-form-ibp} for the spatial pairing. The
time-dependent form argument in Subsection~\ref{s:construction}
gives strong continuity and the integrated identity.
On compact time intervals \eqref{e:energy-id} then implies
$|E'|\le C_T\sqrt E$. In particular, $\sqrt{E+\zeta^2}$ is
Lipschitz with constant at most $C_T/2$, uniformly in $\zeta>0$.
Its limit $F$ is locally absolutely continuous. To obtain
\eqref{e:F-ineq} across the zero set, use
$(E+\zeta^2 e^{-2\nu\tau})^{1/2}$ in the integrated inequality
and let $\zeta\downarrow0$.
\end{proof}

\begin{lemma}\label{l:jacobi-Hardy}
For the Jacobi operator and norms in \eqref{e:Hs}, with
$A_J=\alpha+1$ and $B_J=1/2$,
\begin{equation}\label{e:ordinary-first-derivative}
 \|q_z\|_{L^2_z(\omega\dd z)}\le C\|\J q\|_{L^2_z(\omega\dd z)},\qquad q\in\HD^2.
\end{equation}
\end{lemma}
\begin{proof}

For a polynomial $q$, put $b=6-(14+4\alpha)z$, so
$(\aaa\omega)'=b\omega$. Integration by parts gives
\[
 2\int_0^1\omega(\J q)bq_z\dd z
 =\int_0^1\omega(b^2-\aaa b')q_z^2\dd z.
\]
The boundary term vanishes because
$\aaa\omega=4z^{3/2}(1-z)^{\alpha+2}$.
Since $b'<0$, $b(0)=6$ and $b(1)=-8-4\alpha$,
$c_\alpha:=\min_{[0,1]}(b^2-\aaa b')>0$. Cauchy--Schwarz gives
$c_\alpha\|q_z\|_{L^2_z(\omega\dd z)}\le
2\|b\|_{L^\infty_z}\|\J q\|_{L^2_z(\omega\dd z)}$.
For $q\in\HD^2$, apply this inequality to the differences of its
partial sums $q_n=P_nq$. Then
\[
 \|\partial_z(q_n-q_m)\|_{L^2_z(\omega\dd z)}
 \le C\|\J(q_n-q_m)\|_{L^2_z(\omega\dd z)}
 \le C\|q_n-q_m\|_{\HD^2}\longrightarrow0.
\]
On compact subintervals of $(0,1)$ the weight is bounded below,
so $q_n\to q$ in $L^2_z$ there. The limit of $\partial_z q_n$
is therefore the distributional derivative $q_z$, giving
\eqref{e:ordinary-first-derivative}.
\end{proof}

\subsection{Local construction, recovery, and uniqueness}\label{s:construction}
\begin{proposition}\label{p:local}
Fix $\sigma>0$, $g_0\ge0$, $\theta\ge0$ and an admissible order
$s$. Suppose the data at a finite time $\tau_0$ satisfy
\[
 (S_0,S_1)\in\HD^{s+1}\times\HD^s,\qquad
 \min_{[0,1]}\{\RR S_0,S_0-2\RR S_0\}>0,
\]
Then the following hold.
\begin{enumerate}
\item There is a unique local divergence solution in the sense of
Definition~\ref{d:divergence}, and $\eta=\RR S$ satisfies the
radius equation \eqref{e:eta}.

\item A finite endpoint cannot be a breakdown time if
\[
 \|S\|_{\HD^{s+1}}+\|S_\tau\|_{\HD^s}
 +\bigl(\min\eta\bigr)^{-1}+\bigl(\min(S-2\eta)\bigr)^{-1}
\]
remains bounded.

\item On a common finite time interval, the solution map is locally Lipschitz into $C_\tau\HD^s\cap C^1_\tau\HD^{s-1}$, with a Lipschitz constant depending on the interval and the bounds in part~\textup{(ii)}.

\item For $\alpha\ge3/2$ and $s=N$, this solution belongs to Definition~\ref{d:strong}; writing $b=\eta(\tau,0)$ and $Q=\eta_z$, the continuation bound is equivalently
\begin{equation}\label{e:continuation-norm-general}
 |b|+|b_\tau|+\|Q\|_{\HQ^{N+1}}+\|Q_\tau\|_{\HQ^N}
 +(\min\eta)^{-1}+(\min f)^{-1}<\infty.
\end{equation}
The equivalence of these formulations is proved in Subsection~\ref{s:high-transfer}.
\end{enumerate}
\end{proposition}
\begin{proof}
\proofstep{Polynomial approximation and a common lifespan}
Let $P_n$ be the Jacobi projections defined after \eqref{e:Hs}.
We solve
\[
 (S_n)_{\tau\tau}+(S_n)_\tau
 =P_n\bigl[\eps\{c_n\J S_n+\NN_n\}-g_0e^{-\tau}\GG_n\bigr],
 \qquad S_n(\tau_0)=P_nS_0,\quad(S_n)_\tau(\tau_0)=P_nS_1.
\]
Here $\eta_n=\RR S_n$, and the coefficients are evaluated at
$(k,z,\eta_n,S_n)$. Reconstruction preserves polynomials, and
$d_n=S_n-3\eta_n$ vanishes at $z=0$. Thus $d_n^2/z$ is a
polynomial. Lemma~\ref{l:gravity} gives $\GG_n\in\HD^s$ on the
positive coefficient range. The projected equation is consequently
a smooth finite-dimensional system as long as $\eta_n,f_n>0$.

Set
\[
 m_0=\min_{[0,1]}\{\RR S_0,S_0-2\RR S_0\},\qquad
 R_0=\|S_0\|_{\HD^s}.
\]
The embeddings and $P_nS_0\to S_0$ in $\HD^{s+1}$ give an
$n_0$ such that, for $n\ge n_0$,
\[
 \min\{\RR P_nS_0,(I-2\RR)P_nS_0\}\ge\tfrac34m_0,
 \qquad \|P_nS_0\|_{\HD^s}\le R_0.
\]
We estimate $S_n$ as long as $\|S_n\|_{\HD^s}\le R_0+1$ and
$\eta_n,f_n\ge m_0/2$. On $[\tau_0,\tau_0+1]$ the acoustic
weight satisfies
\[
 0<\sigma^2e^{-p(\tau_0+1)}\le\eps(\tau)
       \le\sigma^2e^{-p\tau_0}<\infty.
\]
The energy with $S_*=0$ and $u_n=\Lambda^sS_n$ has source
\[
 \mathcal S_n=P_n\!\left[
 \eps\{[\Lambda^s,c_n]\J S_n+\Lambda^s\NN_n\}
 -g_0e^{-\tau}\Lambda^s\GG_n\right].
\]
The initial energy is bounded by the prescribed
$\HD^{s+1}\times\HD^s$ norm. On the chosen interval,
$0\le k\le\theta e^{-p\tau_0}$, including when $\tau_0<0$.
Proposition~\ref{p:energy-global} with $S_*=0$ gives, for
$F_n=\sqrt{E_n}$,
\[
 F_n'\le C(1+F_n+F_n^2),\qquad
 \|S_n(\tau)-P_nS_0\|_{\HD^s}
 \le C\int_{\tau_0}^{\tau}F_n(q)\dd q.
\]
The constant is independent of $n$ and depends on $R_0,m_0^{-1}$,
the bounds for $\eps$ and the coefficients on this interval.
Set $F_0=\sup_{n\ge n_0}F_n(\tau_0)<\infty$ and $B=2(F_0+1)$.
After increasing $C$ to bound $\RR$ and $I-2\RR$ from $\HD^s$
to $C^0_z$, choose $0<h\le1$ such that
\[
 Ch(1+B+B^2)<\frac{B-F_0}{2},\qquad
 CBh<\min\{\tfrac12,\tfrac18m_0\}.
\]
Under the preceding position and coefficient bounds and $F_n\le B$,
integration gives
\[
 F_n<\frac{B+F_0}{2}<B,\qquad
 \|S_n\|_{\HD^s}<R_0+\frac12,\qquad
 \eta_n,f_n>\frac58m_0.
\]
None of the three bounds can first fail before $\tau_0+h$.
The finite-dimensional continuation criterion thus gives every
$S_n$ on $I=[\tau_0,\tau_0+h]$.

\proofstep{Compactness and identification of the equation}
The equation and the preceding energy bound give
\begin{equation}\label{e:compact}
 \sup_{n\ge n_0}\left(\|S_n\|_{L^\infty_\tau(I;\HD^{s+1})}
 +\|(S_n)_\tau\|_{L^\infty_\tau(I;\HD^s)}
 +\|(S_n)_{\tau\tau}\|_{L^\infty_\tau(I;\HD^{s-1})}\right)<\infty.
\end{equation}
Indeed, \eqref{e:mult} bounds $c_n\J S_n$ in $\HD^{s-1}$,
whereas \eqref{e:N-bound}--\eqref{e:G-bound} bound
$\NN_n,\GG_n$ in $\HD^s$. For $0<\zeta<1$, H\"older's
inequality in the coefficient sum \eqref{e:Hs} gives
\[
 \|q\|_{\HD^{r-\zeta}}
 \le\|q\|_{\HD^{r-1}}^\zeta\|q\|_{\HD^r}^{1-\zeta}.
\]
Applying this to time differences and using \eqref{e:compact},
we obtain uniform $\zeta$-H\"older bounds for $S_n$ in
$\HD^{s+1-\zeta}$ and for $(S_n)_\tau$ in $\HD^{s-\zeta}$.
The spectral tail estimate
\[
 \|(I-P_J)q\|_{\HD^{r-\zeta}}^2
 \le(1+\ell_{J+1})^{-\zeta}\|q\|_{\HD^r}^2
\]
and Arzel\`a--Ascoli for each finite collection of coefficients
give, after passage to a subsequence,
\begin{equation}\label{e:strong}
 S_n\longrightarrow S\quad\hbox{in }C_\tau(I;\HD^{s+1-\zeta}),\qquad
 (S_n)_\tau\longrightarrow S_\tau\quad\hbox{in }C_\tau(I;\HD^{s-\zeta}),
 \quad 0<\zeta<\min\{1,s-\alpha-2\}.
\end{equation}
Reconstruction preserves this convergence. Since
$s-\zeta>\alpha+2$, the state and velocity converge uniformly;
the additional derivative on $S_n$ also gives uniform convergence
of its weighted spatial gradient. Smooth composition gives uniform
coefficient convergence. The polarized identity
\eqref{e:center-split} and the order-$(s-\zeta)$ product estimates give
\[
 \NN_n\to\NN,\quad\GG_n\to\GG
 \quad\hbox{in }C_\tau(I;\HD^{s-\zeta}),\qquad
 c_n\J S_n\to c\J S
 \quad\hbox{in }C_\tau(I;\HD^{s-1-\zeta}).
\]
Testing against a polynomial removes $P_n$ once $n$ exceeds its
degree. Passing to the limit gives \eqref{e:S-eq}, first against
polynomials and then by density. The convergence in \eqref{e:strong}
identifies the data at $\tau_0$ and, together with
\eqref{e:compact}, the weak limits at orders $s+1$ and $s$ at
each time. Integrating the velocity, we obtain
\[
 S(\tau)-S(\upsilon)=\int_\upsilon^\tau S_q(q)\dd q\quad\hbox{in }\HD^s;
\]
in particular, $S\in W^{1,\infty}_\tau(I;\HD^s)$ and the positive lower bounds for $\eta$ and $f$ persist.

\proofstep{Strong continuity in the energy spaces}
For $u=\Lambda^sS$, use the fixed spaces
$V=\HD^1\subset H=L^2_z(\omega\dd z)$ and set
\[
 q_\tau[v,w]=\eps\int_0^1\omega(c\aaa v_zw_z+vw)\dd z,
 \qquad\langle A_\tau v,w\rangle=q_\tau[v,w].
\]
The positive bounds for $\eps,c$ on $I$ give
\[
 \kappa_I\|v\|_{\HD^1}^2\le q_\tau[v,v]
            \le C_I\|v\|_{\HD^1}^2,
 \qquad v\in\HD^1,
\]
where $\kappa_I>0$. Smooth composition in the algebra $\HD^s$ gives
\[
 c\in W^{1,\infty}_\tau(I;\HD^s)\subset W^{1,\infty}_\tau(I;L^\infty_z),
 \qquad \sqrt\aaa\,\partial_zc\in L^\infty_\tau(I;L^\infty_z(0,1)).
\]
The first bound uses $S\in W^{1,\infty}_\tau(I;\HD^s)$ and
$\eta=\RR S$; the second uses the $\HD^{s+1}$ bound. They imply
$|\partial_\tau q_\tau[v,w]|\le
C_I\|v\|_{\HD^1}\|w\|_{\HD^1}$.
In distributions,
\[
 A_\tau u=-\eps c\J u-\eps\aaa(\partial_zc)u_z+\eps u,
\]
and the commuted equation becomes
\[
 u_{\tau\tau}+A_\tau u
 =\mathcal S-u_\tau-\eps\aaa(\partial_zc)u_z+\eps u\in L^2_\tau(I;H).
\]
Use \eqref{e:source} with $S_*=0$ and
\[
 \|\aaa(\partial_zc)u_z\|_H
 \le\|\sqrt\aaa\,\partial_zc\|_{L^\infty_z}
      \|\sqrt\aaa\,u_z\|_H.
\]
Thus $u\in L^\infty_\tau(I;V)\cap W^{1,\infty}_\tau(I;H)$,
$u_{\tau\tau}\in L^2_\tau(I;V^*)$ and
$u_{\tau\tau}+A_\tau u\in L^2_\tau(I;H)$.
Lemma~\ref{mf:lem:moving-form} therefore gives
\[
 S\in C_\tau(I;\HD^{s+1}),\qquad S_\tau\in C_\tau(I;\HD^s)
\]
and the integrated identity \eqref{e:energy-id}. Continuity of the
pressure and gravitational source maps, together with
\eqref{e:mult}, then gives
$S_{\tau\tau}\in C_\tau(I;\HD^{s-1})$.

\proofstep{Recovery of the material equation}
Lemma~\ref{l:jacobi-Hardy} and $s+1>2$ give
\[
 \|S_z\|_{L^2_z(\omega\dd z)}\le C\|S\|_{\HD^2}
       \le C\|S\|_{\HD^{s+1}}.
\]
In \eqref{e:F}, the coefficient of $(1-z)S_z$ is bounded
on the positive range; the remaining terms are controlled by
composition and \eqref{e:center-split}. Thus $S\mapsto\FF$
is continuous from that subset of $\HD^{s+1}$ to
$L^2_z(\omega\dd z)$. In particular,
\[
 \mathscr E:=\eta_{\tau\tau}+\eta_\tau-\eps\FF
                  +g_0e^{-\tau}\mu\eta^{-2}
 \in C_\tau(I;L^2_z(\omega\dd z)).
\]
For the range of $\zeta$ in \eqref{e:strong},
$s-\zeta>\alpha+2>2$. Hence
\[
 \|\partial_z(S_n-S)\|_{C_\tau(I;L^2_z(\omega\dd z))}
 \le C\|S_n-S\|_{C_\tau(I;\HD^2)}\longrightarrow0.
\]
Uniform coefficient convergence and the polarized identity
\eqref{e:center-split} give $\FF_n\to\FF$ in the same
$C_\tau L^2_z(\omega\dd z)$ space. We may therefore pass to the limit in the identity of
Proposition~\ref{p:exact} in distributions on $(0,1)$. The limit equation
\eqref{e:S-eq} implies
\[
 (3+2z\partial_z)\mathscr E=0,\qquad
 \mathscr E(\tau,z)=C(\tau)z^{-3/2}.
\]
By \eqref{e:kernel-exclusion}, $C(\tau)$ must vanish almost
everywhere on $I$. The continuity of $\mathscr E$ in
$L^2_z(\omega\dd z)$ then gives \eqref{e:eta} at every time.

For the material acceleration at the center, the differentiated
term in $a\FF$ contains the factor
\[
 2\sqrt z(1-z)S_z=\sqrt{1-z}\,\sqrt\aaa S_z.
\]
Its representative is continuous and vanishes at $z=0$.
The remaining terms of $a\FF$ have the same property by
\eqref{e:center-split} and multiplication by $a=\sqrt z$.
Consequently
\[
 r_{tt}=\frac{V^2a}{\lambda}
       (\eps\FF-g_0e^{-\tau}\mu\eta^{-2})\in C^0_{\tau,a},
 \qquad r_{tt}(\tau,0)=0.
\]

\proofstep{Uniqueness and dependence on the Cauchy data}
Let $S_1,S_2$ be two solutions on a finite time interval $I$, with common positive lower bounds for $\eta_i,f_i$ and bounded norms of $(S_i,(S_i)_\tau)$ in $\HD^{s+1}\times\HD^s$, $i=1,2$.
Put $v=S_1-S_2$.
The difference equation is
\[
 v_{\tau\tau}+v_\tau-\eps c_1\J v=R_v,\qquad
 R_v=\eps\{(c_1-c_2)\J S_2+\NN_1-\NN_2\}
             -g_0e^{-\tau}(\GG_1-\GG_2).
\]
Composition and Lemma~\ref{l:R} give
$\|c_1-c_2\|_{\HD^s}\le C_I\|v\|_{\HD^s}$. Hence
\[
 \|(c_1-c_2)\J S_2\|_{\HD^{s-1}}
 \le C\|c_1-c_2\|_{\HD^s}\|S_2\|_{\HD^{s+1}}
 \le C_I\|v\|_{\HD^s}.
\]
We estimate the remaining source differences by
\eqref{e:source-map-differences}. Together with the lower-order
commutator bound \eqref{e:lower-commutator-explicit}, this gives
\begin{equation}\label{e:lower-difference-source}
 \|R_v\|_{\HD^{s-1}}
 +\|[\Lambda^{s-1},c_1]\J v\|_{L^2_z(\omega\dd z)}
 \le C_I\|v\|_{\HD^s}.
\end{equation}

Set $u=\Lambda^{s-1}v$ and
\[
 E_v=\frac12\int_0^1\omega
       \{u_\tau^2+\eps c_1\aaa u_z^2+\eps u^2\}\dd z.
\]
Apply \eqref{e:energy-id} at order $s-1$, with coefficient $c_1$
and source
$\Lambda^{s-1}R_v+\eps[\Lambda^{s-1},c_1]\J v$.
The fixed-space energy argument above justifies this identity.
On $I$, the positive lower bound for $\eps$,
\eqref{e:lower-difference-source}, and the coefficient bounds
imply
\[
 E_v\sim_I\|v_\tau\|_{\HD^{s-1}}^2+\|v\|_{\HD^s}^2,
 \qquad E_v'\le C_IE_v,
 \qquad E_v(\tau)\le e^{C_I(\tau-\tau_0)}E_v(\tau_0).
\]
We conclude
\begin{equation}\label{e:finite-dependence}
 \sup_{\tau\in I}\bigl(\|v(\tau)\|_{\HD^s}
                      +\|v_\tau(\tau)\|_{\HD^{s-1}}\bigr)
 \le C_I\bigl(\|v(\tau_0)\|_{\HD^s}
                      +\|v_\tau(\tau_0)\|_{\HD^{s-1}}\bigr).
\end{equation}
Equal initial data give $v=0$.

To prove part~\textup{(ii)}, assume the indicated bound holds up
to some $T<\infty$. With $\tau_0<T$ as new time origin, the
parameters become
\[
 (\sigma e^{-p\tau_0/2},\ g_0e^{-\tau_0},\ \theta e^{-p\tau_0}).
\]
As $\tau_0\uparrow T$ these remain bounded, and $\eps$ stays
bounded below on $[\tau_0,\tau_0+1]$. The choice of $h$ in the
local construction is therefore uniform for $\tau_0$ close to $T$.
Choosing $0<T-\tau_0<h$ and invoking uniqueness extends the
original solution past $T$. For part~\textup{(iv)} we will use
\eqref{e:scale-equivalence}, proved in
Subsection~\ref{s:high-transfer}, to pass between the divergence
and quotient norms.
\end{proof}

\subsection{Expansion near a prescribed free motion}
We integrate \eqref{e:F-ineq} against the damped kernel
$e^{-\nu(\tau-r)}$. The same calculation will apply to the
energy on interior balls in Section~\ref{s:center-lift}.

\begin{lemma}\label{l:scalar-closure}
Let $F\ge0$ be locally absolutely continuous and satisfy, almost everywhere,
\[
 F'+\nu F\le b(\tau)F+CF^2+C(\sigma^2e^{-p\tau}+g_0e^{-\tau}),
 \qquad F(0)\le d,\qquad \int_0^\infty b\le L,
\]
where $b\ge0$, $\nu=\min\{1,p/2\}$, and $C\ge1,L\ge0$ are fixed.
For sufficiently small $\epsilon_0:=d+\sigma^2+g_0$,
$F\le K\epsilon_0h_p$ throughout its interval of definition.
One may take
\[
 \begin{gathered}
 B_p=\begin{cases}\max\{2/p,(1-p/2)^{-1}\},&p<2,\\1,&p\ge2,\end{cases}
 \qquad C_A=Ce^L,\qquad
 K=2\max\{C_AB_p,e^L,1\},\\
 C_AQ_pK\epsilon_0\le\tfrac14,
 \end{gathered}
\]
where
\begin{equation}\label{e:quadratic-convolution-explicit}
 \int_0^\tau e^{-\nu(\tau-r)}h_p(r)^2\dd r
 \le Q_ph_p(\tau),\qquad
 Q_p=\begin{cases}2/p,&p<2,\\5,&p\ge2.\end{cases}
\end{equation}
The corresponding integral and tail estimates follow from
\begin{equation}\label{e:explicit-tail-integral}
 \int_\tau^\infty h_p(r)\dd r=
 \begin{cases}(2/p)e^{-p\tau/2},&p<2,\\(\tau+2)e^{-\tau},&p\ge2,
 \end{cases}
 \quad\le J_ph_p(\tau),\quad
 J_p=\begin{cases}2/p,&p<2,\\2,&p\ge2.\end{cases}
\end{equation}
\end{lemma}
\begin{proof}
Multiplication by $\exp(\nu\tau-\int_0^\tau b)$ gives
\[
 F(\tau)\le e^Ld e^{-\nu\tau}
 +C_A\int_0^\tau e^{-\nu(\tau-r)}
       (F(r)^2+\sigma^2e^{-pr}+g_0e^{-r})\dd r.
\]
When $p<2$, factoring out $e^{-p\tau/2}$ leaves two integrable
exponentials. When $p\ge2$, each forcing term is bounded by a
constant times $e^{-r}$. Thus
\[
 \begin{split}
 &\int_0^\tau e^{-\nu(\tau-r)}
             (\sigma^2e^{-pr}+g_0e^{-r})\dd r\\
 &\quad\le
 \begin{cases}
 e^{-p\tau/2}\bigl(2\sigma^2/p+g_0/(1-p/2)\bigr),&p<2,\\
 (\sigma^2+g_0)\tau e^{-\tau},&p\ge2,
 \end{cases}
 \quad\le B_p(\sigma^2+g_0)h_p(\tau).
 \end{split}
\]
For the quadratic convolution, direct integration gives
\[
 \begin{aligned}
 \int_0^\tau e^{-p(\tau-r)/2}e^{-pr}\dd r
 &\le\frac2p e^{-p\tau/2},&&0<p<2,\\
 \int_0^\tau e^{-(\tau-r)}(1+r)^2e^{-2r}\dd r
 &\le e^{-\tau}\int_0^\infty(1+r)^2e^{-r}\dd r
 =5e^{-\tau},&&p\ge2.
 \end{aligned}
\]
For $\epsilon_0>0$, the bound $F\le K\epsilon_0h_p$ holds
strictly at time zero. On its interval of validity,
\eqref{e:quadratic-convolution-explicit} and the forcing bound give
\[
 F\le\frac K2\epsilon_0h_p
       +C_AQ_pK^2\epsilon_0^2h_p
 \le\frac{3K}{4}\epsilon_0h_p.
\]
The strict improvement extends the bound over the whole interval
of existence. When $\epsilon_0=0$, $F(0)=0$ and the inequality
$F'\le(b+CF)F$ gives $F=0$ by Gronwall on each compact
interval. Integration of $h_p$ gives \eqref{e:explicit-tail-integral}.
\end{proof}

For the prescribed physical data the reference is stationary:
\begin{equation}\label{e:data}
 S_*=3\eta_*+2z(\eta_*)_z,\qquad S(0)=S_*,\qquad S_\tau(0)=0,
 \qquad \min\{\eta_*,\eta_*+2z(\eta_*)_z\}>0.
\end{equation}
For a nonstationary reference the perturbation has a limit relative
to the asymptotic state $S_+$ in \eqref{e:free-reference}.

\begin{proposition}\label{p:bootstrap}
Let \eqref{e:free-reference} have positive reconstructed factors
$\RR S_\pm$ and $S_\pm-2\RR S_\pm$.
For Cauchy data in $\HD^{s+1}\times\HD^s$, put $W=S-S_*$,
$\delta=\sigma^2+g_0$, and assume
$\|W(0)\|_{\HD^s}+F(0)\le d$.
If $\delta+d$ is sufficiently small, the local solution extends
globally and
\begin{align}
 F(\tau)&\le C_*(\delta+d)h_p(\tau),\label{e:F-decay}\\
 \|W(\tau)\|_{\HD^s}&\le C_*(\delta+d),\label{e:low-close}\\
 \|W(\tau)\|_{\HD^{s+1}}
 &\le C_*\sigma^{-1}(\delta+d)e^{p\tau/2}h_p(\tau).
 \label{e:high-growth}
\end{align}
The geometric factors remain positive. There is $W_\infty\in\HD^s$
with
\[
 \|W_\tau\|_{\HD^s}+\|W-W_\infty\|_{\HD^s}
 \le C_*(\delta+d)h_p(\tau),\qquad S_\infty=S_++W_\infty.
\]
All constants depend on the fixed reference, order, exponent and
coefficient bounds. For \eqref{e:data}, $d=0$.
\end{proposition}
\begin{proof}
Linearity of reconstruction and the convex combination
\eqref{e:free-reference} give the lower bound
\[
 m_*:=\min\{\min\RR S_-,\min\RR S_+,
             \min(S_--2\RR S_-),\min(S_+-2\RR S_+)\}>0.
\]
Assume on a bootstrap interval that $\|W\|_{\HD^s}\le1$ and
$\eta,f\ge m_*/2$. Both inequalities hold strictly at the initial
time when $d$ is sufficiently small.
Proposition~\ref{p:energy-global} gives \eqref{e:F-ineq}, whose
linear coefficient, for $\sigma\le1$, satisfies
\[
 C_*\int_0^\infty
 (e^{-p\tau}+\iota_*e^{-\tau}+\sigma e^{-p\tau/2})\dd\tau
 \le C_*(3/p+\iota_*).
\]
Lemma~\ref{l:scalar-closure}, with initial bound $d$, gives
\eqref{e:F-decay} for small $\delta+d$. Integration yields
\[
 \|W(\tau)\|_{\HD^s}
 \le d+\int_0^\tau\|W_q(q)\|_{\HD^s}\dd q
 \le d+C_*(\delta+d)\int_0^\tau h_p(q)\dd q
 \le C_*(\delta+d)J_p.
\]
Choose $\delta+d$ so that the last bound is below $1/2$ and
implies $\|\RR W\|_{C^0_z},\|(I-2\RR)W\|_{C^0_z}<m_*/4$.
Then
\[
 \|W\|_{\HD^s}<\frac12,
 \qquad \eta,f>\frac34m_*.
\]
Continuity and this strict improvement exclude a first exit.

By \eqref{e:equivalence},
\[
 \|W\|_{\HD^{s+1}}
 \le C_*\eps^{-1/2}F
 \le C_*\sigma^{-1}(\delta+d)e^{p\tau/2}h_p(\tau),
\]
which proves \eqref{e:high-growth}. On every finite interval,
this estimate, the velocity bound, and the positive lower bounds for
$\eta,f$ satisfy the continuation criterion of
Proposition~\ref{p:local}\textup{(ii)}.

For $\tau_2>\tau_1$, the same velocity bound gives
\[
 \|W(\tau_2)-W(\tau_1)\|_{\HD^s}
 \le C_*(\delta+d)\int_{\tau_1}^{\tau_2}h_p(q)\dd q
 \le C_*(\delta+d)J_ph_p(\tau_1).
\]
Thus $W(\tau)$ converges in $\HD^s$ to
$W_\infty=W(0)+\int_0^\infty W_\tau\dd\tau$. Letting
$\tau_2\to\infty$ gives the stated rate. Since
$S_*(\tau)=S_++e^{-\tau}(S_--S_+)$, the limit of $S$ is
$S_++W_\infty$.
\end{proof}

\subsection{Basic physical reconstruction}\label{s:physical}
\begin{theorem}\label{t:core}
Fix $\alpha>0$, an admissible order $s$, a pressure law satisfying
\eqref{e:EOS}, and a smooth profile $\eta_*$ such that
$\eta_*,f_*>0$. With the physical density and mass fixed and
$V=HL$, the following hold for all sufficiently large $H$.
The lower bound for $H$ may depend on the profile, the pressure
law, $\alpha$ and $s$.
\begin{enumerate}
\item The initial data \eqref{e:data} generate the unique global solution of Proposition~\ref{p:bootstrap}. It satisfies \eqref{e:F-decay}--\eqref{e:high-growth} at the fixed order, and
\begin{equation}\label{e:physical-close}
 \sup_{\tau\ge0}\left[
 \|a(\eta-\eta_*)\|_{C^1_a([0,1])}
 +\|a\eta_\tau\|_{C^1_a([0,1])}\right]\le C\delta.
\end{equation}
The radial quotients $\eta-\eta_*$ and $\eta_\tau$ are also $O(\delta)$ in $C^0_z$.

\item Material shells obey
\[
 c\lambda\le r/a,r_a\le C\lambda,\qquad
 cV\le r_t/a,r_{ta}\le CV.
\]
The Eulerian velocity and enthalpy are $C^1$ up to the physical vacuum, whose slope remains strictly positive.

\item An asymptotic velocity $v_\infty$ exists, with
\[
 r_t(t,\cdot)\to v_\infty,\qquad r(t,\cdot)/t\to v_\infty
 \quad\text{in }C^1_a([0,1]).
\]
\end{enumerate}

\end{theorem}
\begin{proof}
Fix $L$ and use $V=HL$. Then
\[
 \delta=\sigma^2+g_0
 =H^{-2}(\kappa L^{-p-2}+GM L^{-3}).
\]
Choose $H$ so that Proposition~\ref{p:bootstrap} applies at the
fixed order with $d=0$. For $a>0$, reconstruction gives
\[
 \partial_a(a\eta)=f=S-2\RR S,\qquad
 \partial_a(a\eta_\tau)=f_\tau=S_\tau-2\RR S_\tau.
\]
At $a=0$, $f(0)=\eta(0)=S(0)/3$, so both identities extend
continuously. Applying the $\HD^s$ embedding and Lemma~\ref{l:R}
to $S-S_*$ and $S_\tau$ gives
\[
 \|a(\eta-\eta_*)\|_{C^1_a}
       +\|a\eta_\tau\|_{C^1_a}
 \le C\bigl(\|S-S_*\|_{\HD^s}+\|S_\tau\|_{\HD^s}\bigr)
 \le C\delta.
\]
This proves \eqref{e:physical-close} and the two quotient bounds.
Increase $H$ so that the corresponding corrections to
$\eta,f,\eta+\eta_\tau,f+f_\tau$ are smaller than half the
positive minimum of $\eta_*,f_*$. The normalization
\eqref{e:normalized-geometry} then gives the shell bounds.

Differentiating \eqref{e:chi} gives
\[
 \begin{gathered}
 \chi_a=\kappa\lambda^{-p}\eta^{-2\beta}f^{-\beta}
 \left[-2a-2\beta(1-z)\frac{\eta_a}{\eta}
                  -\beta(1-z)\frac{f_a}{f}\right],\\
 \eta_a=2a\eta_z,\qquad f_a=2a(S_z-2\eta_z).
 \end{gathered}
\]
The only differentiated factors are controlled by
\[
 2a(1-z)q_z=\sqrt{1-z}\sqrt\aaa\,q_z,
 \qquad q=S,\eta.
\]
Their continuous representatives vanish at the center and at vacuum.
Thus $\chi_a\in C^0_a$, $\chi_a(0)=0$, and
$\chi_a(1)=-2\kappa\lambda^{-p}\eta(1)^{-2\beta}f(1)^{-\beta}$. Since
$h_a=\alpha A(\chi)\chi_a$ and $\partial_R=r_a^{-1}\partial_a$,
\begin{equation}\label{e:vacuum}
 -\partial_R h(\rho)\big|_{R_b^-}
 =2\alpha\kappa A(0)\lambda^{-p-1}
             \eta(1)^{-2\beta}f(1)^{-\beta-1}>0.
\end{equation}
The radial derivatives of $\chi$ and $h$ vanish at the center.
Since $r_a$ has a positive lower bound on each finite time
interval, the change to Eulerian radius preserves their $C^1$
regularity. For the velocity,
\[
 u_R=\frac V\lambda\frac{f+f_\tau}{f},\qquad
 \frac uR=\frac V\lambda\frac{\eta+\eta_\tau}{\eta}.
\]
Their center limits agree because $f(0)=\eta(0)$ and
$f_\tau(0)=\eta_\tau(0)$. Thus the Cartesian velocity
$v(t,X)=u(t,|X|)X/|X|$ has the continuous spatial derivatives
\[
 \partial_{X_j}v_i=\frac uR\delta_{ij}
       +\left(u_R-\frac uR\right)\frac{X_iX_j}{R^2},\qquad R=|X|.
\]
The recovery argument gives continuity of the material acceleration.
The Eulerian time derivatives satisfy
\[
 \partial_tu\big|_R=r_{tt}-uu_R,\qquad
 \partial_t\chi\big|_R=\frac V\lambda\chi
       \left(-p-2\beta\frac{\eta_\tau}{\eta}
                    -\beta\frac{f_\tau}{f}\right)-u\chi_R.
\]
These expressions are continuous through the center and up to
the boundary, and $h_t=\alpha A(\chi)\chi_t$. Since
$\rho=\chi^\alpha$, the density is $C^1$ at vacuum when
$\alpha\ge1$; when $\alpha<1$, \eqref{e:vacuum} gives
$\rho\sim(R_b-R)^\alpha$.

For the stationary data \eqref{e:data}, Proposition~\ref{p:bootstrap}
with $d=0$ supplies $S_\infty=S_*+W_\infty$ and the tails in
$\HD^s$. Set $\eta_\infty=\RR S_\infty$ and
$v_\infty=Va\eta_\infty$. The identities
\[
 r_t-v_\infty=Va(\eta-\eta_\infty+\eta_\tau),\qquad
 r/t-v_\infty=Va(\eta-\eta_\infty)+(L/t)a\eta
\]
and the reconstruction estimates yield
\[
 \begin{aligned}
 \|r_t-v_\infty\|_{C^1_a}&\le CV\delta h_p(\tau),\\
 \|r/t-v_\infty\|_{C^1_a}&\le CV\delta h_p(\tau)+CL/t.
 \end{aligned}
\]
For fixed $H$, both right-hand sides tend to zero. The positive
lower bounds for the velocity quotient and derivative pass to
$v_\infty/a$ and $(v_\infty)_a$.
\end{proof}

Lemma~\ref{l:prescribed-relabeling} supplies the smooth reference profile for every density in Theorem~\ref{t:physical-main}. It remains to bound one derivative of the radius quotient through the center.

\section{Center and higher weighted regularity}\label{s:center-lift}
The $C^1_a$ bound for the radius in Theorem~\ref{t:core}
does not suffice to control the pressure quotient
in \eqref{e:F} pointwise. We also need bounds for
$(1-z)S_z$ and $\eta_z$. Since
\[
 (1-z)S_z=\frac{\aaa S_z}{4z},\qquad
 \eta_z=\frac{S-3\RR S}{2z},
\]
both quantities can be estimated on $[z_0,1]$ for any
$z_0>0$ by means of the conormal estimate below.
Near $z=0$, we work in Cartesian coordinates
$x\in\mathbb R^3$, with $z=|x|^2$, and estimate
$S_z$ and $\eta_z$ using the second derivatives
with respect to $x$. For this purpose, it suffices
to propagate an interior $H^4_x$ bound for $S$, see \eqref{e:quotient-lift}.

\subsection{Center regularity and quotient reconstruction}
\begin{lemma}\label{l:conormal}
For $s>\alpha+2$,
\begin{equation}\label{e:conormal}
 \|q\|_{C^0_z}+\|\aaa q_z\|_{C^0_z}\le C_s\|q\|_{\HD^s}.
\end{equation}
The conormal derivative has zero trace at both endpoints.
\end{lemma}
\begin{proof}
Apply the conormal estimate following
\eqref{e:conormal-evaluation-explicit} with
$(A_J,B_J)=(\alpha+1,1/2)$. The summation condition there is
$s>\max\{3/2,A_J+1,B_J+1\}=\alpha+2$.
The uniform convergence of the differentiated polynomial expansion
gives the zero traces.
\end{proof}

We identify $S(\tau,z)$ and $\eta(\tau,z)$ with radial scalar
functions of $x$ by setting $z=|x|^2$. In these coordinates,
\begin{equation}\label{e:cartesian-R}
 \RR q(x)=\int_0^1t^2q(tx)\dd t,
 \qquad \partial^I\RR q=\int_0^1t^{|I|+2}(\partial^Iq)(tx)\dd t.
\end{equation}
For $|I|\le j$, Minkowski's inequality and dilation give
\[
 \|\partial^I\RR q\|_{L^2_x(B_b)}
 \le\int_0^1t^{|I|+1/2}
             \|\partial^Iq\|_{L^2_x(B_{tb})}\dd t
 \le\frac{\|\partial^Iq\|_{L^2_x(B_b)}}{|I|+3/2}.
\]
Summing over $I$ yields
\begin{equation}\label{e:ball-R}
 \|\RR q\|_{H^j_x(B_b)}\le C_j\|q\|_{H^j_x(B_b)}.
\end{equation}
The same estimate holds on $\mathbb R^3$. For the local comparison
we shall use the additional fact, immediate from \eqref{e:cartesian-R},
that $q|_{B_b}$ determines $(\RR q)|_{B_b}$.
The identities
\begin{align}
 \J S&=(1-|x|^2)\Delta S-(4+2\alpha)x\cdot\nabla S,\notag\\
 \Gamma(u,v)&=(1-|x|^2)\nabla u\cdot\nabla v,
 &d^2/z&=|\nabla\eta|^2,
 &\Gamma(z,S)&=2(1-|x|^2)x\cdot\nabla S
 \label{e:cartesian-operators}
\end{align}
remove all singular factors at the center. The principal part on
an interior ball is $\partial_\tau^2-\eps A_c\Delta$, where
$A_c=c(1-|x|^2)>0$. Its propagation speed is $\sqrt{\eps A_c}$
by \eqref{e:material-characteristics}.

\begin{lemma}\label{l:center-local-comparison}
Fix an integer $m\ge4$, an admissible global order $s$, and a
finite interval in $\tau$. Radial data in
$H^{m+1}_x(B_{b_0})\times H^m_x(B_{b_0})$ with
$5/8\le b_0\le3/4$ and $\eta,f>0$ give a local radial solution
of the interior equation. Its lifespan is uniform under fixed
bounds for the data and coefficients and fixed positive lower
bounds for $\eta,f$.

Suppose the data on $B_{b_0}$ are the restriction of the data of
a divergence solution. Then the two solutions agree on every common
shrinking ball whose boundary moves inward at least as fast as both
acoustic speeds. For this assertion it suffices that the divergence
solution satisfy $(S,S_\tau)\in C_\tau(H^3_x\times H^2_x)$ on
interior balls.

For two interior solutions with a common bound in
$C_\tau H^{m+1}_x\cap C^1_\tau H^m_x$, common positive geometric
bounds, and a common shrinking ball $B_{b(\tau)}$ whose inward speed
dominates both acoustic speeds, put $v=S_1-S_2$.
On a finite interval $I=[\tau_0,T]$ with $5/8\le b\le3/4$,
\begin{equation}\label{e:interior-finite-dependence}
 \begin{split}
 \sup_{\tau\in I}\bigl(
 \|v(\tau)\|_{H^m_x(B_{b(\tau)})}
 +\|v_\tau(\tau)\|_{H^{m-1}_x(B_{b(\tau)})}\bigr)
 \le C_I\bigl(
 \|v(\tau_0)\|_{H^m_x(B_{b(\tau_0)})}
 +\|v_\tau(\tau_0)\|_{H^{m-1}_x(B_{b(\tau_0)})}\bigr).
 \end{split}
\end{equation}
Here $C_I$ depends on the stated bounds, the coefficient bounds,
the interval $I$, and $(\inf_I\eps)^{-1}$.
\end{lemma}
\begin{proof}
\proofstep{Restriction of the Jacobi spaces to interior balls}
We first check the interior regularity available for the
divergence solution. On $B_{b'}$, $b'<1$, the radial measures
$\omega\dd z$ and $\dd x$ are comparable, and the Cartesian
expression for $\J$ in \eqref{e:cartesian-operators} is uniformly
elliptic. For a polynomial $q$, $b<b'$ and an integer $j\ge0$,
interior elliptic regularity gives
\[
 \|q\|_{H^{j+2}_x(B_b)}
 \le C_{b,b',j}\bigl(\|\J q\|_{H^j_x(B_{b'})}
                         +\|q\|_{L^2_x(B_{b'})}\bigr).
\]

Iterating on nested balls and comparing the radial measures, we obtain
\[
 \|q\|_{H^{2j}_x(B_b)}
 \le C_{b,j}\sum_{i=0}^j\|\J^iq\|_{L^2_z(\omega\dd z)}
 \le C_{b,j}\|q\|_{\HD^{2j}}.
\]
The restriction $q\mapsto q(|x|^2)|_{B_b}$ is already defined on
$L^2_z(\omega\dd z)$, since
\[
 \|q(|x|^2)\|_{L^2_x(B_b)}^2
 =2\pi\int_0^{b^2}|q(z)|^2z^{1/2}\dd z
 \le 2\pi(1-b^2)^{-\alpha-1}\|q\|_{L^2_z(\omega\dd z)}^2.
\]
Polynomial density thus extends the even-order estimates to
$\HD^{2j}$. Interpolation between consecutive even orders for
this restriction operator gives
\begin{equation}\label{e:interior-graph-restriction}
 \|q(|x|^2)\|_{H^r_x(B_b)}\le C_{b,r}\|q\|_{\HD^r},
 \qquad r\ge0.
\end{equation}
Since $s>\alpha+2>2$, Definition~\ref{d:divergence} and
\eqref{e:interior-graph-restriction} give, on every finite interval $I$,
\begin{equation}\label{e:energy-to-interior}
 \|S\|_{C_\tau H^3_x(B_b)}+\|S_\tau\|_{C_\tau H^2_x(B_b)}
 \le C_b\bigl(\|S\|_{C_\tau\HD^{s+1}}
                       +\|S_\tau\|_{C_\tau\HD^s}\bigr)<\infty.
\end{equation}
Sobolev embedding and \eqref{e:ball-R} therefore give
$\nabla S,S_\tau,\nabla\RR S\in C_\tau L^\infty_x(B_b)$.

\proofstep{Construction of the interior solution}
Fix a positive constant $S_{\rm bg}$ and
write $S=S_{\rm bg}+w$, so that $\RR S=S_{\rm bg}/3+\RR w$.
We first solve an extended equation on $\mathbb R^3$ and then
restrict the solution to the shrinking ball. Extend the Cauchy
data for $w$ from $B_b$ with a Sobolev extension operator
averaged over rotations.
For $5/8\le b\le3/4$, scaling gives
\[
 \|E_bq\|_{H^j_x(\mathbb R^3)}\le C_j\|q\|_{H^j_x(B_b)},
 \qquad j=m,m+1,
\]
with constants independent of $b$. Use \eqref{e:cartesian-R} also
for nonradial functions, and use the Cartesian expressions in
\eqref{e:cartesian-operators} to extend the equation. Outside
$B_{7/8}$, extend $1-|x|^2$ to a bounded positive function and
replace explicit occurrences of $|x|^2$ by a bounded smooth radial
function with values in $[0,1)$; choose both extensions constant
outside a larger ball. Truncate the state arguments outside
a fixed enlargement of the range of $(\eta,f)$ contained in $(0,\infty)^2$. Finally cut off
the drift and the inhomogeneous terms outside a larger ball. The
resulting coefficients are smooth, the acoustic coefficient is
uniformly positive, and the argument of $A$ is nonnegative.
The modified equation agrees with \eqref{e:S-eq} on
$B_{3/4}$ while the state remains in that range.

Freeze the principal coefficient $A_j$ and the lower-order terms
$F_j$ at $S_{\rm bg}+w^{(j)}$. To construct $w^{(j+1)}$, let $P_R$
denote the Fourier projection onto $|\xi|\le R$ and solve the
linear equation with projected Cauchy data
\[
 (w_R)_{\tau\tau}+(w_R)_\tau
 =P_R\{\eps A_j\Delta w_R+F_j\},\qquad w_R=P_Rw_R.
\]
For fixed $R$, $\Delta P_R$ is bounded on each Sobolev space.
After differentiation, testing by $\partial^I(w_R)_\tau$ removes
the projection, since $P_R$ is self-adjoint and commutes with
spatial derivatives. We use the commutator and gradient-product
estimates
\begin{align*}
 \|[\partial^{\le m},A_j]\Delta w\|_{L^2_x}
 &\le C_m\bigl(\|\nabla A_j\|_{L^\infty_x}\|w\|_{H^{m+1}_x}
       +\|A_j-A_{j,\infty}\|_{H^m_x}\|\Delta w\|_{L^\infty_x}\bigr),\\
 \|\nabla u\cdot\nabla v\|_{H^m_x}
 &\le C_m\bigl(\|\nabla u\|_{L^\infty_x}\|v\|_{H^{m+1}_x}
       +\|\nabla v\|_{L^\infty_x}\|u\|_{H^{m+1}_x}\bigr).
\end{align*}
Here $A_{j,\infty}$ denotes the constant part of the coefficient;
fixed smooth cutoff terms have bounded Sobolev norms. On a finite
time interval $I$, $0<\inf_I\eps\le\sup_I\eps<\infty$.
The order-$m$ energy is therefore equivalent to
$\|w_\tau\|_{H^m_x}^2+\|w\|_{H^{m+1}_x}^2$.
For iterates bounded by $B$ in these norms, composition and
\eqref{e:ball-R} give
\[
 \|(A_j-A_{j-1})\Delta w^{(j)}\|_{H^{m-1}_x}
 \le C_B\|w^{(j)}-w^{(j-1)}\|_{H^m_x}.
\]
Here $H^{m-1}_x(\mathbb R^3)$ is an algebra and
$\Delta w^{(j)}\in H^{m-1}_x$. For differences of gradient products
write $\nabla u_1\cdot\nabla v_1-\nabla u_2\cdot\nabla v_2$
as $\nabla(u_1-u_2)\cdot\nabla v_1+\nabla u_2\cdot\nabla(v_1-v_2)$
and use the same algebra bound. At fixed $j$ the estimates for
the projected linear problem are uniform in $R$. The equation also
bounds $(w_R)_{\tau\tau}$ in $H^{m-1}_x$. We may thus take weak
limits at orders $m+1,m$ and strong limits locally one order lower
for $w_R,(w_R)_\tau$. Testing against smooth compactly supported
functions and using $P_R\to I$ identifies the limit with the
linear iterate $w^{(j+1)}$.

Let $\mathcal M_j$ be the supremum of the $H^{m+1}_x\times H^m_x$
norm of $(w^{(j)},w^{(j)}_\tau)$, and let $\mathcal D_j$ be the
supremum of the $H^m_x\times H^{m-1}_x$ norm of the difference of
successive iterates. With the same initial data for each iterate,
the energy inequalities on an interval of length $h$ give
\[
 \mathcal M_{j+1}\le C_0+C_Bh(1+\mathcal M_{j+1}),\qquad
 \mathcal D_{j+1}\le C_Bh\mathcal D_j.
\]
Choose $B>2(C_0+1)$ and then $C_Bh<1/4$. These choices give
\[
 \mathcal M_{j+1}\le\frac{C_0+C_Bh}{1-C_Bh}<B,
 \qquad \mathcal D_j\le4^{-j}\mathcal D_0.
\]
The iterates thus converge in $C_\tau H^m_x\times C_\tau H^{m-1}_x$.
In particular $A_j\to A_c$ locally in $C_\tau H^m_x$,
and $\Delta w^{(j+1)}\to\Delta w$ in $C_\tau H^{m-2}_x$.
Since $m-2>3/2$, we can pass to the limit in
$A_j\Delta w^{(j+1)}$ in $H^{m-2}_x$ locally. The polarized
gradient estimate gives convergence of the lower-order terms.
The iterate bounds also give
\[
 \|(A_j)_\tau\|_{L^\infty_\tau L^\infty_x}
   +\|\nabla A_j\|_{L^\infty_\tau L^\infty_x}\le C_B.
\]
For the limit, write the extended equation as
\[
 w_{\tau\tau}+w_\tau=\eps A_c\Delta w+\mathcal L,
\]
where $\mathcal L$ contains the lower-order terms. For
$v_I=\partial^Iw$, $|I|\le m$, this gives
\[
 \begin{aligned}
 (v_I)_{\tau\tau}-\eps\nabla\cdot(A_c\nabla v_I)+v_I
 &=\mathcal F_I,\\
 \mathcal F_I
 &=-(v_I)_\tau+\partial^I\mathcal L
   +\eps[\partial^I,A_c]\Delta w
   -\eps\nabla A_c\cdot\nabla v_I+v_I.
 \end{aligned}
\]
The product and commutator bounds above imply
$\mathcal F_I\in L^2_\tau(I;L^2_x)$ for every $|I|\le m$.
Apply Lemma~\ref{mf:lem:moving-form} to $v_I$, with
$V=H^1_x(\mathbb R^3)$, $H=L^2_x(\mathbb R^3)$ and
\[
 q_\tau[v,w]=\int_{\mathbb R^3}
       \bigl(\eps A_c\nabla v\cdot\nabla w+vw\bigr)\dd x,
 \qquad v,w\in H^1_x(\mathbb R^3).
\]
On $I$, this form is uniformly coercive on $H^1_x$, and
$\|\partial_\tau(\eps A_c)\|_{L^\infty_\tau L^\infty_x}<\infty$.
The lemma gives strong continuity in $H^{m+1}_x\times H^m_x$.
For $j\ge m$, the same tame estimates give
\[
 \mathcal E_j'\le C_{B,j}(1+\mathcal E_j),\qquad
 \mathcal E_j\sim_I
       \|w_\tau\|_{H^j_x}^2+\|w\|_{H^{j+1}_x}^2.
\]
The factors $\nabla w,\Delta w,w_\tau$ are bounded by the
order-$m$ norm because $m\ge4$. Smooth radial data thus produce
smooth radial solutions on the same order-$m$ lifespan; radial
symmetry follows from uniqueness and rotational invariance.

\proofstep{Comparison on shrinking balls}
The interior construction gives
$(S_1,(S_1)_\tau)\in C_\tau(H^{m+1}_x\times H^m_x)$, while
\eqref{e:energy-to-interior} already gives
$(S_2,(S_2)_\tau)\in C_\tau(H^3_x\times H^2_x)$ for the divergence
solution. We compare them in $H^1_x\times L^2_x$ on $B_{b(\tau)}$,
where $b$ is a $C^1$ radius with $0<b(\tau)\le3/4$.
Put $v=S_1-S_2$ and
$\eta_i=\RR S_i$, $d_i=S_i-3\eta_i$. Formula~\eqref{e:ball-R}
applies on every time slice. For $C^{(i)}=C(k,|x|^2,\eta_i,S_i)$,
use the coefficient difference formula preceding
\eqref{e:source-map-differences}, with $\eta_1-\eta_2=\RR v$.
The solutions and their first spatial derivatives are bounded on
the ball. Applying the mean value formula and
\eqref{e:ball-R} at orders zero and one gives
\[
 \|C^{(1)}-C^{(2)}\|_{H^j_x(B_b)}
 \le C_I\|v\|_{H^j_x(B_b)},\qquad j=0,1.
\]
In particular,
\begin{align*}
 \|A_{c,1}-A_{c,2}\|_{H^1_x(B_b)}
 &\le C_I\|v\|_{H^1_x(B_b)},\\
 \|(A_{c,1}-A_{c,2})\Delta S_2\|_{L^2_x(B_b)}
 &\le\|A_{c,1}-A_{c,2}\|_{L^6_x(B_b)}
          \|\Delta S_2\|_{L^3_x(B_b)}
 \le C_I\|v\|_{H^1_x(B_b)},
\end{align*}
since $\Delta S_2\in H^1_x(B_b)\subset L^3_x(B_b)$.
For each quadratic gradient term, we use the polarization identity
\[
 \nabla u_1\cdot\nabla v_1-\nabla u_2\cdot\nabla v_2
 =\nabla(u_1-u_2)\cdot\nabla v_1
       +\nabla u_2\cdot\nabla(v_1-v_2),
 \qquad u_i,v_i\in\{S_i,\RR S_i\}.
\]
Keeping the undifferenced gradients in $L^\infty_x$ bounds each
product in $L^2_x$ by $C_I\|v\|_{H^1_x}$. The difference of
the coefficients costs only $C_I\|v\|_{L^2_x}$, since the two
undifferenced gradients are bounded. The drift contains at most
one derivative. Finally, $\mu$ is fixed and \eqref{e:ball-R}
controls $\RR v$ on the same ball as $v$, so \eqref{e:G} gives
$\|\GG_1-\GG_2\|_{L^2_x}\le C_I\|v\|_{L^2_x}$. Altogether,
\[
 v_{\tau\tau}+v_\tau-\eps A_{c,1}\Delta v=R_v,
 \qquad \|R_v\|_{L^2_x(B_b)}\le C_I\|v\|_{H^1_x(B_b)}.
\]
For the higher-order comparison, both solutions are bounded in
$H^{m+1}_x\times H^m_x$. The coefficient difference formula and
the algebra property of $H^{m-1}_x$ give
\[
 \begin{aligned}
 \|C^{(1)}-C^{(2)}\|_{H^{m-1}_x}&\le C_I\|v\|_{H^{m-1}_x},\\
 \|(A_{c,1}-A_{c,2})\Delta S_2\|_{H^{m-1}_x}
 &\le C_I\|v\|_{H^{m-1}_x}\|S_2\|_{H^{m+1}_x}.
 \end{aligned}
\]
The coefficient bounds apply along the whole segment joining the
states, since both geometric factors depend linearly on $S$.
At order $k=m-1$ the differentiated equation reads
\[
 (\partial^Iv)_{\tau\tau}+(\partial^Iv)_\tau
 -\eps A_{c,1}\Delta\partial^Iv=\mathcal R_I,
 \qquad |I|\le k.
\]
The commutator estimate and polarization give
\[
 \begin{aligned}
 \|[\partial^{\le m-1},A_{c,1}]\Delta v\|_{L^2_x}
 &\le C\bigl(\|\nabla A_{c,1}\|_{L^\infty_x}\|v\|_{H^m_x}
       +\|A_{c,1}\|_{H^{m-1}_x}\|\Delta v\|_{L^\infty_x}\bigr)
 \le C_I\|v\|_{H^m_x},\\
 \||\nabla S_1|^2-|\nabla S_2|^2\|_{H^{m-1}_x}
 &=\|\nabla v\cdot\nabla(S_1+S_2)\|_{H^{m-1}_x}
 \le C_I\|v\|_{H^m_x}.
 \end{aligned}
\]
Here $H^m_x\hookrightarrow W^{2,\infty}_x$ because $m\ge4$.
Equation~\eqref{e:ball-R} gives the same bounds for gradients of
$\RR S_i$. The drift and gravity terms require at most one
derivative. Consequently, for $k=m-1$ and also for
$k=0$ under the weaker regularity proved above,
\[
 \left(\sum_{|I|\le k}\|\mathcal R_I\|_{L^2_x(B_b)}^2\right)^{1/2}
 \le C_I\|v\|_{H^{k+1}_x(B_b)},\qquad \mathcal R_0=R_v.
\]
Define the difference energy
\[
 \mathcal D_k=\frac12\sum_{|I|\le k}\int_{B_{b(\tau)}}
 \bigl(|\partial^Iv_\tau|^2+
 \eps A_{c,1}|\nabla\partial^Iv|^2+|\partial^Iv|^2\bigr)\dd x.
\]
For $w=\partial^Iv$, Reynolds' formula and integration by parts
contribute the bulk terms
\[
 \int_{B_b}\bigl\{
 (\mathcal R_I-w_\tau+w)w_\tau
 -\eps\nabla A_{c,1}\cdot\nabla w\,w_\tau
 +\tfrac12\partial_\tau(\eps A_{c,1})|\nabla w|^2\bigr\}\dd x
\]
and the lateral flux
\[
 \int_{\partial B_b}\left\{
 \frac{b'}2(w_\tau^2+\eps A_{c,1}|\nabla w|^2+w^2)
       +\eps A_{c,1}w_\tau\partial_nw\right\}\dd S\le0.
\]
Indeed, twice the absolute value of the mixed term in the flux is
bounded by $\sqrt{\eps A_{c,1}}
(w_\tau^2+\eps A_{c,1}|\partial_nw|^2)$, and
$b'\le-\sup\sqrt{\eps A_{c,1}}$. Since
$\inf_I\eps>0$, the bulk estimate yields
\[
 \mathcal D_k\sim_I\|v_\tau\|_{H^k_x}^2+\|v\|_{H^{k+1}_x}^2,
 \qquad \mathcal D_k'\le C_I\mathcal D_k,
 \qquad \mathcal D_k(\tau)\le
 e^{C_I(\tau-\tau_0)}\mathcal D_k(\tau_0).
\]
For $k=0$ we have $v\in C_\tau H^3_x$ and
$v_\tau\in C_\tau H^2_x$. For $k=m-1$ the corresponding bounds are
$v\in C_\tau H^{m+1}_x$ and $v_\tau\in C_\tau H^m_x$.
In either case $\nabla w,w_\tau\in C_\tau H^1_x$ and the difference
equation gives $w_{\tau\tau}\in C_\tau L^2_x$. These bounds justify
the integrated identity by regularization and the $H^1_x$ trace
theorem on the moving spheres.
Taking $k=0$ proves equality on the shrinking ball for identical
initial data. Taking $k=m-1$ gives \eqref{e:interior-finite-dependence}.
\end{proof}

\begin{proposition}\label{p:center}
Fix an integer $m\ge4$ and a reference as in
Proposition~\ref{p:bootstrap}, with $S_\pm(|x|^2)\in H^{m+2}_x(B_{3/4})$.
In addition to its global assumptions, suppose the interior data
belong to $H^{m+1}_x\times H^m_x$ and
$\|W(0)\|_{H^m_x(B_{3/4})}+F_m(0)\le d$, where $F_m$
is the energy below. If $\delta+d$ is sufficiently small, then
\begin{align}
 \|W(\tau)\|_{H^m_x(B_{1/2})}&\le C_m(\delta+d),\label{e:center-close}\\
 \|W_\tau(\tau)\|_{H^m_x(B_{1/2})}
 +\|W(\tau)-W_\infty\|_{H^m_x(B_{1/2})}
 &\le C_m(\delta+d)h_p(\tau).
 \label{e:center-tail}
\end{align}
For the stationary exact data \eqref{e:data}, $d=0$,
$W_\tau=S_\tau$ and $W-W_\infty=S-S_\infty$.
The smallness threshold may depend on $m$. The quotient estimates
below use $m=4$.
\end{proposition}
\begin{proof}
\proofstep{Choice of the ball and the interior energy}
Fix a compact set $\mathcal K\Subset(0,\infty)^2$ whose interior
contains the reconstructed reference range for all $\tau\ge0$.
By \eqref{e:low-close}, boundedness of $\RR$, and
$\HD^s\hookrightarrow C^0_z$, the pair $(\eta,f)$ of the global
divergence solution stays in $\mathcal K$ for small $\delta+d$.
Choose
\[
 K>\sup_{\substack{0\le k\le\theta,\ 0\le z\le9/16\\(\eta,f)\in\mathcal K}}
 \sqrt{(1-z)\eta^{-2\beta}f^{-\beta-2}
       A\!\left(k(1-z)\eta^{-2\beta}f^{-\beta}\right)}.
\]
With this bound on the speed, take
\begin{equation}\label{e:ball-path}
 b(\tau)=\frac34-K\int_0^\tau\sqrt\eps\dd q
        =\frac34-\frac{2K\sigma}{p}(1-e^{-p\tau/2}).
\end{equation}
Impose $2K\sigma/p<1/8$, so that $5/8<b(\tau)\le3/4$ and
$-b'=K\sqrt\eps>\sqrt{\eps A_c}$. This condition holds for
large $H$, since $2K\sigma/p=O(H^{-1})$ with the profiles and exponent fixed.
Apply Lemma~\ref{l:center-local-comparison} to the interior data.
For the resulting interior solution, write $W=S-S_*$,
$v_I=\partial^IW$, and set
\[
 \begin{split}
 E_m&=K_m+U_m
 =\frac12\sum_{|I|\le m}\int_{B_{b(\tau)}}
       \{v_{I,\tau}^2+\eps A_c|\nabla v_I|^2+\eps v_I^2\}\dd x,\\
 X_m&=\|W\|_{H^{m+1}_x(B_{b(\tau)})},\qquad F_m=\sqrt{E_m}.
 \end{split}
\]
Here $K_m$ and $U_m$ are the kinetic and potential terms, respectively.
For smooth solutions the lateral flux satisfies
\begin{equation}\label{e:center-flux}
 \begin{split}
 &\int_{\partial B_b}\left\{
 \frac{b'}2(v_{I,\tau}^2+\eps A_c|\nabla v_I|^2+\eps v_I^2)
       +\eps A_cv_{I,\tau}\partial_n v_I\right\}\dd S\le0,\\
 &\eps A_c|v_{I,\tau}\partial_nv_I|
 \le\frac{\sqrt{\eps A_c}}2
       (v_{I,\tau}^2+\eps A_c|\partial_nv_I|^2),
 \qquad b'=-K\sqrt\eps<-\sqrt{\eps A_c}.
 \end{split}
\end{equation}

We use $\|W\|_{H^m_x(B_b)}\le\rho$ as a bootstrap assumption.
Choose $\rho$ small enough that \eqref{e:ball-R} and
$H^m_x\hookrightarrow W^{2,\infty}_x$ keep $(\eta,f)$ in
$\mathcal K$. Thus the flux has the sign in \eqref{e:center-flux}
for the interior solution as well. On this interval composition gives
\[
 \|A_c\|_{H^m_x(B_b)}+\|\nabla A_c\|_{L^\infty_x(B_b)}\le C_{m,*},
 \qquad
 \left\|\frac{\partial_\tau A_c}{A_c}\right\|_{L^\infty_x(B_b)}
 \le C_{m,*}(e^{-p\tau}+\iota_*e^{-\tau}+\|W_\tau\|_{H^m_x(B_b)}).
\]
All constants are uniform for $5/8\le b\le3/4$.
Differentiating the equation for $W$ gives
\[
 (v_I)_{\tau\tau}+(v_I)_\tau-\eps A_c\Delta v_I=\mathcal S_I,
 \qquad |I|\le m,
\]
where
\[
 \begin{aligned}
 \mathcal S_I={}&\eps[\partial^I,A_c]\Delta W
 -(4+2\alpha)\eps\partial^I(c\,x\cdot\nabla W)\\
 &+\eps\partial^I(c\J S_*+\NN)
       -g_0e^{-\tau}\partial^I\GG.
 \end{aligned}
\]
The principal commutator satisfies
\[
 \begin{split}
 [\partial^I,A_c]\Delta W
 &=\sum_{0<J\le I}\binom IJ
             (\partial^JA_c)\Delta\partial^{I-J}W,\\
 \|[\partial^{\le m},A_c]\Delta W\|_{L^2_x(B_b)}
 &\le C_m\bigl(\|\nabla A_c\|_{L^\infty_x}\|W\|_{H^{m+1}_x}
             +\|A_c\|_{H^m_x}\|\Delta W\|_{L^\infty_x}\bigr)
 \le C_{m,*}X_m.
 \end{split}
\]
For $u,v\in\{S,\RR S\}$, the gradient product estimate in the
proof of Lemma~\ref{l:center-local-comparison} gives
\[
 \|\nabla u\cdot\nabla v\|_{H^m_x}
 \le C_m\bigl(\|\nabla u\|_{L^\infty_x}\|v\|_{H^{m+1}_x}
       +\|\nabla v\|_{L^\infty_x}\|u\|_{H^{m+1}_x}\bigr)
 \le C_{m,*}(1+X_m).
\]
The bootstrap norm controls the $L^\infty_x$ factors, and
\eqref{e:ball-R} controls reconstruction. Thus
\[
 \|\NN\|_{H^m_x(B_b)}\le C_{m,*}(1+X_m),\qquad
 \|\GG\|_{H^m_x(B_b)}\le C_{m,*}.
\]
Here the quotient $d^2/z$ is another gradient product,
$|\nabla\eta|^2$. For gravity, both $\mu$ and $(1-|x|^2)^\alpha$
are smooth on $B_{3/4}$, and \eqref{e:G} contains no derivative
of $S$. The drift in \eqref{e:cartesian-operators} costs at most
one derivative of $W$, while $c\J S_*$ is bounded in $H^m_x$
by the fixed $H^{m+2}_x$ norm of the reference. We obtain
\[
 \left(\sum_{|I|\le m}\|\mathcal S_I\|_{L^2_x(B_b)}^2\right)^{1/2}
 \le C_{m,*}\eps(1+X_m)+C_{m,*}g_0e^{-\tau}.
\]
Multiplication by $(v_I)_\tau$, summation, and the flux sign in
\eqref{e:center-flux} give, as in \eqref{e:energy-id},
\[
 \begin{aligned}
 E_m'+2K_m+pU_m
 &\le\left(\sum_{|I|\le m}\|\mathcal S_I\|_{L^2_x(B_b)}^2\right)^{1/2}
             \sqrt{2K_m}\\
 &\quad+C\sqrt\eps\bigl(1+\|\nabla A_c\|_{L^\infty_x(B_b)}\bigr)E_m
       +\left\|\frac{\partial_\tau A_c}{A_c}\right\|_{L^\infty_x(B_b)}U_m.
 \end{aligned}
\]
Since
\[
 E_m\sim\|W_\tau\|_{H^m_x(B_b)}^2+\eps X_m^2,
 \qquad 2K_m+pU_m\ge2\nu E_m,
\]
we obtain
\begin{equation}\label{e:center-energy}
 F_m'+\nu F_m\le C_{m,*}(e^{-p\tau}+\iota_*e^{-\tau}+\sigma e^{-p\tau/2})F_m
 +C_{m,*}F_m^2+C_{m,*}(\sigma^2e^{-p\tau}+g_0e^{-\tau}).
\end{equation}
As in \eqref{e:F-ineq}, one can first take the square root of
$E_m+\zeta^2e^{-2\nu\tau}$ and then let $\zeta\downarrow0$. For $\sigma\le1$, the linear coefficient in
\eqref{e:center-energy} has integral at most
$C_{m,*}(3/p+\iota_*)$. Lemma~\ref{l:scalar-closure}, with
initial bound $F_m(0)\le d$, therefore gives
$F_m\le C_m(\delta+d)h_p$. Since the balls are nested,
\[
 \|W(\tau)\|_{H^m_x(B_{b(\tau)})}
 \le d+\int_0^\tau\|W_q(q)\|_{H^m_x(B_{b(q)})}\dd q
 \le C_m(\delta+d)J_p.
\]

With $\mathcal K$, $K$ and $\rho$ fixed, choose $\delta+d$
to satisfy the smallness condition of Lemma~\ref{l:scalar-closure} and
$C_m(\delta+d)J_p\le\rho/2$. The resulting bound
$\|W(\tau)\|_{H^m_x(B_{b(\tau)})}\le\rho/2$ closes the
bootstrap on the lifespan of the interior solution.

For Sobolev Cauchy data, take smooth radial approximations in
$H^{m+1}_x\times H^m_x$. Convergence of the initial energies and
reconstructed factors preserves the common coefficient range and
the strict flux inequality. Lemma~\ref{l:center-local-comparison}
identifies the limit in $H^m_x\times H^{m-1}_x$, and weak lower
semicontinuity at the highest order gives
\[
 E_m(\tau)\le\liminf_{n\to\infty}E_m^{(n)}(\tau).
\]
The uniform energy bound for the approximations thus passes to
the Sobolev solution. Only the smooth approximations enter the
boundary flux calculation.

\proofstep{Continuation and convergence}

Suppose the interior estimates hold on $[0,T)$ with $T<\infty$.
Since $\eps\ge\sigma^2e^{-pT}>0$ there, the energy bounds
the interior data in $H^{m+1}_x\times H^m_x$ uniformly up to $T$.
The lower bounds for $\eta,f$ and the uniform extension estimates
on $5/8\le b\le3/4$ give a common lifespan $h_T>0$ in
Lemma~\ref{l:center-local-comparison} for data at $\tau_0<T$ near $T$.
Choose $\tau_0$ with $0<T-\tau_0<h_T/2$ and restart there.
On the extended interval the bootstrap keeps the interior speed
below $K\sqrt\eps$. We already have the same speed bound for the
global divergence solution. The comparison lemma therefore
identifies the two solutions on $B_{b(\tau)}$, since
\[
 b(\tau_0)-K\int_{\tau_0}^\tau\sqrt{\eps(q)}\dd q=b(\tau).
\]
This extends the interior solution past $T$. Since every
$B_{b(\tau)}$ contains $B_{1/2}$, we now have
$C_\tau H^{m+1}_x(B_{1/2})\cap C^1_\tau H^m_x(B_{1/2})$
regularity on each finite interval. On this fixed ball the
velocity estimate gives
\[
 \int_\tau^\infty\|W_q(q)\|_{H^m_x(B_{1/2})}\dd q
 \le C_m(\delta+d)J_p h_p(\tau).
\]
It follows that $W(\tau)$ converges in $H^m_x(B_{1/2})$ with
the stated rate. By uniqueness of the distributional limit on this
ball, Proposition~\ref{p:bootstrap} identifies the limit as
$W_\infty$. The estimate for $W_\tau$ follows directly from
$\|W_\tau(\tau)\|_{H^m_x(B_{1/2})}\le\sqrt2F_m(\tau)$.
\end{proof}

\begin{remark}\label{r:center-optional}
If the admissible global order satisfies $s>7/2$,
\eqref{e:interior-graph-restriction} and
$H^s_x(B_b)\hookrightarrow C^2_x(\overline{B_b})$ give the
$C^2_x$ bounds needed for the quotient and pressure estimates
directly from the global energy. When $s\ge4$, the same restriction
also gives the full $H^4_x$ bound. An order $s>7/2$ exists for
noninteger $\alpha>1/2$ ($1<\gamma<3$); integer $\alpha$ has no
gravitational upper-order restriction. In particular, the stronger
order $s=N$ needs no separate center estimate for the quotient and
pressure bounds below.
\end{remark}

Fix $m=4$ and put
\[
 \|q\|_{\mathfrak Z}=\|q\|_{\HD^s}+\|q(|x|^2)\|_{H^4_x(B_{1/2})}.
\]
For a radial $C^2_x$ scalar $u$ and $a>0$,
\[
 u_a(0)=0,\qquad
 \frac{u_a(a)}a=\int_0^1u_{aa}(ta)\dd t,
 \qquad
 \left\|\frac{u_a}a\right\|_{C^0_a}\le\|D_x^2u\|_{C^0_x}.
\]

Apply this identity to $q(a^2)$ and $(\RR q)(a^2)$.
Since $2q_z=u_a/a$, \eqref{e:ball-R} and
$H^4_x(B_{1/2})\hookrightarrow C^2_x(\overline{B_{1/4}})$ give
\[
 \|q_z\|_{C^0_z([0,1/16])}
 +\|(\RR q)_z\|_{C^0_z([0,1/16])}
 \le C\|q(|x|^2)\|_{H^4_x(B_{1/2})}.
\]
The integral formula supplies continuity at zero. For $z\ge1/16$,
use $(1-z)q_z=\aaa q_z/(4z)$ and
$(\RR q)_z=(q-3\RR q)/(2z)$; Lemma~\ref{l:conormal} and
bounded reconstruction control both by $C\|q\|_{\HD^s}$.
Together these estimates yield
\begin{equation}\label{e:quotient-lift}
 \|\RR q\|_{C^1_z}+\|(1-z)q_z\|_{C^0_z}
 \le C\|q\|_{\mathfrak Z}.
\end{equation}
The weighted derivative $(1-z)q_z$ has zero trace at $z=1$.
For the stationary exact data \eqref{e:data}, Propositions~\ref{p:bootstrap} and~\ref{p:center} yield
\begin{align}
 \|\eta-\eta_*\|_{C^1_z}+\|S-S_*\|_{\mathfrak Z}&\le C\delta,
 \label{e:lift-close}\\
 \|\eta-\eta_\infty\|_{C^1_z}+\|\eta_\tau\|_{C^1_z}
 +\|S-S_\infty\|_{\mathfrak Z}+\|S_\tau\|_{\mathfrak Z}
 &\le C\delta h_p(\tau).
 \label{e:lift-tail}
\end{align}
Here \eqref{e:quotient-lift} is applied to $S-S_\infty$ and
$S_\tau$. These bounds also give convergence of the pressure
quotient through Lemma~\ref{l:force-map}.

\subsection{Weighted estimates for the radius quotient}\label{s:high-transfer}
For $\alpha\ge3/2$, we apply the divergence energy estimate at
the order $N$ in~\eqref{e:N-choice} and transfer it to the radius
quotient. Put $b(\tau)=\eta(\tau,0)$ and $Q=\pa_z\eta$.

\begin{lemma}\label{l:derivative-transfer}
For every real $r\ge0$,
\begin{equation}\label{e:derivative-transfer}
 \|\partial_z\RR q\|_{\HQ^r}\le C_r\|q\|_{\HD^r}.
\end{equation}

For $\alpha\ge3/2$ and every integer $j>\alpha+2$, each
$S\in\HD^j$ determines a unique $b\in\R$ and $Q\in\HQ^j$ through
\[
 S=(3+2z\partial_z)\eta,\qquad \eta=b+\TT Q=\RR S.
\]
Conversely, each such pair $(b,Q)$ determines $S\in\HD^j$, with
\begin{equation}\label{e:scale-equivalence}
 \|S\|_{\HD^j}\sim |b|+\|Q\|_{\HQ^j}.
\end{equation}
\end{lemma}
\begin{proof}
For a polynomial $q$, put $\eta=\RR q$ and differentiate
$(3+2z\partial_z)\eta=q$ exactly $k$ times:
\begin{equation}\label{e:transfer-identity}
 2z\eta^{(k+1)}=q^{(k)}-(2k+3)\eta^{(k)}.
\end{equation}
Write $w_k=z^{k+1/2}(1-z)^{k+\alpha+1}$ for the order-$k$
weight in the divergence norm. The corresponding weight for $Q$
contains two more powers of $z$. By \eqref{e:R-identity},
\[
 \|z\eta^{(k+1)}\|_{L^2_z(w_k\dd z)}
 \le\frac12\left(1+\frac{2k+3}{k+3/2}\right)
              \|q^{(k)}\|_{L^2_z(w_k\dd z)}
 =\frac32\|q^{(k)}\|_{L^2_z(w_k\dd z)}.
\]
Squaring, multiplying by $4^k$ and summing over $k$ proves
\eqref{e:derivative-transfer} at integer orders. Interpolating
$\partial_z\RR$ between consecutive integer orders gives the
bound for real $r$. Hence $\partial_z\RR P_nq$ is Cauchy in
$\HQ^r$ whenever $q\in\HD^r$, and Lemma~\ref{l:R} gives
$\RR P_nq\to\RR q$ in $\HD^r$.
On compact subintervals of $(0,1)$, both convergences hold in
ordinary $L^2_z$. Thus the derivative limit is
$\partial_z\RR q$ in distributions.
This proves \eqref{e:derivative-transfer}.

The estimate for $|b|+\|Q\|_{\HQ^j}$ follows from
\eqref{e:derivative-transfer} and $b=S(0)/3$, since
$j>\alpha+2$ gives the center trace. Conversely,
$\|\eta\|_{L^\infty_z}\le|b|+\|Q\|_{L^\infty_z}$ and
\[
 S=3\eta+2zQ,\qquad
 S^{(k)}=(2k+3)Q^{(k-1)}+2zQ^{(k)},\quad 1\le k\le j.
\]
For the weighted derivatives of $Q$, write
\[
 w_{Q,k}=z^2w_k=z^{k+5/2}(1-z)^{k+\alpha+1}.
\]
For $k\ge1$, the weights satisfy
\[
 \partial_z(zw_k)
 =(k+\tfrac32)w_k-(k+\alpha+1)w_{Q,k-1},\qquad
 z^2w_k=w_{Q,k}.
\]
For $u\in C^\infty([0,1])$, the boundary term $zw_ku^2$
vanishes at both endpoints. Integration by parts therefore gives
\[
 (k+\tfrac32)\int_0^1w_ku^2\dd z
 =(k+\alpha+1)\int_0^1w_{Q,k-1}u^2\dd z
       -2\int_0^1zw_kuu_z\dd z.
\]
Cauchy--Schwarz and Young's inequality yield
\[
 \|u\|_{L^2_z(w_k\dd z)}^2
 \le\frac{2(k+\alpha+1)}{k+3/2}
             \|u\|_{L^2_z(w_{Q,k-1}\dd z)}^2
       +\frac4{(k+3/2)^2}
             \|u_z\|_{L^2_z(w_{Q,k}\dd z)}^2.
\]
Apply this estimate to $u=Q^{(k-1)}$, and use
\[
 \|zQ^{(k)}\|_{L^2_z(w_k\dd z)}
       =\|Q^{(k)}\|_{L^2_z(w_{Q,k}\dd z)}.
\]
The shifted derivative norm equivalences and
$\HQ^j\hookrightarrow C^0_z$ now prove
$\|S\|_{\HD^j}\le C_j(|b|+\|Q\|_{\HQ^j})$.
To extend the converse beyond polynomials, let $Q_n$ be the first
$n+1$ Jacobi modes of $Q\in\HQ^j$, and set
$\eta_n=b+\TT Q_n$, $S_n=3\eta_n+2zQ_n$.
The bound just proved gives
\[
 \|S_n-S_m\|_{\HD^j}\le C_j\|Q_n-Q_m\|_{\HQ^j}
 \longrightarrow0.
\]
Since $\HQ^j\hookrightarrow C^0_z$, $\eta_n\to b+\TT Q$
uniformly. Thus $S_n\to S=3(b+\TT Q)+2zQ$ in $\HD^j$ and
$\RR S=\lim_n\RR S_n=b+\TT Q$. Conversely, for $S\in\HD^j$,
apply \eqref{e:derivative-transfer} and the center trace estimate
to $P_nS\to S$. Passing to the limit in
$\RR P_nS=(P_nS)(0)/3+\TT(\partial_z\RR P_nS)$ gives the claimed
representation and uniqueness of $(b,Q)$.
\end{proof}

\begin{lemma}\label{l:quotient-algebra}
For $\alpha\ge3/2$ and every integer $r>\alpha+2$,
$\AA^r$ embeds continuously in $C^1_z$, and multiplication satisfies
\[
 \|\phi\psi\|_{\AA^r}
       \le C\|\phi\|_{\AA^r}\|\psi\|_{\AA^r}.
\]
Smooth composition and inversion preserve $\AA^r$ on fixed
compact positive ranges. Also
\[
 \|\phi\|_{\HQ^r}+\|\phi+2z\phi_z\|_{\HQ^r}
       \le C\|\phi\|_{\AA^r}.
\]
\end{lemma}
\begin{proof}
For $\phi=b+\TT q$, one has $\partial_z^j\phi=\partial_z^{j-1}q$
for $j\ge1$. Since $0\le\aaa\le1$, the shifted derivative norms give
\[
 \begin{aligned}
 \|\phi\|_{\HQ^r}^2
 &\le C_r\left(|b|^2+\|q\|_{L^\infty_z}^2
       +\sum_{j=1}^r\int_0^1\varpi_\alpha\aaa^j
                         |\partial_z^{j-1}q|^2\dd z\right)\\
 &\le C_r\left(|b|^2+\|q\|_{L^\infty_z}^2
                         +\|q\|_{\HQ^{r-1}}^2\right)
 \le C_r\|\phi\|_{\AA^r}^2.
 \end{aligned}
\]
Here Appendix~\ref{s:dyadic} applies with parameters
$(\alpha+1,5/2)$ and $r>\max\{\alpha+2,7/2\}=\alpha+2$.
Also $\|\phi\|_{C^1_z}\le |b|+2\|q\|_{L^\infty_z}
\le C_r\|\phi\|_{\AA^r}$.
For $\psi=\widetilde b+\TT\widetilde q$, the product estimate in
$\HQ^r$ yields
\[
 \begin{aligned}
 \|\phi\psi\|_{\AA^r}
 &=|b\widetilde b|+\|q\psi+\phi\widetilde q\|_{\HQ^r}\\
 &\le |b\widetilde b|+C_r\bigl(
       \|q\|_{\HQ^r}\|\psi\|_{\HQ^r}
       +\|\phi\|_{\HQ^r}\|\widetilde q\|_{\HQ^r}\bigr)
 \le C_r\|\phi\|_{\AA^r}\|\psi\|_{\AA^r}.
 \end{aligned}
\]
For a smooth function $F$ on the range of $\phi$,
\[
 F(\phi)=F(b)+\TT\bigl(F'(\phi)q\bigr),\qquad
 \|F(\phi)\|_{\AA^r}
 \le |F(b)|+C_r\|F'(\phi)\|_{\HQ^r}\|q\|_{\HQ^r}.
\]
The composition estimate in $\HQ^r$ bounds $F'(\phi)$ on the
right. Taking $F(y)=1/y$ gives inversion when $\phi$ is bounded
away from zero. Finally,
$\|\phi+2z\phi_z\|_{\HQ^r}
\le\|\phi\|_{\HQ^r}+2\|zq\|_{\HQ^r}
\le C_r\|\phi\|_{\AA^r}$, because multiplication by $z$ is bounded
on $\HQ^r$.
\end{proof}

For $\alpha\ge3/2$, the integer $N$ in \eqref{e:N-choice} satisfies
$N>\alpha+4$ and
\[
 \begin{cases}
 N=6<3\alpha+2,&3/2\le\alpha<2,\\
 N=8=3\alpha+2,&\alpha=2,\\
 N\le\alpha+6<3\alpha+2,&\alpha>2.
 \end{cases}
\]
Thus $N$ lies in the admissible interval when $\alpha$ is noninteger.
At integer $\alpha$, the gravity coefficients are polynomials and
there is no upper-order restriction. The divergence estimates
therefore apply at $s=N$ for every $\alpha\ge3/2$.

\begin{definition}\label{d:strong}
For $\alpha\ge3/2$, the reconstructed solution has
\begin{equation}\label{e:solution-class-general}
 b\in C^2_\tau,\qquad Q\in C_\tau\HQ^{N+1}\cap C^1_\tau\HQ^N\cap C^2_\tau\HQ^{N-1},
 \qquad \min\{\eta,\eta+2zQ\}>0.
\end{equation}

Write $b_i=\partial_\tau^i b(0)$ and $Q_i=\partial_\tau^iQ(0)$ for $i=0,1$. The fixed-mass Cauchy topology is measured by the increments
\begin{equation}\label{e:Cauchy-topology}
 |\delta b_0|+|\delta b_1|+
 \|\delta Q_0\|_{\HQ^{N+1}}+\|\delta Q_1\|_{\HQ^N}.
\end{equation}

The physical data are
\begin{equation}\label{e:Cauchy-physical}
 r_0=La\eta_0,\qquad u_0=Va(\eta_0+\eta_1),\qquad
 \rho_0=\bar\rho/(L^3\eta_0^2f_0),\quad
 \eta_i=b_i+\TT Q_i,\quad f_0=\eta_0+2zQ_0.
\end{equation}
\end{definition}

Proposition~\ref{p:local} applies at $s=N$. By \eqref{e:scale-equivalence},
\[
 \|S_0\|_{\HD^{N+1}}+\|S_1\|_{\HD^N}
 \sim |b_0|+\|Q_0\|_{\HQ^{N+1}}+|b_1|+\|Q_1\|_{\HQ^N}.
\]
The same equivalence at each time gives the continuation bound
\eqref{e:continuation-norm-general}; at the initial time it gives
the Cauchy topology \eqref{e:Cauchy-topology}. Since $N-1>\alpha+2$, the
center trace of $S_{\tau\tau}\in C_\tau\HD^{N-1}$ exists, and
\[
 b_{\tau\tau}(\tau)=\tfrac13S_{\tau\tau}(\tau,0),\qquad
 Q_{\tau\tau}=\partial_z\RR S_{\tau\tau}\in C_\tau\HQ^{N-1}.
\]
Applying \eqref{e:derivative-transfer} also at orders $N$ and $N+1$ proves every assertion of \eqref{e:solution-class-general}, and hence part~\textup{(iv)} of Proposition~\ref{p:local}.

\begin{theorem}\label{t:quantitative}
Assume $\alpha\ge3/2$ and take Cauchy data
$(b_0,b_1,Q_0,Q_1)\in\mathbb R^2\times\HQ^{N+1}\times\HQ^N$.
Fix bounds $K,\Theta$ for
\[
 |b_0|+\|Q_0\|_{\HQ^N}\le K,\qquad
 \min\{\eta_0,f_0\}\ge K^{-1},\qquad 0<\theta\le\Theta.
\]
Suppose
\begin{equation}\label{e:delta-in}
 \delta_{\rm in}=|b_1|+\|Q_1\|_{\HQ^N}
                 +\sigma\|Q_0\|_{\HQ^{N+1}}+\sigma^2+g_0
\end{equation}
is sufficiently small in terms of $K,\Theta,\alpha$ and the pressure
coefficient bounds. Then the following conclusions hold.
\begin{enumerate}
\item The solution exists globally and satisfies
\begin{align}
 |b-b_0|+\|Q-Q_0\|_{\HQ^N}&\le C\delta_{\rm in},\label{e:global-position}\\
 |b_\tau|+\|Q_\tau\|_{\HQ^N}
      +\sigma e^{-p\tau/2}\|Q\|_{\HQ^{N+1}}
 &\le C\delta_{\rm in}h_p(\tau).
 \label{e:global-velocity}
\end{align}

\item There are constants depending only on the fixed bounds such that
\begin{equation}\label{e:global-geometry}
 c\lambda\le r/a,r_a\le C\lambda,\qquad
 cV\le r_t/a,r_{ta}\le CV.
\end{equation}

\item There are limits $b_\infty,Q_\infty$, with $\eta_\infty=b_\infty+\TT Q_\infty$ and $f_\infty=\eta_\infty+2zQ_\infty$ having positive minima, such that
\begin{equation}\label{e:normalized-tail}
 |b-b_\infty|+\|Q-Q_\infty\|_{\HQ^N}
 \le C\delta_{\rm in}h_p(\tau).
\end{equation}
The reconstructed flow is classical up to the physical vacuum,
conserves energy, and satisfies the asymptotic estimates of
Section~\ref{s:forces} in the ranges specified there.

\item Strict inequalities in the initial bounds and smallness condition define an open set in \eqref{e:Cauchy-topology}; asymptotic profiles have the continuity stated in Proposition~\ref{p:terminal-continuity}.
\end{enumerate}
\end{theorem}
\begin{proof}
Use \eqref{e:energy} at $s=N$ with $W=S-3b_0$.
Since $\J(3b_0)=0$, no differentiated reference term occurs;
\eqref{e:scale-equivalence} gives
\[
 \begin{aligned}
 F(0)&\le C\bigl(\|S_1\|_{\HD^N}
              +\sigma\|S_0-3b_0\|_{\HD^{N+1}}\bigr)\\
 &\le C\bigl(|b_1|+\|Q_1\|_{\HQ^N}
                    +\sigma\|Q_0\|_{\HQ^{N+1}}\bigr)
 \le C\delta_{\rm in}.
 \end{aligned}
\]
The constant reference has norm bounded in terms of $|b_0|\le K$.
On the bootstrap region
\[
 \|S-S_0\|_{\HD^N}\le1,\qquad \eta,f\ge(2K)^{-1},
\]
the norm $\|S\|_{\HD^N}$ is bounded in terms of $K$ by
\eqref{e:scale-equivalence}. Proposition~\ref{p:energy-global}
therefore applies with constants depending only on the stated
bounds. The initial inequalities are strict, and for $\sigma\le1$
the linear coefficient in \eqref{e:F-ineq} has bounded integral.
Lemma~\ref{l:scalar-closure}, with $d=C\delta_{\rm in}$, yields
\[
 F(\tau)\le C\delta_{\rm in}h_p(\tau),\qquad
 \|S(\tau)-S_0\|_{\HD^N}
 \le\int_0^\tau\|S_q(q)\|_{\HD^N}\dd q
 \le C\delta_{\rm in}J_p.
\]
Choose $\delta_{\rm in}$ so that the displacement bound is below
$1/2$ and implies
$\|\RR(S-S_0)\|_{C^0_z},\|(I-2\RR)(S-S_0)\|_{C^0_z}<(4K)^{-1}$.
Then
\[
 \|S-S_0\|_{\HD^N}<\frac12,\qquad
 \eta,f>\frac3{4K}.
\]
Continuity excludes a first exit from the bootstrap region.
Moreover, \eqref{e:equivalence} gives
\[
 \|S-3b_0\|_{\HD^{N+1}}
 \le C\sigma^{-1}e^{p\tau/2}\delta_{\rm in}h_p(\tau).
\]
This and the velocity and positivity bounds meet the continuation
criterion in Proposition~\ref{p:local}\textup{(ii)}, giving global existence.

Apply Lemma~\ref{l:derivative-transfer} to $S-S_0$, $S_\tau$
and $W$. Since $\partial_z\RR(3b_0)=0$, it gives
\[
 \begin{aligned}
 |b-b_0|+\|Q-Q_0\|_{\HQ^N}
 &\le C\|S-S_0\|_{\HD^N},\\
 |b_\tau|+\|Q_\tau\|_{\HQ^N}
       +\sigma e^{-p\tau/2}\|Q\|_{\HQ^{N+1}}
 &\le C\bigl(\|S_\tau\|_{\HD^N}
       +\sqrt\eps\|W\|_{\HD^{N+1}}\bigr)
 \le CF.
 \end{aligned}
\]
This proves \eqref{e:global-position}--\eqref{e:global-velocity}.
As in Proposition~\ref{p:bootstrap}, integration in $\HD^N$ gives
\[
 \begin{gathered}
 S_\infty=S_0+\int_0^\infty S_\tau(q)\dd q,\\
 \|S(\tau)-S_\infty\|_{\HD^N}
 \le C\delta_{\rm in}\int_\tau^\infty h_p(q)\dd q
 \le C\delta_{\rm in}J_ph_p(\tau).
 \end{gathered}
\]
Applying the reconstruction estimate to $S-S_\infty$ gives
\eqref{e:normalized-tail}.

Decrease $\delta_{\rm in}$ so that the sum of the position and
velocity corrections in $C^0_z$ is below $(2K)^{-1}$.
The four factors $\eta,f,\eta+\eta_\tau,f+f_\tau$ are then
uniformly positive; \eqref{e:normalized-geometry} gives
\eqref{e:global-geometry}, and the position bounds pass to the limit.
Since $N\ge6$, \eqref{e:interior-graph-restriction} also supplies
the center regularity required by the physical and asymptotic
results in Section~\ref{s:forces}. Finally,
\eqref{e:scale-equivalence} and the embeddings make the strict
initial inequalities open in \eqref{e:Cauchy-topology};
Proposition~\ref{p:terminal-continuity} gives the asserted continuity.
\end{proof}

\begin{theorem}\label{t:frozen-profile}
Let $\alpha\ge3/2$, $\eta_*=b_*+\TT Q_*$, $Q_*\in\HQ^{N+2}$, and $\min\{\eta_*,\eta_*+2zQ_*\}>0$. Take Cauchy data in $\mathbb R^2\times\HQ^{N+1}\times\HQ^N$.
For $0<\theta\le\Theta$ with fixed $\Theta$, sufficiently small
\begin{equation}\label{e:relative-size}
 \delta_*^{\rm in}=|b_0-b_*|+\|Q_0-Q_*\|_{\HQ^N}
 +|b_1|+\|Q_1\|_{\HQ^N}+\sigma\|Q_0-Q_*\|_{\HQ^{N+1}}
 +\sigma^2+g_0
\end{equation}
gives a global solution with the following properties.
\begin{enumerate}
\item Relative to $\eta_*$, the solution satisfies
\begin{align}
 |b-b_*|+\|Q-Q_*\|_{\HQ^N}
 &\le C\delta_*^{\rm in},\label{e:relative-position}\\
 |b_\tau|+\|Q_\tau\|_{\HQ^N}
 +\sigma e^{-p\tau/2}\|Q-Q_*\|_{\HQ^{N+1}}
 &\le C\delta_*^{\rm in}h_p(\tau).
 \label{e:relative-velocity}
\end{align}

\item The flow satisfies the shell bounds \eqref{e:global-geometry}
and the physical-vacuum condition. It conserves energy and has the
asymptotics of Theorem~\ref{t:quantitative} in the same norms and
exponent ranges.
\end{enumerate}

For the initial data $\eta(0)=\eta_*$ and $\eta_\tau(0)=0$, $\delta_*^{\rm in}=\sigma^2+g_0$; the initial density is unchanged when $V$ increases.
\end{theorem}
\begin{proof}
By \eqref{e:scale-equivalence},
$S_*=(3+2z\partial_z)\eta_*\in\HD^{N+2}$ and, for $W=S-S_*$,
\[
 \|W(0)\|_{\HD^N}+F(0)
 \le C_*\bigl(\|W(0)\|_{\HD^N}+\|W_\tau(0)\|_{\HD^N}
                 +\sigma\|W(0)\|_{\HD^{N+1}}\bigr)
 \le C_*\delta_*^{\rm in}.
\]
Here $\sigma|b_0-b_*|\le|b_0-b_*|$ once $\sigma\le1$.
Proposition~\ref{p:bootstrap} applies with $s=N$,
$S_-=S_+=S_*$ and $d=C_*\delta_*^{\rm in}$, since
$\sigma^2+g_0\le\delta_*^{\rm in}$. Apply
Lemma~\ref{l:derivative-transfer} and the center trace to
$W,W_\tau$ at order $N$, and to $W$ at order $N+1$.
This proves \eqref{e:relative-position}--\eqref{e:relative-velocity}
and gives convergence of the radius quotient in $\AA^N$ with the
stated tail bound.
Choose the perturbation small relative to the positive reference
minimum. The reconstruction argument in
Theorem~\ref{t:quantitative}, using \eqref{e:normalized-geometry}
and $N\ge6$, then gives the remaining geometric, physical and
asymptotic conclusions. For the exact data,
\eqref{e:relative-size} reduces to $\delta_*^{\rm in}=\sigma^2+g_0$.
\end{proof}

\begin{corollary}\label{c:finite-orders}
Let $\alpha\ge3/2$ and choose a finite nonempty set $\mathcal O$ of
admissible integers $j\ge N$. For each $j\in\mathcal O$,
Theorems~\ref{t:quantitative} and~\ref{t:frozen-profile} remain valid
with $N$ replaced by $j$, with the Cauchy topology
$\AA^{j+1}\times\AA^j$ for $(\eta(0),\eta_\tau(0))$ and with the
corresponding initial smallness quantities. For the frozen-profile
statement require $S_*\in\HD^{j+2}$, equivalently
$\eta_*\in\AA^{j+2}$. Smooth prescribed Hubble data meet these
regularity assumptions. A single sufficiently large $H$ gives all
estimates for the selected finite set $\mathcal O$.
\end{corollary}
\begin{proof}
The local construction and relative energy inequality hold at every
admissible real order. The reconstruction equivalence
\eqref{e:scale-equivalence} holds at each of the integer orders
$j-1,j,j+1,j+2$ used here; the hypothesis $j>\alpha+4$ places
all of them above $\alpha+2$. The quotient algebra also holds at
$j-2$. Thus every step of the two proofs applies with $j$ in place
of $N$, using the same-order source estimates and the fixed reference
only at order $j+2$. Take the minimum of the finitely many smallness
constants. The corresponding maximum of the expansion-rate bounds is
finite. For smooth prescribed data, uniqueness in
Proposition~\ref{p:local} identifies all the resulting solutions
with the solution at the lowest selected order.
\end{proof}

Theorems~\ref{t:quantitative} and~\ref{t:frozen-profile} also give
\begin{equation}\label{e:terminal-velocity-identification}
 r_t\to v_\infty,
 \qquad r/t\to v_\infty\quad\text{in }\YY_N,
 \qquad v_\infty=Va\eta_\infty,
 \quad v_\infty/a\ge cV,\quad(v_\infty)_a\ge cV.
\end{equation}
Indeed, apply \eqref{e:scale-equivalence} to $S-S_\infty$ and
$S_\tau$, and use
$r_t=Va(\eta+\eta_\tau)$ and $r/t=a(V+L/t)\eta$.

\section{Physical forces and asymptotic dynamics}\label{s:forces}
In this section we study the asymptotic velocity as
$H\to\infty$ and the material trajectories as $t\to\infty$.
For the first problem, we fix the initial density, the
pressure law, $G$, and $L$, and obtain the leading velocity
correction by integrating the forces along the free motion.
For the second problem, with $H$ fixed, we identify the
terms in the acceleration whose first time moments are
not integrable.

\begin{lemma}\label{l:force-map}
Let $\gamma>1$, fix an admissible order $s$, and let $\mathfrak Z$
be the space with the combined weighted and interior norm defined
before \eqref{e:quotient-lift}.
Suppose $S,\widetilde S$ have bounded $\mathfrak Z$ norms, their
reconstructed factors $\eta,f,\widetilde\eta,\widetilde f$ have a
common positive lower bound, and $0\le k,\widetilde k\le k_0$.
Then the pressure quotient is continuous on $[0,1]_z$ and
\begin{align}
 \|\FF(k;\eta)\|_{C^0_z}+\|\mu\eta^{-2}\|_{C^0_z}&\le C,
 \label{e:quotient-force-uniform-all}\\
 \|\FF(k;\eta)-\FF(\widetilde k;\widetilde\eta)\|_{C^0_z}
 &\le C\bigl(|k-\widetilde k|+\|S-\widetilde S\|_{\mathfrak Z}\bigr),
 \label{e:quotient-pressure-Lipschitz-all}\\
 \|\mu(\eta^{-2}-\widetilde\eta^{-2})\|_{C^0_z}
 &\le C\|S-\widetilde S\|_{\mathfrak Z}.
 \label{e:quotient-gravity-Lipschitz-all}
\end{align}

At the vacuum boundary,
\begin{equation}\label{e:force-vacuum-trace}
 \FF(k;\eta)(1)=2\alpha A(0)\eta(1)^{-2\beta}f(1)^{-\beta-1}>0.
\end{equation}
\end{lemma}
\begin{proof}
By \eqref{e:quotient-lift} and $f=S-2\RR S$,
\[
 \|\eta\|_{C^1_z}+\|f\|_{C^0_z}
                  +\|(1-z)S_z\|_{C^0_z}\le C.
\]
By linearity, the same bound for the differences has right side
$C\|S-\widetilde S\|_{\mathfrak Z}$. The apparent singularity at
the center disappears upon writing $d=S-3\eta=2z\eta_z$. In fact,
$d^2/z=4z\eta_z^2$ vanishes at $z=0$, and
\[
 \left\|\frac{d^2-\widetilde d^2}{z}\right\|_{C^0_z}
 \le4\bigl(\|\eta_z\|_{C^0_z}+\|\widetilde\eta_z\|_{C^0_z}\bigr)
             \|\eta_z-\widetilde\eta_z\|_{C^0_z}
 \le C\|S-\widetilde S\|_{\mathfrak Z}.
\]
The arguments $\chi=k(1-z)\eta^{-2\beta}f^{-\beta}$ of $A$
lie in a fixed compact interval. The positive lower bounds for
$\eta,f$ and the mean value formula therefore give
\[
 \|c\|_{C^0_z}\le C,\qquad
 \|c-\widetilde c\|_{C^0_z}
 \le C\bigl(|k-\widetilde k|
       +\|\eta-\widetilde\eta\|_{C^0_z}
       +\|f-\widetilde f\|_{C^0_z}\bigr).
\]
Substituting these bounds in
\[
 \FF=c\{2(1-z)S_z+2\alpha f+2(1-z)\eta^{-1}d^2/z\}
\]
proves the pressure estimates. For gravity, use the boundedness
of $\mu$ and
\[
 \eta^{-2}-\widetilde\eta^{-2}
 =-\frac{(\eta-\widetilde\eta)(\eta+\widetilde\eta)}
             {\eta^2\widetilde\eta^2}.
\]
At $z=1$ we have $\chi=0$ and $(1-z)S_z=0$ by
\eqref{e:quotient-lift}. Only $2\alpha cf$ survives in the
pressure formula, which gives \eqref{e:force-vacuum-trace}.
\end{proof}

To expand the pressure to second order we shall also need its
derivatives with respect to $k$ and to the deformation.

\begin{lemma}
\label{l:strong-force}\label{l:force-Taylor}
Let $\alpha\ge3/2$ and let $j\ge N$ be an integer. On bounded
subsets of $\AA^j$, with fixed positive lower bounds for
$\phi$ and $J_\phi=\phi+2z\phi_z$, the pressure map
\[
 [0,k_0]\times\AA^j\longrightarrow\AA^{j-2},\qquad
 (k,\phi)\longmapsto\FF(k;\phi)
\]
is $C^2$, with bounded first and second derivatives. If $j$ is
also admissible for gravity, the map $\phi\mapsto\mu\phi^{-2}$
is locally Lipschitz into $\AA^j$. Thus
\begin{equation}\label{e:strong-force-bound}
 \|\FF(k;\phi)\|_{\AA^{j-2}}+
             \|\mu\phi^{-2}\|_{\AA^j}\le C,
\end{equation}
and the corresponding difference is bounded by
$C(|k-\widetilde k|+\|\phi-\widetilde\phi\|_{\AA^j})$.
For noninteger $\alpha$, the gravitational estimate requires
$j<3\alpha+2$. There is no upper restriction on $j$ when $\alpha$
is an integer, or in the estimates for pressure alone.
If the segment from $(0,U)$ to $(k,U+v)$ stays in the specified set,
\begin{align}
 &\|\FF(k;U+v)-\FF(0;U)-D_\phi\FF(0;U)[v]
                    -k\partial_k\FF(0;U)\|_{\AA^{j-2}}
 \notag\\[-1mm]
 &\hspace{30mm}\le C(k+\|v\|_{\AA^j})^2.
 \label{e:force-Taylor-remainder}
\end{align}
For $J=U+2zU_z$, $Z=v+2zv_z$, and
\[
 \Theta=(1-z)U^{-2\beta}J^{-\beta},\qquad
 \Theta_v=-\beta\Theta(2v/U+Z/J),
\]
the derivatives are
\begin{align}
 D_\phi\FF(0;U)[v]
 &=-\frac{2A(0)}\beta
       \left(\frac{\partial_z\Theta_v}{J}
                       -\frac{\Theta_z Z}{J^2}\right),
 \label{e:force-first-variation}\\
 \partial_k\FF(0;U)
 &=\frac{A'(0)}{A(0)}\Theta\FF(0;U).
 \label{e:force-EOS-variation}
\end{align}
The derivative formulas hold in the interior and define elements
of $\AA^{j-2}$ on the full interval.
\end{lemma}
\begin{proof}
Put $S=(3+2z\partial_z)\phi$ and $r=j-2>\alpha+2$.
For smooth profiles, \eqref{e:transformed-force} gives
\[
 (3+2z\partial_z)\FF(k;\phi)=T_p,
 \qquad T_p=c\J S+\NN.
\]
Reconstruction gives $\FF(k;\phi)=\RR T_p$, since the difference
is a multiple of $z^{-3/2}$ and both terms are bounded at the center.
It thus suffices to estimate $T_p$ and its two variations in $\HD^r$.
By Lemma~\ref{l:calculus},
\[
 \|c\J S\|_{\HD^r}
       \le C\|c\|_{\HD^r}\|S\|_{\HD^j},\qquad
 \|\Gamma(u,v)\|_{\HD^r}
       \le C\|u\|_{\HD^{j-1}}\|v\|_{\HD^{j-1}}.
\]
Writing $d=S-3\phi$, we have $d^2/z=\Gamma(\phi,\phi)+d^2$,
so the same bounds apply at the center. The coefficients in
\eqref{e:coeff} and \eqref{e:N} are smooth in $(k,z,\phi,S)$ on
the given range. Differentiating in $(k,\phi)$ leaves the spatial
orders in the preceding estimates unchanged. For instance, if
$h=(h_k,h_\phi)$ and $S_h=(3+2z\partial_z)h_\phi$, then
\[
 \begin{aligned}
 D(c\J S)[h]&=Dc[h]\J S+c\J S_h,\\
 D^2(c\J S)[h_1,h_2]
 &=D^2c[h_1,h_2]\J S
       +Dc[h_1]\J S_{h_2}+Dc[h_2]\J S_{h_1}.
 \end{aligned}
\]
The terms containing $\Gamma$ are bilinear in its two arguments.
Each variation replaces one argument by its variation, so the
same $\HD^{j-1}$ bound applies to each factor. Using the
composition estimate for the coefficients and
\eqref{e:scale-equivalence}, we obtain
\[
 \|D^\ell T_p[h_1,\ldots,h_\ell]\|_{\HD^r}
 \le C\prod_{i=1}^\ell
       (|(h_i)_k|+\|(h_i)_\phi\|_{\AA^j}),
 \qquad \ell=0,1,2,
\]
where the empty product is one. The coefficient difference estimates
and polarization give continuity of the derivatives.

For $\phi\in\AA^j$, take $S_n=P_nS$ and $\phi_n=\RR S_n$.
By \eqref{e:scale-equivalence} and
\eqref{e:interior-graph-restriction},
\[
 \|S_n-S\|_{\HD^j}+\|\phi_n-\phi\|_{\AA^j}
       +\|S_n-S\|_{H^4_x(B_{1/2})}\longrightarrow0.
\]
Since $j\ge N\ge6$, positivity persists for large $n$.
The preceding estimates give $T_p[S_n]\to T_p[S]$ in $\HD^r$,
and Lemma~\ref{l:force-map} gives convergence of
$\FF(k;\phi_n)$ in $C^0_z$. Consequently
$\FF(k;\phi)=\RR T_p$, with the asserted $C^2$ bounds into
$\AA^r$. Along the segment in the statement, Taylor's formula gives
\[
 \begin{aligned}
 &\FF(k;U+v)-\FF(0;U)-D_\phi\FF(0;U)[v]
                                  -k\partial_k\FF(0;U)\\
 &\quad=\int_0^1(1-\vartheta)
       D^2\FF(\vartheta k;U+\vartheta v)[(k,v),(k,v)]\dd\vartheta.
 \end{aligned}
\]
This proves \eqref{e:force-Taylor-remainder}.

For the gravitational force we use
\[
 (3+2z\partial_z)(\mu\phi^{-2})
 =I_\alpha^{-1}(1-z)^\alpha\phi^{-2}
                    -2\mu\phi^{-3}(S-3\phi)
\]
and the bounds for $(1-z)^\alpha$ and $\mu$ in
Lemma~\ref{l:gravity}. The right side belongs to $\HD^j$ at every
order allowed by that lemma. Subtraction at $\phi$ and
$\widetilde\phi$, followed by the $\HD^j$ algebra estimate,
bounds its difference by $C\|\phi-\widetilde\phi\|_{\AA^j}$.
Applying $\RR$ gives the asserted bound for the force.

Finally, for smooth profiles, differentiate
\[
 \FF(k;\phi)=-\frac2\beta
       A(k\Theta_\phi)\frac{\partial_z\Theta_\phi}{J_\phi},
 \qquad \Theta_\phi=(1-z)\phi^{-2\beta}J_\phi^{-\beta}.
\]
The variation of $\Theta_\phi$ at $\phi=U$ is $\Theta_v$,
so the product rule gives \eqref{e:force-first-variation} and
\eqref{e:force-EOS-variation}. Approximate $U$ and $v$ by
their reconstructed polynomial sums. The $C^2$ bounds give convergence
of both derivatives in $\AA^{j-2}$.
\end{proof}

\begin{proposition}\label{p:terminal-pressure-all}
For every $\gamma>1$, the force coefficients $\mathcal P_\infty$
and $\mathcal G_\infty$ in \eqref{e:physical-terminal-coefficients}
belong to $\XX_0$. Put $U_\infty=V\eta_\infty=v_\infty/a$,
and write $\FF_0=\FF(0;\cdot)$. Then the following assertions hold.
\begin{enumerate}
\item The coefficient of the pressure force satisfies
\begin{equation}\label{e:pressure-limit-X0-all}
 P_\infty=\kappa V^{-1-p}\FF_0[\eta_\infty]
          =\kappa\FF_0[U_\infty]\in C^0_z,
 \qquad \mathcal P_\infty(a)=aP_\infty(a^2),
\end{equation}
and, for fixed physical parameters and $t\ge2$,
\begin{equation}\label{e:pressure-leading-X0-all}
 \mathsf P(t):=F_p(t)/a
 =t^{-1-p}P_\infty+O_{C^0_z}(t^{-1-p-\nu}\log t),
 \qquad \nu=\min\{1,p/2\}.
\end{equation}
For fixed $0<p<2$, the logarithm in the remainder in
\eqref{e:pressure-leading-X0-all} can be omitted, with constants
allowed to depend on $p$.

\item The nonzero boundary coefficient is
\begin{equation}\label{e:terminal-pressure-trace-all}
 P_\infty(1)=\frac{2\kappa A(0)}\beta U_\infty(1)^{-2\beta}
       [U_\infty(1)+2(U_\infty)_z(1)]^{-\beta-1}>0.
\end{equation}
Thus the pressure force has a finite first time moment in $\XX_0$ exactly when $p>1$.
For solutions in Definition~\ref{d:strong}, the force convergence and the moment criterion also hold in $\YY_{N-2}$.
\end{enumerate}
\end{proposition}
\begin{proof}
Let $U=V\eta_\infty$, $J_U=Vf_\infty$, and $\mathcal B=C^0_z$.
The global and interior estimates give $S_\infty\in\mathfrak Z$.
Since $k=\theta e^{-p\tau}$, Lemma~\ref{l:force-map} gives
\[
 \|\FF(k;\eta)-\FF(0;\eta_\infty)\|_{\mathcal B}
       \le C(e^{-p\tau}+h_p(\tau)).
\]
In the class of Definition~\ref{d:strong}, the same inequality
holds in $\mathcal B=\AA^{N-2}$ by \eqref{e:scale-equivalence}
and Lemma~\ref{l:strong-force}.
Since $\lambda=Vt+L$, $e^\tau=\lambda/L$, and
$\FF(0;\ell\phi)=\ell^{-1-p}\FF(0;\phi)$,
\[
 \|t^{1+p}\mathsf P(t)-\kappa\FF(0;U)\|_{\mathcal B}
 \le C\{t^{-1}+t^{-p}+h_p(\log(\lambda/L))\}.
\]
This proves \eqref{e:pressure-limit-X0-all} and
\eqref{e:pressure-leading-X0-all}. For $0<p<2$, all three terms
on the right are $O(t^{-p/2})$, so the logarithm can be omitted.

In the notation of \eqref{e:physical-terminal-coefficients},
\[
 \begin{aligned}
 W_\infty&=\kappa(1-z)U^{-2\beta}J_U^{-\beta},\\
 (W_\infty)_z&=-\kappa U^{-2\beta}J_U^{-\beta}
 \left[1+\beta(1-z)\left(\frac{2U_z}{U}
                         +\frac{(J_U)_z}{J_U}\right)\right].
 \end{aligned}
\]
Interior $H^4_x$ regularity gives continuity at the center.
At vacuum, $(J_U)_z=V(S_\infty)_z-2U_z$ and
\eqref{e:quotient-lift} give the zero trace of the conormal term.
It follows that
\[
 \mathcal P_\infty/a=-\frac{2A(0)}\beta
              \frac{(W_\infty)_z}{J_U}=\kappa\FF(0;U),
 \qquad \mathcal G_\infty/a=\frac{GM\mu}{U^2}
\]
extend continuously to both endpoints. Moreover,
$(W_\infty)_z(1)=-\kappa U(1)^{-2\beta}J_U(1)^{-\beta}$,
which proves \eqref{e:terminal-pressure-trace-all}.

The positive boundary coefficient and the pressure remainder give
$ct^{-1-p}\le\|F_p(t)\|_{\XX_0}\le Ct^{-1-p}$ for large $t$.
In the stronger class, the upper bound in $\YY_{N-2}$ and the
embedding $\YY_{N-2}\hookrightarrow\XX_0$ give the same
two-sided estimate in $\YY_{N-2}$. The first time moment is
therefore finite exactly when
$\int_2^\infty t^{-p}\dd t<\infty$, that is, when $p>1$.
\end{proof}

\subsection{Classical regularity and conservation of energy}\label{s:physical-complete}
By Theorem~\ref{t:core}, the Eulerian velocity, $\rho^\beta$,
and the enthalpy are $C^1$. To evaluate the pressure up to the
boundary, recall from \eqref{e:lift-close}--\eqref{e:lift-tail}
that $\eta,\eta_\tau\in C_\tau C^1_z$ on finite intervals and
$(1-z)S_z\in C_\tau C^0_z$ vanishes at $z=1$. Differentiating
$\chi=\kappa\lambda^{-p}(1-z)D_0$, where $D_0=\eta^{-2\beta}f^{-\beta}$,
gives
\begin{align*}
 \chi_z&=-\kappa\lambda^{-p}D_0
  -\beta\kappa\lambda^{-p}(1-z)D_0
                  \left(2\frac{\eta_z}{\eta}
                         +\frac{S_z-2\eta_z}{f}\right),\\
 \chi_\tau&=-p\chi-\beta\chi
                   \left(2\frac{\eta_\tau}{\eta}
                              +\frac{f_\tau}{f}\right).
\end{align*}
These formulas use only $\eta_z$, $S_\tau$, and the conormal
quantity $(1-z)S_z$. Lemma~\ref{l:force-map} gives
$r_{tt}/a\in C_tC^0_z$.

For solutions in Definition~\ref{d:strong},
Lemma~\ref{l:strong-force} gives
$\FF\in\AA^{N-2}\hookrightarrow C^1_z$. Therefore
\begin{equation}\label{e:enthalpy-second-new}
 \frac{h_R}{R}=-\kappa\lambda^{-p-2}\frac{\FF}{\eta},\qquad
 h_{RR}=-\kappa\lambda^{-p-2}\frac{\FF+2z\FF_z}{f}
\end{equation}
are continuous up to both endpoints. Since $f(0)=\eta(0)$, the two
expressions have the same limit at the center. The radial Hessian formula
\[
 \partial_{X_iX_j}h=(h_R/R)\delta_{ij}
                  +(h_{RR}-h_R/R)\frac{X_iX_j}{R^2},\qquad R>0,
\]
therefore gives Cartesian $C^2$ regularity of the enthalpy.

For every exponent, we recover the gravitational potential from
the continuous density. Define the enclosed mass by
$M_t(r(t,a))=m(a)$ for $0\le a\le1$, and set
\begin{equation}\label{e:potential-reconstruction}
 \Phi(t,R)=
 \begin{cases}
 -GM/R_b(t)-\displaystyle\int_R^{R_b(t)}\frac{G M_t(s)}{s^2}\dd s,
                  &0\le R\le R_b(t),\\[4pt]
 -GM/R, &R\ge R_b(t).
 \end{cases}
\end{equation}
Since $\rho$ is continuous and $M_t'(R)=4\pi R^2\rho(t,R)$, the integral is finite at zero and
\[
 \Phi_R=\frac{G M_t(R)}{R^2},\qquad
 \Phi_{RR}=4\pi G\rho(t,R)-\frac{2G M_t(R)}{R^3}.
\]
As $R\to0$, $M_t(R)/R^3\to4\pi\rho(t,0)/3$, so $\Phi_{RR}$ and
$\Phi_R/R$ have the same limit. At the vacuum boundary,
$M_t(R_b)=M$ and $\rho(t,R_b)=0$, so the first and second
derivatives agree with those of the exterior potential. Thus $\Phi$ is spatially $C^2$ on
$\mathbb R^3$, satisfies $\Delta_X\Phi=4\pi G\rho$ also at the
center and interface, and tends to zero at infinity. The pressure
and velocity equations hold classically in the positive-density region.

At the boundary $\chi=0$, and \eqref{e:enthalpy} gives
\begin{equation}\label{e:vacuum-slope-general}
 c_{\rm pv}(t):=-h_R(t,r(t,1)^-)
 =\frac{2\kappa A(0)}\beta\lambda^{-p-1}
      \eta(\tau,1)^{-2\beta}f(\tau,1)^{-\beta-1}>0.
\end{equation}
At vacuum, the derivative of the squared sound speed equals
$\beta h_R$. Taking the logarithmic derivative of
\eqref{e:vacuum-slope-general} gives
\begin{equation}\label{e:vacuum-transport-general}
 (\log c_{\rm pv})_\tau=-(p+1)-2\beta\frac{\eta_\tau(1)}{\eta(1)}
                         -(\beta+1)\frac{f_\tau(1)}{f(1)}.
\end{equation}
By \eqref{e:lift-tail} and the positive lower bounds for
$\eta,f$, the last two terms are integrable in $\tau$. Thus
\begin{equation}\label{e:vacuum-limit-general}
 \lambda^{p+1}c_{\rm pv}(t)\longrightarrow
 \frac{2\kappa A(0)}\beta\eta_\infty(1)^{-2\beta}f_\infty(1)^{-\beta-1}>0.
\end{equation}
To recover the density itself at the boundary, use
$r_a(t,1)=\lambda f(\tau,1)>0$. Then
\[
 \lim_{a\uparrow1}\frac{1-a^2}{r(t,1)-r(t,a)}
       =\frac{2}{\lambda f(\tau,1)}.
\]
Hence the mass identity gives
\[
 \frac{\rho(t,a)}{(r(t,1)-r(t,a))^\alpha}\longrightarrow
 \frac{\kappa^\alpha\lambda^{-3}}{\eta(1)^2f(1)}
                     \left(\frac2{\lambda f(1)}\right)^\alpha>0.
\]
In particular, $\rho\sim(R_b-R)^\alpha$. Since
$\rho_R=\alpha\chi^{\alpha-1}\chi_R$ and $\chi_R$ has a finite
negative limit at the surface, extension by zero gives a $C^1$
density for $\alpha>1$. At $\alpha=1$ the interior derivative
has a nonzero limit. For $0<\alpha<1$ its magnitude grows like
$(R_b-R)^{\alpha-1}$, although the enthalpy and the squared sound
speed both have finite, nonzero slopes there.

By \eqref{e:physical-forces} and the force estimates above, for
every exponent we have
\[
 \|F_p\|_{\XX_0}\le C\kappa\lambda^{-p-1},\qquad
 \|F_g\|_{\XX_0}\le CGM\lambda^{-2}.
\]
For solutions in Definition~\ref{d:strong}, Lemma~\ref{l:strong-force} gives
\begin{equation}\label{e:forces-Y}
 \|F_p\|_{\YY_{N-2}}\le C\kappa\lambda^{-p-1},\qquad
 \|F_g\|_{\YY_N}\le CGM\lambda^{-2}.
\end{equation}
Integrating in time and using $\YY_{N-2}\hookrightarrow\XX_1$ gives
\begin{equation}\label{e:impulse-general}
 \int_0^\infty\left(\|(F_p+F_g)/a\|_{L^\infty_a}+
                     \|(F_p+F_g)_a\|_{L^\infty_a}\right)\dd t
 \le CV\left(\frac{\sigma^2}{p}+g_0\right).
\end{equation}
Indeed $\int_0^\infty\kappa\lambda^{-p-1}\dd t=V\sigma^2/p$ and
$\int_0^\infty GM\lambda^{-2}\dd t=Vg_0$.

Let
\begin{equation}\label{e:physical-energy-general}
 e_{\rm int}(\rho)=\int_0^\rho\frac{P(s)}{s^2}\dd s,\qquad
 E_{\rm phys}(t)=\int_0^M\left(\frac12r_t^2+e_{\rm int}(\rho)-\frac{Gm}{r}\right)\dd m.
\end{equation}
On the range of densities attained by the solution,
$P(\rho)\le C\rho^{1+\beta}$. Since $\beta>0$, integration at
vacuum gives $0\le e_{\rm int}(\rho)\le C\rho^\beta$.
By the geometric bounds and $m(a)\le CMa^3$,
\[
 r_t^2\le CV^2a^2,\qquad
 \frac{Gm}{r}\le\frac{CGM}{\lambda}a^2,\qquad
 e_{\rm int}(\rho)\le C\kappa\lambda^{-p},
\]
so every term in $E_{\rm phys}$ is integrable against $\dd m$.

\begin{proposition}\label{p:physical-energy-general}
For every $\gamma>1$, the physical energy in
\eqref{e:physical-energy-general} is conserved, and
\begin{equation}\label{e:terminal-energy-general}
 E_{\rm phys}(0)=\frac12\int_0^M v_\infty(m)^2\dd m>0.
\end{equation}
The conservation law and terminal-energy formula also hold for any
classical physical-vacuum material solution satisfying
\eqref{e:physical-geometry-main}, with $r_t\to v_\infty$ uniformly
and $\inf(v_\infty/a)>0$. The geometric constants may depend on
that solution; closeness to free expansion is not required.

For the constructed solutions, each shell satisfies
\begin{equation}\label{e:shell-work-general}
 \partial_t\left(\frac12r_t^2-\frac{Gm}{r}\right)=r_tF_p,
\end{equation}
and its pressure work is absolutely integrable in time.
\end{proposition}
\begin{proof}
Put $e=\frac12r_t^2+e_{\rm int}(\rho)-Gm/r$. At fixed material label,
\begin{align*}
 \partial_t(\tfrac12r_t^2)&=-\frac{r_tP_a}{\rho r_a}-\frac{Gm r_t}{r^2},\\
 \partial_t e_{\rm int}(\rho)&=-\frac P\rho
                    \left(2\frac{r_t}{r}+\frac{r_{ta}}{r_a}\right),\\
 \partial_t(-Gm/r)&=Gm r_t/r^2.
\end{align*}
Since $m_a=4\pi\rho r^2r_a$ is independent of time, these give the exact flux identity
\begin{equation}\label{e:energy-local-flux}
 m_a e_t=-4\pi\partial_a(Pr^2r_t).
\end{equation}
Integrate on $\varepsilon<a<1-\varepsilon$ and a finite time interval.
The center flux is $O_T(\varepsilon^3)$, since $r,r_t=O_T(a)$
and $P$ is bounded there. Near vacuum,
$P=O_T((1-a)^{\alpha+1})$, so the outer flux is
$O_T(\varepsilon^{\alpha+1})$. Also
$|e|m_a\le C_Ta^2(1-a^2)^\alpha$. For $0\le t_0\le t_1\le T$, the integrated identity is
\[
 \int_\varepsilon^{1-\varepsilon}
       [e(t_1,a)-e(t_0,a)]m_a\dd a
 =-4\pi\int_{t_0}^{t_1}[Pr^2r_t]_{a=\varepsilon}^{1-\varepsilon}\dd t.
\]
The boundary fluxes tend to zero as $\varepsilon\to0$.
Dominated convergence on the left yields
$E_{\rm phys}(t_1)=E_{\rm phys}(t_0)$.

For the asymptotic energy, the geometric bounds and uniform
convergence of $r_t$ give
\[
 \begin{aligned}
 \int_0^M e_{\rm int}(\rho)\dd m
 &\le CM\kappa\lambda^{-p}\longrightarrow0,\\
 \int_0^M\frac{Gm}{r}\dd m
 &\le\frac{CGM^2}{\lambda}\longrightarrow0,\\
 \left|\int_0^M(r_t^2-v_\infty^2)\dd m\right|
 &\le M\bigl(\|r_t\|_{L^\infty_a}
                  +\|v_\infty\|_{L^\infty_a}\bigr)
                  \|r_t-v_\infty\|_{L^\infty_a}\longrightarrow0,\\
 \frac12\int_0^M v_\infty^2\dd m
 &\ge\tfrac12\bigl(\inf(v_\infty/a)\bigr)^2\int_0^M a^2\dd m>0.
 \end{aligned}
\]
Energy conservation now gives \eqref{e:terminal-energy-general}.

The gravitational terms cancel when we differentiate the shell
energy, giving \eqref{e:shell-work-general}. The absolute time
integral of the pressure work is bounded by
\[
 CV\kappa a^2\int_0^\infty(L+Vt)^{-p-1}\dd t
   =C\kappa a^2/(pL^p)<\infty.\qedhere
\]
\end{proof}

\begin{proof}[Proof of Theorem~\ref{t:physical-main} and Corollary~\ref{c:physical-weighted}]
Use the mass coordinate of Lemma~\ref{l:prescribed-relabeling}.
Then $r_*=La\eta_*$ with $\eta_*,f_*$ smooth and positive, and
\eqref{e:initial-density-pullback} gives the prescribed density
and mass. At global order $s=2\alpha+2$ and interior order $m=4$,
the stationary reference belongs to $\HD^{s+2}$ and to
$H^6_x(B_{3/4})$ after radial extension. Both perturbation
energies vanish initially, since $S(0)=S_*$ and $S_\tau(0)=0$.
Choose $H$ to meet the smallness conditions of
Propositions~\ref{p:bootstrap} and~\ref{p:center} and the travel
bound \eqref{e:ball-path}. Theorem~\ref{t:core} gives the unique
global solution. Applying \eqref{e:quotient-lift} to the global
and interior bounds gives
\[
 \begin{aligned}
 \|\eta-\eta_*\|_{C^1_z}+\|\eta_\tau\|_{C^1_z}
       &\le C\delta,\\
 \|\eta-\eta_\infty\|_{C^1_z}+\|\eta_\tau\|_{C^1_z}
       &\le C\delta h_p(\tau),
 \end{aligned}
\]
where $\delta=O(H^{-2})$ by \eqref{e:H-threshold}, with the
fixed density and physical parameters held constant.

The identities
$f-f_*=(I-2\RR)(S-S_*)$ and $f_\tau=(I-2\RR)S_\tau$
give the corresponding $C^0_z$ estimates for $f$.
Increase $H$ so that the $C^0_z$ deviations of
$\eta,f,\eta+\eta_\tau,f+f_\tau$ from
$\eta_*,f_*,\eta_*,f_*$ are less than half the corresponding
positive minima. Equations~\eqref{e:normalization} and
\eqref{e:normalized-acceleration} give
\eqref{e:physical-geometry-main}. For $\ell=1+Ht$,
$\lambda=L\ell$, and $V=HL$, reconstruction gives
\begin{align*}
 \frac r\ell-r_*&=La(\eta-\eta_*),\\
 \frac{r_t}H-r_*&=La(\eta-\eta_*+\eta_\tau),\\
 r_t-v_\infty&=Va(\eta-\eta_\infty+\eta_\tau),\\
 \frac rt-v_\infty&=Va(\eta-\eta_\infty)+\frac Lt a\eta,
 \qquad v_\infty=Va\eta_\infty.
\end{align*}
The first two identities prove \eqref{ag:e:ballistic-main};
the last two give convergence in $\XX_1$. Passing the positive
velocity margins to the limit proves \eqref{e:v-margins}.
The reconstruction above gives classical regularity, and
\eqref{e:vacuum-slope-general} proves the physical-vacuum condition.

For $\alpha\ge3/2$, repeat the construction at the admissible
order $s=N$. The exact data have $\delta_*^{\rm in}=\delta$
in Theorem~\ref{t:frozen-profile}. Combining
\eqref{e:relative-position}--\eqref{e:relative-velocity} with
\eqref{e:scale-equivalence} gives the corresponding bounds and
convergence in $\YY_N$. Uniqueness at the smaller admissible
order identifies the two constructions, and
\eqref{e:enthalpy-second-new} gives the asserted $C^2$ regularity
of the enthalpy. Propositions~\ref{p:openness} and
\ref{p:terminal-continuity} prove openness and continuity of the
asymptotic quantities in the respective Cauchy topologies.
\end{proof}

\subsection{The velocity correction for large expansion rates}\label{s:large-H}
\begin{proposition}\label{p:large-H-impulse}
Fix the initial density, $G$, and the pressure law, and let $H$ vary.
Define
\begin{equation}\label{e:averaged-pressure-coefficient}
 w_0(a)=\rho_*(r_*(a))^\beta,\qquad
 A_{\rm av}(w)=\int_0^1A(\zeta w)\dd\zeta.
\end{equation}
For all sufficiently large $H$,
\begin{align}
 \sup_{t\ge0}\left(\left\|\frac{r(t)}{1+Ht}-r_*\right\|_{\XX_1}
       +\left\|\frac{r_t(t)}H-r_*\right\|_{\XX_1}\right)
       &\le CH^{-2},\label{e:uniform-ballistic}\\
 \|v_\infty-Hr_*\|_{\XX_1}&\le CH^{-1},\label{e:terminal-H-bound}\\
 v_\infty&=Hr_*+H^{-1}\mathcal I_*+O_{\XX_0}(H^{-3}),
 \label{e:terminal-impulse-expansion}
\end{align}
where
\begin{equation}\label{e:terminal-impulse-coefficient}
 \mathcal I_*=-\frac{A_{\rm av}(w_0)}{\beta p}\frac{(w_0)_a}{r_*'}
                     -\frac{Gm}{r_*^2}.
\end{equation}

For $1<\gamma\le5/3$, the first two estimates hold in $\YY_N$,
and the remainder in \eqref{e:terminal-impulse-expansion} is
$O_{\YY_{N-2}}(H^{-3})$.
\end{proposition}
\begin{proof}
Write $\ell=1+Ht=e^\tau$, so $\lambda=L\ell$ and $V=HL$.
The reference and $\theta=\kappa/L^p$ are fixed as $H$ varies.
By \eqref{e:lift-close}, $\eta,f$ remain in a common compact
subinterval of $(0,\infty)$ for all sufficiently large $H$, and
\[
 0\le k=\theta\ell^{-p}\le\theta,\qquad
 \sup_{\tau\ge0}\|S-S_*\|_{\mathfrak Z}\le CH^{-2}.
\]
The bound \eqref{e:uniform-ballistic} is \eqref{ag:e:ballistic-main},
and its velocity estimate at $t=\infty$ gives \eqref{e:terminal-H-bound}.
Corollary~\ref{c:physical-weighted} gives both estimates in $\YY_N$
when $1<\gamma\le5/3$.

To find the coefficient of $H^{-1}$, integrate the material
equation from $0$ to $\infty$:
\[
 v_\infty-Hr_*=\int_0^\infty(F_p+F_g)\dd t.
\]
The integral converges absolutely by the bounds in
Subsection~\ref{s:physical-complete}. Along the free trajectory
$r^0(t,a)=\ell r_*(a)$, the density is $\ell^{-3}\rho_*(r_*(a))$.
The two forces there are
\[
 F_p^0=-\frac{(w_0)_a}{\beta r_*'}\ell^{-p-1}A(\ell^{-p}w_0),\qquad
 F_g^0=-\frac{Gm}{r_*^2}\ell^{-2}.
\]
Both motions have the same $k=\theta\ell^{-p}$. Comparing their
deformations at this value of $k$ in Lemma~\ref{l:force-map} gives
\begin{align*}
 \|F_p-F_p^0\|_{\XX_0}
 &=\kappa(L\ell)^{-1-p}
       \|\FF(k;\eta)-\FF(k;\eta_*)\|_{C^0_z}
 \le CH^{-2}\ell^{-1-p},\\
 \|F_g-F_g^0\|_{\XX_0}
 &=GM(L\ell)^{-2}\|\mu(\eta^{-2}-\eta_*^{-2})\|_{C^0_z}
 \le CH^{-2}\ell^{-2}.
\end{align*}
For $1<\gamma\le5/3$, Lemma~\ref{l:strong-force} applies to
the uniform $\AA^N$ bound in \eqref{e:relative-position} and
gives the two estimates in $\YY_{N-2}$.
Since $\dd t=H^{-1}\dd\ell$,
\begin{equation}\label{e:force-impulse-comparison}
 \left\|\int_0^\infty[(F_p+F_g)-(F_p^0+F_g^0)]\dd t\right\|_{\XX_0}
 \le CH^{-3}\int_1^\infty(\ell^{-p-1}+\ell^{-2})\dd\ell
 =CH^{-3}(p^{-1}+1).
\end{equation}
It remains to integrate the forces along $r^0$. With $\zeta=\ell^{-p}$,
\[
 \int_1^\infty\ell^{-p-1}A(w\ell^{-p})\dd\ell=\frac{A_{\rm av}(w)}p,
 \qquad \int_1^\infty\ell^{-2}\dd\ell=1.
\]
Inserting these values in the free-force integral gives
$H^{-1}\mathcal I_*$ with $\mathcal I_*$ as in
\eqref{e:terminal-impulse-coefficient}. Estimate
\eqref{e:force-impulse-comparison} bounds the error in $\XX_0$,
and in $\YY_{N-2}$ when $1<\gamma\le5/3$. Smooth radiality of
$w_0$ gives a continuous quotient $(w_0)_a/a$ at the center.
Since $r_*'(0)>0$ and $m/a^3$, $r_*/a$ have limits there,
$\mathcal I_*/a$ is continuous as well.
\end{proof}

\subsection{Trajectory equations and time integration}\label{s:scattering}
For the long-time limits, keep $H$ and the dimensional parameters
fixed. We work with the quotients
\begin{equation}\label{e:quotient-variables}
 \mathsf R(t,z)=r(t,\sqrt z)/\sqrt z,\quad
 \mathsf U=\mathsf R_t,\quad U=U_\infty=v_\infty/a,
 \quad\mathsf g=GM\mu,\quad \mathsf P=F_p/a.
\end{equation}
The material equation and the asymptotic velocity give
\begin{equation}\label{e:quotient-system}\mathsf R_{tt}=-\mathsf g\mathsf R^{-2}+\mathsf P,
 \qquad \mathsf R_t-U=-\int_t^\infty\mathsf R_{ss}(s)\dd s.
\end{equation}
We use $\mathcal B=\AA^{s_*}$, $s_*=N-2$, for the solutions
of Definition~\ref{d:strong} when $p\le2$, and $\mathcal B=C^0_z$
when $p>2$. Multiplication by $a$ gives $\YY_{s_*}$ or $\XX_0$
estimates, respectively. The force lemmas and reconstruction give
$\mathsf R\in C_t^2\mathcal B$, so \eqref{e:quotient-system}
holds also at the center and in these norms.
The global bounds give a positive lower bound for
$\mathsf R/(1+t)$ and a bounded $\mathcal B$ norm of this quotient.

In \eqref{e:quotient-system}, each term $ct^{-1-q}$ in the
acceleration can be integrated explicitly. A position shift
exists once the remaining acceleration has finite first moment.
\begin{lemma}
\label{l:first-moment-tail}
Let $\mathcal B$ be a Banach space, let
$X\in C^2([2,\infty);\mathcal B)$, and suppose
$\int_2^\infty\|X''(s)\|_{\mathcal B}\dd s<\infty$.
Then $X'(t)$ has a limit $U$.
For a finite set of $q>0$ and coefficients
$c_q\in\mathcal B$, set
\begin{equation}\label{e:acceleration-primitives}
 K_q(t;c)=
 \begin{cases}-\dfrac{c}{q(1-q)}t^{1-q},&q\ne1,\\
               -c\log t,&q=1.
 \end{cases}
 \qquad K_q'=-\frac cq t^{-q},\quad K_q''=ct^{-1-q}.
\end{equation}
Put $Y=X-tU-\sum_qK_q(t;c_q)$ and $E=Y''$.
Then $Y'(t)\to0$ and $Y'(t)=-\int_t^\infty E(s)\dd s$.
If $\int_2^\infty s\|E(s)\|_{\mathcal B}\dd s<\infty$, then
\begin{equation}\label{e:corrected-trajectory-integrals}
 B=Y(2)+\int_2^\infty Y'(s)\dd s,\qquad
 Y(t)-B=\int_t^\infty(s-t)E(s)\dd s.
\end{equation}
The constant $B$ is unique.
Without the first-moment assumption, one has
$\|Y(t)\|_{\mathcal B}\le\|Y(2)\|_{\mathcal B}
+\int_2^t\int_s^\infty\|E(u)\|_{\mathcal B}\dd u\dd s$.
For $q>0$ and integers $m\ge0$,
\begin{equation}\label{e:time-tail-integrals}\begin{aligned}
 \int_t^\infty s^{-1-q}(\log s)^m\dd s
 &=(-\partial_q)^m\frac{t^{-q}}q,\\
 \int_t^\infty(s-t)s^{-1-q}(\log s)^m\dd s
 &=(-\partial_q)^m\frac{t^{1-q}}{q(q-1)},\qquad q>1.
 \end{aligned}
\end{equation}
In particular an acceleration remainder
$O(t^{-1-q}(\log t)^m)$ gives a velocity remainder
$O(t^{-q}(\log t)^m)$; it gives a position remainder
$O(t^{1-q}(\log t)^m)$ when $q>1$.
\end{lemma}
\begin{proof}
For $t_2>t_1\ge2$,
\[
 \|X'(t_2)-X'(t_1)\|_{\mathcal B}
 \le\int_{t_1}^{t_2}\|X''(s)\|_{\mathcal B}\dd s\longrightarrow0
 \qquad(t_1\to\infty).
\]
Thus $X'$ has a limit $U$ in $\mathcal B$. Since every
$K_q'$ tends to zero, $Y'(t)\to0$. Integrating $Y''=E$ from
$t$ to infinity gives $Y'(t)=-\int_t^\infty E(s)\dd s$.
If $E$ has finite first moment,
\[
 \int_2^\infty\|Y'(t)\|_{\mathcal B}\dd t
 \le\int_2^\infty\int_t^\infty\|E(s)\|_{\mathcal B}\dd s\dd t
 =\int_2^\infty(s-2)\|E(s)\|_{\mathcal B}\dd s<\infty.
\]
Thus $Y(t)$ has the limit $B$ in \eqref{e:corrected-trajectory-integrals}.
Fubini's theorem then gives
\[
 Y(t)-B=-\int_t^\infty Y'(u)\dd u
       =\int_t^\infty\int_u^\infty E(s)\dd s\dd u
       =\int_t^\infty(s-t)E(s)\dd s.
\]
The limit determines $B$ uniquely. Without a finite first moment,
integrate $Y'$ only over $[2,t]$ to obtain the stated finite-time bound.
Finally, direct integration gives the formulas for $m=0$.
Applying $(-\partial_q)^m$ inserts $(\log s)^m$;
on compact subsets of $q>0$, respectively $q>1$, the differentiated
integrands have an integrable bound, which justifies each differentiation.
\end{proof}

\begin{lemma}
\label{l:C0-trajectory-tail}\label{l:Banach-trajectory-tail}
Let $\mathcal B=C^0_z$, $C^1_z$, or $\AA^r$ with
$\alpha\ge3/2$ and integer $r>\alpha+2$. Suppose
$\mathsf R\in C^2_t\mathcal B$ satisfies
\eqref{e:quotient-system}, $\mathsf R_t\to U$ in $\mathcal B$,
and, for fixed $c_0,M_0>0$,
\[
 \begin{gathered}
 \mathsf R\ge c_0(1+t),\qquad U\ge c_0,\\
 \|\mathsf R(0)\|_{\mathcal B}+\|\mathsf g\|_{\mathcal B}\le M_0,
 \qquad\|\mathsf P(t)\|_{\mathcal B}\le M_0(1+t)^{-1-p}.
 \end{gathered}
\]
For $\mathcal B=C^1_z$ or $\AA^r$, assume in addition
$\|\mathsf R/(1+t)\|_{\mathcal B}+\|U\|_{\mathcal B}\le M_0$.
This additional upper bound is unnecessary in $C^0_z$.
If $p>1$, set $D=\mathsf g/U^2$. There is a unique $B\in\mathcal B$
such that
\begin{align}
 \mathsf R_t&=U+D/t+O_{\mathcal B}(t^{-p}+t^{-2}\log t),
 \label{e:C0-tail-velocity}\\
 \mathsf R&=tU+D\log t+B
                    +O_{\mathcal B}(t^{1-p}+t^{-1}\log t).
 \label{e:C0-tail-position}\end{align}
The norm of $B$ and the constants in the remainder estimates
depend only on $p,c_0,M_0$ and the chosen algebra. In $C^0_z$,
they are independent of upper bounds for $U$ and
$\mathsf R/(1+t)$. Moreover,
\begin{equation}\label{e:C0-tail-shift}B=\mathsf R(2)-2U-D\log2
          +\int_2^\infty(\mathsf R_t(s)-U-D/s)\dd s.
\end{equation}
\end{lemma}
\begin{proof}
In $C^0_z$, the lower radius bound alone controls $\mathsf R^{-2}$.
For $\mathcal B=C^1_z$ or $\AA^r$, use in addition the
assumed bound for $\|\mathsf R/(1+t)\|_{\mathcal B}$.
Since $p>1$, the two forces give
$\mathsf R_{tt}=O_{\mathcal B}((1+t)^{-2})$. Two integrations give
\[
 \begin{aligned}
 \|\mathsf R_t(t)-U\|_{\mathcal B}
 &\le C\int_t^\infty(1+s)^{-2}\dd s\le C(1+t)^{-1},\\
 \|\mathsf R(t)-tU\|_{\mathcal B}
 &\le\|\mathsf R(0)\|_{\mathcal B}
       +C\int_0^t(1+s)^{-1}\dd s
 \le C(1+\log(1+t)).
 \end{aligned}
\]
For $x,y\ge c_0$, the scalar mean-value estimate
$|x^{-2}-y^{-2}|\le2c_0^{-3}|x-y|$ proves the required inverse
difference bound in $C^0_z$ without upper bounds on $x,y$.
In the stronger algebras, the uniform bounds for the factors and
their inverses give the same Lipschitz estimate by
\begin{equation}\label{e:inverse-identity}
 \phi^{-2}-U^{-2}
       =-\frac{(\phi-U)(\phi+U)}{\phi^2U^2},\qquad\phi=\mathsf R/t.
\end{equation}
For $t\ge2$ we have $\phi-U=O_{\mathcal B}(t^{-1}\log t)$.
Multiplying the inverse difference by $\mathsf g t^{-2}$ gives
\begin{equation}\label{e:gravity-asymptotic}
 \mathsf g\mathsf R^{-2}=Dt^{-2}+O_{\mathcal B}(t^{-3}\log t).
\end{equation}
For $Y=\mathsf R-tU-D\log t$, one has
$Y''=O(t^{-1-p}+t^{-3}\log t)$. Its first moment is finite because
\[
 \int_2^\infty t\bigl(t^{-1-p}+t^{-3}\log t\bigr)\dd t
 =\frac{2^{1-p}}{p-1}+\frac{1+\log2}{2}<\infty.
\]
Lemma~\ref{l:first-moment-tail}, with the scalar integrals
\eqref{e:time-tail-integrals}, gives the two remainder bounds and
the formula for $B$.
\end{proof}

\subsection{Density and the first gravitational correction}
\label{ag:s:large-p-asymptotics}
\begin{proposition}\label{p:scattering-general}\label{p:p-gt-two-asymptotics}
For every $p>1$, the solution constructed by the divergence and
center estimates satisfies
\eqref{e:C0-tail-velocity}--\eqref{e:C0-tail-position} in $C^0_z$.
For $1<p\le2$, the order-$N$ class gives the same expansions in
$\AA^{s_*}$. In either case
$aD=Gm/v_\infty^2$ and $r_\infty(a)=aB(a^2)$.
The density satisfies
\begin{equation}\label{e:density-p-gt-two}
 \frac{t^3\rho}{\bar\rho}
  =\frac1{U^2J_U}+
    \begin{cases}O_{\HQ^{s_*}}(t^{-1}\log t),&1<p\le2,\\
                  O_{C^0_z}(t^{-1}\log t),&p>2,
     \end{cases}
 \qquad J_U=U+2zU_z=(v_\infty)_a.
\end{equation}
At vacuum, the density quotient is defined by cancelling
$\bar\rho$ in the mass-conservation identity. For the initial
velocities $u_0(R)=HR$, with $p>2$ and the density fixed, the
constant in the $C^0_z$ density remainder is independent of
$H\ge H_{\rm suff}\ge1$.
Under the stronger hypotheses of Proposition~\ref{p:C1-force-extension},
the $2<p\le3$ trajectory estimates hold in $\XX_1$.
Corollary~\ref{c:factored-density-C1} gives $C^1_z$ estimates for
$t^3\rho/\bar\rho$ under the global hypotheses specified there.
\end{proposition}
\begin{proof}
Apply Lemma~\ref{l:C0-trajectory-tail} with
$\mathsf g=GM\mu$ and $\mathsf P=F_p/a$. The force estimates
give $\|\mathsf P(t)\|_{\mathcal B}\le C(1+t)^{-1-p}$.
The geometric bounds control $\mathsf R/(1+t)$ and $U$ from
below and bound their norms in $\AA^{s_*}$ in the order-$N$
class. This gives the stated expansions for $\mathsf R_t$ and
$\mathsf R$. To recover the density we use the mass identity
\begin{equation}\label{e:density-asymptotic-identity}
 \frac{t^3\rho}{\bar\rho}=(\phi^2J_\phi)^{-1},\qquad
 \phi=\mathsf R/t,\quad J_\phi=\phi+2z\phi_z.
\end{equation}
If $1<p\le2$, the quotient algebra gives
\[
 \|(\phi^2J_\phi)^{-1}-(U^2J_U)^{-1}\|_{\HQ^{s_*}}
 \le C\|\phi-U\|_{\AA^{s_*}}\le Ct^{-1}\log t.
\]
For $p>2$, the center and conormal estimates
\eqref{e:lift-tail}, together with $\phi=(V+L/t)\eta$, give
\begin{equation}\label{e:normalized-shape-C1-p-gt-two}
 \|\phi-U\|_{C^1_z}\le Ct^{-1}\log t.
\end{equation}
Since $J_\phi-J_U=(\phi-U)+2z(\phi-U)_z$, the positive lower
bounds for $\phi,J_\phi,U,J_U$ now give the $C^0_z$ density estimate.
To retain the stated uniformity in $H$, write $\ell=1+Ht$:
\[
 \frac{t^3\rho}{\bar\rho}
 =(HL)^{-3}(Ht/\ell)^3(\eta^2f)^{-1},\qquad
 (U^2J_U)^{-1}=(HL)^{-3}(\eta_\infty^2f_\infty)^{-1}.
\]
The uniform positivity bounds, $\delta=O(H^{-2})$, and
\eqref{e:lift-tail} imply, for $p>2$,
\begin{equation}\label{e:density-H-uniform-p-gt-two}
 \left\|\frac{t^3\rho}{\bar\rho}-(U^2J_U)^{-1}\right\|_{C^0_z}
 \le CH^{-3}\left(\frac1{Ht}
       +\frac{H^{-2}(1+\log\ell)}\ell\right).
\end{equation}
Since $\ell\ge Ht$ and $\log\ell\le\log H+\log(t+1)$ for $H\ge1$,
this is bounded by $Ct^{-1}\log t$ independently of $H$.
\end{proof}

\begin{corollary}
\label{c:factored-density-C1}
For $1<\gamma\le2$, the following estimates hold for the
expanding solutions in the indicated classes. Put
\[
 \mathscr D(t,z)=\frac{t^3\rho(t,a)}{\bar\rho(a)},\qquad
 \mathscr D_\infty(z)=
       \frac1{(v_\infty/a)^2(v_\infty)_a},\qquad z=a^2.
\]
At vacuum we define $\mathscr D$ by cancelling $\bar\rho$ in
\eqref{e:divergence-density-reconstruction}. The denominator in
$\mathscr D_\infty$ is strictly positive up to $a=1$.
\begin{enumerate}
\item For $0<p\le2$, take the order-$N$ class of
Theorem~\ref{t:quantitative} or~\ref{t:frozen-profile}, or
the fixed-velocity-shape class of
Corollary~\ref{c:velocity-shape-orders} at $J=N$. Then
\begin{equation}\label{e:C1-density-all}
 \|\mathscr D(t)-\mathscr D_\infty\|_{C^1_z}
 \le C\begin{cases}t^{-p/2},&0<p<2,\\
                    t^{-1}\log t,&p=2,
       \end{cases}\qquad t\ge2.
\end{equation}
\item For $2<p\le3$, take a global divergence order
\begin{equation}\label{e:C1-extension-order}
 \alpha+4<r<3\alpha+2\quad(1<\alpha<3/2),
 \qquad r=6\quad(\alpha=1).
\end{equation}
Take the solution of Proposition~\ref{p:bootstrap} at $s=r$,
with its stated Cauchy and smallness hypotheses and fixed
reference endpoints in $\HD^{r+2}$. Then
\begin{equation}\label{e:C1-factored-density}
 \|\mathscr D(t)-\mathscr D_\infty\|_{C^1_z}
       \le Ct^{-1}\log t,\qquad t\ge2.
\end{equation}
For smooth prescribed physical data, including the velocity shapes of
Theorem~\ref{t:velocity-shape}, center order $4$ suffices for the
physical solution. The density estimate follows from the global bound
at order $r$ alone.
\item For $0<p\le1$ in the order-$N+2$ class of
Lemma~\ref{l:higher-global-class}, including its fixed
velocity-shape class, the stronger rates are
\begin{equation}\label{e:C1-density-higher}
 \|\mathscr D(t)-\mathscr D_\infty\|_{C^1_z}
 \le C\begin{cases}t^{-p},&0<p<1,\\
                    t^{-1}\log t,&p=1,
       \end{cases}\qquad t\ge2.
\end{equation}
\end{enumerate}
Fix the physical parameters and reference profiles. In
\textup{(i)}, \textup{(ii)}, and \textup{(iii)}, respectively,
set $j=N,r,N+2$. On the open set where the smallness inequalities
are strict, the map from the data in $\HD^{j+1}\times\HD^j$ to
$\mathscr D_\infty\in C^1_z$ is continuous. For $j=N$ this is
the topology of \eqref{e:Cauchy-topology}. For $j=r$, imposing
the interior regularity used to construct the physical solution
gives the stronger data topology
\begin{equation}\label{e:density-Cauchy-topology}
 (\HD^{r+1}\cap H^5_x(B_{3/4}))
       \times(\HD^r\cap H^4_x(B_{3/4})).
\end{equation}
The constants in the decay estimates may depend on $H$ and are
uniform on bounded data neighborhoods with common strict bounds
in the smallness and positivity conditions.

For $1<p<2$, \eqref{e:density-p-gt-two} gives the faster rate
$O(t^{-1}\log t)$ in $\HQ^{s_*}$. For $\gamma\le2$, the $C^1_z$ regularity up to
vacuum concerns the quotient $t^3\rho/\bar\rho$. The regularity
of the physical density extended by zero is described in
Subsection~\ref{s:physical-complete}.
\end{corollary}
\begin{proof}
Let $j=N,r,N+2$ be the order in the respective assertion.
The global estimates give
\[
 \sup_{\tau\ge0}\|S(\tau)\|_{\HD^j}\le C,\qquad
 \|S-S_\infty\|_{\HD^j}\le Ch_p(\tau).
\]
For a free reference, the additional term
$e^{-\tau}(S_0-S_v)$ is absorbed by the same tail.
The orders $N,N+2$ are admissible by
Subsection~\ref{s:high-transfer} and Lemma~\ref{l:higher-global-class};
the admissibility of $r$ follows from Lemma~\ref{l:gravity}.
In every case $j>\alpha+4$ by \eqref{e:order-conditions} and
\eqref{e:C1-extension-order}.

Set $\phi=\mathsf R/t=(V+L/t)\RR S$ and
$U=V\RR S_\infty$. Lemmas~\ref{l:R} and
\ref{l:ordinary-Jacobi-embedding} give
\begin{equation}\label{e:C1-divergence-density-tail}
 \|\phi-U\|_{C^1_z}
 +\|(V+L/t)S-VS_\infty\|_{C^1_z}
       \le C\{h_p(\log(1+Ht))+t^{-1}\}.
\end{equation}
Indeed,
\[
 \phi-U=(V+L/t)\RR(S-S_\infty)+(L/t)\RR S_\infty,
\]
and the divergence difference has the same decomposition without
$\RR$. For fixed $H$ and $t\ge2$, the right side is
$O(t^{-p/2})$ if $p<2$ and $O(t^{-1}\log t)$ if $p\ge2$.

Since $r=ta\phi$ and $r_a=tJ_\phi$, mass conservation gives
\begin{equation}\label{e:divergence-density-reconstruction}
 \begin{gathered}
 J_\phi=\phi+2z\phi_z=(V+L/t)S-2\phi,\qquad
 \mathscr D=(\phi^2J_\phi)^{-1},\\
 J_U=U+2zU_z=VS_\infty-2U=(v_\infty)_a,\qquad
 \mathscr D_\infty=(U^2J_U)^{-1}.
 \end{gathered}
\end{equation}
The right sides define the density quotients at vacuum.
The geometric estimates bound $\phi,J_\phi,U,J_U$ uniformly
away from zero, and the global estimate at order $j$ bounds
their $C^1_z$ norms. We write
\[
 (\phi^2J_\phi)^{-1}-(U^2J_U)^{-1}
 =\frac{(U-\phi)(U+\phi)J_U+\phi^2(J_U-J_\phi)}
          {\phi^2J_\phi U^2J_U}.
\]
Multiplication and inversion, followed by
\eqref{e:C1-divergence-density-tail}, yield
\[
 \|\mathscr D-\mathscr D_\infty\|_{C^1_z}
 \le C\bigl(\|\phi-U\|_{C^1_z}+\|J_\phi-J_U\|_{C^1_z}\bigr)
 \le C\{h_p(\log(1+Ht))+t^{-1}\}.
\]
This proves \textup{(i)--(ii)}, including the endpoint derivatives.

For \textup{(iii)}, use the improved shape estimate
\eqref{e:sharp-physical-shape} and \eqref{e:scale-equivalence}:
\begin{equation}\label{e:density-shape-divergence}
 \begin{gathered}
 (3+2z\partial_z)(\phi-U)=(V+L/t)S-VS_\infty,\\
 \|(V+L/t)S-VS_\infty\|_{\HD^N}
       \le C\|\phi-U\|_{\AA^N}.
 \end{gathered}
\end{equation}
Since $N>\alpha+4$, both $\phi-U$ and $J_\phi-J_U$
converge in $C^1_z$ at the improved rate. The same inverse
identity proves \eqref{e:C1-density-higher}.

Finally, by \eqref{e:finite-dependence} each $S(\tau)$ depends
continuously on the data in $\HD^j$, and its limit $S_\infty$ is
locally uniform in that norm. By Lemma~\ref{l:uniform-tail-continuity},
$S_\infty$ is continuous in the data. Passing from $S_\infty$ to
$\mathscr D_\infty$ in \eqref{e:divergence-density-reconstruction}
uses only the order-$j$ embedding and inversion in $C^1_z$ on
the fixed positive range.
\end{proof}

\subsection{Pressure coefficients at finite admissible orders}
\label{s:sharp-low-p}\label{s:second-pressure}
Denote the leading pressure and gravitational coefficients by
\begin{equation}\label{e:P-infty}P_\infty=\kappa\FF(0;U),\qquad D^{\rm g}=\mathsf g/U^2.
\end{equation}
The pressure at time $t$ can be written as
\begin{equation}\label{e:physical-pressure-normalization}
 \mathsf P(t)=\kappa t^{-1-p}\FF(\kappa t^{-p};\phi(t)),
 \qquad\phi=\mathsf R/t.
\end{equation}
Indeed, insert $\rho^\beta=\kappa t^{-p}(1-z)\phi^{-2\beta}J_\phi^{-\beta}$
in $\mathsf P=-a^{-1}h_a/r_a$. Each application of the pressure
estimate costs two derivatives. Starting at order $N+2$, we may
integrate the acceleration in $\AA^N$ to improve the rate for
$\phi-U$, then estimate the resulting pressure error in $\AA^{N-2}$.
A second pressure coefficient requires one further application, so
we start at $N+4$. We fix these orders before choosing $H$.

\begin{lemma}\label{l:higher-global-class}
For $0<p\le1$, $J=N+2$ is admissible; for $0<p\le1/2$,
$J=N+4$ is also admissible. At one such fixed $J$, take a reference
$S_*\in\HD^{J+2}$ with positive reconstructed factors and data
$(S_0,S_1)\in\HD^{J+1}\times\HD^J$. Sufficiently small
\begin{equation}\label{e:higher-smallness}
 d_J=\|S_0-S_*\|_{\HD^J}+\|S_1\|_{\HD^J}
    +\sigma\|S_0-S_*\|_{\HD^{J+1}}+\sigma^2+g_0
\end{equation}
gives the global order-$J$ bounds and
\begin{equation}\label{e:higher-global-tail}
 \|S_\tau\|_{\HD^J}+\|S-S_\infty\|_{\HD^J}
       \le C_Jd_Je^{-p\tau/2}.
\end{equation}
The pressure and trajectory results below also apply to the general
velocity-shape class of Corollary~\ref{c:velocity-shape-orders}
at the same fixed order $J$, with its stated reference profiles,
Cauchy topology, and smallness conditions. The threshold may depend on $J$.
\end{lemma}
\begin{proof}
For noninteger $\alpha=3/p$, the choice of $N$ gives
\[
 \begin{aligned}
 p\le1&\ \Longrightarrow\ \alpha>3,\qquad
             N+2\le\alpha+8<3\alpha+2,\\
 p\le\tfrac12&\ \Longrightarrow\ \alpha>6,\qquad
             N+4\le\alpha+10<3\alpha+2.
 \end{aligned}
\]
At integer $\alpha$, gravity is polynomial and imposes no upper
bound on the order. Corollary~\ref{c:finite-orders} therefore
applies at $J=N+2$ or $N+4$ in the stated range. The source
$c\J S_*$ requires the reference in $\HD^{J+2}$, whereas the
initial energy requires the Cauchy data in
$\HD^{J+1}\times\HD^J$.
For the velocity-shape class, adding the explicit free motion to
the perturbation estimate \eqref{e:shape-order-tail} gives
\[
 \|S_\tau\|_{\HD^J}+\|S-S_\infty\|_{\HD^J}
 \le C_Jd_Jh_p(\tau)+2e^{-\tau}\|S_v-S_0\|_{\HD^J},
\]
where $d_J$ is given by \eqref{e:shape-order-smallness}.
The endpoints $S_0,S_v$ are fixed, and $e^{-\tau}\le h_p(\tau)$,
so the bound is locally uniform in the data.
\end{proof}

\begin{proposition}
\label{p:sharp-pressure}\label{p:second-pressure}
In the order-$N$ class, Proposition~\ref{p:terminal-pressure-all} gives
\begin{equation}\label{e:pressure-leading}\mathsf P=P_\infty t^{-1-p}+
 \begin{cases}O_{\AA^{s_*}}(t^{-1-3p/2}),&0<p<2,\\
 O_{\AA^4}(t^{-4}\log t),&p=2.
 \end{cases}
\end{equation}
In the order-$N+2$ class and $0<p\le1$, one has
\begin{align}
 \|\phi-U\|_{\AA^N}
 &\le C\begin{cases}t^{-p},&p<1,\\t^{-1}\log t,&p=1,
             \end{cases}\label{e:sharp-physical-shape}\\
 \mathsf P-P_\infty t^{-1-p}
 &=\begin{cases}O_{\AA^{s_*}}(t^{-1-2p}),&p<1,\\
                  O_{\AA^{s_*}}(t^{-3}\log t),&p=1.
   \end{cases}\label{e:sharp-physical-pressure}
\end{align}
In the order-$N+4$ class and $0<p\le1/2$, define
\begin{equation}\label{e:second-pressure-coefficients}
 Z_1=-\frac{P_\infty}{p(1-p)},\qquad
 P_{\infty,2}=\kappa D_\phi\FF(0;U)[Z_1]
                       +\kappa^2\partial_k\FF(0;U).
\end{equation}
Then $Z_1\in\AA^{N+2}$, $P_{\infty,2}\in\AA^{s_*}$, and
\begin{equation}\label{e:second-pressure-expansion}
 \mathsf P=P_\infty t^{-1-p}+P_{\infty,2}t^{-1-2p}
 +\begin{cases}O_{\AA^{s_*}}(t^{-1-3p}+t^{-2-p}\log t),&p<1/2,\\
               O_{\AA^{s_*}}(t^{-5/2}\log t),&p=1/2.
   \end{cases}
\end{equation}
The constants are locally uniform on bounded data sets with common
strict smallness and positivity margins. The term involving $A'(0)$
in the second coefficient is given by \eqref{e:force-EOS-variation}.
\end{proposition}
\begin{proof}
It remains to prove the two higher-order estimates, since
\eqref{e:pressure-leading} follows from Proposition~\ref{p:terminal-pressure-all}.
Let $J=N+2$ for $p\le1$, or $J=N+4$ for $p\le1/2$. By
Lemma~\ref{l:strong-force} the acceleration is
$O_{\AA^{J-2}}(t^{-1-p}+t^{-2})$. Integrating back from the
asymptotic velocity and then forward from time $2$, we find
\[
 \begin{aligned}
 \|\mathsf R_t(t)-U\|_{\AA^{J-2}}
 &\le C\int_t^\infty(s^{-1-p}+s^{-2})\dd s
 \le C(t^{-p}+t^{-1}),\\
 \phi(t)-U&=\frac{\mathsf R(2)-2U}{t}
       +\frac1t\int_2^t(\mathsf R_t(s)-U)\dd s,\\
 \|\phi(t)-U\|_{\AA^{J-2}}
 &\le\frac Ct\left(1+\int_2^t(s^{-p}+s^{-1})\dd s\right)
 \le C\begin{cases}t^{-p},&p<1,\\t^{-1}\log t,&p=1.
       \end{cases}
 \end{aligned}
\]
For $J=N+2$, a second application of Lemma~\ref{l:strong-force},
now at $j=N$, yields
\[
 \|\mathsf P-P_\infty t^{-1-p}\|_{\AA^{s_*}}
 \le Ct^{-1-p}(t^{-p}+\|\phi-U\|_{\AA^N}),
\]
which proves \eqref{e:sharp-physical-pressure}.

If $J=N+4$, the same argument bounds $\phi-U$ in $\AA^{N+2}$.
Moreover, $U\in\AA^{N+4}$ gives $P_\infty$ and $Z_1$ in
$\AA^{N+2}$. Applying Lemma~\ref{l:strong-force} at $j=N+2$ now gives
\[
 \|\mathsf P-P_\infty t^{-1-p}\|_{\AA^N}
 \le Ct^{-1-p}\bigl(t^{-p}+\|\phi-U\|_{\AA^{N+2}}\bigr)
 \le Ct^{-1-2p}.
\]
Since $\mathsf g\mathsf R^{-2}=O_{\AA^N}(t^{-2})$, integration
from $t$ to infinity gives
$\mathsf R_t-U=-P_\infty t^{-p}/p+O_{\AA^N}(t^{-2p}+t^{-1})$.
Integrating this expression from $2$ to $t$ and dividing by $t$ yields
\begin{equation}\label{e:second-pressure-shape}
 \phi-U-Z_1t^{-p}=
 \begin{cases}O_{\AA^N}(t^{-2p}+t^{-1}\log t),&p<1/2,\\
               O_{\AA^N}(t^{-1}\log t),&p=1/2.
 \end{cases}
\end{equation}
In the Taylor formula \eqref{e:force-Taylor-remainder}, take
$j=N$, $k=\kappa t^{-p}$, and $v=\phi-U$.
Its quadratic error is $O_{\AA^{s_*}}(t^{-2p})$.
Replacing $v$ in the linear term by $Z_1t^{-p}$ incurs the error
in \eqref{e:second-pressure-shape}. Multiplication by
$\kappa t^{-1-p}$ proves \eqref{e:second-pressure-expansion}.
\end{proof}

\subsection{Trajectory expansions and pressure resonances}
\begin{theorem}
\label{t:other-asymptotics}\label{p:two-correction-offset}
\label{t:sharp-low-p}\label{t:second-pressure-offset}

Suppose the solution belongs to one of the following classes from
Theorem~\ref{t:quantitative} or Lemma~\ref{l:higher-global-class}.
In each case there is a unique $B_n\in\AA^{s_*}$ such that
\begin{align}
 \mathsf R_t&=U+D^{\rm g}/t
       -\sum_{j=1}^n\frac{P_{\infty,j}}{jp}t^{-jp}
                     +O_{\AA^{s_*}}(E(t)/t),
 \label{e:critical-velocity}\\
 \mathsf R&=tU+D^{\rm g}\log t
       +\sum_{j=1}^nK_{jp}(t;P_{\infty,j})+B_n
                     +O_{\AA^{s_*}}(E(t)).
 \label{e:critical-position}
\end{align}
Here $P_{\infty,1}=P_\infty$,
$P_{\infty,2}$ is defined in \eqref{e:second-pressure-coefficients},
and $K_q$ is defined in \eqref{e:acceleration-primitives}.
The admissible orders and error bounds are as follows:
\begin{enumerate}
\item At order $N$, take $n=1$. For $p=1$, $E(t)=t^{-1/2}$;
for $2/3<p<1$, $E(t)=t^{1-3p/2}+t^{-p}$.
\item At order $N+2$, take $n=1$. For $p=1$,
$E(t)=t^{-1}\log t$; for $1/2<p<1$,
$E(t)=t^{1-2p}+t^{-p}$.
\item At order $N+4$, take $n=2$. For $1/3<p<1/2$,
$E(t)=t^{1-3p}+t^{-p}\log t$; for $p=1/2$,
$E(t)=t^{-1/2}\log t$.
\end{enumerate}
At $p=1$, the logarithmic coefficient is $D^{\rm g}-P_\infty$.
At $p=1/2$, it is $D^{\rm g}-P_{\infty,2}$ and the first
pressure correction is $-4P_\infty\sqrt t$.
Multiplication by $a$ gives the physical trajectory formulas.

At order $N$, the following leading estimates hold for every $0<p<1$:
\begin{align}
 \mathsf R_t&=U-P_\infty t^{-p}/p
                 +O_{\AA^{s_*}}(t^{-1}+t^{-3p/2}),
 \label{e:subcritical-velocity}\\
 \mathsf R&=tU-\frac{P_\infty}{p(1-p)}t^{1-p}
       +O_{\AA^{s_*}}\left(1+\log t+\int_2^t s^{-3p/2}\dd s\right).
 \label{e:subcritical-position}
\end{align}
These remainders are $o(t^{-p})$ and $o(t^{1-p})$, respectively.
The assertions at higher orders also hold in the general
velocity-shape class of Lemma~\ref{l:higher-global-class}.
For $0<p\le1/3$, \eqref{e:second-pressure-expansion} still holds.
The bound on its remainder has infinite first time moment in this
range.
\end{theorem}
\begin{proof}
We use $\mathcal B=\AA^{s_*}$ throughout this proof.
Lemma~\ref{l:strong-force} at order $N$ gives
$\mathsf R_{tt}=O_{\mathcal B}(t^{-1-p}+t^{-2})$.
The two integrations in the proof of Proposition~\ref{p:sharp-pressure},
now in $\mathcal B$, give
$\phi-U=O_{\mathcal B}(t^{-p})$ for $p<1$ and
$O_{\mathcal B}(t^{-1}\log t)$ for $p=1$.
The inverse-square identity \eqref{e:inverse-identity} then gives
$-\mathsf g\mathsf R^{-2}=-D^{\rm g}t^{-2}
 +O(t^{-2-p})$ if $p<1$, and an error $O(t^{-3}\log t)$ if $p=1$.
At $p=1$, adding the pressure expansion gives the total acceleration
$-(D^{\rm g}-P_\infty)t^{-2}+O(t^{-5/2})$ at order $N$, or
$-(D^{\rm g}-P_\infty)t^{-2}+O(t^{-3}\log t)$ at order $N+2$.
Both errors have finite first moment, so
Lemma~\ref{l:first-moment-tail} gives the stated critical rates.

For $p<1$, the leading acceleration at order $N$ is
$P_\infty t^{-1-p}$ with error $O(t^{-2}+t^{-1-3p/2})$.
Its velocity error is therefore $O(t^{-1}+t^{-3p/2})$.
Integration over $[2,t]$ gives \eqref{e:subcritical-position}:
the gravity error contributes $O(\log t)$ and
$\int_2^t s^{-3p/2}\dd s$ is $O(t^{1-3p/2})$ for $p<2/3$,
$O(\log t)$ for $p=2/3$, and $O(1)$ for $p>2/3$.

For $p<1$, put $n=1$ at orders $N,N+2$ and $n=2$ at order
$N+4$. Subtracting the gravitational and pressure terms gives
\[
 \left\|\mathsf R_{tt}+D^{\rm g}t^{-2}
         -\sum_{j=1}^n P_{\infty,j}t^{-1-jp}\right\|_{\mathcal B}
 \le C\begin{cases}
 t^{-1-3p/2}+t^{-2-p},&\text{at order }N,\\
 t^{-1-2p}+t^{-2-p},&\text{at order }N+2,\\
 t^{-1-3p}+t^{-2-p}\log t,&\text{at order }N+4 .
 \end{cases}
\]
After multiplication by $t$, the first terms on the right are
$t^{-3p/2}$, $t^{-2p}$, and $t^{-3p}$, respectively. Their
integrability gives exactly the three lower bounds on $p$ in the
statement. The terms $t^{-2-p}$ and $t^{-2-p}\log t$ have finite
first moment for every $p>0$. Thus the corrected radius in
\eqref{e:critical-position} has a limit by
\eqref{e:corrected-trajectory-integrals}. Applying
\eqref{e:time-tail-integrals} with $q=3p/2,2p,3p$ to the first
terms, and with $q=1+p$ to the remaining terms, gives the errors
$O(E(t)/t)$ and $O(E(t))$ in velocity and position.
At $p=1/2$, gravity and the second pressure term sum to
$-(D^{\rm g}-P_{\infty,2})t^{-2}$. Formula
\eqref{e:acceleration-primitives} with $q=1$ gives the logarithmic
correction; $q=p=1/2$ gives $-4P_\infty\sqrt t$.
The remaining acceleration is $O_{\mathcal B}(t^{-5/2}\log t)$, so
\eqref{e:time-tail-integrals} with $q=3/2$, $m=1$ gives the
stated remainders. Every shift is the limit of its corrected
radius in $\mathcal B$ and is therefore unique.
\end{proof}

\begin{proposition}
\label{p:pressure-tail}
For $1<p<2$, in the order-$N$ class the shift $B$ of
\eqref{e:C0-tail-position} also satisfies
\begin{align}
 \mathsf R_t&=U+D^{\rm g}/t-P_\infty t^{-p}/p
             +O_{\AA^{s_*}}(t^{-2}\log t+t^{-3p/2}),
 \label{e:pressure-tail-velocity}\\
 \mathsf R&=tU+D^{\rm g}\log t+B
       +\frac{P_\infty}{p(p-1)}t^{1-p}
             +O_{\AA^{s_*}}(t^{-1}\log t+t^{1-3p/2}).
 \label{e:pressure-tail-position}
\end{align}
The position remainder is $o(t^{1-p})$. At $p=2$ the same formulas
hold with errors $O_{\AA^4}(t^{-2}\log t)$ and
$O_{\AA^4}(t^{-1}\log t)$; the next proposition gives the coefficients at the next order.
\end{proposition}
\begin{proof}
Set $Y=\mathsf R-tU-D^{\rm g}\log t-K_p(t;P_\infty)$.
By \eqref{e:gravity-asymptotic} and \eqref{e:pressure-leading},
\[
 \|Y''(t)\|_{\AA^{s_*}}
 \le C\begin{cases}
 t^{-3}\log t+t^{-1-3p/2},&1<p<2,\\
 t^{-3}\log t,&p=2.
 \end{cases}
\]
Apply Lemma~\ref{l:first-moment-tail} and
\eqref{e:time-tail-integrals} with $(q,m)=(2,1)$ and,
for $p<2$, $(q,m)=(3p/2,0)$. Both values of $q$ exceed one,
so the velocity and position tails have the asserted orders.
Since $K_p(t;P_\infty)\to0$ for $p>1$, the limit of $Y$
is the shift $B$ already obtained in \eqref{e:C0-tail-position}.
For $1<p<2$, the position error divided by $t^{1-p}$ is
$O(t^{p-2}\log t+t^{-p/2})$, which tends to zero.
\end{proof}

\begin{proposition}
\label{p:endpoint-next-order}\label{p:p-gt-two-next-order}
For $p\ge2$, let $D=D^{\rm g}$ and let $B$ be the shift above.
Set $\Pi=P_\infty$ at $p=2$ and $\Pi=0$ at $p>2$. In
$\mathcal B=\AA^4$ for $p=2$ and $\mathcal B=C^0_z$ for $p>2$,
\begin{align}
 \mathsf R_t&=U+\frac Dt
 -\frac{\frac DU[D(\log t+\frac12)+B]+\Pi/2}{t^2}
                   +O_{\mathcal B}(\delta_v),
 \label{e:endpoint-next-velocity}\\
 \mathsf R&=tU+D\log t+B
 +\frac{\frac DU[D(\log t+\frac32)+B]+\Pi/2}{t}
                   +O_{\mathcal B}(\delta_x),
 \label{e:endpoint-next-position}\end{align}
where $(\delta_v,\delta_x)=(t^{-3}\log^2t,t^{-2}\log^2t)$ at
$p=2$, and $(t^{-3}\log^2t+t^{-p},t^{-2}\log^2t+t^{1-p})$ at
$p>2$. These errors are $o(t^{-2})$ and $o(t^{-1})$.
Under Proposition~\ref{p:C1-force-extension}, the $2<p\le3$
formulas hold in $C^1_z$, hence in $\XX_1$ after multiplication by $a$.
\end{proposition}
\begin{proof}
In either algebra, the first trajectory estimate gives
\[
 q=\mathsf R/(tU)-1=(D\log t+B)/(tU)+O(t^{-2}\log t).
\]
Substituting
$(1+q)^{-2}=1-2q+q^2(3+2q)/(1+q)^2$ in the gravitational
force and using \eqref{e:pressure-leading-X0-all} for the
pressure (or \eqref{e:pressure-leading} when $p=2$), we obtain
\begin{equation}\label{e:endpoint-next-acceleration}
 \mathsf R_{tt}=-Dt^{-2}
    +\left[\frac{2D}{U}(D\log t+B)+\Pi\right]t^{-3}+E(t),
\end{equation}
with $E=O(t^{-4}\log^2t)$ for $p=2$ and
$E=O(t^{-4}\log^2t+t^{-1-p})$ for $p>2$.
Apply \eqref{e:corrected-trajectory-integrals} to
$Y=\mathsf R-tU-D\log t$. The scalar formulas at $q=2$ give
$\int_t^\infty s^{-3}\log s\dd s
 =\tfrac12t^{-2}(\log t+\tfrac12)$ and
$\int_t^\infty(s-t)s^{-3}\log s\dd s
 =\tfrac12t^{-1}(\log t+\tfrac32)$.
Substitution gives the stated coefficients and remainder estimates.
Under Proposition~\ref{p:C1-force-extension}, the same calculation
holds in $C^1_z$.
\end{proof}

\subsection{Differentiable forces and trajectories}
\label{s:C1-force-extension}
\begin{proposition}\label{p:C1-force-extension}
Let $5/3<\gamma\le2$, so $1\le\alpha<3/2$ and $2<p\le3$,
and choose $r$ as in \eqref{e:C1-extension-order}. Set
\[
 \|S\|_{\mathfrak Z^{(1)}_r}
  =\|S\|_{\HD^r}+\|S(|x|^2)\|_{H^6_x(B_{1/2})}.
\]
On bounded subsets with common positive lower bounds for
$\eta=\RR S$ and $f=S-2\eta$, the pressure and gravitational
quotients belong to $C^1_z$. Uniformly for $0\le k,\widetilde k\le k_0$,
\begin{equation}\label{e:C1-force-Lipschitz}
 \begin{split}
 &\|\FF(k;\eta)-\FF(\widetilde k;\widetilde\eta)\|_{C^1_z}
 +\|\mu(\eta^{-2}-\widetilde\eta^{-2})\|_{C^1_z}\\
 &\hspace{12mm}\le C\bigl(|k-\widetilde k|
              +\|S-\widetilde S\|_{\mathfrak Z^{(1)}_r}\bigr).
 \end{split}
\end{equation}
For smooth prescribed data, choose the sufficient threshold
at global order $r$ and interior order $6$. Then the trajectory
expansions in Propositions~\ref{p:p-gt-two-asymptotics}
and~\ref{p:p-gt-two-next-order} hold in $\XX_1$, and the
corresponding quotient expansions hold in $C^1_z$.
The position shift and all displayed force and trajectory coefficients
are continuous in these norms on the associated open neighborhood
with initial-data topology
\begin{equation}\label{e:C1-extension-topology}
 (\HD^{r+1}\cap H^7_x(B_{3/4}))
       \times(\HD^r\cap H^6_x(B_{3/4})).
\end{equation}
The same conclusions hold for the fixed strictly expanding velocity
profiles of Theorem~\ref{t:velocity-shape}, at these same orders.
The density estimate \eqref{e:C1-factored-density} and its asymptotic
continuity require only the weaker center hypotheses of
Corollary~\ref{c:factored-density-C1}.
The large-time constants may depend on the fixed expansion rate $H$.
\end{proposition}
\begin{proof}
\proofstep{The force estimates}
Put $q=r-2>\alpha+2$ and $T_p=c\J S+\NN$.
The pressure-divergence calculation in Lemma~\ref{l:strong-force}
uses only the real-order bounds
$\J:\HD^r\to\HD^q$ and
$\Gamma:\HD^{q+1}\times\HD^{q+1}\to\HD^q$,
the center identity \eqref{e:center-split}, and smooth
composition. It therefore gives
\[
 \|T_p\|_{\HD^q}\le C,\qquad
 \|T_p-\widetilde T_p\|_{\HD^q}
 \le C(|k-\widetilde k|+\|S-\widetilde S\|_{\HD^r}).
\]
Near the center, \eqref{e:cartesian-operators} and
\eqref{e:ball-R} give
\[
 \|\J S\|_{H^4_x}\le C\|S\|_{H^6_x},\qquad
 \|\nabla u\cdot\nabla v\|_{H^4_x}
 \le C\|u\|_{H^5_x}\|v\|_{H^5_x},\qquad u,v\in\{S,\RR S\}.
\]
The $H^4_x$ algebra and composition estimates yield the same
bounds for $T_p$ in $H^4_x(B_{1/2})$, with the right side
using $\|S-\widetilde S\|_{H^6_x}$.
Local smooth approximation gives \eqref{e:transformed-force}
in distributions on $(0,1)$. Lemma~\ref{l:force-map} makes
$\FF$ continuous, and Lemma~\ref{l:R} gives
$\FF-\RR T_p\in L^2_z(\omega\dd z)$.
The divergence identity makes this difference equal to $Cz^{-3/2}$. Equation~\eqref{e:kernel-exclusion}
forces $C=0$. The quotient lift at global order $q$ and interior
order $4$ thus bounds the pressure difference in $C^1_z$.
For gravity,
\[
 \mu_z(z)=-\frac\alpha{I_\alpha}
   \int_0^1t^4(1-zt^2)^{\alpha-1}\dd t,
 \qquad \|\mu_z\|_{C^0_z}\le\frac\alpha{5I_\alpha}
\]
because $\alpha\ge1$. The $C^1_z$ product and inversion bounds
complete \eqref{e:C1-force-Lipschitz}.

\proofstep{Trajectory asymptotics}
At $(s,m)=(r,6)$ the smooth reference belongs to $\HD^{r+2}$
and to $H^8_x$ in the interior. For the free reference
\eqref{e:shape-free-reference}, both endpoints $S_0,S_v$ have
these bounds. With Cauchy data in \eqref{e:C1-extension-topology},
Propositions~\ref{p:bootstrap} and~\ref{p:center} apply for
large $H$ on a sufficiently small neighborhood of the reference
data. Reconstruction gives $\mathsf R_t\to U_\infty$ in $C^1_z$.
Both $\mathsf R/(1+t)$ and $U_\infty$ have bounded $C^1_z$ norms
and positive lower bounds. By \eqref{e:C1-force-Lipschitz},
$\mathsf P=O_{C^1_z}((1+t)^{-1-p})$ and the material equation
holds in $C^1_z$. Lemma~\ref{l:C0-trajectory-tail} now gives
the first expansion in this space. For the next order we use
\eqref{e:endpoint-next-acceleration} with $\Pi=0$.
The inverse-square expansion holds in the $C^1_z$ algebra and
has error $O_{C^1_z}(t^{-4}\log^2t+t^{-1-p})$.
Apply \eqref{e:time-tail-integrals} to this error with
$(q,m)=(3,2)$ and $(p,0)$. Since $p>2$, both first moments
are finite, giving the asserted trajectory remainders in $C^1_z$.

We prove continuity of the coefficients and the position shift in
Subsection~\ref{ss:asymptotic-maps}.
\end{proof}

\begin{proof}[Proof of Theorem~\ref{t:main-asymptotics}]
By Proposition~\ref{p:terminal-pressure-all}, multiplication by
$a$ gives the physical coefficients $\mathcal P_\infty=aP_\infty$
and $\mathcal G_\infty=aD^{\rm g}$. For $p>1$, apply
Proposition~\ref{p:scattering-general} to obtain the trajectories
and density in parts~\textup{(i)} and~\textup{(iv)}. Under the
additional hypotheses of Proposition~\ref{p:C1-force-extension}
the trajectories in part~\textup{(iv)} have the stated $\XX_1$
expansion. For $p=1$ and $0<p<1$, the order-$N$ estimates in
Theorem~\ref{t:other-asymptotics} give parts~\textup{(ii)--(iii)}.
\end{proof}

\subsection{The Chandrasekhar equation of state}\label{s:white-dwarf}
The exact zero-temperature law in \eqref{e:examples} is
\begin{equation}\label{e:Ch-pressure}
 P_{\mathrm{Ch}}(\rho)=\tfrac12
 [q(2q^2-3)\sqrt{1+q^2}+3\operatorname{arsinh}q],\qquad q=\rho^{1/3}.
\end{equation}
Direct differentiation and integration give
\begin{align}
 P'_{\mathrm{Ch}}(\rho)
 &=\rho^{2/3}A_{\mathrm{Ch}}(\rho^{2/3}),\qquad
 A_{\mathrm{Ch}}(w)=\frac4{3\sqrt{1+w}},
 \label{e:Ch-derivative}\\
 h_{\mathrm{Ch}}(\rho)&=4(\sqrt{1+\rho^{2/3}}-1),\qquad
 \rho(h)=(h/2+h^2/16)^{3/2}.
 \label{e:Ch-enthalpy}
\end{align}
The enthalpy is smooth and vanishes simply at vacuum if and only if
$\rho^{2/3}$ has these properties.
For every integer $j\ge0$,
$A_{\mathrm{Ch}}^{(j)}(w)=\frac43(-1)^j(1/2)_j(1+w)^{-j-1/2}$;
on every compact interval of $\rho^{2/3}$, $A_{\mathrm{Ch}}$
has a positive minimum and bounded derivatives of every fixed order.

\begin{corollary}\label{c:white-dwarf}\label{c:Ch-first-impulse}
Let $\rho_*$ be any prescribed radial density of positive finite mass
whose power $\rho_*^{2/3}$ is smooth, regular at the center, positive
inside its support, and has a simple vacuum zero with negative outward
derivative. For $u_0(R)=HR$ with $H$ sufficiently large, the solution for the
exact law \eqref{e:Ch-pressure} satisfies all conclusions of
Theorem~\ref{t:physical-main} and Corollary~\ref{c:physical-weighted},
including openness in \eqref{e:Cauchy-topology}.
Here $v_\infty\in\YY_6$, $r_\infty\in\YY_4$, and
\begin{align}
 r_t&=v_\infty+Gm/(tv_\infty^2)+O_{\YY_4}(t^{-2}\log t),
 \label{e:Ch-velocity}\\
 r&=tv_\infty+(Gm/v_\infty^2)\log t+r_\infty
                         +O_{\YY_4}(t^{-1}\log t).
 \label{e:Ch-position}
\end{align}
Proposition~\ref{p:endpoint-next-order} gives the coefficients of
$t^{-2}\log t$ and $t^{-2}$ in the velocity.
For the fixed initial density let $w_0(a)=\rho_*(r_*(a))^{2/3}$.
Then, as $H\to\infty$,
\begin{align}
 v_\infty&=Hr_*+H^{-1}\mathcal I_*^{\mathrm{Ch}}
                                  +O_{\YY_4}(H^{-3}),
 \label{e:Ch-terminal-impulse}\\
 \mathcal I_*^{\mathrm{Ch}}
 &=-\frac{2}{\sqrt{1+w_0}+1}\frac{(w_0)_a}{r_*'}-\frac{Gm}{r_*^2}.
 \label{e:Ch-impulse-coefficient}
\end{align}
The remainder constant is independent of $H$, and every center quotient
extends continuously. The pressure contribution is outward where the
initial density decreases, with no uniform sign assumed on other shells.
\end{corollary}
\begin{proof}
The parameters are $(\beta,\alpha,p,\nu,N,s_*)=(2/3,3/2,2,1,6,4)$;
\eqref{e:Ch-enthalpy} gives $h_R=2(\rho^{2/3})_R$ at vacuum.
At $N=6$, Corollary~\ref{c:physical-weighted} gives the global
solution and Proposition~\ref{p:scattering-general} gives
\eqref{e:Ch-velocity}--\eqref{e:Ch-position} in $\YY_4$. For the impulse,
\[
 A_{\rm av}(w)=\frac43\int_0^1(1+\zeta w)^{-1/2}\dd\zeta
       =\frac8{3(\sqrt{1+w}+1)},\qquad \beta p=\frac43.
\]
Substitution in Proposition~\ref{p:large-H-impulse} proves the formula.
The center extensions follow from that proposition.
\end{proof}

For this law, $I_{3/2}=\pi/32$ and
\begin{equation}\label{e:Ch-specialization}
 \begin{gathered}
 \kappa=(8M/\pi^2)^{2/3},\qquad
 \mu(z)=\frac{32}\pi\int_0^1s^2(1-zs^2)^{3/2}\dd s,\\
 \J=4z(1-z)\pa_z^2+(6-20z)\pa_z,
 \quad\omega=z^{1/2}(1-z)^{5/2},\\
 \JJ_{3/2}=4z(1-z)\pa_z^2+14(1-2z)\pa_z,
 \quad\varpi_{3/2}=z^{5/2}(1-z)^{5/2},\\
 c=\tfrac43\eta^{-4/3}f^{-8/3}(1+\chi)^{-1/2}.
 \end{gathered}
\end{equation}
The physical-vacuum slope is
\begin{equation}\label{e:Ch-slope}
 c_{\rm pv}=4\kappa\lambda^{-3}\eta(1)^{-4/3}f(1)^{-5/3}.
\end{equation}
Here $3\alpha+2=13/2$, and the sharp regularity bounds for gravity
are $(1-z)^{3/2}\in\HD^6\setminus\HD^7$ and
$\mu'\in\HQ^6\setminus\HQ^7$. This accounts for the orders six
and four in the divergence and pressure estimates. These orders
and the decay $t^{-3}$ of the pressure force follow from the
$5/3$ vacuum exponent. The coefficient
\eqref{e:Ch-impulse-coefficient}, in contrast, involves
$\sqrt{1+w_0}$ at the initial shell density. The corollary
allows any fixed finite mass, with $H$ chosen for the prescribed
density profile.

For $P=K\rho^{3/2}$ instead, $(\alpha,p,N)=(2,3/2,8)$,
$A=3K/2$, and the divergence and quotient operators are
$4z(1-z)\pa_z^2+(6-22z)\pa_z$ and
$4z(1-z)\pa_z^2+(14-30z)\pa_z$, with weights
$z^{1/2}(1-z)^3$ and $z^{5/2}(1-z)^3$. Polynomial gravity permits
order eight, and the position remainder is $O_{\YY_6}(t^{-1/2})$.

\section{Continuous dependence and expanding velocity profiles}\label{s:stability}
We fix the physical parameters and the mass measure
$\dd m=4\pi\bar\rho(a)a^2\dd a$, and allow the initial
radius and velocity to vary. By the estimates of
Sections~\ref{s:global-construction} and~\ref{s:center-lift},
the expansion persists under small perturbations of the
initial data. Moreover, the remainders in the asymptotic
expansions can be made uniform with respect to these
perturbations. Together with continuous dependence at
finite times, this yields continuity of the asymptotic
velocity and, in the ranges where it is defined, the
position shift. We also treat more general initial
velocities of the form $Hw(a)$ with $w_a>0$, taking
$r_*(a)+Ht\,w(a)$ as the free trajectory.

\subsection{Finite-time comparison and uniform tails}
\begin{lemma}\label{l:finite-time-comparison}
Let $S_1,S_2$ be solutions of \eqref{e:S-eq}, bounded in
$C_\tau\HD^{s+1}\cap C^1_\tau\HD^s$ on $[0,T]$ at an admissible
order $s$. Assume a common positive lower bound for $\eta_i,f_i$.
Then $v=S_1-S_2$ satisfies \eqref{e:finite-dependence}.
If the solutions also have common $H^{m+1}_x\times H^m_x$ bounds,
$m\ge4$, on the shrinking balls of \eqref{e:ball-path}, with a
common inward speed exceeding both acoustic speeds, they satisfy
\eqref{e:interior-finite-dependence}.
The constants depend on these bounds, $T$, and $\min_{[0,T]}\eps>0$.
Under these interior bounds with $m=4$, the finite-time position and
physical velocity maps are continuous into $\XX_1$ in the initial
topology \eqref{e:initial-topology}. At $s=N$, the weighted position
and velocity maps are continuous into $\mathbb R\times\HQ^N$ and
$\mathbb R\times\HQ^{N-1}$, respectively.
\end{lemma}
\begin{proof}
Apply Proposition~\ref{p:local} to $v=S_1-S_2$ for
\eqref{e:finite-dependence}, and Lemma~\ref{l:center-local-comparison}
on the common family of balls for \eqref{e:interior-finite-dependence}.
At $m=4$, denote by $d$ the distance between the Cauchy data in
$(\HD^s\cap H^4_x(B_{3/4}))\times(\HD^{s-1}\cap H^3_x(B_{3/4}))$.
Since each ball contains $B_{1/2}$, these estimates yield
\[
 \|v\|_{\mathfrak Z}
 +\|v_\tau\|_{\HD^{s-1}}+\|v_\tau\|_{H^3_x(B_{1/2})}
 \le C_Td.
\]
Thus $\|\RR v\|_{C^1_z}\le C_Td$ by \eqref{e:quotient-lift}.
At $s=N$, applying \eqref{e:scale-equivalence} to $v$ and
$v+v_\tau$ at orders $N$ and $N-1$, respectively, gives the
weighted position and velocity estimates.

The difference estimate for $v_\tau$ loses one derivative. For
the physical velocity it suffices to recover any orders above
$\alpha+2$ globally and $7/2$ in the interior. Take
$0<\zeta<\min\{s-\alpha-2,1/2\}$ and interpolate on $[0,T]$:
\[
 \begin{aligned}
 \|v_\tau\|_{\HD^{s-\zeta}}
 &\le\|v_\tau\|_{\HD^{s-1}}^\zeta
       \|v_\tau\|_{\HD^s}^{1-\zeta}\le C_Td^\zeta,\\
 \|v_\tau\|_{H^{4-\zeta}_x(B_{1/2})}
 &\le C\|v_\tau\|_{H^3_x(B_{1/2})}^\zeta
       \|v_\tau\|_{H^4_x(B_{1/2})}^{1-\zeta}\le C_Td^\zeta.
 \end{aligned}
\]
Thus $v_\tau$ is $O(d^\zeta)$ in $C^0_z$ globally and in
$C^2_x$ on $B_{1/2}$. The reconstruction used in
\eqref{e:quotient-lift} gives $\|\RR v_\tau\|_{C^1_z}\le C_Td^\zeta$.
Together with the bound for $\RR v$, this proves continuity of
$r_t=Va\RR(S+S_\tau)$ in $\XX_1$.
\end{proof}

\begin{lemma}
\label{l:uniform-tail-continuity}
Let $\mathcal D$ be a metric space of data and $\mathcal B$ a
Banach space. Suppose $F_T:\mathcal D\to\mathcal B$ is continuous
for each finite $T$, and, locally uniformly in $d\in\mathcal D$,
\[
 \|F_T(d)-F_\infty(d)\|_{\mathcal B}\le\omega(T),
 \qquad \omega(T)\longrightarrow0.
\]
Then $F_\infty:\mathcal D\to\mathcal B$ is continuous.
\end{lemma}
\begin{proof}
For $d,d_0$ in one such neighborhood,
\[
 \|F_\infty(d)-F_\infty(d_0)\|_{\mathcal B}
 \le2\omega(T)+\|F_T(d)-F_T(d_0)\|_{\mathcal B}.
\]
Take the upper limit as $d\to d_0$ at fixed $T$. Continuity
of $F_T$ bounds it by $2\omega(T)$, which tends to zero.
\end{proof}

\begin{lemma}\label{l:expansion-local-uniformity}
Fix $\alpha$, finitely many admissible divergence orders $s$, and
finitely many interior orders $m\ge4$. Suppose the reference endpoints
in \eqref{e:free-reference} have common bounds in $\HD^{s+2}$ and
$H^{m+2}_x(B_{3/4})$, and their reconstructed factors have a common
positive lower bound. Assume common bounds for $\theta$ and the
constitutive derivatives used at these orders, on a compact interval
containing the density arguments, with a common positive lower bound
for $A$. Then the constants and smallness thresholds in
Propositions~\ref{p:bootstrap} and~\ref{p:center} can be chosen
uniformly, subject to $\sigma\le1$ and a common strict margin in
the acoustic-travel condition \eqref{e:ball-path}.
\end{lemma}
\begin{proof}
The reference factors $(\eta_*,f_*)$ vary in a fixed compact
subset of $(0,\infty)^2$. On a sufficiently small neighborhood
of this set all composition estimates are uniform. The two extra
derivatives of the reference bound $\J S_*$ at the energy order,
and Lemma~\ref{l:gravity} bounds the gravitational coefficients.
Consequently the linear terms in the global and interior energy
inequalities have time integral bounded by
\[
 C\int_0^\infty
 (e^{-p\tau}+e^{-\tau}+\sigma e^{-p\tau/2})\dd\tau
 =C(1+p^{-1}+2\sigma/p).
\]
Fix $K$ from Lemma~\ref{l:scalar-closure} with these bounds.
For $C_AQ_pK(\delta+d)\le1/4$, the displacement at either order
is bounded by
\[
 d+K(\delta+d)\int_0^\infty h_p(q)\dd q
 \le (1+KJ_p)(\delta+d).
\]
After reconstruction, the changes in $\eta,f$ are at most
$C(1+KJ_p)(\delta+d)$. Choosing $\delta+d$ sufficiently small
keeps both factors in the prescribed neighborhood and improves
both displacement bounds. The resulting upper bound for $c$
bounds the acoustic speed uniformly. Since $5/8\le b\le3/4$,
the Sobolev constants on the moving balls are uniform as well.
\end{proof}

\subsection{Open expanding classes and asymptotic maps}\label{ss:asymptotic-maps}
Fix $\gamma>1$ and the smooth stationary reference $S_*$ associated
with the prescribed density in \eqref{e:physical-data}. For the
basic physical class take $s=2\alpha+2$; when $1<\gamma\le5/3$,
take $s=N$ for the stronger weighted class. Define
\begin{equation}\label{e:initial-topology}
 \begin{split}
 d_{\rm in}={}&\|S(0)-S_*\|_{\HD^{s+1}}+\|S_\tau(0)\|_{\HD^s}\\
 &+\|(S(0)-S_*)(|x|^2)\|_{H^5_x(B_{3/4})}
       +\|S_\tau(0,|x|^2)\|_{H^4_x(B_{3/4})}.
 \end{split}
\end{equation}
The physical radius and velocity are $La\RR S(0)$ and
$Va\RR(S(0)+S_\tau(0))$. For $\alpha\ge3/2$,
\eqref{e:Cauchy-topology} controls the displayed interior norms
by \eqref{e:interior-graph-restriction}.

\begin{proposition}\label{p:openness}
For the datum \eqref{e:physical-data} and sufficiently large $H$,
there is an open fixed-mass neighborhood in
\eqref{e:initial-topology} of global expanding physical-vacuum
solutions with $r/a,r_a,r_t/a,r_{ta}>0$. Uniformly
on a sufficiently small such neighborhood,
\begin{equation}\label{e:open-tail}
 \begin{aligned}
 \|S-S_*\|_{\mathfrak Z}&\le C(\delta+d_{\rm in}),\\
 \|S_\tau\|_{\mathfrak Z}+\|S-S_\infty\|_{\mathfrak Z}
   &\le C(\delta+d_{\rm in})h_p(\tau).
 \end{aligned}
\end{equation}
In the stronger range $\alpha\ge3/2$, the analogous openness
and estimates for $\eta-\eta_*$,
$\eta_\tau$, and $\eta-\eta_\infty$ hold in $\AA^N$ with
topology \eqref{e:Cauchy-topology}. In particular,
\eqref{ag:e:ballistic-main} persists for perturbations of size
$O(H^{-2})$; for general small perturbations its right side
is $C(H^{-2}+d_{\rm in})$.
\end{proposition}
\begin{proof}
For $W=S-S_*$, the global and interior energy equivalences give
\[
 \|W(0)\|_{\HD^s}+F(0)
 +\|W(0)\|_{H^4_x(B_{3/4})}+F_4(0)
 \le C(1+\sigma)d_{\rm in}.
\]
The fixed reference belongs to $\HD^{s+2}$ and
$H^6_x(B_{3/4})$. By Lemma~\ref{l:expansion-local-uniformity},
choose $H$ so that $\sigma\le1$, $2K\sigma/p<1/8$, and $\delta$
is below half the common smallness threshold. Then restrict the
initial-data neighborhood so that $\delta+Cd_{\rm in}$ is below
that threshold. Propositions~\ref{p:bootstrap} and~\ref{p:center},
with $m=4$, give global existence and \eqref{e:open-tail}.
Reconstruction yields
\[
 \begin{split}
 &\|\eta-\eta_*\|_{C^0_z}+\|f-f_*\|_{C^0_z}
       +\|\eta_\tau\|_{C^0_z}+\|f_\tau\|_{C^0_z}\\
 &\qquad\le C(\delta+d_{\rm in})
 <\tfrac12\min\{\min\eta_*,\min f_*\},
 \end{split}
\]
after increasing $H$ and decreasing the neighborhood if necessary.
Thus $\eta,f,\eta+\eta_\tau,f+f_\tau$ remain positive.
The mass identity \eqref{e:mass-identity} fixes the mass, and
\eqref{e:vacuum-slope-general} gives the physical-vacuum condition.

For $\alpha\ge3/2$, take $s=N$ and use
\eqref{e:scale-equivalence} and \eqref{e:interior-graph-restriction}.
The initial norms in Theorems~\ref{t:quantitative}
and~\ref{t:frozen-profile} are continuous in
\eqref{e:Cauchy-topology}, as are the geometric minima, since
\[
 |\min\eta_0-\min\widetilde\eta_0|
 +|\min f_0-\min\widetilde f_0|
 \le C\|S_0-\widetilde S_0\|_{\HD^N}.
\]
Their strict initial inequalities therefore define open sets.
Finally, \eqref{e:normalization} and \eqref{e:normalized-geometry}
turn \eqref{e:open-tail} into the bound
$C(\delta+d_{\rm in})\le C(H^{-2}+d_{\rm in})$
in \eqref{ag:e:ballistic-main}.
\end{proof}

The same smallness conditions can be checked at a later time
$t_*$. Put $\tau_*=\log((L+Vt_*)/L)$ and write the translated
parameters as
\begin{equation}\label{e:restart-parameters}
 \begin{gathered}
 L_*=L+Vt_*,\quad \sigma_* =\sigma e^{-p\tau_*/2},\quad
 (g_0)_*=g_0e^{-\tau_*},\quad\theta_*=\theta e^{-p\tau_*},\\
 \widetilde\tau=\log\frac{L_*+V(t-t_*)}{L_*}=\tau-\tau_*.
 \end{gathered}
\end{equation}
Substitution in \eqref{e:S-eq} gives the same normalized equation
with these parameters and Cauchy data $(S,S_\tau)(\tau_*)$.
For the exact data \eqref{e:data}, \eqref{e:F-decay}--\eqref{e:high-growth}
imply
\begin{equation}\label{e:restart-small-new}
 \begin{split}
 &\|S_\tau(\tau_*)\|_{\HD^s}
   +\sigma_*\|S(\tau_*)\|_{\HD^{s+1}}+\sigma_*^2+(g_0)_*\\
 &\qquad\le C\delta h_p(\tau_*)
       +\sigma e^{-p\tau_*/2}\|S_*\|_{\HD^{s+1}}\longrightarrow0.
 \end{split}
\end{equation}
In addition, $\sup_{\tau_*}\|S(\tau_*)\|_{\HD^s}<\infty$ and
$\inf_{\tau_*,z}\min(\eta,f)>0$ by \eqref{e:lift-close}
and the geometric bounds.

For $\alpha\ge3/2$, Theorems
\ref{t:quantitative} and~\ref{t:frozen-profile} give, respectively,
\[
 \begin{aligned}
 &|\eta_\tau(\tau_*,0)|+\|Q_\tau(\tau_*)\|_{\HQ^N}
   +\sigma_*\|Q(\tau_*)\|_{\HQ^{N+1}}+\sigma_*^2+(g_0)_*\\
 &\qquad\le\begin{cases}
 C\delta_{\rm in}h_p(\tau_*),&\text{under Theorem~\ref{t:quantitative}},\\
 C\delta_*^{\rm in}h_p(\tau_*)
        +\sigma_*\|Q_*\|_{\HQ^{N+1}},
        &\text{under Theorem~\ref{t:frozen-profile}}.
 \end{cases}
 \end{aligned}
\]
For large $\tau_*$, the right side is arbitrarily small. The
order-$N$ position norm stays bounded, and $\eta,f$ retain their
positive lower bounds. These are the hypotheses of
Theorem~\ref{t:quantitative} for the translated data.
The total inward displacement of the center ball after $\tau_*$
is $b(\tau_*)-b(\infty)$, so it still contains $B_{1/2}$.
At every finite $\tau_*$, local existence for these data follows
from Proposition~\ref{p:local}.

\begin{proposition}\label{p:terminal-continuity}
Fix the physical parameters. On the open set of
Proposition~\ref{p:openness}, the asymptotic velocity is continuous
into $\XX_1$; for $p>1$ the position shift is continuous into
$\XX_0$. On the sets defined by the strict smallness conditions of
Theorem~\ref{t:quantitative} or~\ref{t:frozen-profile}, the
asymptotic velocity is continuous into $\YY_N$, and the position shifts for
$1\le p\le2$ and the two-correction shifts for $2/3<p<1$
are continuous into $\YY_{N-2}$. The pressure and gravitational
coefficients are continuous in their stated norms, including
the coefficients for $0<p<1$ and the next-order coefficients
at $p=2$ and $p>2$.
\end{proposition}
\begin{proof}
Work on a bounded neighborhood where the smallness inequalities
are strict and the geometric lower bounds are uniform. For fixed
$T$, Lemma~\ref{l:finite-time-comparison} gives continuity of
$S(T)$ in the data. The convergence $S(T)\to S_\infty$ is
uniform there by Lemma~\ref{l:expansion-local-uniformity} and
\eqref{e:open-tail} in $\mathfrak Z$, or by
\eqref{e:normalized-tail} and \eqref{e:relative-velocity} at
order $N$. Lemma~\ref{l:uniform-tail-continuity} therefore gives
continuity of $v_\infty=Va\RR S_\infty$ in $\XX_1$ or $\YY_N$,
respectively. Evaluation at $k=0$ in Lemmas~\ref{l:force-map}
and~\ref{l:strong-force} then gives continuity of the pressure
and gravitational coefficients.

The shift is the limit of the corrected position. For $T\ge2$ set
\[
 F_T=\mathsf R(T)-TU-D^{\rm g}\log T
 -\begin{cases}
 0,&p>1,\\
 K_p(T;P_\infty),&2/3<p\le1 .
 \end{cases}
\]
Each $F_T$ is continuous by the finite-time comparison and the
continuity of its coefficients. Write $F_\infty$ for the quotient
shift and take $\mathcal B=C^0_z$ in the basic class or
$\mathcal B=\AA^{N-2}$ in the order-$N$ class.
Lemma~\ref{l:C0-trajectory-tail}, Proposition~\ref{p:scattering-general},
and Theorem~\ref{t:other-asymptotics} give
\[
 \|F_T-F_\infty\|_{\mathcal B}
 \le C\begin{cases}
 T^{1-p}+T^{-1}\log T,&p>1,\\
 T^{-1/2},&p=1,\\
 T^{1-3p/2}+T^{-p},&2/3<p<1.
 \end{cases}
\]
Since each right side tends to zero uniformly on the neighborhood,
$F_\infty$ is continuous by Lemma~\ref{l:uniform-tail-continuity}.
Multiplication by $a$ gives the physical shift. For $p\ge2$ the
next coefficients in \eqref{e:endpoint-next-velocity} and
\eqref{e:endpoint-next-position} are sums of products of $U^{-1}$,
$D^{\rm g}$, $B$, and $\Pi$.
Their continuity follows from the positive lower bound for $U$ and
the algebra estimates in $C^0_z$ or $\AA^{s_*}$.
\end{proof}

\begin{proposition}
\label{p:enhanced-terminal-continuity}
Fix the physical parameters and reference profiles in
Lemma~\ref{l:higher-global-class}. Take $J=N+2$ for the first
pressure correction or $J=N+4$ for the second, in the respective
ranges of Proposition~\ref{p:sharp-pressure}. Wherever the
smallness and positivity inequalities are strict, the map from
Cauchy data in $\HD^{J+1}\times\HD^J$ to $v_\infty\in\YY_J$ is
continuous. The corresponding pressure coefficients and position
shifts, when multiplied by $a$, depend continuously on the data
in $\YY_{s_*}$. This holds also for the prescribed velocity
profiles of Corollary~\ref{c:velocity-shape-orders}.
\end{proposition}
\begin{proof}
By Lemmas~\ref{l:finite-time-comparison} and~\ref{l:expansion-local-uniformity},
the convergence of the continuous maps $S(T)$ in
\eqref{e:higher-global-tail} and \eqref{e:shape-order-tail} is
locally uniform in $\HD^J$. Thus $S_\infty$ depends continuously
on the data in $\HD^J$, and $U=V\RR S_\infty$ does so in $\AA^J$.

By Lemma~\ref{l:strong-force} the map $U\mapsto
P_\infty=\kappa\FF(0;U)$ is continuous from $\AA^J$ to $\AA^{J-2}$.
At $J=N+4$ the same is true for $Z_1=-P_\infty/[p(1-p)]$,
with values in $\AA^{N+2}$.
Both $D_\phi\FF(0;U)[Z_1]$ and $\partial_k\FF(0;U)$ are continuous
in $\AA^{s_*}$ by the $C^2$ force estimate at order $N$.
Formula~\eqref{e:second-pressure-coefficients} therefore gives
continuity of $P_{\infty,2}$ in that space. Inversion in the quotient algebra
gives continuity of $D^{\rm g}=\mathsf g/U^2$.
For each asserted shift, the continuous finite-time map
\[
 \mathsf R(T)-TU-D^{\rm g}\log T
       -\sum_{j=1}^nK_{jp}(T;P_{\infty,j})
\]
converges to $B_n$ in $\AA^{s_*}$ with locally uniform error
$O(E(T))$ by \eqref{e:critical-position}. Since $E(T)\to0$
in the stated ranges, Lemma~\ref{l:uniform-tail-continuity}
gives continuity of $B_n$. Multiplication by $a$ gives the
asserted physical topologies.
\end{proof}

\begin{proof}[Continuity in Proposition~\ref{p:C1-force-extension}]
Apply Lemmas~\ref{l:finite-time-comparison}
and~\ref{l:expansion-local-uniformity} at $(s,m)=(r,6)$.
They give locally uniform tails and continuity of $S(T)$ in
$\mathfrak Z^{(1)}_r$ for data in \eqref{e:C1-extension-topology}.
Lemma~\ref{l:uniform-tail-continuity} therefore gives continuity
of $S_\infty$ in this space, hence of $U_\infty$ and the force
coefficients in $C^1_z$ by \eqref{e:quotient-lift} and
\eqref{e:C1-force-Lipschitz}. Apply the same lemma in $C^1_z$ to
$\mathsf R(T)-TU_\infty-(\mathsf g/U_\infty^2)\log T$,
using its locally uniform error $O(T^{1-p}+T^{-1}\log T)$.
This proves continuity of the shift and, by multiplication and
inversion on the fixed positive range, of the remaining coefficients.
\end{proof}

\subsection{A fixed strictly expanding velocity profile}\label{s:velocity-shape}\label{s:extensions}
If the initial velocity is $Hw(a)$, the normalized free motion
interpolates between the initial radius profile and the velocity
profile. The positivity of $w/a$ and $w_a$ keeps both geometric
factors positive throughout this interpolation.

\begin{theorem}\label{t:velocity-shape}
Fix a density satisfying Theorem~\ref{t:physical-main}, its mass
relabeling $r_*$, and a smooth function $\omega$ on $[0,1]$ such that
\[
 w(a)=a\omega(a^2),\qquad
 \min\omega>0,\qquad \min(\omega+2z\omega_z)>0.
\]
For all sufficiently large $H$, the initial velocity
$u_0(r_*(a))=Hw(a)$ generates a unique global solution in the same
class as Theorem~\ref{t:physical-main}, with physical vacuum and
positive lower bounds for all four quantities in
\eqref{e:physical-geometry-main}.
For $r^{\rm f}(t,a)=r_*(a)+Ht\,w(a)$,
\begin{equation}\label{e:shape-free-close}
 \sup_{t\ge0}\left(
 \left\|\frac{r-r^{\rm f}}{1+Ht}\right\|_{\XX_1}
 +\left\|\frac{r_t}{H}-w\right\|_{\XX_1}\right)\le CH^{-2}.
\end{equation}
Both $r_t$ and $r/t$ converge in $\XX_1$ to a profile
$v_\infty$ satisfying $v_\infty/a>0$ and $(v_\infty)_a>0$.
The constants and the threshold for $H$ depend on $r_*,w$.
The expansion and convergence persist in a fixed-mass neighborhood
of the data in \eqref{e:shape-data-topology}. There the right side
of \eqref{e:shape-free-close} becomes $C(H^{-2}+d_w)$, hence
remains $O(H^{-2})$ for perturbations of size $O(H^{-2})$.

When comparing values of $H$ for different profiles we normalize
$w(1)=R_*$ by rescaling $w$ and $H$ inversely. In this normalization
$HR_*$ is the initial boundary speed.
\end{theorem}
\begin{proof}
\proofstep{The free reference and energy estimates}
Fix the two profiles and take $V=HL$, so that
$\tau=\log(1+Ht)$. The normalized free motion is given by
$\eta_0=r_*/(La)$, $\eta_v=w/(La)$ and
\begin{equation}\label{e:shape-free-reference}
 \eta^{\rm f}=e^{-\tau}\eta_0+(1-e^{-\tau})\eta_v,
 \quad S^{\rm f}=(3+2z\partial_z)\eta^{\rm f},
 \quad S_i=(3+2z\partial_z)\eta_i\quad(i=0,v).
\end{equation}
For $f_i=\eta_i+2z(\eta_i)_z$, the hypotheses give
\[
 \begin{aligned}
 f^{\rm f}&=e^{-\tau}f_0+(1-e^{-\tau})f_v,\\
 \min\{\eta^{\rm f},f^{\rm f}\}
 &\ge\min\{\min\eta_0,\min\eta_v,\min f_0,\min f_v\}>0.
 \end{aligned}
\]
Since $S^{\rm f}_{\tau\tau}+S^{\rm f}_\tau=0$ and
$S^{\rm f}_\tau=e^{-\tau}(S_v-S_0)$, subtracting the free
motion from \eqref{e:S-eq} gives, for $W=S-S^{\rm f}$,
\begin{equation}\label{e:shape-perturbation-equation}
 W_{\tau\tau}+W_\tau-\eps c\J W
 =\eps\{c\J S^{\rm f}+\NN(k,S)\}
             -g_0e^{-\tau}\GG(S),
\end{equation}
with zero Cauchy data. This is the equation of
Proposition~\ref{p:energy-global} with $S_-=S_0$, $S_+=S_v$,
and $\iota_*=1$ in \eqref{e:free-reference}. Since $S_0,S_v$
belong to $\HD^{s+2}$, the term $c\J S^{\rm f}$ is bounded in
$\HD^s$, and the energy satisfies
\begin{equation}\label{e:shape-energy}
 F'+\nu F\le
 C(e^{-p\tau}+e^{-\tau}+\sigma e^{-p\tau/2})F
 +CF^2+C(\sigma^2e^{-p\tau}+g_0e^{-\tau}).
\end{equation}
Take $s=2\alpha+2$ and $m=4$. The radial extensions of $S_0,S_v$
belong to $H^6_x(B_{3/4})$, and $F(0)=F_4(0)=0$. As $H$ grows,
$\delta=\sigma^2+g_0$ tends to zero and the acoustic travel
bound $2K\sigma/p<1/8$ in \eqref{e:ball-path} holds. Choose $H$
so that $\delta$ also meets the smallness conditions of
Propositions~\ref{p:bootstrap} and~\ref{p:center}.
Applying these propositions gives a global solution and
$W_\infty\in\mathfrak Z$ such that
\begin{equation}\label{e:shape-W-tail}
 \sup_\tau\|W\|_{\mathfrak Z}\le C\delta,
 \qquad \|W_\tau\|_{\mathfrak Z}
       +\|W-W_\infty\|_{\mathfrak Z}\le C\delta h_p(\tau).
\end{equation}
For perturbed data keep $S^{\rm f}$ fixed and set
\begin{equation}\label{e:shape-data-topology}
 \begin{split}
 d_w={}&\|S(0)-S_0\|_{\HD^{s+1}}
       +\|S_\tau(0)-(S_v-S_0)\|_{\HD^s}\\
 &+\|S(0)-S_0\|_{H^5_x(B_{3/4})}
       +\|S_\tau(0)-(S_v-S_0)\|_{H^4_x(B_{3/4})}.
 \end{split}
\end{equation}
The energy equivalences give
$F(0)+F_4(0)\le C(1+\sigma)d_w$, and the lower-order position
norms are bounded by $Cd_w$. If $\delta+Cd_w$ lies below the
same two thresholds, Propositions~\ref{p:bootstrap} and~\ref{p:center}
give \eqref{e:shape-W-tail} with $\delta+d_w$ in place of $\delta$.
By Lemma~\ref{l:expansion-local-uniformity}, the constants are
uniform for sufficiently large $H$ and small $d_w$, with the
profiles and derivative orders fixed.

\proofstep{Physical reconstruction}
Since $\eta^{\rm f}+\eta^{\rm f}_\tau=\eta_v$ and
$f^{\rm f}+f^{\rm f}_\tau=f_v$, reconstruction gives
\[
 \begin{aligned}
 \eta-\eta^{\rm f}&=\RR W,&
 f-f^{\rm f}&=(I-2\RR)W,\\
 \eta+\eta_\tau-\eta_v&=\RR(W+W_\tau),&
 f+f_\tau-f_v&=(I-2\RR)(W+W_\tau).
 \end{aligned}
\]
By \eqref{e:quotient-lift} and \eqref{e:shape-W-tail},
each right side is bounded in $C^0_z$ by $C(\delta+d_w)$.
Choose $H$ and then the data neighborhood so that
$C(\delta+d_w)<\frac12\min\{\min\eta_0,\min\eta_v,\min f_0,\min f_v\}$.
This gives \eqref{e:physical-geometry-main}. The identities
\[
 \frac{r-r^{\rm f}}{1+Ht}=La\RR W,\qquad
 \frac{r_t}H-w=La\RR(W+W_\tau)
\]
give \eqref{e:shape-free-close} for the exact data $d_w=0$, and
the bound $C(H^{-2}+d_w)$ for the neighborhood, since
$\delta=O(H^{-2})$.
Set $\eta_\infty=\eta_v+\RR W_\infty$ and
$v_\infty=HL\,a\eta_\infty$. For $t>0$, reconstruction gives
\[
 \begin{aligned}
 r_t-v_\infty&=HL\,a\RR(W-W_\infty+W_\tau),\\
 r/t-v_\infty&=HL\,a\RR(W-W_\infty)
                    +(L/t)a(\eta_0+\RR W).
 \end{aligned}
\]
Applying \eqref{e:quotient-lift} to \eqref{e:shape-W-tail}, we obtain
\[
 \begin{aligned}
 \|r_t-v_\infty\|_{\XX_1}&\le CHL(\delta+d_w)h_p(\tau),\\
 \|r/t-v_\infty\|_{\XX_1}&\le CHL(\delta+d_w)h_p(\tau)+CL/t.
 \end{aligned}
\]
For fixed $H$ both errors tend to zero, so $v_\infty/a$ and
$(v_\infty)_a$ inherit the positive lower bounds for the velocity.
Classical regularity and the boundary slope follow from
Subsection~\ref{s:physical-complete} and \eqref{e:vacuum-slope-general}.
Uniqueness follows from Proposition~\ref{p:local}. The mass
measure $\dd m$ is the same for every datum in the neighborhood.
Finally $W(T)$ depends continuously on the data in $\mathfrak Z$
by Lemma~\ref{l:finite-time-comparison}. Its limit in
\eqref{e:shape-W-tail} is locally uniform, so
Lemma~\ref{l:uniform-tail-continuity} proves continuity of
$W_\infty$ in $\mathfrak Z$ and of $v_\infty$ in $\XX_1$.
\end{proof}

\begin{corollary}
\label{c:velocity-shape-orders}
Let $\alpha\ge3/2$ and fix the reference
\eqref{e:shape-free-reference}. Let $J\ge6$ be an integer satisfying $J>\alpha+4$ and, for noninteger
$\alpha$, $J<3\alpha+2$. Suppose $S_0,S_v\in\HD^{J+2}$.
For Cauchy data in $\HD^{J+1}\times\HD^J$, set
$W_0=S(0)-S_0$, $W_1=S_\tau(0)-(S_v-S_0)$ and
\begin{equation}\label{e:shape-order-smallness}
 d_J=\|W_0\|_{\HD^J}+\|W_1\|_{\HD^J}
       +\sigma\|W_0\|_{\HD^{J+1}}+\delta.
\end{equation}
For sufficiently small $d_J$, with the smallness constant
depending on this fixed reference and order,
\begin{equation}\label{e:shape-order-tail}
 \begin{split}
 \sup_\tau\|W\|_{\HD^J}&\le C_Jd_J,\\
 \|W_\tau\|_{\HD^J}+\|W-W_\infty\|_{\HD^J}
     &\le C_Jd_Jh_p(\tau),\\
 \|S_\tau\|_{\HD^J}+\|S-S_\infty\|_{\HD^J}
     &\le C_Jd_Jh_p(\tau)+2e^{-\tau}\|S_v-S_0\|_{\HD^J}.
 \end{split}
\end{equation}
Normalized deformations are bounded and converge in $\AA^J$.
Consequently, choosing $J=N$, $N+2$, or $N+4$ in its admissible
range gives the corresponding weighted asymptotic conclusions
for the fixed velocity-shape family. Continuity of the asymptotic
quantities uses $\HD^{J+1}\times\HD^J$ at that order.

Proposition~\ref{p:C1-force-extension} and
Corollary~\ref{c:factored-density-C1} require their respective
global orders and interior topologies. For smooth prescribed profiles, any fixed finite collection of
these conclusions holds once $H$ exceeds the largest of the
corresponding thresholds.
\end{corollary}
\begin{proof}
At $s=J$, the energy equivalence \eqref{e:equivalence} gives
$\|W_0\|_{\HD^J}+F(0)\le C_Jd_J$.
Apply Proposition~\ref{p:bootstrap} with the fixed free reference
$S_-=S_0$, $S_+=S_v$ in $\HD^{J+2}$ and $d=C_Jd_J$.
Since $\delta\le d_J$, its smallness condition holds after
reducing $d_J$. The proposition gives global existence and the
first two lines of \eqref{e:shape-order-tail}; adding
$S^{\rm f}_\tau=e^{-\tau}(S_v-S_0)$ and
$S^{\rm f}-S_v=e^{-\tau}(S_0-S_v)$ gives the third.
Interior restriction and $J\ge6$ supply the basic center norms,
while Lemma~\ref{l:derivative-transfer} gives convergence in $\AA^J$.

The force and trajectory estimates in Section~\ref{s:forces}
apply to these bounds, with the same positive lower bounds and
loss of two derivatives; Lemma~\ref{l:higher-global-class} checks
the orders $J=N+2,N+4$. The locally uniform $h_p$ remainder and
Lemma~\ref{l:uniform-tail-continuity} give continuity of the
asymptotic quantities. For finitely many orders, take the maximum
of their thresholds.
\end{proof}

\begin{proposition}\label{p:shape-impulse}
Under Theorem~\ref{t:velocity-shape}, define
\[
 r^{\rm f}_s(a)=r_*(a)+s w(a),\qquad
 \rho^{\rm f}_s(a)=\frac{\bar\rho(a)a^2}
 {(r^{\rm f}_s(a))^2\partial_a r^{\rm f}_s(a)}.
\]
The integral in the following formula converges in $\XX_0$:
\begin{equation}\label{e:shape-impulse}
 \mathcal I_w
 =-\int_0^\infty
       \frac{\partial_a h(\rho^{\rm f}_s)}
                          {\partial_a r^{\rm f}_s}\dd s
       -\frac{Gm}{r_*w}.
\end{equation}
For the family with $r_*,w$ fixed and $H\to\infty$,
\begin{equation}\label{e:shape-impulse-expansion}
 v_\infty=Hw+H^{-1}\mathcal I_w+O_{\XX_0}(H^{-3}).
\end{equation}
For $w=r_*$, \eqref{e:shape-impulse} reduces to the explicit
formula for the averaged pressure coefficient in
Proposition~\ref{p:large-H-impulse}.
With $e_{\rm int}$ as in \eqref{e:physical-energy-general}, one has
\begin{equation}\label{e:shape-impulse-work}
 \int_0^M w\mathcal I_w\dd m
 =\int_0^M e_{\rm int}(\rho_*)\dd m
                  -\int_0^M\frac{Gm}{r_*}\dd m.
\end{equation}
\end{proposition}
\begin{proof}
Use $s=Ht$ as the time variable. The convex combination
\eqref{e:shape-free-reference} gives positive lower bounds for
the two free geometric factors, uniformly for $s\ge0$, and
\eqref{e:shape-W-tail} bounds $S-S^{\rm f}$ by $CH^{-2}$ in
$\mathfrak Z$. The parameter $k=\theta(1+s)^{-p}$ is common to
both motions. By Lemma~\ref{l:force-map} and \eqref{e:physical-forces},
\[
 \begin{aligned}
 \|F_p^{\rm f}\|_{\XX_0}+H^2\|F_p-F_p^{\rm f}\|_{\XX_0}
     &\le C(1+s)^{-1-p},\\
 \|F_g^{\rm f}\|_{\XX_0}+H^2\|F_g-F_g^{\rm f}\|_{\XX_0}
     &\le C(1+s)^{-2}.
 \end{aligned}
\]
In $v_\infty-Hw=\int_0^\infty(F_p+F_g)\dd t$, replace the two
forces by their values on $r_s^{\rm f}$. Since $\dd t=H^{-1}\dd s$,
the resulting error in $\XX_0$ is at most
\[
 CH^{-3}\int_0^\infty\bigl((1+s)^{-1-p}+(1+s)^{-2}\bigr)\dd s
 =CH^{-3}(p^{-1}+1).
\]
The pressure integral is that in \eqref{e:shape-impulse}, while
$\int_0^\infty(r_*+sw)^{-2}\dd s=(r_*w)^{-1}$ for $a>0$.
The gravitational quotient $Gm/(ar_*w)$ extends continuously
through the center because $m/a^3$, $r_*/a$, and $w/a$ do,
with the latter two positive. This proves
\eqref{e:shape-impulse-expansion}.

For \eqref{e:shape-impulse-work}, let $U^{\rm f}(s)$ and
$W^{\rm f}(s)$ be the internal and gravitational energies of the
free path. Differentiating its mass identity gives
\[
 \partial_s\rho_s^{\rm f}
 =-\rho_s^{\rm f}\left(2w/r_s^{\rm f}
                    +w_a/(r_s^{\rm f})_a\right).
\]
Since $\dd m=4\pi\rho_s^{\rm f}(r_s^{\rm f})^2
(r_s^{\rm f})_a\dd a$, pressure integration by parts yields
\[
 \frac{\dd U^{\rm f}}{\dd s}
 =-4\pi\int_0^1P(\rho_s^{\rm f})
                        \partial_a[(r_s^{\rm f})^2w]\dd a
 =-\int_0^M wF_p^{\rm f}\dd m,
 \qquad
 \frac{\dd W^{\rm f}}{\dd s}
 =-\int_0^M wF_g^{\rm f}\dd m.
\]
The pressure boundary term vanishes at vacuum because $P(0)=0$,
and at the center because $(r_s^{\rm f})^2w=O(a^3)$.
The free geometry and the pressure law give
$U^{\rm f}(s)=O((1+s)^{-p})$ and $W^{\rm f}(s)=O((1+s)^{-1})$.
Integrating to infinity therefore proves \eqref{e:shape-impulse-work};
the bound
\[
 \int_0^\infty\int_0^M
       |w|(|F_p^{\rm f}|+|F_g^{\rm f}|)\dd m\dd s
 \le CM\|w\|_{L^\infty_a}
       \int_0^\infty\{(1+s)^{-1-p}+(1+s)^{-2}\}\dd s<\infty
\]
justifies the interchange of integrals.
\end{proof}

\subsection{Small density and local pressure laws}
\label{s:small-density-local-EOS}
\begin{corollary}\label{c:small-density}
Fix a smooth admissible density $\widehat\rho$ of prescribed support
radius, a pressure law satisfying \eqref{e:EOS}, and $G>0$. Put
\[
 \rho_{*,\epsilon}=\epsilon^\alpha\widehat\rho,
 \qquad u_0(R)=R,
 \qquad 0<\epsilon\le1.
\]
For sufficiently small $\epsilon$ these data generate global
classical physical-vacuum solutions with all geometric and
asymptotic-velocity conclusions of Theorem~\ref{t:physical-main}.
Their mass relabeling is independent of $\epsilon$,
and
\begin{equation}\label{e:small-density-error}
 \sup_{t\ge0}\left(
 \left\|\frac{r(t)}{1+t}-\widehat r_*\right\|_{\XX_1}
 +\|r_t(t)-\widehat r_*\|_{\XX_1}\right)
 \le C(\epsilon+\epsilon^\alpha).
\end{equation}
For any fixed finite set of admissible higher orders, the
corresponding stronger conclusions hold after decreasing the
allowed $\epsilon$. The constants are uniform for
$0<\epsilon\le\epsilon_0$.
\end{corollary}
\begin{proof}
Both mass and reference density scale by $\epsilon^\alpha$, so
mass relabeling gives $r_{*,\epsilon}=\widehat r_*$ and
$\mu_\epsilon=\widehat\mu$. Fix $L$ and take $H=1$, $V=L$.
Since $M_\epsilon=\epsilon^\alpha\widehat M$ and
$\kappa_\epsilon=\epsilon\widehat\kappa$,
\[
 \theta_\epsilon=\epsilon\widehat\kappa L^{-p},\qquad
 \sigma_\epsilon^2=\epsilon\widehat\kappa L^{-p-2},\qquad
 (g_0)_\epsilon=\epsilon^\alpha G\widehat M L^{-3}.
\]
The reference norms and positive margins are fixed, and
$0\le k\le\widehat\kappa L^{-p}$ keeps all constitutive arguments
in a fixed compact interval. Lemma~\ref{l:expansion-local-uniformity}
therefore gives constants independent of $\epsilon$.
Moreover,
\[
 \sigma_\epsilon^2+(g_0)_\epsilon\le C(\epsilon+\epsilon^\alpha),
 \qquad 2K\sigma_\epsilon/p=O(\epsilon^{1/2}).
\]
For small $\epsilon$, Propositions~\ref{p:bootstrap} and~\ref{p:center}
apply at $s=2\alpha+2$, $m=4$, with stationary reference and
zero perturbation data. They give
$\sup_{\tau\ge0}(\|S-S_*\|_{\mathfrak Z}
+\|S_\tau\|_{\mathfrak Z})\le C(\epsilon+\epsilon^\alpha)$.
Since $\lambda=L(1+t)$, reconstruction and
\eqref{e:quotient-lift} prove \eqref{e:small-density-error}.
With $V=L$, the same bounds and
$\|S-S_\infty\|_{\mathfrak Z}+\|S_\tau\|_{\mathfrak Z}
 \le C(\epsilon+\epsilon^\alpha)h_p(\tau)$ give
$r_t,r/t\to La\RR S_\infty$ in $\XX_1$.
Formula~\eqref{e:vacuum-slope-general} gives the physical-vacuum slope.
For finitely many higher orders, choose $\epsilon$ below the
smallness threshold required at each order.
\end{proof}

The large-velocity rescaling
\[
 T=Ht,\qquad \widetilde u=u/H,\qquad
 \widetilde\rho=H^{-2\alpha}\rho,\qquad
 \widetilde\Phi=H^{-2}\Phi
\]
changes the pressure derivative to
$\widetilde\rho^\beta A(H^2\widetilde\rho^\beta)$ and gives
\[
 \Delta\widetilde\Phi=4\pi GH^{2\alpha-2}\widetilde\rho.
\]
For $P=K\rho^\gamma$ the rescaled law has the same $K$.
The gravitational coupling, however, is $GH^{2\alpha-2}$, so
except at $\alpha=1$ the large-$H$ family has varying coupling
in these variables. The small-density result above keeps $G$
fixed and assumes radial symmetry.

\begin{corollary}\label{c:local-EOS}
Let $w_{\max}=\max_R\rho_*(R)^\beta$. For the prescribed data
in Theorems~\ref{t:physical-main} and~\ref{t:velocity-shape},
it suffices that $A$ be smooth and positive on $[0,w_{\max}]$,
with smooth extensions at the endpoints. The pressure law is
evaluated only on this interval. For an open neighborhood of
the data it suffices to assume the same hypotheses on
$[0,w_{\max}+\zeta]$ for some $\zeta>0$.
\end{corollary}
\begin{proof}
Choose a smooth positive extension of $A$ to $[0,\infty)$ and
apply Theorem~\ref{t:physical-main} or~\ref{t:velocity-shape}.
Along every interior shell $0<a<1$, mass conservation gives
\[
 \partial_t\rho(t,a)
   =-\rho(t,a)\left(2\frac{r_t(t,a)}{r(t,a)}
                         +\frac{r_{ta}(t,a)}{r_a(t,a)}\right)<0.
\]
At the center, $f(\tau,0)=\eta(\tau,0)$ and
$f_\tau(\tau,0)=\eta_\tau(\tau,0)$ give
\[
 \partial_t\log\rho(t,0)
 =-\frac{3V}{\lambda}
   \frac{\eta(\tau,0)+\eta_\tau(\tau,0)}{\eta(\tau,0)}<0.
\]
Together with $\rho(t,1)=0$, these inequalities imply
$0\le\rho(t,a)^\beta\le\rho_*(r_*(a))^\beta\le w_{\max}$.
The solution therefore uses only the original pressure law.
Local uniqueness, applied on successive finite intervals, shows
that different positive extensions produce the same solution.

For the open-neighborhood assertion, the initial mass identity gives
\[
 w_0(z)=\rho_0(r_0(a))^\beta
       =\kappa L^{-p}(1-z)\eta_0^{-2\beta}f_0^{-\beta}.
\]
On a common positive range, the mean value theorem and
reconstruction give
\[
 \|w_0-\widetilde w_0\|_{C^0_z}
 \le C\bigl(\|\eta_0-\widetilde\eta_0\|_{C^0_z}
                +\|f_0-\widetilde f_0\|_{C^0_z}\bigr)
 \le C\|S_0-\widetilde S_0\|_{\HD^s}.
\]
Choose the initial-data neighborhood so that the right side is
less than $\zeta$. Then $\max w_0\le w_{\max}+\zeta$,
and the preceding monotonicity and uniqueness argument applies
throughout this neighborhood.
\end{proof}

\section{Necessary expansion rates and concentration}\label{s:threshold}

For solutions expanding as in Theorem~\ref{t:physical-main},
the internal and gravitational energies vanish as $t\to\infty$,
and the total energy is therefore equal to the limiting
kinetic energy. For initial velocities of the form $u_0(R)=HR$,
this gives a lower bound on $H$ if the sum of the initial
internal and gravitational energies is negative. We show
that, under suitable assumptions on the pressure law and
the mass, this lower bound can be arbitrarily large even
when the mass and the support radius are fixed.

\subsection{The necessary energy bound}
Fix an admissible density, its pressure law, and $G$. With
$\dd m=4\pi\rho_*(R)R^2\dd R$, define
\begin{equation}\label{e:initial-energy-components}
 \begin{aligned}
 I_*&=\int_0^M r_*^2\dd m,&
 U_*&=\int_0^M e_{\rm int}(\rho_*)\dd m,\\
 W_*&=-\int_0^M\frac{Gm}{r_*}\dd m,&
 e_{\rm int}(q)&=\int_0^q\frac{P(s)}{s^2}\dd s.
 \end{aligned}
\end{equation}
The assumptions at the center and at vacuum ensure that these integrals
are finite, with $U_*,I_*>0$ and $W_*<0$.

\begin{proposition}\label{p:necessary-energy-threshold}
Let $H>0$. Suppose the corresponding solution is global in the
divergence class of Definition~\ref{d:divergence} at $s_0=2\alpha+2$,
with the classical and physical-vacuum regularity of
Theorem~\ref{t:physical-main}. Assume the geometric bounds
\eqref{e:physical-geometry-main} and the convergence
$r_t,r/t\to v_\infty$ in $\XX_1$, with
$\inf(v_\infty/a),\inf(v_\infty)_a>0$.
The geometric constants may depend on $H$. Then
\begin{equation}\label{e:necessary-energy-threshold}
 \tfrac12H^2 I_*+U_*+W_*
   =\tfrac12\int_0^M v_\infty^2\dd m>0.
\end{equation}
Consequently, with $[x]_+=\max\{x,0\}$,
\begin{equation}\label{e:HE}
 H\ge H_E:=\left(\frac{2[-U_*-W_*]_+}{I_*}\right)^{1/2}.
\end{equation}
If $U_*+W_*<0$, the inequality is strict.
\end{proposition}
\begin{proof}
Since $r_t(0)=Hr_*$, the initial kinetic energy is $H^2I_*/2$.
Under the stated bounds on $r$ and $r_t$, Proposition~\ref{p:physical-energy-general}
identifies the total energy with the right-hand side of
\eqref{e:necessary-energy-threshold}. It is positive because
$v_\infty(a)>0$ for $a>0$. Solving for $H$ gives \eqref{e:HE},
with strict inequality when $U_*+W_*<0$.
\end{proof}

Nonpositive energy thus precludes the expansion described in
Proposition~\ref{p:necessary-energy-threshold}. The question of
finite-time collapse is separate. To see what the virial identity
implies here, let $I(t)=\int r^2\dd m$, $T(t)=\tfrac12\int r_t^2\dd m$,
and denote by $U(t)$ and $W(t)$ the other two terms in
\eqref{e:physical-energy-general}. Then
\begin{equation}\label{e:virial-threshold}
 \tfrac12 I''(t)=2T(t)+3\int_{\mathbb R^3}P(\rho)\dd X+W(t).
\end{equation}
Indeed, twice differentiating $I$ and using the material equation gives
\[
 \begin{aligned}
 \tfrac12 I''
 &=\int_0^M r_t^2\dd m+\int_0^M rr_{tt}\dd m\\
 &=2T-4\pi\int_0^1r^3P_a\dd a-\int_0^M\frac{Gm}{r}\dd m\\
 &=2T+12\pi\int_0^1Pr^2r_a\dd a+W.
 \end{aligned}
\]
The boundary term $Pr^3$ vanishes at both ends, since $r=0$ at
the center and $P=0$ at vacuum. Changing variables from $a$ to
$R=r(t,a)$ gives \eqref{e:virial-threshold}. For a polytrope, the
pressure integral is $pU/3$. With $E=T+U+W=E_{\rm phys}(0)$ we obtain
$\tfrac12I''=E+T+(p-1)U$. If $p\ge1$ and $E>0$, integration gives
$I(t)\ge I(0)+I'(0)t+Et^2$ throughout the classical lifespan.
This lower bound concerns the moment of inertia of the whole gas.
For related virial criteria under additional regularity assumptions,
see \cite[Theorems~1.1 and~1.5, Remark~1.8]{CCL}.

The work identity \eqref{e:shape-impulse-work}, specialized to
$w=r_*$, gives
\begin{equation}\label{e:impulse-energy-consistency}
 \int_0^M r_*\mathcal I_*\dd m=U_*+W_*.
\end{equation}
The same identity follows by substituting
$v_\infty=Hr_*+H^{-1}\mathcal I_*+O_{\XX_0}(H^{-3})$ in
\eqref{e:necessary-energy-threshold}, cancelling $H^2I_*/2$, and
letting $H\to\infty$. For a pressureless shell,
$\tfrac12r_t^2-Gm/r$ is conserved and is positive precisely when
$H^2>2Gm/r_*^3$ at $m>0$. In the gas, the pressure work in
\eqref{e:shell-work-general} changes this shell energy.
Preventing shell crossing also requires control of $r_a$.

For a polytropic pressure $P=K\rho^\gamma$, consider the fixed-mass
dilation $\rho_\ell(R)=\ell^{-3}\rho_*(R/\ell)$. Changing variables gives
\begin{equation}\label{e:homology-energy}
 I_\ell=\ell^2I_*,\qquad W_\ell=\ell^{-1}W_*,\qquad
 U_\ell=\ell^{-p}U_*.
\end{equation}
Each density remains admissible, with support radius $\ell R_*$.
Equation~\eqref{e:HE} becomes
\[
 H_E(\rho_\ell)^2
 =\frac2{I_*}\bigl[-\ell^{-p-2}U_*-\ell^{-3}W_*\bigr]_+.
\]
For $p<1$, this gives
$H_E(\rho_\ell)^2=(2|W_*|/I_*)\ell^{-3}(1+o(1))$ as
$\ell\downarrow0$. For $p=1$, it gives
$H_E(\rho_\ell)^2=2[-U_*-W_*]_+\ell^{-3}/I_*$.
Thus no rate depending only on the mass guarantees expansion for
every admissible density when $p<1$, or when $p=1$ and $U_*+W_*<0$.
If $p>1$, the internal energy dominates under
this dilation and the argument gives no such obstruction.

\subsection{Concentration at fixed mass and radius}
We keep the support radius fixed by surrounding the core with a
positive density that vanishes at the prescribed boundary. To estimate
the energy of their sum, write
\[
 \Psi(\rho)=\rho e_{\rm int}(\rho),\qquad
 U(\rho)=\int_{\mathbb R^3}\Psi(\rho)\dd X,\qquad
 W(\rho)=-\frac G2\iint_{\mathbb R^3\times\mathbb R^3}
                \frac{\rho(X)\rho(Y)}{|X-Y|}\dd X\dd Y.
\]
For radial densities, the last expression agrees with
$-\int Gm/r\dd m$. We also write
$I(\rho)=\int_{\mathbb R^3}|X|^2\rho(X)\dd X$.
Let $C_{\rm N}$ be the sharp constant in
\begin{equation}\label{e:sharp-Newton-normalization}
 \frac12\iint\frac{\rho(X)\rho(Y)}{|X-Y|}\dd X\dd Y
 \le C_{\rm N}\left(\int\rho\dd X\right)^{2/3}
                       \int\rho^{4/3}\dd X,
 \qquad
 M_{\rm Ch}(K,G)=\left(\frac{3K}{GC_{\rm N}}\right)^{3/2}.
\end{equation}
Up to the symmetries of the inequality, the optimizer is a $4/3$
Lane--Emden density. The sharp constant for the full double integral
in \cite[Theorem~3.1]{CCL} is $2C_{\rm N}$, so their mass formula
agrees with \eqref{e:sharp-Newton-normalization}.
For the nondimensional exact law \eqref{e:examples}, put
$M_{\rm Ch}=M_{\rm Ch}(1,G)$. This is the limiting equilibrium mass by
\cite[Lemma~5.1]{CCL}, after restoring the gravitational constant $G$.

\begin{proposition}
\label{p:mass-radius-obstruction}
Assume \eqref{e:EOS} and fix $M,R_*>0$. If
\begin{equation}\label{e:high-density-limsup}
 L_+:=\limsup_{\rho\to\infty}\frac{\Psi(\rho)}{\rho^{4/3}}
       <GC_{\rm N}M^{2/3},
\end{equation}
then $H_E$ is unbounded over admissible densities of mass $M$ and
support radius $R_*$. Consequently, no rate depending only on
$M,R_*,G$ and $P$ guarantees the expansion in
Proposition~\ref{p:necessary-energy-threshold} for all such densities.
\end{proposition}
\begin{proof}
Choose $M_c$ strictly between $(L_+/(GC_{\rm N}))^{3/2}$ and $M$,
as allowed by \eqref{e:high-density-limsup}. We seek a smooth radial
core $q\ge0$ of mass $M_c$ such that
\begin{equation}\label{e:negative-core-energy}
 L_+\int q^{4/3}\dd X+W(q)<0.
\end{equation}
Start with a Lane--Emden optimizer $q$ of mass $M_c$, obtained by
scaling the amplitude. Equality in \eqref{e:sharp-Newton-normalization}
gives
\[
 L_+\int q^{4/3}\dd X+W(q)
 =\bigl(L_+-GC_{\rm N}M_c^{2/3}\bigr)\int q^{4/3}\dd X<0.
\]
Mollifying $q$ with a compactly supported radial mollifier gives
smooth nonnegative $q_j$ of the same mass, all supported in a common
ball $B_b$. The convergence $q_j\to q$ in $L^1_X\cap L^{4/3}_X$
also implies convergence of the gravitational energy. Indeed,
interpolation and the Hardy--Littlewood--Sobolev inequality give
\[
 \begin{aligned}
 \|q_j-q\|_{L^{6/5}_X}
 &\le\|q_j-q\|_{L^1_X}^{1/3}
       \|q_j-q\|_{L^{4/3}_X}^{2/3}\longrightarrow0,\\
 |W(q_j)-W(q)|
 &\le CG\|q_j-q\|_{L^{6/5}_X}
       \bigl(\|q_j\|_{L^{6/5}_X}+\|q\|_{L^{6/5}_X}\bigr)
       \longrightarrow0.
 \end{aligned}
\]
Thus \eqref{e:negative-core-energy} persists under mollification.
Henceforth $q$ denotes one of these smooth profiles.

Let $e(X)=c(1-|X|^2/R_*^2)_+^\alpha$, with $c$ chosen so that
$\int e\dd X=M-M_c$. Concentrating $q$ at the origin gives
\begin{equation}\label{e:core-envelope-family}
 \rho_\ell(X)=\ell^{-3}q(X/\ell)+e(X),\qquad \ell b<R_*.
\end{equation}
Each $\rho_\ell$ is positive on $B_{R_*}$ and has mass $M$. In the
interior, $\rho_\ell^\beta$ is a smooth function of $|X|^2$.
Near $|X|=R_*$ it equals $c^\beta(1-|X|^2/R_*^2)$, so the physical
vacuum condition holds at the same radius for every $\ell$.

For every $\epsilon>0$, the definition of $L_+$ and continuity of
$e_{\rm int}$ at bounded density give
\begin{equation}\label{e:Psi-growth-dominator}
 0\le\Psi(\rho)\le(L_++\epsilon)\rho^{4/3}+C_\epsilon\rho,
 \qquad \rho\ge0.
\end{equation}
The reverse triangle inequality yields
\[
 \left|\ell^{3/4}\|\rho_\ell\|_{L^{4/3}_X}
                    -\|q\|_{L^{4/3}_X}\right|
 \le\ell^{3/4}\|e\|_{L^{4/3}_X}\longrightarrow0,
\]
and hence
\begin{equation}\label{e:core-envelope-power-limit}
 \ell\int\rho_\ell^{4/3}\dd X\longrightarrow\int q^{4/3}\dd X.
\end{equation}
Integrating \eqref{e:Psi-growth-dominator}, multiplying by $\ell$,
and using \eqref{e:core-envelope-power-limit}, we obtain
\[
 \limsup_{\ell\downarrow0}\ell U(\rho_\ell)
 \le (L_++\epsilon)\int q^{4/3}\dd X
\]
for every $\epsilon>0$, since the linear term contributes at most
$\ell C_\epsilon M$. For the gravitational energy, the potential
of $e$ obeys
\[
 \sup_{X\in B_{R_*}}\int_{B_{R_*}}\frac{e(Y)}{|X-Y|}\dd Y
 \le \|e\|_{L^\infty_X}\int_{B_{2R_*}}|Y|^{-1}\dd Y<\infty.
\]
The interaction with the core is bounded by $GM_c$ times this
supremum, independently of $\ell$. The gravitational self-energy
of the core is $\ell^{-1}W(q)$, so $W(\rho_\ell)=\ell^{-1}W(q)+O(1)$.
Letting $\epsilon\downarrow0$ in the internal energy bound gives
\begin{equation}\label{e:core-envelope-energy-limsup}
 \begin{aligned}
 \limsup_{\ell\downarrow0}\ell\{U(\rho_\ell)+W(\rho_\ell)\}
 &\le L_+\int q^{4/3}\dd X+W(q)<0,\\
 I(\rho_\ell)&=\ell^2I(q)+I(e)\longrightarrow I(e)>0.
 \end{aligned}
\end{equation}
For small $\ell$, $U(\rho_\ell)+W(\rho_\ell)\le-c/\ell$ and
$I(\rho_\ell)\le2I(e)$, so
\[
 H_E(\rho_\ell)^2
 =\frac{2[-U(\rho_\ell)-W(\rho_\ell)]_+}{I(\rho_\ell)}
 \ge\frac{c}{I(e)\ell}\longrightarrow\infty.\qedhere
\]
\end{proof}

If $\Psi(\rho)/\rho^{4/3}\to L\in[0,\infty)$ as $\rho\to\infty$,
the energy of \eqref{e:core-envelope-family} has the limit
\begin{equation}\label{e:core-envelope-energy-limit}
 \ell\{U(\rho_\ell)+W(\rho_\ell)\}
       \longrightarrow L\int q^{4/3}\dd X+W(q).
\end{equation}
Outside $\ell B_b$, the contribution to $\ell U$ is at most
$\ell\int\Psi(e)\dd X\to0$. Inside that ball, changing variables
$X=\ell Y$ gives the integrand
$\ell^4\Psi(\ell^{-3}q(Y)+e(\ell Y))$.
It tends to $Lq(Y)^{4/3}$ where $q(Y)>0$ and to zero where $q(Y)=0$,
because $e$ is bounded. Equation~\eqref{e:Psi-growth-dominator}, with
one fixed $\epsilon>0$, bounds it by $C_e(1+q+q^{4/3})$ on $B_b$.
Dominated convergence, together with the scaling of the gravitational
energy, proves \eqref{e:core-envelope-energy-limit}.

For a polytrope, $\Psi=K\rho^\gamma/(\gamma-1)$. Thus
\eqref{e:high-density-limsup} holds for every mass if $1<\gamma<4/3$,
and precisely for $M>M_{\rm Ch}(K,G)$ if $\gamma=4/3$.
For a general law this condition concerns high density. Even when
the vacuum exponent is below $4/3$, a stiffer pressure in the core
can dominate its gravitational energy.

For the exact Chandrasekhar law \eqref{e:examples}, integration by
parts gives
\[
 \Psi_{\rm Ch}'(\rho)
 =e_{\rm int}(\rho)+\frac{P_{\rm Ch}(\rho)}\rho
 =\int_0^\rho\frac{P_{\rm Ch}'(s)}s\dd s
 =4\bigl(\sqrt{1+\rho^{2/3}}-1\bigr).
\]
Since $\Psi_{\rm Ch}(0)=0$, it follows that
\begin{equation}\label{e:Ch-internal-energy-exact}
 \begin{gathered}
 \Psi_{\rm Ch}(\rho)=4\int_0^\rho
                   \bigl(\sqrt{1+s^{2/3}}-1\bigr)\dd s,\\
 \max\{0,3\rho^{4/3}-4\rho\}\le\Psi_{\rm Ch}(\rho)
                                      \le3\rho^{4/3}.
 \end{gathered}
\end{equation}
The bounds follow from
$s^{1/3}\le\sqrt{1+s^{2/3}}\le1+s^{1/3}$ and
$\Psi_{\rm Ch}\ge0$. In particular,
\[
 \lim_{\rho\to\infty}\frac{\Psi_{\rm Ch}(\rho)}{\rho^{4/3}}=3.
\]
Proposition~\ref{p:mass-radius-obstruction} therefore applies for
every $M>M_{\rm Ch}$, although the vacuum exponent of this law is $5/3$.

At $M=M_{\rm Ch}$, equality in \eqref{e:sharp-Newton-normalization}
cancels $3\int q^{4/3}\dd X+W(q)$ for the critical Lane--Emden
profile. One can approximate this profile by smooth cores and let the
envelope mass tend to zero with the core radius. The next term
$-4\rho$ in $\Psi_{\rm Ch}$ then gives $U+W\to-4M_{\rm Ch}$ while
$I\to0$, extending the obstruction to the critical mass.

\appendix
\section{Fractional Jacobi calculus and operator domains}\label{s:dyadic}
The Jacobi operators introduced in Sections~\ref{s:normalization}
and~\ref{s:center-lift} differ only in the parameters of their
weights. We therefore establish the product and commutator
estimates for general parameters $A_J,B_J>-1/2$.
Our estimates for the localized kernels rely on the annular
estimate of Petrushev--Xu
\cite[Theorem~2, \textup{(2.14)}, p.~565]{PX}
and the cutoff estimate of Kyriazis--Petrushev--Xu
\cite[Definition~1.1, \textup{(1.10)}, and Lemma~2.5]{KPX}.
\subsection{Jacobi expansions and weighted derivative norms}
With $\aaa=4z(1-z)$, write
\[
 \begin{gathered}
 w=z^{B_J}(1-z)^{A_J},\qquad D_J=\max\{A_J+1,B_J+1\},\\
 J=4z(1-z)\partial_z^2+4[B_J+1-(A_J+B_J+2)z]\partial_z.
 \end{gathered}
\]
Let $\pi_n$ be the orthonormal polynomial proportional to
$P_n^{(A_J,B_J)}(2z-1)$. Its eigenvalue is
\[
 -J\pi_n=\ell_n\pi_n,\qquad \ell_n=4n(n+A_J+B_J+1).
\]
The polynomials $\pi_n$ form an orthonormal basis of $L^2_z(w\dd z)$.
For $r\ge0$, $H_J^r$ consists of those $q\in L^2_z(w\dd z)$ for which
\begin{equation}\label{e:appendix-spectral-norm}
 \|q\|_{H_J^r}^2=\sum_{n\ge0}(1+\ell_n)^r|\langle q,\pi_n\rangle_w|^2
\end{equation}
is finite. Thus $\|q\|_{H_J^r}=\|\Lambda^rq\|_{L^2_z(w\dd z)}$,
where $\Lambda^r\pi_n=(1+\ell_n)^{r/2}\pi_n$.
The spectral realization of $J$ has domain $H_J^2$ and acts by
\[
 Jq=-\sum_{n\ge0}\ell_n\langle q,\pi_n\rangle_w\pi_n
 \quad\text{in }L^2_z(w\dd z).
\]
For $q\in H_J^2$, both the Jacobi partial sums of $q$ and those of
$Jq$ converge in $L^2_{\mathrm{loc}}(0,1)$. Testing against
$C_c^\infty(0,1)$ therefore identifies the series with the
distributional action of the differential operator.

Write $(b)_j=b(b+1)\cdots(b+j-1)$ and $(b)_0=1$. For $n\ge j$,
differentiation and the Jacobi squared-norm formula give
\begin{align}
 \partial_z^jP_n^{(A_J,B_J)}(2z-1)
  &=(n+A_J+B_J+1)_jP_{n-j}^{(A_J+j,B_J+j)}(2z-1),\\
 \int_0^1w\aaa^j\pi_n^{(j)}\pi_k^{(j)}\dd z
  &=\delta_{nk}\,4^j(n-j+1)_j(n+A_J+B_J+1)_j.
 \label{e:shifted-orthogonality-explicit}
\end{align}
The derivative is zero for $j>n$. For an integer $m\ge0$ this gives
\begin{equation}\label{e:integer-spectral-equivalence}
 \|q\|_{H_J^m}^2\sim
 \sum_{j=0}^m\int_0^1w\aaa^j|\partial_z^jq|^2\dd z.
\end{equation}
Indeed,
\[
 \sum_{j=0}^{\min\{m,n\}}
 4^j(n-j+1)_j(n+A_J+B_J+1)_j
 \sim(1+\ell_n)^m
\]
uniformly in $n$. The term $j=0$ controls the finitely many
$n<m$, and the term $j=m$ is comparable to $(1+\ell_n)^m$ for
$n\ge m$. This proves \eqref{e:integer-spectral-equivalence} for
polynomials. For $q\in H_J^m$, its Jacobi partial sums $q_n$ converge
in $H_J^m$ by \eqref{e:appendix-spectral-norm}. The polynomial
estimate makes $\partial_z^j q_n$ Cauchy in $L^2_z(w\aaa^j\dd z)$ for
each $j\le m$. Testing on compact subintervals identifies the limits
with $\partial_z^j q$, which proves the equivalence on $H_J^m$.

For real orders, H\"older's inequality in the coefficient sum gives
\[
 \|q\|_{H_J^{(1-\vartheta)r_0+\vartheta r_1}}
 \le\|q\|_{H_J^{r_0}}^{1-\vartheta}
       \|q\|_{H_J^{r_1}}^\vartheta,\qquad 0<\vartheta<1.
\]
Exact interpolation of weighted $\ell^2$ spaces also interpolates
operator bounds between these orders, including bounds between
spaces with different Jacobi weights.

For $q\in C^\infty([0,1])$, each $J^kq$ is smooth and
$\aaa w$ vanishes at both endpoints. Repeated integration by
parts therefore gives
\[
 (1+\ell_n)^m\langle q,\pi_n\rangle_w
      =\langle(1-J)^m q,\pi_n\rangle_w.
\]
Parseval's identity places $q$ in $H_J^{2m}$ for every integer
$m\ge0$. Let $H_J^{-1}$ be the continuous linear functionals on
$H_J^1$, identifying $f\in L^2_z(w\dd z)$ with the functional
$v\mapsto\int_0^1fv\,w\dd z$. For $u\in H_J^1$, define $-Ju$
by integration by parts:
\begin{equation}\label{e:closed-form-ibp}
 \langle-Ju,v\rangle_{H_J^{-1},H_J^1}
 =\int_0^1w\aaa u_zv_z\dd z,\qquad u,v\in H_J^1.
\end{equation}
For $u\in H_J^2$ this pairing agrees with the weighted $L^2_z$
inner product.

We shall need to multiply elements of the form domain by a coefficient
$c$ with $c,\sqrt\aaa\,c_z\in L^\infty_z$. To see that the product
remains in the spectral domain $H_J^1$, take first a polynomial $v$
and put $g=cv$. Both $g$ and $\sqrt\aaa\,g_z$ are bounded. In
particular $w\aaa g\pi_n'$ vanishes at both endpoints, and integration
by parts gives
\[
 \ell_n\langle g,\pi_n\rangle_w=\int_0^1 w\aaa g_z\pi_n'\dd z,
 \qquad n\ge1.
\]
By \eqref{e:shifted-orthogonality-explicit},
$\{\pi_n'/\sqrt{\ell_n}\}_{n\ge1}$ is orthonormal in
$L^2_z(w\aaa\dd z)$. Applying Bessel's inequality to $g_z$ gives
\[
 \sum_{n\ge1}\ell_n|\langle g,\pi_n\rangle_w|^2
 \le\int_0^1 w\aaa |g_z|^2\dd z.
\]
Adding $\|cv\|_{L^2_z(w\dd z)}^2$ and expanding $(cv)_z$ yields,
by density of the polynomials,
\begin{equation}\label{e:form-multiplier}
 \|cv\|_{H_J^1}
 \le C\bigl(\|c\|_{L^\infty_z}
               +\|\sqrt\aaa c_z\|_{L^\infty_z}\bigr)\|v\|_{H_J^1}.
\end{equation}
Define $cJu\in H_J^{-1}$ by
$\langle cJu,v\rangle=\langle Ju,cv\rangle$. The product rule gives
\[
 \langle cJu,v\rangle_{H_J^{-1},H_J^1}
 =-\int_0^1w\aaa c u_zv_z\dd z
  -\int_0^1w\aaa c_z u_zv\dd z.
\]
Both integrals are continuous in $u,v\in H_J^1$ by Cauchy--Schwarz
and \eqref{e:form-multiplier}.

The choices $(A_J,B_J)=(\alpha+1,1/2)$ and $(\alpha+1,5/2)$
give $\HD^r$ and $\HQ^r$, respectively. Their values of $D_J$
are $\alpha+2$ and $\max\{\alpha+2,7/2\}$. In particular $D_J>2$ for both weights, and $D_J=\alpha+2$
for both when $\alpha\ge3/2$.

\subsection{Localized kernels and polynomial estimates}
Choose $\phi\in C^\infty([0,\infty))$ with $\phi=1$ on $[0,1]$
and $\phi=0$ on $[2,\infty)$. Define
\[
 L_jq=\sum_{n\ge0}\phi(2^{-j}n)\langle q,\pi_n\rangle_w\pi_n,
 \quad \Delta_0=L_0,\quad \Delta_j=L_j-L_{j-1}\quad(j\ge1).
\]
Then $\sum_{j\ge0}\Delta_jq=q$ in $L^2_z(w\dd z)$, and $\Delta_0$
contains the constant polynomial. The supports of the dyadic
multipliers have bounded overlap, and
$1+\ell_n\sim(1+n)^2$. Hence
\begin{equation}\label{e:dyadic-equivalence-explicit}
 \|q\|_{H_J^r}^2\sim\sum_{j\ge0}2^{2rj}\|\Delta_jq\|_{L^2_z(w\dd z)}^2.
\end{equation}
Let $d(z,y)=|\arcsin\sqrt z-\arcsin\sqrt y|$, and set
\[
 W_n(z)=(z+n^{-2})^{B_J+1/2}(1-z+n^{-2})^{A_J+1/2}.
\]
Under $x=2z-1$, the Jacobi distance of \cite{PX,KPX} becomes
$2d(z,y)$ and the measure becomes a constant multiple of $w\dd z$.
For a smooth symbol supported in a fixed annulus, or a smooth
compactly supported cutoff equal to one near zero, the kernel
at degree $n$ therefore satisfies, for every integer $M>0$,
\begin{equation}\label{e:localized-kernel-explicit}
 |K_n(z,y)|\le
 \frac{C_M n}{\sqrt{W_n(z)W_n(y)}}(1+nd(z,y))^{-M}.
\end{equation}
The constant depends on finitely many derivatives of the symbol.
For an annular multiplier of order $r$, divide its symbol by $n^r$.
The resulting function
\[
 n^{-r}\bigl(1+4n\xi(n\xi+A_J+B_J+1)\bigr)^{r/2}\psi(\xi)
\]
has uniformly bounded derivatives for $n\ge1$ when $\psi$ is smooth
and supported in a fixed annulus. Restoring $n^r$ gives the same
factor on the right of \eqref{e:localized-kernel-explicit}.

Let $V(z,r)$ be the $w\dd z$ measure of the ball of radius $r$
centered at $z$ with respect to the metric $d$.
The substitution $z=\sin^2\vartheta$ gives density
$2\sin^{2B_J+1}\vartheta\cos^{2A_J+1}\vartheta$ in this metric.
For $r\le1/8$ and $\vartheta\le\pi/4$, the cosine is bounded
below on the ball. Integrating the sine factor gives
$V(z,r)\sim r(\vartheta+r)^{2B_J+1}$. Reflection about $\pi/4$ gives
$V(z,r)\sim r(\pi/2-\vartheta+r)^{2A_J+1}$ for $\vartheta\ge\pi/4$.
For $r\ge1/8$ the volume is comparable to one. In particular,
$V(z,n^{-1})\sim n^{-1}W_n(z)$, and for $k\ge0$,
\[
 V(z,2^kr)\le C2^{2D_Jk}V(z,r).
\]
On $nd(z,y)<1$ for $k=0$, and on $2^{k-1}\le nd(z,y)<2^k$ for $k\ge1$, one also has
$V(y,n^{-1})\ge C^{-1}2^{-2D_Jk}V(z,n^{-1})$.
Since the prefactor in \eqref{e:localized-kernel-explicit} is
comparable to $[V(z,n^{-1})V(y,n^{-1})]^{-1/2}$, the integrals
of the kernel and its first distance moment are bounded by
\[
 C\sum_{k\ge0}2^{(3D_J-M)k},\qquad
 Cn^{-1}\sum_{k\ge0}2^{(3D_J+1-M)k},
\]
respectively. Taking $M>3D_J+1$ gives
\begin{equation}\label{e:Schur-moment-explicit}
 \begin{split}
 &\sup_z\int |K_n(z,y)|w(y)\dd y+
   \sup_y\int |K_n(z,y)|w(z)\dd z\le C,\\
 &\sup_z\int d(z,y)|K_n(z,y)|w(y)\dd y+
   \sup_y\int d(z,y)|K_n(z,y)|w(z)\dd z\le Cn^{-1}.
 \end{split}
\end{equation}
For an annular multiplier of order $r$, the first distance moment
is bounded by $Cn^{r-1}$. With $n=2^j$, the first line of
\eqref{e:Schur-moment-explicit} gives the $L^\infty_z$ bound for
$L_j$ directly and the $L^2_z(w\dd z)$ bound by Schur's test. Thus
\[
 \sup_{j\ge0}\|L_j\|_{L^q_z(w\dd z)\to L^q_z(w\dd z)}<\infty,
 \qquad q=2,\infty.
\]

A polynomial $q_j$ of degree at most $C2^j$ satisfies
\begin{equation}\label{e:Bernstein}
 \begin{aligned}
 \|q_j\|_{L^\infty_z}&\le C2^{D_Jj}\|q_j\|_{L^2_z(w\dd z)},\\
 \|\sqrt\aaa(q_j)_z\|_{L^2_z(w\dd z)}&\le C2^j\|q_j\|_{L^2_z(w\dd z)},\\
 \|\sqrt\aaa(q_j)_z\|_{L^\infty_z}&\le C2^{(D_J+1)j}\|q_j\|_{L^2_z(w\dd z)},\\
 \|Jq_j\|_{L^\infty_z}&\le C2^{(D_J+2)j}\|q_j\|_{L^2_z(w\dd z)}.
 \end{aligned}
\end{equation}
To prove the first estimate, choose a smooth cutoff equal to one
on the degree support of $q_j$. Its kernel satisfies
$\int|K_n(z,y)|^2w(y)\dd y\le C/V(z,n^{-1})$ by
\eqref{e:localized-kernel-explicit}. The reproduction formula
and Cauchy--Schwarz then give
\[
 |q_j(z)|\le C\frac{2^{j/2}}{\sqrt{W_{2^j}(z)}}\|q_j\|_{L^2_z(w\dd z)}.
\]
Here $2^{-j}W_{2^j}(z)\gtrsim 2^{-2D_Jj}$ uniformly in $z$,
as follows from the volume bounds on the two half intervals.
The weighted $L^2_z$ derivative bound follows from
\eqref{e:shifted-orthogonality-explicit}. Since
$\sqrt\aaa\partial_z=\partial_\vartheta$ for
$z=\sin^2\vartheta$, the trigonometric Bernstein inequality gives
\[
 \|\sqrt\aaa(q_j)_z\|_{L^\infty_z}
 \le C2^j\|q_j\|_{L^\infty_z}.
\]
Finally, $Jq_j$ has the same degree bound, and its spectral
coefficients give
\[
 \|Jq_j\|_{L^\infty_z}
 \le C2^{D_Jj}\|Jq_j\|_{L^2_z(w\dd z)}
 \le C2^{(D_J+2)j}\|q_j\|_{L^2_z(w\dd z)}.
\]
For $s>D_J$, these bounds and Cauchy--Schwarz yield
\[
 \begin{aligned}
 \sum_{j\ge0}\|\Delta_jq\|_{L^\infty_z}
 &\le C\left(\sum_{j\ge0}2^{-2(s-D_J)j}\right)^{1/2}
              \|q\|_{H_J^s},\\
 \sum_{j\ge0}\|\sqrt\aaa(\Delta_jq)_z\|_{L^\infty_z}
 &\le C\left(\sum_{j\ge0}2^{-2(s-D_J)j}\right)^{1/2}
              \|q\|_{H_J^{s+1}}.
 \end{aligned}
\]
Both series converge uniformly on the closed interval. Their limits
agree with $q$ and $\sqrt\aaa q_z$ on $(0,1)$ by the $L^2_z$
convergence and integration against compactly supported test functions.
Each polynomial term in the derivative series vanishes at both
endpoints, so the sum does as well.

\begin{lemma}\label{l:ordinary-Jacobi-embedding}
If $r>D_J+2$, then $H_J^r\hookrightarrow C^1([0,1])$ continuously.
In particular, for $r>\alpha+4$,
\begin{equation}\label{e:ordinary-Jacobi-embedding}
 \|q\|_{C^1_z}+\|\RR q\|_{C^1_z}
       +\|q-2\RR q\|_{C^1_z}\le C_r\|q\|_{\HD^r}.
\end{equation}
\end{lemma}
\begin{proof}
The unweighted Markov inequality for a polynomial of degree at most
$C2^j$, followed by \eqref{e:Bernstein}, gives
\[
 \|\pa_z\Delta_jq\|_{L^\infty_z}
 \le C2^{2j}\|\Delta_jq\|_{L^\infty_z}
 \le C2^{(D_J+2)j}\|\Delta_jq\|_{L^2_z(w\dd z)}.
\]
For $r>D_J+2$, Cauchy--Schwarz and
\eqref{e:dyadic-equivalence-explicit} therefore give
\[
 \sum_{j\ge0}\|\pa_z\Delta_jq\|_{L^\infty_z}
 \le C\left(\sum_{j\ge0}2^{-2(r-D_J-2)j}\right)^{1/2}
       \|q\|_{H_J^r}.
\]
Since the partial sums and their derivatives converge uniformly
on $[0,1]$, their limit belongs to $C^1([0,1])$.
For the divergence scale, $D_J=\alpha+2$. Differentiating the
integral in \eqref{e:R}, we also obtain
\[
 \|\RR q\|_{L^\infty_z}\le\tfrac13\|q\|_{L^\infty_z},
 \qquad
 \|\pa_z\RR q\|_{L^\infty_z}\le\tfrac15\|\pa_zq\|_{L^\infty_z},
\]
which proves \eqref{e:ordinary-Jacobi-embedding}.
\end{proof}

The Jacobi product coefficients satisfy
\begin{equation}\label{e:degree-triangle}
 \langle\pi_i\pi_j,\pi_k\rangle_w=0
 \quad\hbox{unless}\quad |i-j|\le k\le i+j.
\end{equation}
Indeed, any one of the three polynomials is orthogonal to the
product of the other two if its degree exceeds the sum of theirs. The identity
$2\Gamma(u,v)=J(uv)-uJv-vJu$ gives the same restriction on the degrees
occurring in $\Gamma(\pi_i,\pi_j)$. Products of blocks with separated
degrees therefore lie in annuli with bounded overlap. Products of
blocks with comparable degrees can contain all lower degrees.

\subsection{Product, commutator, and difference estimates}\label{ss:Jacobi-products}
Fix $s>D_J$ and put $\rho=s-D_J$. We take $s>2$ in the estimates
at order $s-1$ (both weights in the paper have $D_J>2$).
For polynomial inputs write $u_j=\Delta_j u$ and $v_j=\Delta_j v$.
By \eqref{e:degree-triangle} we can fix $C_0$ so that for
$k<j-C_0$ the product $u_kv_j$ is supported at degrees comparable
to $2^j$. Bounded overlap then allows us to sum in $\ell^2$ over
$j$. When $|k-j|\le C_0$ the product can reach degree zero, and
we sum the output norms directly. In both cases we use, for $a\ge0$,
\begin{equation}\label{e:discrete-sums}
 \begin{aligned}
 \sup_j\sum_{k<j}2^{-a(j-k)}2^{-\rho k}|b_k|
 &\le(1-2^{-2\rho})^{-1/2}\|b\|_{\ell^2},\\
 \sum_j2^{-\rho j}|a_j|\sum_{|k-j|\le C_0}|b_k|
 &\le(2C_0+1)\|a\|_{\ell^2}\|b\|_{\ell^2}.
 \end{aligned}
\end{equation}
Both follow from Cauchy--Schwarz, applied in the second line for
each fixed difference $k-j$.

\proofstep{Multiplication estimates}
For \eqref{e:product}, \eqref{e:mult}, and \eqref{e:diff-product},
the two input orders and the output order are, respectively,
\[
 (s_1,s_2,r)=(s,s,s),\quad (s,s-1,s-1),\quad(s-1,1,0).
\]
In each case $s_1+s_2=s+r$ and $0\le r\le\min\{s_1,s_2\}$.
Set $a_j=2^{s_1j}\|u_j\|_{L^2_z(w\dd z)}$ and
$b_j=2^{s_2j}\|v_j\|_{L^2_z(w\dd z)}$.
For $k<j-C_0$, Bernstein's inequality \eqref{e:Bernstein} gives
\[
 2^{rj}\|u_kv_j\|_{L^2_z(w\dd z)}
 \le C b_j\,2^{-(s_2-r)(j-k)}2^{-\rho k}a_k .
\]
Sum first over $k$ by \eqref{e:discrete-sums} with $a=s_2-r$,
then over $j$ in $\ell^2$. Interchanging the inputs gives the
bound for $j<k-C_0$. If $|k-j|\le C_0$, the degree is at most
$C2^j$. Since $r\ge0$, we have
\[
 \|u_kv_j\|_{H_J^r}\le C2^{rj}\|u_kv_j\|_{L^2_z(w\dd z)}
 \le C2^{-\rho j}a_kb_j .
\]
The second line of \eqref{e:discrete-sums} now proves all three
multiplication estimates.

\proofstep{The principal commutator}
We prove \eqref{e:comm} and its analogue for the difference equation,
\begin{equation}\label{e:lower-commutator-explicit}
 \|[\Lambda^{s-1},c]Jq\|_{L^2_z(w\dd z)}
       \le C\|c\|_{H_J^{s+1}}\|q\|_{H_J^s}.
\end{equation}
Let $\sigma=s$ or $s-1$, and put
\[
 a_j=2^{(s+1)j}\|c_j\|_{L^2_z(w\dd z)},\qquad
 b_j=2^{(\sigma+1)j}\|q_j\|_{L^2_z(w\dd z)}.
\]
Consider first the terms in which the coefficient has smaller degree.
With $c_{<j-C_0}=\sum_{k<j-C_0}c_k$, both $Jq_j$ and
$c_{<j-C_0}Jq_j$ are supported where one annular cutoff
$\widetilde\Delta_j$ equals one, by \eqref{e:degree-triangle}. With $K_j^{(\sigma)}$ the kernel of
$\Lambda^\sigma\widetilde\Delta_j$, we have
\[
 [\Lambda^\sigma,c_{<j-C_0}]Jq_j(z)
 =\int_0^1K_j^{(\sigma)}(z,y)
       [c_{<j-C_0}(y)-c_{<j-C_0}(z)]Jq_j(y)w(y)\dd y .
\]
In the coordinate $z=\sin^2\vartheta$, the absolute value of
the coefficient difference is bounded by
$d(z,y)\|\sqrt\aaa\,\partial_z c_{<j-C_0}\|_{L^\infty_z}$.
The first moment bound in \eqref{e:Schur-moment-explicit}
and Schur's test give
\begin{equation}\label{e:low-high-commutator-explicit}
 \begin{aligned}
 \|[\Lambda^\sigma,c_{<j-C_0}]Jq_j\|_{L^2_z(w\dd z)}
 &\le C2^{(\sigma-1)j}\|\sqrt\aaa\,\partial_z c_{<j-C_0}\|_{L^\infty_z}
                       2^{2j}\|q_j\|_{L^2_z(w\dd z)}\\
 &\le C\|c\|_{H_J^{s+1}}b_j .
 \end{aligned}
\end{equation}
In the last line we used \eqref{e:Bernstein} and
$\sum_{k<j-C_0}2^{-\rho k}a_k\le C\|a\|_{\ell^2}$.
The outputs have bounded overlap in $j$.

If instead $k<j-C_0$ in $c_jJq_k$, the multiplier
$\Lambda^\sigma$ is bounded by $C2^{\sigma j}$ on the degree
support of the product and by $C2^{\sigma k}$ on that of $Jq_k$.
We obtain
\[
 \begin{aligned}
 \|\Lambda^\sigma(c_jJq_k)\|_{L^2_z(w\dd z)}
 &\le C a_j 2^{-(s+1-\sigma)(j-k)}2^{-\rho k}b_k ,\\
 \|c_j\Lambda^\sigma Jq_k\|_{L^2_z(w\dd z)}
 &\le C a_j 2^{-(s+1)(j-k)}2^{-\rho k}b_k .
 \end{aligned}
\]
Indeed, $\|Jq_k\|_{L^\infty_z}\le
C2^{(D_J+2)k}\|q_k\|_{L^2_z(w\dd z)}$, and the same estimate
applied to $\Lambda^\sigma q_k$ gives the second line. The
first line of \eqref{e:discrete-sums} and bounded overlap give
$C\|a\|_{\ell^2}\|b\|_{\ell^2}$ for these contributions.
When $|k-j|\le C_0$, the same two estimates with the upper
degree bound $C2^j$ give $C2^{-\rho j}a_jb_k$. Summing by
the second line of \eqref{e:discrete-sums} finishes the proof
for both values of $\sigma$, including the lowest blocks.

\proofstep{Gradient products}
For polynomial blocks,
\[
 \|\Gamma(u_i,v_j)\|_{L^2_z(w\dd z)}
 \le\|\sqrt\aaa(u_i)_z\|_{L^\infty_z}
       \|\sqrt\aaa(v_j)_z\|_{L^2_z(w\dd z)}.
\]
Set $a_j=2^{(s+1)j}\|u_j\|_{L^2_z(w\dd z)}$ and
$b_j=2^{(s+1)j}\|v_j\|_{L^2_z(w\dd z)}$. When $i<j-C_0$, the $H_J^s$ norm of the sum is bounded by
the $\ell^2$ norm of $b_j\sum_{i<j-C_0}2^{-\rho i}a_i$, by
\eqref{e:Bernstein} and bounded overlap. Interchanging $u,v$
handles $j<i-C_0$. The comparable-degree
contribution is at most
$C\sum_j2^{-\rho j}a_j\sum_{|k-j|\le C_0}b_k$.
Equation~\eqref{e:discrete-sums} proves \eqref{e:gamma-est}.

For $u\in H_J^s$ and $v\in H_J^{s+1}$, replace $a_j$ by
$2^{sj}\|u_j\|_{L^2_z(w\dd z)}$ and estimate the product in
$H_J^{s-1}$. The two contributions from separated degrees are bounded
by the $\ell^2$ norms of
\[
 a_j\sum_{k<j-C_0}2^{-\rho k}b_k,
 \qquad b_j2^{-j}\sum_{k<j-C_0}2^{(1-\rho)k}a_k;
\]
the comparable sum is unchanged. Hence
\begin{equation}\label{e:lower-Gamma-explicit}
 \|\Gamma(u,v)\|_{H_J^{s-1}}
       \le C\|u\|_{H_J^s}\|v\|_{H_J^{s+1}}.
\end{equation}
For general inputs take Jacobi partial sums in the indicated spaces.
For each bilinear expression $T$ estimated above, the identity
\[
 T(u_n,v_n)-T(u_m,v_m)
 =T(u_n-u_m,v_n)+T(u_m,v_n-v_m)
\]
gives convergence in the output norm. The limits of the products
agree locally on $(0,1)$ with the products of the functions or their
first derivatives, by the weighted derivative estimates and
Cauchy--Schwarz.

For $c,q\in H_J^{s+1}$, the multiplier estimate gives
$cJq\in H_J^{s-1}$, hence $\Lambda^s(cJq)\in H_J^{-1}$.
Also $\Lambda^sJq\in H_J^{-1}$, and
\eqref{e:form-multiplier} defines $c\Lambda^sJq$ in that dual space.
The polynomial commutators satisfy
\[
 [\Lambda^s,c_n]Jq_n-[\Lambda^s,c_m]Jq_m
 =[\Lambda^s,c_n-c_m]Jq_n
       +[\Lambda^s,c_m]J(q_n-q_m).
\]
By \eqref{e:comm} they are Cauchy in $L^2_z(w\dd z)$, with distributional limit
$\Lambda^s(cJq)-c\Lambda^sJq$.
To identify the lower-order commutator, we also need multiplication
on $H_J^{s-2}$. For fixed $c\in H_J^s$, the $L^\infty_z$ embedding
and \eqref{e:mult} give
\[
 \|cv\|_{L^2_z(w\dd z)}\le C\|c\|_{H_J^s}\|v\|_{L^2_z(w\dd z)},
 \qquad
 \|cv\|_{H_J^{s-1}}\le C\|c\|_{H_J^s}\|v\|_{H_J^{s-1}}.
\]
Interpolating these two bounds for the fixed map $v\mapsto cv$ gives
\[
 \|cv\|_{H_J^{s-2}}
 \le C\|c\|_{H_J^s}\|v\|_{H_J^{s-2}},\qquad s>2.
\]
For $c\in H_J^{s+1}$ and $q\in H_J^s$,
\eqref{e:lower-commutator-explicit} makes the polynomial
commutators Cauchy in $L^2_z(w\dd z)$; the multiplier bound just
proved identifies their distributional limit. This defines the
commutator even when its two individual terms lie only in
$H_J^{-1}$.

\subsection{Smooth composition at real orders}\label{ss:Jacobi-composition}
For integers $r\ge0$,
$0\le h\le r$, and $q=2,\infty$, a polynomial $P_n$ of degree
at most $n$ satisfies
\begin{equation}\label{e:Markov}
 \|\aaa^{(r-h)/2}\partial_z^rP_n\|_{L^q_z(w\dd z)}
       \le C(1+n)^{r+h}\|P_n\|_{L^q_z(w\dd z)}.
\end{equation}
For $q=2$ and $h=0$, this is
\eqref{e:shifted-orthogonality-explicit}. To prove the
$L^\infty_z$ bound with $h=0$, put $z=\sin^2y$ and
$T(y)=P_n(\sin^2y)$. This trigonometric polynomial has degree
at most $2n$. Repeated application of
$\partial_z=(\sin2y)^{-1}\partial_y$ gives
\[
 \aaa^{r/2}P_n^{(r)}(\sin^2y)
  =T^{(r)}(y)+\sum_{\ell<r}b_{r\ell}(y)T^{(\ell)}(y),
 \qquad |b_{r\ell}(y)|\le C_r
       \operatorname{dist}(y,\{0,\pi/2\})^{\ell-r}.
\]
On the region where this distance is at least $(1+n)^{-1}$,
Bernstein's inequality for trigonometric polynomials bounds every term by
$C_r(1+n)^r\|P_n\|_{L^\infty_z}$. On the complementary region,
$\aaa^{r/2}\le C_r(1+n)^{-r}$ and Markov's polynomial inequality gives
$\|P_n^{(r)}\|_{L^\infty_z}\le C_r(1+n)^{2r}
\|P_n\|_{L^\infty_z}$. This proves the $h=0$ estimate.

Where $z,1-z\ge(1+n)^{-2}$, the factor
$\aaa^{-h/2}$ is at most $C(1+n)^h$. On
$0<z<(1+n)^{-2}$, apply the polynomial evaluation estimate
with shifted parameters $(A_J+r,B_J+r)$ to $P_n^{(r)}$;
\eqref{e:shifted-orthogonality-explicit} gives
\[
 |P_n^{(r)}(z)|\le C(1+n)^{2r+B_J+1}
                          \|P_n\|_{L^2_z(w\dd z)}.
\]
Consequently
\[
 \begin{split}
 \int_0^{(1+n)^{-2}}w\aaa^{r-h}|P_n^{(r)}|^2\dd z
 &\le C(1+n)^{4r+2B_J+2}\|P_n\|_{L^2_z(w\dd z)}^2
                   \int_0^{(1+n)^{-2}}z^{B_J+r-h}\dd z\\
 &\le C(1+n)^{2r+2h}\|P_n\|_{L^2_z(w\dd z)}^2.
 \end{split}
\]
Here $B_J+r-h>-1$. On the interval adjacent to one, replace
$z$ by $1-z$ and $B_J$ by $A_J$. For the corresponding
$L^\infty_z$ estimates, Markov's polynomial inequality and
$\aaa^{(r-h)/2}\le C(1+n)^{-(r-h)}$ give the same power.
This proves \eqref{e:Markov}.

To estimate $F(q)$ at a real order, telescope the smooth cutoffs of
$q$. With $d_j=L_{j+1}q-L_jq$, the fundamental theorem of calculus gives
\begin{equation}\label{e:composition-telescope}
 F(q)=F(L_0q)+\sum_{j\ge0}g_j,
 \qquad
 g_j=d_j\int_0^1F'(L_jq+td_j)\dd t.
\end{equation}
If $\|q\|_{L^\infty_z}\le K$, uniform boundedness of $L_j$ gives
$|L_jq+td_j|\le C K$ for $0\le t\le1$. Choose a smooth extension
of $F$ to this fixed compact range, agreeing with $F$ on the range
of $q$. The constants below depend on finitely many derivatives
of that extension. For vector-valued $q$, the integrand is the differential of $F$
applied to $d_j$. To justify the series, observe that
\[
 \begin{aligned}
 \sum_{j=0}^m g_j&=F(L_{m+1}q)-F(L_0q),\\
 \|F(L_{m+1}q)-F(q)\|_{L^2_z(w\dd z)}
 &\le C_{F,K}\|L_{m+1}q-q\|_{L^2_z(w\dd z)}\longrightarrow0.
 \end{aligned}
\]
Thus \eqref{e:composition-telescope} holds in $L^2_z(w\dd z)$.

The summands $g_j$ need not be polynomials. To control their Jacobi
coefficients at degrees much larger than $2^j$, we apply $J^m$ to
$g_j$. For integers $m\ge0$ we have
\begin{equation}\label{e:J-power-factorization}
 J^m=\sum_{\ell=0}^{2m}
       \aaa^{\max\{\ell-m,0\}}b_{m\ell}(z)\partial_z^\ell,
 \qquad b_{m\ell}\in C^\infty([0,1]).
\end{equation}
For the induction, applying $\aaa\partial_z^2$ to a term
$\aaa^v b\partial_z^\ell$ produces derivative orders
$\ell+2,\ell+1,\ell$ with coefficients vanishing to orders at least
$v+1,v,\max\{v-1,0\}$, respectively. The first-order part of $J$
produces orders $\ell+1,\ell$ with vanishing orders at least
$v,\max\{v-1,0\}$. Each is bounded below by
$\max\{\ell'-(m+1),0\}$ at derivative order $\ell'$.
In $\partial_z^\ell g_j$, each term is a derivative of $F$ times
a product of polynomial factors, one coming from $d_j$ and the
others from $L_jq+td_j$. If $r_i$ counts the derivatives on the
$i$th factor, then $\sum_i r_i=\ell$. For $v=\max\{\ell-m,0\}$,
$0\le\ell-2v\le\ell$, so we may choose integers $0\le h_i\le r_i$
with $\sum_i h_i=\ell-2v$. This distributes exactly the available
weight, $\prod_i\aaa^{(r_i-h_i)/2}=\aaa^v$. Apply \eqref{e:Markov}
in $L^2_z(w\dd z)$ to the factor from $d_j$ and in $L^\infty_z$
to all the others. The total power of the degree is
\[
 2^{j\sum_i(r_i+h_i)}=2^{j(2\ell-2v)}\le2^{2mj}.
\]
The derivatives of $F$ are bounded on the fixed range, so
\begin{equation}\label{e:composition-high-block}
 \begin{aligned}
 \|(1-J)^mg_j\|_{L^2_z(w\dd z)}
   &\le C_{F,m,\|q\|_{L^\infty_z}}2^{2mj}\|d_j\|_{L^2_z(w\dd z)},\\
 \|g_j\|_{L^2_z(w\dd z)}&\le C_{F,K}\|d_j\|_{L^2_z(w\dd z)}.
 \end{aligned}
\end{equation}
Each $g_j$ is smooth on the closed interval, so its Jacobi norm is
finite at every order. The coefficients of $\Delta_kg_j$ have
$1+\ell_n\sim2^{2k}$; hence
\[
 \|\Delta_kg_j\|_{L^2_z(w\dd z)}
   \le C_{F,m,K}\min\{1,2^{-2m(k-j)}\}\|d_j\|_{L^2_z(w\dd z)}.
\]
For a given real order $r>0$, choose an integer $m$ with $2m>r$.
After multiplication by $2^{rk}$, the convolution kernels are
$2^{r(k-j)}$ for $k\le j$ and $2^{-(2m-r)(k-j)}$ for $k>j$.
The sum of their $\ell^1$ norms is bounded by
$(1-2^{-r})^{-1}+(1-2^{-(2m-r)})^{-1}$.
The initial term in \eqref{e:composition-telescope} satisfies
\[
 \|(1-J)^mF(L_0q)\|_{L^2_z(w\dd z)}\le C_{F,m,K},
\]
since $L_0q$ has bounded degree and coefficients. Young's inequality
for the two summable kernels and \eqref{e:dyadic-equivalence-explicit},
with $d_j=\Delta_{j+1}q$, now give
\[
 \|F(q)\|_{H_J^r}\le C_{F,r,\|q\|_{L^\infty_z}}(1+\|q\|_{H_J^r}).
\]
To include smooth dependence on $z$, treat $z$ as an additional
argument of $F$. For inversion, extend the reciprocal smoothly
outside the fixed positive range of its argument. Finally,
\[
 F(u)-F(v)=\sum_i(u_i-v_i)
       \int_0^1\partial_iF(v+t(u-v))\dd t
\]
and the multiplication estimates give, on a bounded $H_J^s$ set,
\[
 \|F(u)-F(v)\|_{H_J^s}\le C\|u-v\|_{H_J^s},\qquad
 \|F(u)-F(v)\|_{H_J^{s-1}}\le C\|u-v\|_{H_J^{s-1}}.
\]
The order-$s+1$ bound holds on bounded $H_J^{s+1}$ sets.
At a fixed order $r>0$, the proof uses derivatives of the extension
through order $2m+1$, with $m=\lfloor r/2\rfloor+1$;
the difference estimate uses one more derivative.

\subsection{Estimates for the conormal derivative}
For both Jacobi weights in the paper, $\aaa q_z$ extends
continuously to the endpoints already at order $s>D_J$. To see
this, let $q$ be a polynomial of degree at most $Cn$, $n\ge1$.
By \eqref{e:shifted-orthogonality-explicit},
$\|q_z\|_{L^2_z(w\aaa\dd z)}\le Cn\|q\|_{L^2_z(w\dd z)}$.
The polynomial evaluation bound following \eqref{e:Bernstein},
applied to $q_z$ with parameters $(A_J+1,B_J+1)$, gives
\begin{equation}\label{e:conormal-evaluation-explicit}
 |\aaa q_z(z)|\le Cn^{3/2}
 \frac{z(1-z)}{(z+n^{-2})^{(B_J+3/2)/2}
                   (1-z+n^{-2})^{(A_J+3/2)/2}}\|q\|_{L^2_z(w\dd z)}.
\end{equation}
On $0\le z\le1/2$, the factor involving $1-z$ is bounded, and
\[
 \sup_{0\le z\le1/2}
 \frac{z}{(z+n^{-2})^{(B_J+3/2)/2}}
       \le C\max\{1,n^{B_J-1/2}\}.
\]
On $1/2\le z\le1$, the corresponding bound is
$C\max\{1,n^{A_J-1/2}\}$. Hence
\[
 \|\aaa q_z\|_{L^\infty_z}
 \le Cn^{\max\{3/2,A_J+1,B_J+1\}}
                          \|q\|_{L^2_z(w\dd z)}.
\]
For the two scales used here, this exponent equals $D_J$:
$D_J=\alpha+2$ for $(A_J,B_J)=(\alpha+1,1/2)$ and
$D_J=\max\{\alpha+2,7/2\}$ for $(\alpha+1,5/2)$.
For $s>D_J$, Cauchy--Schwarz therefore gives
\[
 \sum_{j\ge0}\bigl(\|\Delta_jq\|_{C^0_z}
            +\|\aaa\partial_z\Delta_jq\|_{C^0_z}\bigr)
 \le C\left(\sum_{j\ge0}2^{-2(s-D_J)j}\right)^{1/2}
          \|q\|_{H_J^s}.
\]
The partial sums and their conormal derivatives therefore converge
uniformly on $[0,1]$. On the open interval their limits are $q$ and
$\aaa q_z$ in distributions. Since $\aaa\partial_z\Delta_j q$ vanishes
at $z=0,1$ for every $j$, we conclude that
\[
 \|q\|_{C^0_z}+\|\aaa q_z\|_{C^0_z}\le C\|q\|_{H_J^s},
 \qquad (\aaa q_z)(0)=(\aaa q_z)(1)=0.
\]

\section{Energy identity for time-dependent forms}
\label{app:moving}
In the local existence proof the acceleration lies in $V^*$, whereas
the velocity is bounded only in $H$. We justify differentiation of
the acoustic energy at this regularity by using the resolvent of the
spatial operator.

\begin{lemma}\label{mf:lem:moving-form}
Let $V$ and $H$ be real Hilbert spaces, with $V$ dense in $H$ and
$\|z\|_H\le C\|z\|_V$. Write $V^*$ for the continuous dual of $V$
and identify $g\in H$ with the functional
$z\mapsto(g,z)_H$. Let $q_t[z,w]$ be symmetric bilinear in
$z,w\in V$, with
\begin{align}
 q&\in W^{1,\infty}_t(0,T;\mathcal L(V,V^*)),\label{mf:eq:form-abstract-Lip}\\
 |q_t[z,w]|&\le C_q\|z\|_{V}\|w\|_{V},\label{mf:eq:form-abstract-bound}\\
 q_t[z,z]+c_H\|z\|_{H}^2&\ge c_V\|z\|_{V}^2,
                      \qquad c_H\ge0,\quad c_V>0.\label{mf:eq:form-abstract-Garding}
\end{align}
In the first condition, $q_t'$ is the time derivative measured in
the norm of $\mathcal L(V,V^*)$. Thus
$q_t-q_s=\int_s^tq_\tau'\dd\tau$ in that norm and
$\|q_t'\|_{\mathcal L(V,V^*)}$ is bounded almost everywhere.
Define $A(t):V\to V^*$ by
$\langle A(t)z,w\rangle=q_t[z,w]$. Suppose
\begin{equation}\label{mf:eq:form-energy-hypotheses}
\begin{gathered}
 u\in L^\infty_t(0,T;V)\cap W^{1,\infty}_t(0,T;H),
 \qquad u_{tt}\in L^2_t(0,T;V^*),\\
 F=u_{tt}+A(t)u\in L^2_t(0,T;H)\,.
\end{gathered}
\end{equation}
Then the following assertions hold.
\begin{enumerate}
\item The solution and its velocity have representatives in
$C([0,T];V)$ and $C([0,T];H)$, respectively.

\item The energy
\begin{equation}\label{mf:eq:abstract-energy}
 \mathscr E(t)=\frac12\|u_t(t)\|_{H}^2+\frac12q_t[u(t),u(t)]
\end{equation}
is absolutely continuous and satisfies
\begin{equation}\label{mf:eq:abstract-energy-identity}
 \mathscr E'(t)=(F(t),u_t(t))_H+\frac12q_t'[u(t),u(t)]
\end{equation}
for almost every $t$. Its integrated identity holds at every pair of times,
including the endpoints.
\end{enumerate}
\end{lemma}
\begin{proof}
\proofstep{Bounds and weak continuity}
Use the Lipschitz representative of $q$ and set
\[
 a_t[z,w]=q_t[z,w]+c_H(z,w)_H,
 \qquad \langle B_tz,w\rangle=a_t[z,w].
\]
By the continuous embedding $V\hookrightarrow H$,
\begin{equation}\label{mf:eq:shifted-form-equivalent-abstract}
 c_V\|z\|_{V}^2\le a_t[z,z]\le C\|z\|_{V}^2,
\end{equation}
where $C$ depends on $C_q$, $c_H$, and the embedding
$V\hookrightarrow H$.
With $v=u_t$ and $\widetilde F=F+c_Hu$, the equation is
$v_t+B_tu=\widetilde F$, and
$v\in W^{1,2}_t(0,T;V^*)$.
For $\psi\in V$,
\[
 (v(t)-v(s),\psi)_H
       =\int_s^t\langle v_\tau,\psi\rangle\dd\tau.
\]
Let $M=\|v\|_{L^\infty_t(0,T;H)}$. For Lebesgue times $s,t$,
$h\in H$, and $\psi\in V$, the preceding identity gives
\[
 |(v(t)-v(s),h)_H|
 \le2M\|h-\psi\|_H
    +|t-s|^{1/2}\|v_t\|_{L^2_t(0,T;V^*)}\|\psi\|_V.
\]
Since $V$ is dense in $H$, this estimate gives a uniformly
continuous representative of $(v,h)_H$ for every $h\in H$. The
bound $|(v,h)_H|\le M\|h\|_H$ extends to all times, and thus
$v\in C_w([0,T];H)$. For $u$, we already have continuity into
$H$. Given a sequence of Lebesgue times approaching $t$, the uniform
$V$ bound gives a weakly convergent subsequence in $V$. Its limit must
equal $u(t)$ by continuity into $H$. This identifies the weak $V$
value at every $t$ and gives $u\in C_w([0,T];V)$.

\proofstep{Resolvent regularization}
We regularize $u$ and $v$ by the same symmetric operator, so that
the two terms containing $B_t$ cancel in the energy derivative.
For $\epsilon>0$ and $f\in V^*$, let $J_\epsilon(t)f\in V$
be the solution of
\begin{equation}\label{mf:eq:variational-J-def}
 (J_\epsilon(t)f,w)_H
     +\epsilon a_t[J_\epsilon(t)f,w]=\langle f,w\rangle,
 \qquad w\in V.
\end{equation}
The form on the left is bounded and coercive with constant
$\epsilon c_V$. The Lax--Milgram theorem gives a unique solution and
$\|J_\epsilon\|_{\mathcal L(V^*,V)}\le(\epsilon c_V)^{-1}$.
The defining equation and symmetry imply
\[
 \langle f,J_\epsilon g\rangle=\langle g,J_\epsilon f\rangle.
\]
Subtracting the equations at times $s$ and $t$ gives
\begin{equation}\label{mf:eq:resolvent-time}
 \begin{aligned}
 J_\epsilon(t)-J_\epsilon(s)
   &=-\epsilon J_\epsilon(t)(B_t-B_s)J_\epsilon(s),\\
 J_\epsilon'&=-\epsilon J_\epsilon B_t'J_\epsilon
       \quad\text{a.e.}
 \end{aligned}
\end{equation}
Indeed, the first identity bounds
$\|J_\epsilon(t)-J_\epsilon(s)\|_{\mathcal L(V^*,V)}$ by
$\epsilon(\epsilon c_V)^{-2}\|B_t-B_s\|_{\mathcal L(V,V^*)}$.
Taking the difference quotient at a Lebesgue point of $B_t'$ gives
the second identity, and symmetry gives
\begin{equation}\label{mf:eq:J-prime-pairing}
 \langle f,J_\epsilon'g\rangle
       =-\epsilon q_t'[J_\epsilon f,J_\epsilon g].
\end{equation}
Set $p_\epsilon=J_\epsilon v$ and $r_\epsilon=J_\epsilon u$.
Differentiating gives
\[
 (p_\epsilon)_t=J_\epsilon'v+J_\epsilon v_t,
 \qquad (r_\epsilon)_t=J_\epsilon'u+J_\epsilon v,
\]
so both belong to $W^{1,2}_t(0,T;V)$. Their continuous representatives
agree with the pointwise definitions, since
$v\in C([0,T];V^*)$, $u\in C([0,T];H)$, and
$J_\epsilon\in C([0,T];\mathcal L(V^*,V))$.

Define the regularized energy by
\begin{equation}\label{mf:eq:regularized-form-energy}
 \mathscr E_\epsilon
 =\frac12(v,J_\epsilon v)_H
    +\frac1{2\epsilon}
        \bigl(\|u\|_{H}^2-(u,J_\epsilon u)_H\bigr).
\end{equation}
Testing \eqref{mf:eq:variational-J-def} for $r_\epsilon$ with $u$
identifies the potential energy term with $a_t[u,r_\epsilon]/2$.
In the kinetic energy we write $(v,p_\epsilon)_H=\langle v,p_\epsilon\rangle_{V^*,V}$.
The curves $v$ and $p_\epsilon$ are absolutely continuous into
$V^*$ and $V$, respectively. For $s,t\in[0,T]$,
\[
 \begin{split}
 \langle v(t),p_\epsilon(t)\rangle-\langle v(s),p_\epsilon(s)\rangle
 &=\langle v(t)-v(s),p_\epsilon(t)\rangle+\langle v(s),p_\epsilon(t)-p_\epsilon(s)\rangle .
 \end{split}
\]
The two factors without time differences are bounded in $V$ and
$V^*$. Thus the pairing is absolutely continuous, and its derivative
at common points of differentiability is
\[
 \langle v_t,p_\epsilon\rangle+\langle v,(p_\epsilon)_t\rangle
 =2\langle v_t,p_\epsilon\rangle+\langle v,J_\epsilon'v\rangle .
\]
Substituting \eqref{mf:eq:J-prime-pairing} into the derivatives of
the two terms in \eqref{mf:eq:regularized-form-energy} gives
\begin{align*}
 \frac12\frac\dd{\dd t}(v,J_\epsilon v)_H
   &=\langle v_t,p_\epsilon\rangle
          -\frac\epsilon2q_t'[p_\epsilon,p_\epsilon],\\
 \frac\dd{\dd t}
    \frac{\|u\|_{H}^2-(u,J_\epsilon u)_H}{2\epsilon}
   &=\epsilon^{-1}(v,u-r_\epsilon)_H
          +\frac12q_t'[r_\epsilon,r_\epsilon].
\end{align*}
For $g\in H$, the defining equation gives
$B_tJ_\epsilon g=\epsilon^{-1}(g-J_\epsilon g)$.
The symmetry of $J_\epsilon$ therefore yields
\[
 \epsilon^{-1}(v,u-r_\epsilon)_H
   =(v,B_tr_\epsilon)_H
   =(B_tp_\epsilon,u)_H=a_t[p_\epsilon,u].
\]
Adding the two derivatives and testing
$v_t+B_tu=\widetilde F$ against $p_\epsilon$ therefore gives
\begin{equation}\label{mf:eq:regularized-energy-derivative}
 \mathscr E_\epsilon'
  =(\widetilde F,p_\epsilon)_H
      +\frac12q_t'[r_\epsilon,r_\epsilon]
      -\frac\epsilon2q_t'[p_\epsilon,p_\epsilon].
\end{equation}

\proofstep{The energy identity and strong continuity}
Fix $t$. For $g\in H$, test \eqref{mf:eq:variational-J-def}
with $w=J_\epsilon g$. Completing the square gives
\[
 \epsilon a_t[J_\epsilon g,J_\epsilon g]
      +\|J_\epsilon g-g/2\|_H^2=\tfrac14\|g\|_H^2.
\]
In particular,
\[
 \epsilon\|J_\epsilon g\|_V^2\le\frac{\|g\|_H^2}{4c_V},
 \qquad \|J_\epsilon g\|_H\le\|g\|_H.
\]
For $z\in V$, put $r=J_\epsilon z$ and test with $w=r-z$.
Symmetry gives
\[
 \|r-z\|_H^2+\frac\epsilon2a_t[r,r]
       +\frac\epsilon2a_t[r-z,r-z]
       =\frac\epsilon2a_t[z,z].
\]
Thus $r\to z$ in $H$ and $a_t[r,r]\le a_t[z,z]$.
The uniform $V$ bound and the $H$ limit imply $r\rightharpoonup z$
in $V$. Hence $a_t[r,z]\to a_t[z,z]$, and
\[
 0\le a_t[r-z,r-z]
 \le2a_t[z,z]-2a_t[r,z]\longrightarrow0.
\]
The lower bound in \eqref{mf:eq:shifted-form-equivalent-abstract}
therefore gives $J_\epsilon z\to z$ in $V$.

For arbitrary $g\in H$ and $z\in V$, the preceding bounds give
\begin{align*}
 \|J_\epsilon g-g\|_H
   &\le2\|g-z\|_H+\|J_\epsilon z-z\|_H,\\
 \bigl(\epsilon a_t[J_\epsilon g,J_\epsilon g]\bigr)^{1/2}
   &\le\tfrac12\|g-z\|_H
           +\bigl(\epsilon a_t[z,z]\bigr)^{1/2}.
\end{align*}
Letting $\epsilon\downarrow0$ and then $z\to g$ in $H$ gives
\[
 J_\epsilon g\to g\text{ in }H,\qquad
 J_\epsilon z\to z\text{ in }V,\qquad
 \epsilon a_t[J_\epsilon g,J_\epsilon g]\to0.
\]
These limits apply to $g=v(t)\in H$ and $z=u(t)\in V$ at every
time. Since the second term in
\eqref{mf:eq:regularized-form-energy} is $a_t[u,r_\epsilon]/2$,
\begin{equation}\label{mf:eq:regularized-energy-pointwise}
 \mathscr E_\epsilon(t)\longrightarrow
 \widetilde{\mathscr E}(t)
   :=\tfrac12\|v(t)\|_{H}^2+\tfrac12a_t[u(t),u(t)].
\end{equation}
The three terms in \eqref{mf:eq:regularized-energy-derivative} satisfy
\[
 \begin{aligned}
 |(\widetilde F,p_\epsilon)_H|
     &\le\|\widetilde F\|_H\|v\|_H,\\
 |q_t'[r_\epsilon,r_\epsilon]|
     &\le C a_t[r_\epsilon,r_\epsilon]\le C a_t[u,u],\\
 \epsilon|q_t'[p_\epsilon,p_\epsilon]|
     &\le C\epsilon a_t[p_\epsilon,p_\epsilon]\le C\|v\|_H^2.
 \end{aligned}
\]
The right-hand sides are integrable by \eqref{mf:eq:form-energy-hypotheses}.
For almost every $t$, $p_\epsilon\to v$ in $H$, $r_\epsilon\to u$ in $V$,
and $\epsilon a_t[p_\epsilon,p_\epsilon]\to0$. Integrating
\eqref{mf:eq:regularized-energy-derivative} on $[s,t]$, dominated
convergence on the right and \eqref{mf:eq:regularized-energy-pointwise}
at $s,t$ give, for $0\le s\le t\le T$,
\[
 \widetilde{\mathscr E}(t)-\widetilde{\mathscr E}(s)
  =\int_s^t(\widetilde F,v)_H\dd\tau
       +\frac12\int_s^tq_\tau'[u,u]\dd\tau.
\]
Since $\tfrac12\partial_t\|u\|_H^2=(u,v)_H$, subtracting
$c_H\int_s^t(u,v)_H\dd\tau$ gives the integrated identity
\eqref{mf:eq:abstract-energy-identity} and the absolute continuity of
$\mathscr E$.

Fix $s$ and use the norm
$\|(h,z)\|_{H\times V,s}^2=\|h\|_{H}^2+a_s[z,z]$. Then
\[
 \begin{aligned}
 |(a_t-a_s)[u(t),u(t)]|
       &\le C|t-s|\|u\|_{L^\infty_t(0,T;V)}^2,\\
 \|(v(t),u(t))\|_{H\times V,s}^2
 &=2\widetilde{\mathscr E}(t)+(a_s-a_t)[u(t),u(t)]
 \longrightarrow2\widetilde{\mathscr E}(s).
 \end{aligned}
\]
Weak continuity and convergence of the norm in this fixed Hilbert
space give $(v(t),u(t))\to(v(s),u(s))$ in $H\times V$,
with one-sided limits at $0$ and $T$.
\end{proof}

\section*{Statements and Declarations}
\subsection*{Funding}
G.C.\ was partially supported by NSF Grants DMS-2350301 and
CAREER-DMS-2540992, by the Simons Foundation MP-TSM-00002258,
and by the AMS Stefan Bergman Fellowship.
Z.L.\ is supported in part by the National Natural Science Foundation
of China (No.~12494544).

\subsection*{Data availability}
No datasets were generated or analysed during the present theoretical study.

\subsection*{Computational assistance}
OpenAI's ChatGPT/Codex was used during revision for structural and
expository editing, primary-literature retrieval and citation checking,
development and examination of candidate mathematical arguments,
and LaTeX production. The authors are responsible for the final
mathematical statements, proofs, citations, and presentation.

\end{document}